\documentclass[11pt]{article}
\usepackage[T1]{fontenc}
\usepackage[utf8]{inputenc}
\usepackage{lmodern,microtype,amsmath,amssymb,amsthm,mathtools,mathrsfs,bm}
\usepackage[hmargin=0.94in,vmargin=0.94in]{geometry}
\usepackage{graphicx,enumitem,xcolor,fancyhdr}
\usepackage[numbers,sort&compress]{natbib}

\usepackage{tikz}
\usetikzlibrary{arrows.meta,positioning,calc}
\usepackage{hyperref}
\definecolor{ink}{RGB}{0,0,0}
\hypersetup{colorlinks=true,linkcolor=ink,citecolor=ink,urlcolor=ink,
 pdftitle={Two steady Kolmogorov flows with nonsmooth Euler limits on a fixed torus},
 pdfauthor={Chen Gao and Zhiwu Lin},
 pdfsubject={Stationary Navier--Stokes approximation of selected nonsmooth Euler flows},
 pdfkeywords={stationary Navier--Stokes, vanishing viscosity, Kolmogorov flow, Reeb graph, internal layers}}
\setlist{leftmargin=1.65em,itemsep=3pt,topsep=5pt}
\newtheorem{theorem}{Theorem}[section]
\newtheorem{proposition}[theorem]{Proposition}
\newtheorem{lemma}[theorem]{Lemma}
\newtheorem{corollary}[theorem]{Corollary}
\newtheorem*{mainrealization}{Main theorem}
\theoremstyle{definition}\newtheorem{definition}[theorem]{Definition}
\theoremstyle{remark}\newtheorem{remark}[theorem]{Remark}
\numberwithin{equation}{section}
\newcommand{\T}{\mathbb T}\newcommand{\R}{\mathbb R}
\newcommand{\doi}[1]{\href{https://doi.org/#1}{doi:\nolinkurl{#1}}}

\title{\bfseries Two steady Kolmogorov flows with\\ nonsmooth Euler limits on a fixed torus}
\author{Chen Gao \and Zhiwu Lin}
\date{}
\makeatletter
\renewcommand*\l@section[2]{\addpenalty{-300}\addvspace{.46em}%
  \begingroup\bfseries\@dottedtocline{1}{0em}{2.25em}{#1}{#2}\endgroup
  \nobreak}
\renewcommand*\l@subsection{\@dottedtocline{2}{2.25em}{2.95em}}
\makeatother
\begin{document}
\maketitle
\begin{abstract}
On a rectangular torus of aspect ratio sufficiently close to one
from below, we construct two smooth steady Kolmogorov flows for
every sufficiently small viscosity $\nu$. They are the only solutions
in a fixed $C^2$ neighborhood of the cellular streamfunction in the
centrally even, mean-zero class. The force is proportional to viscosity.
As viscosity vanishes on this fixed torus, the two branches
converge to distinct stationary Euler flows.

Each limiting flow satisfies a flux law on the graph of its
streamlines. This law forces a logarithmic
singularity in the fourth derivative of the streamfunction.
The first viscous correction to the vorticity also has a
logarithmic singularity. We
determine the resulting Sobolev rates, including the two thresholds
$5/2$ and $9/2$, and compute the coefficient of $\nu|\log\nu|$ in
the uniform vorticity error.

We transport the streamlines to a fixed graph and balance the normal
diffusion coefficients at each saddle. It then suffices to solve
a scalar advection--diffusion equation for sources whose time average
vanishes along almost every orbit. An estimate based on each
competing solution's own drift rules out any further solutions
in the fixed neighborhood.

\end{abstract}

{\small\tableofcontents}
\clearpage
\section{Introduction}\label{in17:introduction}
Okamoto's computations of nearly singular Kolmogorov flows
\cite{Okamoto1996,Okamoto1998} suggest that a smooth periodic force
can sustain stationary flows whose inviscid limit loses regularity
inside the fluid. We prove this phenomenon on fixed rectangular
tori close to the square. There is no boundary. The loss of regularity
occurs on streamlines passing through hyperbolic stagnation points.
It is mild enough that vorticity converges uniformly, yet strong
enough to determine a sharp threshold for convergence in Sobolev norms.

\subsection{Equation and main result}\label{in17:problem}
On $\T^2=(\R/2\pi\mathbb Z)^2$ put
\[
 D_\alpha=\alpha^2\partial_x^2+\partial_y^2,\qquad
 A_\alpha=\operatorname{diag}(\alpha^2,1),\qquad
 J(f,g)=f_xg_y-f_yg_x.
\]
We seek real periodic streamfunctions satisfying
\begin{equation}\label{in17:NS}
 \nu(D_\alpha^2\psi+\cos y)+J(\psi,D_\alpha\psi)=0,\qquad
 \omega=D_\alpha\psi,\qquad \nu>0 .
\end{equation}
We use normalized area $dm=(2\pi)^{-2}dx\,dy$ for spatial averages,
norms and inner products. We write
$\langle u\rangle=\int_{\T^2}u\,dm$ and
$\langle u,v\rangle=\int_{\T^2}uv\,dm$.
Sublevel and coarea integrals use ordinary area and length.
For $z=(x,y)$ and $k\in\mathbb Z^2$, we write
$\widehat u(k)=\int_{\T^2}u(z)e^{-ik\cdot z}\,dm(z)$.
We use Fourier weight $(1+|k|^2)^s$ in the squared $H^s$ norm.

For a space $X$ of real-valued functions on $\T^2$, set
\[
 X_{\mathrm{ce},0}
 :=\{u\in X:u(-x,-y)=u(x,y),\ \langle u\rangle=0\}.
\]%
This symmetry fixes the phase locally. For $C^2$ streamfunctions
we interpret \eqref{in17:NS} in distributions, with
$J(\psi,D_\alpha\psi)=\operatorname{div}[(D_\alpha\psi)(-\psi_y,\psi_x)]$.
Define
\begin{equation}\label{in17:HC}
 H=-\tfrac12(\cos x+\cos y),\qquad H_{\mathrm a}=\tfrac12(\cos x-\cos y).
\end{equation}
Exchanging $x$ and $y$ fixes $H$ and changes the sign of $H_{\mathrm a}$.
The functions $H$ and $H_{\mathrm a}$ are orthogonal, with
$\langle H_{\mathrm a},H_{\mathrm a}\rangle=1/4$. We distinguish the two branches by the
projection coefficient
\[
 \mathfrak m(u):=\frac{\langle u,H_{\mathrm a}\rangle}{\langle H_{\mathrm a},H_{\mathrm a}\rangle}
          =4\langle u,H_{\mathrm a}\rangle.
\]
Equivalently, $\mathfrak m(u)$ is the coefficient of $\cos x$ minus that of
$\cos y$ in the real Fourier expansion of $u$.

In estimates, $C$ denotes a positive constant that may change from line to line.
In the theorem below, $a\lesssim b$ means $a\le M b$ for a constant
$M>0$ independent of $\nu$, and $a\asymp b$ means that both
$a\lesssim b$ and $b\lesssim a$ hold. The constants may depend on the
fixed aspect ratio, the branch and the exponents indicated by subscripts.

\begin{mainrealization}
There exist $\eta_{\rm asp}>0$ and an open ball $\mathcal O$ centered
at $H$ in $C^2_{\mathrm{ce},0}$ such that the following conclusions hold
for every fixed $1-\eta_{\rm asp}<\alpha_0<1$. Set $D=D_{\alpha_0}$.

\smallskip
\noindent\textup{\bfseries (i) Two viscous branches and their Euler limits.}
There exists $\nu_0=\nu_0(\alpha_0)>0$ such that, for every $0<\nu<\nu_0$,
equation \eqref{in17:NS} at $\alpha=\alpha_0$ has exactly two distributional
solutions in $\mathcal O$. We label them $\psi_\pm^\nu$ so that
\[
 \mathfrak m(\psi_-^\nu)<0<\mathfrak m(\psi_+^\nu).
\]
Both solutions are smooth. At each solution the linearization with
respect to $\psi$ is an isomorphism $H^4_{\mathrm{ce},0}\to L^2_{\mathrm{ce},0}$,
and the corresponding branch admits a local real-analytic continuation
in $(\alpha,\nu)$ at positive viscosity.

The two branches have distinct limits $\Psi_-$ and $\Psi_+$.
Each solves the stationary Euler equation $J(\Psi_\pm,D\Psi_\pm)=0$.
For every $1<p<\infty$,
\[
 \psi_\pm^\nu\longrightarrow\Psi_\pm
 \quad\text{strongly in }W^{4,p}\quad\text{as }\nu\downarrow0.
\]
Each limit belongs to $C^{3,\beta}$ for every $0<\beta<1$.
Neither belongs to $C^{3,1}$, hence neither is $C^4$.

For \textup{(ii)} and \textup{(iii)}, fix either sign and write
$(\psi^\nu,\Psi_*)=(\psi_\pm^\nu,\Psi_\pm)$. Set
\[
 \Omega_*=D\Psi_*,\qquad r_\nu=\psi^\nu-\Psi_*,\qquad \epsilon=\sqrt\nu.
\]

\smallskip
\noindent\textup{\bfseries (ii) First-order correction and Sobolev thresholds.}
There is a nonzero first-order correction $r_1$ such that
$r_\nu/\nu\to r_1$ strongly in $H^s$ for every $s<5/2$ and in $W^{2,p}$
for every $1<p<\infty$ as $\nu\downarrow0$. The two Sobolev thresholds
are sharp in the sense that
\[
 r_1\in\Bigl(\bigcap_{s<5/2}H^s\Bigr)\setminus H^{5/2},\qquad
 \Psi_*\in\Bigl(\bigcap_{s<9/2}H^s\Bigr)\setminus H^{9/2}.
\]
The remainder after subtracting the first-order term satisfies
\[
 \|r_\nu-\nu r_1\|_{H^2}\asymp\nu\sqrt{\epsilon(1+|\log\epsilon|)}.
\]
Since $r_\nu\notin H^s$ for $s\ge9/2$, the estimates
at and above the second threshold concern $\psi^\nu$ itself. We have
\begin{equation}\label{in17:realization}
\begin{aligned}
 \|r_\nu\|_{H^{5/2}}&\asymp\nu\sqrt{|\log\nu|},&
 \|r_\nu\|_{H^s}&\asymp_s\epsilon^{9/2-s} &&(5/2<s<9/2),\\
 \|\psi^\nu\|_{H^{9/2}}&\asymp\sqrt{|\log\nu|},&
 \|\psi^\nu\|_{H^s}&\asymp_s\epsilon^{9/2-s} &&(s>9/2).
\end{aligned}
\end{equation}

\smallskip
\noindent\textup{\bfseries (iii) Uniform vorticity error and classical norms.}
For a positive constant $K_*$ given in \eqref{sharp:constant},
\[
 \|D\psi^\nu-\Omega_*\|_\infty
      = K_*\,\nu|\log\nu|+O(\nu).
\]
For $0<\beta<1$ and $2\le p<\infty$,
\[
 \|r_\nu\|_{C^{3,\beta}}\asymp_\beta\epsilon^{1-\beta},
 \qquad \|r_\nu\|_{W^{4,p}}\asymp_p\epsilon^{1/p}.
\]
For $1<p<2$ the upper bound carries an additional
logarithmic factor. In this range,
\[
 \epsilon^{1/p}\lesssim_p\|r_\nu\|_{W^{4,p}}
 \lesssim_p\epsilon^{1/p}(1+|\log\epsilon|)^{1/p-1/2}.
\]
\end{mainrealization}

At $\alpha=1$ the only mean-zero solution at positive viscosity
is the laminar state $-\cos y$ (Corollary~\ref{cg17:rigidity}).
The order of limits is therefore essential. The theorem neither identifies any numerically
continued component nor classifies flows outside this symmetry class
and neighborhood. The count is proved in Corollary~\ref{dec:count},
nondegeneracy in Theorem~\ref{dec:analytic}, and the rates in
Theorems~\ref{fin:physicalprofile}, \ref{dec:spectrum},
\ref{sharp:exact} and Corollaries~\ref{fin:endpoint}, \ref{dec:holder}.
The two nonmembership statements have independent proofs: the orbit
primitive obstructs $H^{5/2}$ in Theorem~\ref{fin:physicalprofile};
the limiting Fourier bands exclude $H^{9/2}$ in Theorem~\ref{dec:spectrum}.
The lower bounds for the first two derivatives of $Dr_\nu$ hold on either side of
\emph{any} regular arc of a saddle level (Theorem~\ref{arc:sharp}).
Each branch is bi-Lipschitz in $H^3$ when parametrized by
$\nu^{3/4}$ (Corollary~\ref{fin:speed}).

\paragraph{Physical normalization.}
Put $X=x/\alpha$ and
$\widetilde\psi(X,y)=\psi(\alpha X,y)$ on the rectangle of periods
$(2\pi/\alpha,2\pi)$. The velocity
$u=(\widetilde\psi_y,-\widetilde\psi_X)$ has zero mean. Our
signed vorticity is $\Delta\widetilde\psi$, the negative of the
usual scalar curl of this velocity. Equation~\eqref{in17:NS} is the
curl equation for
\begin{equation}\label{in17:momentum}
 (u\cdot\nabla)u+\nabla p
       =\kappa_{\rm phys}\Delta u+\kappa_{\rm phys}(\sin y,0),
 \qquad \kappa_{\rm phys}=\alpha\nu=\mathrm{Re}^{-1}.
\end{equation}
Here $\mathrm{Re}=(\alpha\nu)^{-1}$ is the Reynolds number.
The curl-free velocity residual has zero mean and therefore is a periodic
gradient; thus a smooth solution of \eqref{in17:NS} supplies a periodic
pressure. Fixing the streamfunction mean removes its additive constant.
It does not introduce arbitrary constant harmonic velocities.

The forcing profile is fixed and its amplitude is proportional to physical
viscosity. In this normalization the coefficient of
$\kappa_{\rm phys}|\log\kappa_{\rm phys}|$ in the vorticity error
is $K_*/\alpha_0$. The ratio of force amplitude to viscosity
tends to zero for $o(\kappa_{\rm phys})$ forcing and diverges for a
fixed positive amplitude. The laminar solution is
$\psi=-\cos y$ for every aspect and viscosity. Both branches here
have a nonzero first $x$ harmonic of the streamfunction and hence a
nonzero vertical velocity.

\subsection{Proof strategy: selection, realization and sharp scales}
\label{in17:organization}
There are two distinct small parameters. We first set viscosity to
zero \emph{after} extracting a constraint in which viscosity has
canceled. Varying the aspect in this constraint gives exactly two
near-cellular candidates at each admissible fixed aspect. We then
hold the aspect fixed and restore viscosity near each candidate.
The first argument gives a necessary law for general Morse limits;
the second proves sufficiency for these two states. A final estimate
in physical coordinates is needed to exclude solutions that do not
start in the coordinates used for construction.

\paragraph{Selection.}
The Euler equation
\begin{equation}\label{in17:Euler}
 J(\Psi,\Omega)=0,\qquad \Omega=D_\alpha\Psi
\end{equation}
only says that vorticity is constant along connected streamlines.
For an additional condition, test \eqref{in17:NS} with a function
$v$ constant along the \emph{viscous} streamlines. The transport term
vanishes before we divide by viscosity, leaving
\begin{equation}\label{in17:divided}
 a_\alpha(\omega,v)=\langle\cos y,v\rangle,\qquad
 a_\alpha(u,v)=\langle\nabla u\cdot A_\alpha\nabla v\rangle .
\end{equation}
Let $\mathcal I_\psi$ denote the mean-zero $H^1$ functions annihilated by
$J(\psi,\cdot)$ and $E_\psi^\alpha$ the Dirichlet projection onto
this space for $a_\alpha$.
Since $D_\alpha\cos y=-\cos y$, \eqref{in17:divided} gives
$E_\psi^\alpha\omega=E_\psi^\alpha\cos y$.

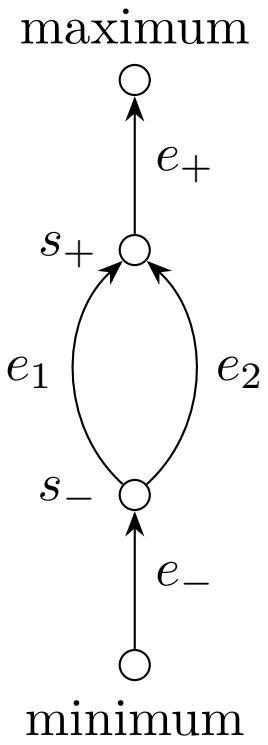
\begin{figure}[htbp]
\centering
\begin{tikzpicture}[scale=.9,>=Stealth,every node/.style={font=\small}]
 \node[circle,draw,inner sep=2pt,label=below:{minimum}] (m) at (0,0) {};
 \node[circle,draw,inner sep=2pt,label=left:{$s_-$}] (a) at (0,1.25) {};
 \node[circle,draw,inner sep=2pt,label=left:{$s_+$}] (b) at (0,3.05) {};
 \node[circle,draw,inner sep=2pt,label=above:{maximum}] (M) at (0,4.3) {};
 \draw[->] (m)--node[right]{$e_-$}(a);
 \draw[->] (a) to[bend left=48] node[left]{$e_1$} (b);
 \draw[->] (a) to[bend right=48] node[right]{$e_2$} (b);
 \draw[->] (b)--node[right]{$e_+$}(M);
 \node[align=left,text width=8cm,anchor=west] at (2,2.15)
 {The level parameter increases along each edge. The central involution
 exchanges $e_1$ and $e_2$. Their conductances and selected currents
 agree. At each saddle, their respective sums match the conductance
 and current of the outer edge.};
\end{tikzpicture}
\caption{The split-saddle Reeb graph near the cellular state. The symbols
$s_-<s_+$ order critical values; they do not prescribe which of the
fixed spatial saddle points has the lower value.}
\label{in17:reeb}
\end{figure}

Without imposing symmetry, we show in Section~\ref{cg17:bounds-section}
that the family of vorticities is precompact in $C^0$. If the limit
streamfunction is a $C^2$ Morse function, we can approximate every
invariant test for the limit by invariant tests for the viscous flows.
In particular, the limit is a \emph{selected state}:
\[
         D_\alpha\Psi=E_\Psi^\alpha\cos y.
\]
This is an equation for the geometry as well as the vorticity.
The Reeb graph is obtained by collapsing each connected component
of a level set to a point. On an edge, with $s=\Psi$, write $\Omega=-F_e(\Psi)$.
If $\tau_e,P_e,C_e$ are respectively the integrals of
$1,\nabla\Psi\cdot A_\alpha\nabla\Psi,\cos y$ against
$d\ell/|\nabla\Psi|$ on that component, the selected equation gives
\begin{equation}\label{in17:graph-system}
                 (P_e F_e')'=C_e,\qquad P_e'=-F_e\tau_e .
\end{equation}
Vertex conditions follow from the full class of tests.
A function of the level alone would not distinguish the two middle
edges in Figure~\ref{in17:reeb}.

Central evenness exchanges those two edges. It reduces the problem to
a single law with a useful global formula:
\[
              F'(s)=\frac{\int_{\{\Psi<s\}}\cos y}
                                {\int_{\{\Psi<s\}}D_\alpha\Psi}.
\]
On compact interior level intervals, the slope is differentiable
in every finite $L^p(ds)$, $p>1$, even when the two saddle heights
merge. At extrema we instead differentiate the spatial gradient
using the cancellation in \eqref{oudec:cancel-gradient}. Section~\ref{ou17:geometry-selection} uses these two facts to solve the selected equation through the
square. The selected states near $H$ form a single curve
parametrized by $\mu=\mathfrak m(\Psi)$. Along this curve the aspect parameter
$\gamma(\mu)=1-\alpha(\mu)^2$ satisfies
\[
 \gamma(\mu)=8\Gamma\mu^2+o(\mu^2),\qquad
 \gamma'(\mu)=16\Gamma\mu+o(|\mu|),
\]
where $0.1943<\Gamma<0.1960$ is the capacity in \eqref{ou17:cp-Gamma}.
We prove the derivative formula separately. It shows that $\gamma$
is strictly monotone on each side of $\mu=0$. Thus each sufficiently
small $\gamma>0$ gives exactly two selected states near $H$, one for
each sign of $\mu$. At each state, the selection equation has an
invertible linearization with respect to $\Psi$ at fixed aspect ratio.

The two signs come from a one-dimensional obstruction at the square.
One first solves an augmented equation using $\mu$ as a coordinate.
The energy--enstrophy identity then determines the aspect ratio.
The leading contribution of the higher modes is quadratic in the
first variation. We compute it by solving a variational problem
on the Reeb graph of the square flow.
The inverse of the selected derivative grows like $|\mu|^{-1}$,
with the rank-one leading term given by \eqref{oudec:residue}. It is essential
below that we invert at a \emph{fixed} nonzero $\mu$.

Write $\Psi_\mu=\Psi(\mu)$ for the curve.
Let $v=(x_v,y_v)$ be a saddle whose height $s_v=\Psi_\mu(v)$
differs from that of the other saddle. On an incident edge $e$,
the orbit period is $t_e\log|s-s_v|+O(1)$, $t_e<0$, and $P_e(v):=\lim_{s\to s_v}P_e(s)>0$, with the limit
taken along $e$. The two
equations in \eqref{in17:graph-system} give, with
$F_v=F_e(s_v)$ and $a_v=F_e'(s_v)$,
\begin{equation}\label{in17:log-coefficient}
 F_e''(s)=A_v\log|s-s_v|+O(1),\qquad
 A_v=\frac{t_e}{P_e(v)}(\cos y_v+F_va_v).
\end{equation}
The coefficient is common to the incident edges. It is nonzero:
$\cos y_v=\pm1$, $F_v$ is small and $a_v$ stays bounded.
Section~\ref{ou17:saddle-section} recovers the full singular tensor
\eqref{dec:tensor} and the sharp $r\log(1/r)$ modulus of the third
derivative. In particular, the logarithm is forced by the flux law.

\paragraph{Realization: which equation should be inverted?}
Write $f=\Psi_*$ for one of the two targets and put
\[
 T=J(f,\cdot),\qquad U(\psi)=E_\psi^{\alpha_0}\cos y,\qquad
 g_*=D\Omega_*+\cos y.
\]
At the fixed aspect $\alpha_0$, write
$\mathcal F_\nu(\psi)=J(\psi,D\psi)+\nu(D^2\psi+\cos y)$ for the
residual in \eqref{in17:NS}. Then $\mathcal F_\nu(f)=\nu g_*$.
On almost every connected
regular orbit $g_*$ has mean zero in travel time. Denote the orbit
average by $\mathcal P$ and call such a source \emph{compatible}.
Testing $(T+\nu D)u=\nu h$ against invariants when $\mathcal P h=0$
shows that the mean-zero unknown satisfies $E_*u=0$, where
$E_*=E_f^{\alpha_0}$. Thus compatibility is an $L^2$ condition on the
\emph{source}, whereas the fast space $\mathcal V_*=\ker E_*$ is
a Dirichlet complement in mean-zero $H^1$ for the \emph{unknown}.
Even the constant of integration on each orbit depends on this distinction.

Why not split the vorticity relative to $f$ and perturb the split?
A small angular deformation of a regular annulus can change the
invariant projection by exactly one in the Dirichlet operator norm
(Theorem~\ref{ge17mv:chart-failure}). An invariant oscillating rapidly
in the new level coordinate oscillates along the old orbits.
Furthermore, expanding transport about $f$ produces a change of
drift with no small factor of viscosity. We remove both difficulties
by solving for the geometry as part of the change of variables.

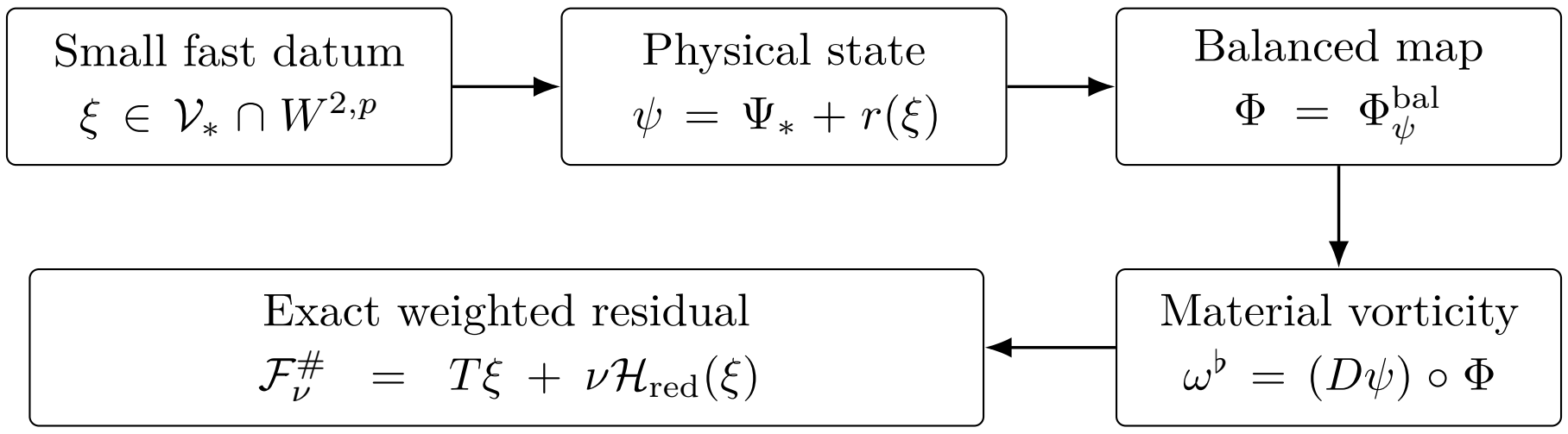
\begin{figure}[!htbp]
\centering
\begin{tikzpicture}[
  >=Latex,
  every node/.style={font=\small},
  materialbox/.style={draw=ink!65,rounded corners=2pt,
    fill=ink!3,align=center,text width=3.15cm,minimum height=1.20cm},
  materialarrow/.style={->,draw=ink!85,line width=.65pt}
]
  \tikzset{materialbox/.append style={draw=black,fill=white},
           materialarrow/.append style={draw=black}}
\node[materialbox] (fast) at (0,0)
  {Small fast datum\\[2pt] $\xi\in\mathcal V_*\cap W^{2,p}$};
\node[materialbox] (physical) at (4.25,0)
  {Physical state\\[2pt] $\psi=\Psi_*+r(\xi)$};
\node[materialbox] (gauge) at (8.5,0)
  {Balanced map\\[2pt] $\Phi=\Phi_\psi^{\rm bal}$};
\node[materialbox] (vorticity) at (8.5,-2.0)
  {Material vorticity\\[2pt] $\omega^\flat=(D\psi)\circ\Phi$};
\node[materialbox,text width=7.05cm] (residual) at (2.125,-2.0)
  {Exact weighted residual\\[2pt]
   $\mathcal F_\nu^\#=T\xi+\nu\mathcal H_{\rm red}(\xi)$};
\draw[materialarrow] (fast) -- (physical);
\draw[materialarrow] (physical) -- (gauge);
\draw[materialarrow] (gauge) -- (vorticity);
\draw[materialarrow] (vorticity) -- (residual);
\end{tikzpicture}
\[
 \psi\circ\Phi=\kappa_\psi(\Psi_*),\qquad
 \omega^\flat=\xi+m(\Psi_*)+c,\qquad
 \mathcal F_\nu^\#=
 \frac{j_\psi}{\kappa_\psi'(\Psi_*)}
                \bigl(\mathcal F_\nu(\psi)\circ\Phi\bigr).
\]
\caption{The change of variables for small $W^{2,p}$ data, $p>2$.
We normalize $m$ by $\langle m(\Psi_*)\rangle=0$ and choose
$c$ so that $\langle j_\psi\omega^\flat\rangle=0$.
The invariant component $m(\Psi_*)+c$ drops out of transport.
For $\psi=\Psi_*+r(\xi)$, $\mathcal H_{\rm red}(\xi)$ is the pullback of
$D^2\psi+\cos y$ with weight $j_\psi/\kappa_\psi'(\Psi_*)$.}
\label{in18:material-figure}
\end{figure}

\paragraph{Fixing the transport exactly.}
Use a map $\Phi$ carrying the level sets of $f$ to those of $\psi$,
with $\psi\circ\Phi=\kappa_\psi(f)$ for an increasing
relabeling $\kappa_\psi$ of the heights. Write $j_\psi=\det\mathrm D\Phi$,
where $\mathrm D\Phi$ is the Jacobian matrix of $\Phi$. We use $u^\flat=u\circ\Phi$ for composition with $\Phi$ alone. For the pulled-back
vorticity $\omega^\flat=(D\psi)\circ\Phi$, define its fast component by
$\xi=(I-E_*)(\omega^\flat-\langle\omega^\flat\rangle)$
as in Figure~\ref{in18:material-figure}.
The chain rule for the Jacobian gives
\[
 \frac{j_\psi}{\kappa_\psi'(f)}
       J(\psi,D\psi)\circ\Phi=J(f,\xi)=T\xi.
\]
In particular the moving drift disappears even for finite changes of
the geometry. For a prescribed $\psi$ the invariant summand is fixed
by the divided identity \eqref{in17:divided} and the physical mean.
It depends affinely on $\xi$. The remaining elliptic equation asks
that this assigned vorticity actually be $D\psi$.
At the target, the derivative with respect to $\psi$ factors as
\[
 D-\mathrm D_\psi U(f)=B_1D,\qquad B_1:=I-\mathrm D_\psi U(f)D^{-1}.
\]
Here $D=D_{\alpha_0}$ acts on the spatial variables and $\mathrm D_\psi U(f)$ denotes the Fr\'echet derivative of $U$ at $\psi=f$.
Lemma~\ref{li17:selected-tangent} proves that $B_1$ is invertible
on the centrally even, mean-zero subspace of $L^2$.

\paragraph{Why the saddle derivative matters.}
Straightening the streamlines leaves freedom in the first derivative
of $\Phi$ at a saddle. In coordinates $f-s_v=xy$ one can stretch $x$
and contract $y$ by reciprocal factors. We choose this factor so that
the two diagonal entries of the transformed diffusion density change
in the \emph{same ratio} relative to the reference density. The
reason is visible in the current through a level. When we integrate a second derivative
against $dx/|x|$, the estimate can grow with the orbit period,
which diverges at the saddle.
After balance, a scalar multiple of the entire reference current
can be subtracted before localization: that current vanishes for a
fast input. The coefficients left on the diagonal vanish at the
saddle, and the mixed derivative enjoys a separate cancellation
(Lemma~\ref{nl17:coarea:mixed}). Summing the currents before taking
a trace also gives a common slope from both sides. Without this
last step a second derivative could contain a measure on the separatrix.

Consequently we can reconstruct $\psi=f+r(\xi)$ for small fast
data in $W^{2,p}$, $p>2$. The key estimate controls the $W^{3,p}$ distance
between two reconstructed perturbations by the $W^{1,p}$ distance
between their fast variables.
Separate the reference source and the principal diffusion
by setting $\mathcal N(\xi):=\mathcal H_{\rm red}(\xi)-g_*-D\xi$.
The transformed equation is now
\[
 (T+\nu D)\xi=-\nu\{g_*+\mathcal N(\xi)\},\qquad
                   \mathcal P\mathcal N(\xi)=0 .
\]
Every change in geometry comes with the factor $\nu$. The only
viscous equation to solve in the iteration is scalar.

\paragraph{The small factor and the size of the ball.}
Write $\mathcal S_\nu h=u$ for the mean-zero solution of
$(T+\nu D)u=\nu h$. For compatible $h\in L^p$, $p>2$, an orbit
primitive and an energy estimate give
$\|u\|_{H^1}\lesssim\epsilon\|h\|_p$. The selected source gives
more. Both $g_*$ and the canonical primitive $Z$ defined by
$TZ=g_*$, $\mathcal P Z=0$, have $L^2$ translation modulus
$O(\sqrt t)$ at distance
$t$. The flux law matches the logarithmic coefficients across an
arc; reflection fixes the integration constants.
By smoothing $Z$ at scale $\epsilon$ and estimating the transport
commutator, we gain another factor of $\epsilon^{1/2}$.
A test on one regular arc proves that
$\|\mathcal S_\nu g_*\|_{H^1}\asymp\epsilon^{3/2}$.

These two bounds serve different purposes. With $\vartheta=1-2/p$ set
\[
 Y_\epsilon(\xi)=\|\xi\|_{H^1}+\epsilon\|\xi\|_{H^2}
                       +\epsilon^{1+\vartheta}\|\xi\|_{W^{2,p}} .
\]
Together with the two-derivative bound in Theorem~\ref{nl17:entry:leading},
the selected estimate sets the radius $M\epsilon^{3/2}$ in this norm.
It ensures smallness even in $W^{2,p}$ if $p<4$.
For compatible $h$, the general estimate gives
$Y_\epsilon(\mathcal S_\nu h)\lesssim\epsilon^{1-\vartheta}\|h\|_p$.
Interpolation gives $\|\xi\|_{W^{1,p}}\lesssim
\epsilon^{-\vartheta}Y_\epsilon(\xi)$. Together these bounds show
that the iteration has Lipschitz constant $O(\epsilon^{1-2\vartheta})$
and is therefore a contraction for $2<p<4$ and small $\epsilon$.

\paragraph{From a shrinking ball to a fixed neighborhood.}
A competing solution is known initially only in $C^2$. We start with
its \emph{own} drift: $w=D\psi-U(\psi)$ solves a compatible scalar
equation transported by $\psi$. The coarse estimate is uniform even
when the saddle heights approach one another.
Together with the uniform slope bound, this estimate gives
$C^2$ compactness. At fixed aspect ratio every limit as $\nu\downarrow0$
is one of the two selected states (Corollary~\ref{dec:count}).
Near either state we can
pull the equation back to the reference streamlines. At this stage
we know only that $X=\|\xi\|_{W^{2,p}}$ is finite.
The transformed diffusion was
defined affinely for arbitrary fast input before solving for $r$.
This gives, without presupposing the reconstruction,
\[
 X\le C\epsilon^{1/2-\vartheta}
                 +C\epsilon^{1-3\vartheta}(1+X).
\]
Choosing $2<p<3$ first gives $X=o(1)$ and then entry into the
contraction ball. This order of estimates is what makes the
two-solution count a statement in physical coordinates.

\paragraph{Two logarithms and the physical inverse.}
The fourth derivative of the Euler state contains the logarithm in
\eqref{in17:log-coefficient}. The first correction $r_1$ satisfies
$B_1Dr_1=-Z$, and the vorticity correction $Dr_1$ has the
same logarithmic term as $-Z$ (Theorem~\ref{fin:physicalprofile}).
The same half derivative lost across a regular arc thus gives two
different thresholds. Matching finite parts rule out a jump at the
same order. The logarithmic coefficients then determine the exact
Fourier band constants. By contrast, the sharp $H^2$ error after
subtraction of $\nu r_1$ detects the larger area of a saddle strip:
a level width $\epsilon$ occupies area of order $\epsilon|\log\epsilon|$
near a saddle, compared with $\epsilon$ along a regular arc. A comparison inside the saddle also fixes the sign
and coefficient of the uniform vorticity error.

Finally, let $L_\nu=\mathrm D_\psi\mathcal F_\nu(\psi^\nu)$
denote the physical linearization at the viscous solution. It differs
from both the selected derivative $B_1D$ and the scalar operator
$T+\nu D$ used in the iteration. Its full inverse has an
infinite-dimensional leading term given by
\[
 \nu L_\nu^{-1}\longrightarrow R E_*D^{-1},
 \qquad R=(B_1D)^{-1}.
\]
The convergence is in operator norm from mean-zero centrally even
$L^2$ to $W^{3,p}$ for every fixed $2<p<\infty$. On compatible data the limit vanishes;
the restricted inverse from $L^P$ to $H^3$, $P>2$, has norm of order
$\nu^{-1/2}$ (Corollary~\ref{fin:fastinverse}). The proof of
Theorem~\ref{dec:analytic} first estimates the defect of a perturbed
physical solution at an exponent close to two. The same change of
variables works at the target exponent. A frequency split handles
$L^2$ data without an endpoint coarea estimate.

\subsection{Relation to previous work}
\label{in17:literature}

\paragraph{Kolmogorov flow and nearly singular limits.}
The stationary bifurcation diagrams of Okamoto and Sh\=oji
\cite{OkamotoShoji1993}, Okamoto's numerical studies of nearly singular flows
\cite{Okamoto1996}, and his ICM analysis \cite{Okamoto1998} motivate
the present problem. Okamoto's variational necessary condition
\cite{Okamoto1994} already identifies viscous selection as an extra
restriction on Euler equilibria. Kim and Okamoto studied rhombic torus
flows \cite{KimOkamoto2003}, large-scale vortices
\cite{KimOkamoto2010}, unimodal patterns \cite{KimOkamoto2015},
Prandtl--Batchelor interpretations \cite{KimOkamoto2020}, and highly
localized vorticity \cite{KimOkamoto2023}. In particular, Okamoto
\cite[pp.~516--518, Fig.~2]{Okamoto1998} reports numerical evidence
of regularity loss at fixed aspect and considers a joint expansion at
$(\mathrm{Re}^{-1},\alpha)=(0,1)$. Our $\nu$ is his $\delta=1/(\mathrm{Re}\,\alpha)$.
The fixed-aspect result here gives a local selection rule as well as
a realization theorem. The spectral comparison requires care:
\eqref{dec:shell} concerns proportional-width bands, not a fit to
individual Fourier shells.

The forcing mode matters even on the square. Golden's numerical
catalogue \cite{Golden2026} concerns wave number four at Reynolds
number $40$. For the fundamental mode on the square, Marchioro
\cite{Marchioro1986} proved global attraction to the laminar flow at
every Reynolds number. Corollary~\ref{cg17:rigidity} gives the
stationary uniqueness argument in our normalization.

\paragraph{Prandtl--Batchelor selection and viscous construction.}
Batchelor's closed-streamline principle \cite{Batchelor1956} explains
how arbitrarily small viscosity can impose an integral restriction on
the outer Euler flow. Childress and Kim \cite{ChildressKim2001}
extend the Feynman--Lagerstrom relation in a perturbed multiple-eddy
configuration, using linear layer theory and comparison with viscous
computations. Thus both selection and its multiple-cell setting have
substantial precedents. Fei, Gao, Lin and Tao construct exact viscous
flows near rotation in a disk \cite{FeiGaoLinTaoDisk} and in an annulus
with viscosity-order forcing \cite{FeiGaoLinTaoAnnulus}. In the
positive-outer-speed regimes of those theorems, the limiting circular
flow has no interior hyperbolic network; the disk has an elliptic
center. The annulus paper separately discusses possible cat-eye
geometry when the outer speed degenerates
\cite[Remark~1.4]{FeiGaoLinTaoAnnulus}. Drivas, Iyer and Nguyen
\cite{DrivasIyerNguyen2024} prove sufficiency of the
Feynman--Lagerstrom condition for periodic Prandtl layers when the
boundary data are close to the trace of a unit-vorticity Euler flow.
The layer and the selected vorticity are determined together. Here the divided forcing produces a nonconstant vorticity
law, and exact realization must accommodate moving internal saddle
levels and their divergent periods.

Recent constructions select a circulation outside a rotating disk
\cite{PanZhao2025}, a Taylor--Couette profile in an expanding annulus
of fixed width \cite{PanZhaoZhao2026}, and a Couette profile depending
on the slip regime in a periodic channel with Navier friction
\cite{ChenWangWang2026}. A useful comparison is the channel with
counter-moving walls \cite{JiaTao2026}. There the limiting Couette
velocity vanishes on an interior line, yet the outer flow and two
wall layers approximate the velocity uniformly. Stagnation alone
does not explain the singularity here: it is the nonzero factor
$\cos y_v+F_va_v$ in \eqref{in17:log-coefficient} that transmits the
divergent saddle period to the vorticity law.

\paragraph{Graph averaging and cellular transport.}
Hamiltonian diffusion on graphs \cite{FreidlinWentzell1993} and
cellular advection--diffusion
\cite{FannjiangPapanicolaou1994,NovikovPapanicolaouRyzhik2005,IyerKomorowskiNovikovRyzhik2014}
identify periods, conductances and vertex fluxes as natural quantities
near separatrices. These theories treat a prescribed drift. In the
present active equation, elliptic inversion recovers the streamfunction
from the transported vorticity, while that same streamfunction
determines the drift and the graph. The complete selection law and the
material estimates below resolve this coupling for the constructed
local family.

For a PDE derivation of edge equations and vertex matching with a
prescribed Hamiltonian, see Ishii and Souganidis
\cite{IshiiSouganidis2012}. Periods also enter the enhanced
dissipation estimates of Bru\`e, Coti Zelati and Marconi
\cite{BrueCotiZelatiMarconi2024} for passive scalars, including the
standard cellular flow.

\paragraph{Steady Euler geometry and measured Reeb graphs.}
The geometric viewpoint is developed in Arnold and Khesin
\cite{ArnoldKhesin1998}. Choffrut and \v Sver\'ak
\cite[Theorem~1]{ChoffrutSverak2012} prove a local correspondence
between steady states and coadjoint orbits near a nondegenerate flow
on an annular domain, with no critical points of the vorticity or
streamfunction. Izosimov, Khesin and
Mousavi \cite{IzosimovKhesinMousavi2016} classify generic coadjoint
orbits using measured Reeb graphs and circulation data. Izosimov and
Khesin \cite{IzosimovKhesin2017} characterize steady realizability;
their sufficiency statement permits a suitable choice of metric.
Here the flat metric is prescribed. Since $F'>1/2$, vorticity
and streamfunction have the same Reeb quotient. In place of
vorticity height, area and circulation we use streamfunction height,
conductance and forcing current to recover the unknown geometry.

A related use of changes of variables appears in Constantin, Drivas
and Ginsberg \cite[Theorem~1.2]{ConstantinDrivasGinsberg2021}.
For a non-stagnant channel flow they deform the domain, prescribe a
compatible Jacobian close to one and adjust the Euler law. Here the
domain stays fixed, the critical values move and the Jacobian is
part of the unknown geometry.

\paragraph{Stationary compactness and selection.}
The drift-independent continuity argument of
Glatt-Holtz, \v Sver\'ak and Vicol \cite{GHSV2015} provides the
compactness input for continuous limiting vorticity. We use a second
truncation to sharpen the modulus in Appendix~\ref{cg17:rev18:drift-appendix}.
This argument does not give
the same modulus for a normalized small correction.

Gui, Xie and Xu \cite[Theorem~1.1, parts (A) and (C), and Remark~1.5]{GuiXieXu2026}
show that classical Euler limits of unforced stationary flows, with
impermeability imposed on the limit, have constant vorticity in smooth
bounded connected planar domains and are shears of degree at most two
in periodic strips (affine for periodic viscous pressure). They assume
local $L^\infty\cap H^1$ convergence, continuity of the viscous
velocities up to the boundary, the relevant zero-flux conditions
and, in the strip, a common velocity period. Their rigidity results
persist for continuous forces $f^\nu$, periodic in the strip, with
$f^\nu/\nu\to0$ in $L^1_{\rm loc}$
\cite[Propositions~4.1 and~5.1]{GuiXieXu2026}. Their Remark~1.4
singles out the different regime $f^\nu=\nu f$. In a forced periodic
strip with slip, Song and Tao \cite{SongTao2027} construct viscous
solutions approaching a shear determined by the force, wall velocity
and prescribed flux. On our torus the force divided by viscosity
drives the current on a graph with two saddle vertices.

\paragraph{Singular Euler states and rigidity.}
Elgindi and Huang \cite{ElgindiHuang2025} construct smooth and singular
Euler families near the Bahouri--Chemin patch.
Their construction leaves open whether a prescribed Kolmogorov
force selects these Euler states and whether exact stationary
Navier--Stokes solutions approximate them. Here the
vorticity remains continuous and the selected logarithm excludes
$C^4$ regularity of the streamfunction. Coti Zelati, Elgindi and
Widmayer \cite[Theorems~1 and~3]{CotiZelatiElgindiWidmayer2023}
construct analytic non-shear Euler states near Kolmogorov shear on
the square and prove shear rigidity in an aspect-dependent $H^3$
velocity neighborhood on nonresonant rectangular tori. Their
horizontal period is $2\pi\delta$, with $\delta>0$ noninteger;
here $\delta=1/\alpha_0$. Our selected states approach the cellular
$H$. In fact, if $\sigma=4\langle\Psi_\mu,H\rangle$, the first
$\cos x$ coefficient is $(\mu-\sigma)/2$. The normalized physical
$L^2$ distance of the velocity from any horizontal shear is therefore
at least $\alpha_0|\sigma-\mu|/(2\sqrt2)$ by its vertical component.
This stays positive as $\mu\to0$. The linear inviscid damping and
enhanced dissipation estimates of Wei, Zhang and Zhao
\cite{WeiZhangZhao2020} concern Kolmogorov shear for $0<\delta\le1$;
here $\delta>1$ and the limiting flow is cellular.

\paragraph{Organization of the paper.}
Section~\ref{cg17:bounds-section} derives the graph law from viscous
solutions. Sections~\ref{ou17:geometry-selection} and
\ref{ou17:saddle-section} solve it near the square and locate the
loss of regularity. For realization, Section~\ref{li17:section}
identifies the source, Section~\ref{ge17:moving-projection} fixes
the streamlines, and Section~\ref{nl17:coarea:section} reconstructs
the geometry. Section~\ref{nl17:entry:section} proves existence and
the local count. Sections~\ref{fin:passive} and \ref{fin:local}
give the spectral and pointwise asymptotics, respectively.
Section~\ref{mod:response} studies the physical inverse and the
dependence on viscosity. The appendices collect the drift estimate,
graph and coordinate arguments, and the refinement for $1<p<2$.

\section{Viscous selection on the streamline graph}
\label{cg17:bounds-section}

We begin with arbitrary smooth stationary solutions, without choosing a
branch or imposing symmetry.  The stationary balances give a uniform
Sobolev bound.  A two-dimensional drift-diffusion argument then gives
uniform continuity of vorticity.  Together these estimates provide the
compactness needed to pass exact viscous identities to an Euler limit
in Sections~\ref{cg17:selection-section}--\ref{cg17:graph-section}
and Theorem~\ref{cg17:graph}.
They do not show that the limiting critical points are nondegenerate.
That additional geometric hypothesis enters only in the complete graph
selection theorem.

Write $\nabla_\alpha=(\alpha\partial_x,\partial_y)$. With the
normalization of Section~\ref{in17:problem}, the stationary equation is
\begin{equation}\label{cg17:NS}
 \nu(D_\alpha\omega+\cos y)+J(\psi,\omega)=0,
 \qquad J(f,g)=f_xg_y-f_yg_x,
 \qquad \int\psi\,dm=0.
\end{equation}
No symmetry is needed for the compactness results below.

\subsection{The energy--enstrophy constraint}

\begin{proposition}[Exact stationary identities]\label{cg17:identities}
Every smooth solution of \eqref{cg17:NS}, with $\alpha,\nu>0$, satisfies
\begin{align}
 \|\omega\|_2^2
 &=\|\nabla_\alpha\omega\|_2^2
 =\langle\cos y,\omega\rangle
 =-\langle\cos y,\psi\rangle,\label{cg17:balances}\\
 \left\|\omega-\tfrac12\cos y\right\|_2^2&=\tfrac18.
 \label{cg17:sphere}
\end{align}
In particular, with $\lambda_\alpha=\min\{\alpha^2,1\}$,
\begin{equation}\label{cg17:uniform-bounds}
 \|\omega\|_2=\|\nabla_\alpha\omega\|_2\le 2^{-1/2},
 \qquad \|\psi\|_{H^3}\le2\lambda_\alpha^{-3/2}.
\end{equation}
Here $\|u\|_{H^s}^2=\sum_{k\in\mathbb Z^2}
(1+|k|^2)^s|\widehat u(k)|^2$.
\end{proposition}

\begin{proof}
Periodic integration gives
$\langle J(\psi,\omega),\psi\rangle
=\langle J(\psi,\omega),\omega\rangle=0$.
Testing \eqref{cg17:NS} with $\psi$ and $\omega$, respectively, yields
\[
 \|\omega\|_2^2=-\langle\cos y,\psi\rangle,
 \qquad
 \|\nabla_\alpha\omega\|_2^2=\langle\cos y,\omega\rangle.
\]
The two right sides agree because $D_\alpha\cos y=-\cos y$.
Completing the square, using $\|\cos y\|_2^2=1/2$, proves
\eqref{cg17:sphere}.  Cauchy--Schwarz gives the first bound in
\eqref{cg17:uniform-bounds}.  For $k=(m,n)\ne0$, put
$\lambda_k=\alpha^2m^2+n^2$.  Then
\[
 (1+|k|^2)^3\le8\lambda_\alpha^{-3}\lambda_k^3,
 \qquad
 \sum_{k\ne0}\lambda_k^3|\widehat\psi(k)|^2
 =\|\nabla_\alpha\omega\|_2^2\le\tfrac12.
\]
Their combination proves the stated $H^3$ estimate.
\end{proof}

\begin{corollary}[Rigidity on and beyond the square]
\label{cg17:rigidity}
If $\alpha\ge1$, the only smooth, mean-zero solution of
\eqref{cg17:NS} is $\psi=-\cos y$.
\end{corollary}
\begin{proof}
Subtracting the first two quantities in \eqref{cg17:balances} gives
\[
 \sum_{k\ne0}\lambda_k^2(\lambda_k-1)|\widehat\psi(k)|^2=0.
\]
For $\alpha\ge1$ every summand is nonnegative.  Thus
$D_\alpha\psi=-\psi$.  The transport term vanishes, and
\eqref{cg17:NS} reduces to $\psi+\cos y=0$.
\end{proof}

The scale of the forcing is essential here.  In physical coordinates
$X=x/\alpha$, the forcing in the velocity equation is proportional to
the physical viscosity $\alpha\nu$.  It is the equation after division
by viscosity that retains the fixed function $\cos y$.

\subsection{A modulus independent of the transport speed}

We adapt the stationary continuity argument of
Glatt-Holtz, \v Sver\'ak and Vicol~\cite[Theorem~5.1, (5.2)]{GHSV2015}.
Testing with a truncation eliminates the divergence-free drift. We give
the disk iteration and covering argument in Appendix~\ref{cg17:rev18:drift-appendix}.

\begin{lemma}[Drift-independent continuity]\label{cg17:drift}
Let $\mathcal M$ be a fixed two-dimensional flat torus.  Suppose
$b$ is smooth and divergence free, $f\in L^\infty(\mathcal M)$
has zero mean, and the mean-zero function $v\in H^1(\mathcal M)$
solves
\[
 -\Delta v+b\cdot\nabla v=f
\]
weakly.  It has a continuous representative and, for
$0<r<r_\mathcal M$,
\begin{equation}\label{cg17:drift-modulus}
 \sup_{d(z,z')\le r}|v(z)-v(z')|
 \le \frac{C_\mathcal M\|f\|_\infty}{\log(1/r)},
 \qquad
 \|v\|_\infty\le C_\mathcal M\|f\|_\infty.
\end{equation}
The constants are independent of $b$ and uniform over a compact
family of flat rectangular geometries.
\end{lemma}

\paragraph{Why the full logarithm occurs.}
A global energy bound gives a square root of a logarithm in the
denominator. Instead truncate $v$ to its range on the small disk.
Then the energy itself is bounded by a constant times that oscillation.
The circle argument in Appendix~\ref{cg17:rev18:drift-appendix}
uses this factor to obtain a full logarithm.

\begin{proposition}[Uniform vorticity modulus]\label{cg17:modulus}
For all smooth solutions of \eqref{cg17:NS} with $\alpha$ in a
fixed compact subset $K\Subset(0,\infty)$, one has
\begin{equation}\label{cg17:vorticity-modulus}
 \|\omega\|_\infty\le C_K,
 \qquad
 \sup_{|z-z'|\le r}|\omega(z)-\omega(z')|
 \le\frac{C_K}{\log(1/r)}
 \quad(0<r<r_K).
\end{equation}
The constants depend only on $K$, not on viscosity or on the chosen
steady solution.
\end{proposition}
\begin{proof}
On the physical rectangle set
\[
 \Psi(X,y)=\psi(\alpha X,y),\qquad
 \Omega(X,y)=\omega(\alpha X,y).
\]
Since $J_{X,y}(\Psi,\Omega)=\alpha J_{x,y}(\psi,\omega)$,
\eqref{cg17:NS} becomes
\[
 -\Delta\Omega-(\alpha\nu)^{-1}J_{X,y}(\Psi,\Omega)=\cos y.
\]
This is the equation in Lemma~\ref{cg17:drift} with
$b=(\alpha\nu)^{-1}(\Psi_y,-\Psi_X)$.
The drift is smooth and divergence free, and both $\Omega$ and
the forcing have zero mean.  Changing back to $(x,y)$ proves
\eqref{cg17:vorticity-modulus}; rectangular geometry and the change
of distances are uniform for $\alpha\in K$.
\end{proof}

\subsection{The Euler limit and the endpoint defect}

\begin{theorem}[Compactness of arbitrary steady sequences]
\label{cg17:compactness}
Let $\nu_j\downarrow0$ and $\alpha_j\to\alpha_0>0$, and let
$\psi_j$ be smooth mean-zero solutions of \eqref{cg17:NS}.
A subsequence converges to $\Psi\in H^3$ with
$\Omega=D_{\alpha_0}\Psi\in H^1\cap C^0$ as follows:
\begin{align}
 \psi_j&\rightharpoonup\Psi\quad\text{in }H^3,
 &\psi_j&\to\Psi\quad\text{in every }H^s,\ s<3,
 \label{cg17:compact-Sobolev}\\
 \omega_j&\to\Omega\quad\text{uniformly},
 &\psi_j&\to\Psi\quad\text{in every }W^{2,p},\ 1<p<\infty.
 \label{cg17:compact-uniform}
\end{align}
In particular $\psi_j\to\Psi$ in $C^{1,\beta}$ for every
$0<\beta<1$, and
\begin{equation}\label{cg17:Euler}
 J(\Psi,\Omega)=0\quad\text{in distributions}.
\end{equation}
The limiting balances are
\begin{equation}\label{cg17:limit-balances}
 \|\Omega\|_2^2=\langle\cos y,\Omega\rangle
 =-\langle\cos y,\Psi\rangle,
 \qquad
 \|\nabla_{\alpha_0}\Omega\|_2^2\le\|\Omega\|_2^2.
\end{equation}
\end{theorem}

\begin{proof}
Proposition~\ref{cg17:identities} gives weak $H^3$ compactness
and Rellich convergence below $H^3$.  Proposition~\ref{cg17:modulus}
and Arzel\`a--Ascoli give uniform convergence of a further vorticity
subsequence; strong $H^2$ convergence identifies its limit with
$D_{\alpha_0}\Psi$.  Uniform elliptic estimates first bound
$\psi_j$ in each finite $W^{2,p}$.  Then
\[
 D_{\alpha_0}(\psi_j-\Psi)
 =\omega_j-\Omega+(\alpha_0^2-\alpha_j^2)\partial_x^2\psi_j
 \longrightarrow0\quad\text{in }L^p
\]
proves strong $W^{2,p}$ convergence.  Taking a countable unbounded
sequence of $p$ and a countable sequence $s\uparrow3$ realizes all
these statements on one subsequence.  Sobolev embedding gives the
asserted $C^{1,\beta}$ convergence.

For a smooth test $\varphi$, cyclic integration writes the transport
pairing as $\langle\omega_j,J(\varphi,\psi_j)\rangle$.
Its limit is the analogous expression for $(\Psi,\Omega)$.
The viscous pairing is $O_\varphi(\nu_j)$ after transferring all
derivatives to the test.  This proves \eqref{cg17:Euler}.
The equalities in \eqref{cg17:limit-balances} pass by strong
convergence; the inequality follows by weak lower semicontinuity.
\end{proof}

Thus a limiting vorticity cannot have a jump.  The logarithmic
modulus does not imply any positive H\"older exponent, however, and
it does not imply that $\Psi$ is $C^2$.  The finite-regularity
singularity constructed later is consistent with these restrictions.

It is useful to identify exactly what prevents the last compactness
statement from being strong convergence at the endpoint.

\begin{proposition}[The endpoint defect]\label{cg17:defect}
For the subsequence in Theorem~\ref{cg17:compactness}, define
\[
 \mathfrak d=\|\Omega\|_2^2-
              \|\nabla_{\alpha_0}\Omega\|_2^2\ge0.
\]
Then
\begin{equation}\label{cg17:defect-distance}
 \lim_{j\to\infty}
 \|\nabla_{\alpha_0}(\omega_j-\Omega)\|_2^2=\mathfrak d.
\end{equation}
Consequently $\mathfrak d=0$ is equivalent to strong $H^1$
vorticity convergence and to strong $H^3$ streamfunction convergence.
\end{proposition}
\begin{proof}
The exact viscous balance gives
$\|\nabla_{\alpha_j}\omega_j\|_2^2
=\|\omega_j\|_2^2\to\|\Omega\|_2^2$.
Replacing $\alpha_j$ by $\alpha_0$ changes this by $o(1)$.
Expand the square in \eqref{cg17:defect-distance} and use weak
$H^1$ convergence for its cross term.  Strong $L^2$ convergence
is already available; elliptic inversion gives the last equivalence.
\end{proof}

\subsection{What survives division by viscosity}
\label{cg17:selection-section}

The Euler equation is the zeroth-order limit of
\eqref{cg17:NS}.  An additional identity survives when the test
function eliminates transport \emph{before} division by $\nu$.
This order is indispensable.  A function invariant under the limiting flow need not be invariant
under the viscous flow.  The resulting transport error cannot be divided
by $\nu$ without a separate estimate.  We first
recover global compositions and tests supported on regular annuli.
The next subsection extends this recovery to all invariant $H^1$ tests
under a finite-Morse hypothesis; that extension will remove the
endpoint defect.

For the limit in Theorem~\ref{cg17:compactness} define the bounded
functional on $H^1$,
\begin{equation}\label{cg17:functional}
 \mathcal L_\Psi(v)
 =-\int\nabla v\cdot A_{\alpha_0}\nabla\Omega\,dm
       +\int\cos y\,v\,dm.
\end{equation}

\begin{proposition}[Global divided selection]\label{cg17:selection}
For every $\Phi\in C^\infty(\mathbb R)$, an exact steady solution
and every limit in Theorem~\ref{cg17:compactness} satisfy
\begin{align}
 -\int\Phi'(\psi)\nabla\psi\cdot A_\alpha\nabla\omega\,dm
       +\int\cos y\,\Phi(\psi)\,dm&=0,
 \label{cg17:composition-gradient}\\
 \int\bigl[\Phi'(\psi)\omega^2
 +\Phi''(\psi)\omega|\nabla_\alpha\psi|^2
 +\cos y\,\Phi(\psi)\bigr]dm&=0.
 \label{cg17:composition-low}
\end{align}
For a limit, $(\psi,\omega,\alpha)$ means
$(\Psi,\Omega,\alpha_0)$.
\end{proposition}
\begin{proof}
Since $J(\psi,\Phi(\psi))=0$, testing
\eqref{cg17:NS} by $\Phi(\psi)$ cancels transport exactly.
Division by viscosity and one integration by parts give
\eqref{cg17:composition-gradient}.  Two integrations by parts,
and the chain rule for $D_\alpha\Phi(\psi)$, give
\eqref{cg17:composition-low}.  The latter passes to the limit by
strong $H^2$ and $C^1$ convergence.  Equivalently, the former
passes by weak $H^1$ convergence of vorticity.  Only values of
$\Phi$ and its derivatives on one compact interval are involved.
\end{proof}

This already settles the endpoint question when $\Omega$ lies in the
$H^1$ closure of the global compositions $\Phi(\Psi)$.  In that case
$\mathcal L_\Psi(\Omega)=0$ and
Proposition~\ref{cg17:defect} gives strong $H^3$ convergence.
A sufficient condition is $\Omega=-F(\Psi)$ with one globally
$C^1$ law $F$.  This criterion does not apply merely because the
vorticity is constant on connected streamlines: different components
at the same level may carry different values.

\begin{lemma}[Selection on one regular annulus]
\label{cg17:tube-tests}
Suppose $U$ is a regular annulus of the limiting streamfunction,
with $C^1$ coordinates $(s,\theta)\in(a,b)\times\mathbb S^1$
such that $\Psi=s$.  For $\Phi\in C_c^\infty((a,b))$, let
$v=\Phi(\Psi)$ on $U$ and extend it by zero.  There are smooth
global functions $v_j$ such that
\[
 J(\psi_j,v_j)=0,
 \qquad v_j\to v\quad\text{strongly in }H^1.
\]
In particular $\mathcal L_\Psi(v)=0$.
\end{lemma}
\begin{proof}
Choose a smooth spatial cutoff $\eta$ supported in a compact
subannulus and equal to one on all levels in
$\operatorname{supp}\Phi$.  Place its transition in two collars
whose $\Psi$ values have positive distance from that support.
Uniform convergence of $\psi_j$ then gives
$\Phi(\psi_j)=0$ on a neighborhood of
$\operatorname{supp}\nabla\eta$.  Set $v_j=\eta\Phi(\psi_j)$.
The product rule gives
$J(\psi_j,v_j)=\Phi(\psi_j)J(\psi_j,\eta)=0$ exactly.
Convergence in $C^1$ proves the required $H^1$ convergence.
The exact divided identity for $v_j$ passes to the limit by the
weak $H^1$ convergence of vorticity.
\end{proof}

This construction obtains componentwise information without taking
limits of normal fluxes on moving boundaries.  Extending it through
critical levels is a geometric task, addressed next.

\subsection{Recovery of the full invariant test space}
\label{cg17:graph-section}

The compactness theorem supplies an Euler limit and a possible endpoint
defect.  We now assume that its streamfunction $\Psi\in C^2$ is Morse,
meaning that every critical point has an invertible Hessian.  Under this
additional hypothesis we recover the full invariant test space.  The
resulting selection law determines the edge currents and vertex matching,
and removes the endpoint defect.  Its variational formulation will also
define the nonlinear selection map in Section~\ref{ou17:geometry-selection}.

The Reeb graph $\mathcal G_\Psi$ identifies points belonging to the same
connected level component.  A vertex represents a component containing
at least one critical point. Several saddles may belong to one vertex,
and different vertices can have equal heights. Regular components at
that same height acquire no artificial matching condition. Open edges correspond to regular annuli.
The graph is finite because the torus is compact and its critical points
are isolated and nondegenerate.

The proof has three stages: describe the invariant $H^1$ space,
approximate its tests by exact viscous invariants, and derive the graph
equations.  The approximation is made on entire critical neighborhoods;
it does not require the viscous streamfunctions to retain the limiting
critical-point structure.

\subsubsection{Coarea, graph tests, and the vertex traces}

Orient each edge by increasing level $s$ and write
$I_e=(\ell_e,u_e)$ for its open interval of heights.
On its circle $L_e(s)$ define the \emph{unnormalized} coarea integrals
\begin{equation}\label{cg17:coarea}
 \begin{split}
 \tau_e(s)&=\int_{L_e(s)}\frac{d\ell}{|\nabla\Psi|},\\
 P_e(s)&=\int_{L_e(s)}
      \frac{\nabla\Psi\cdot A_\alpha\nabla\Psi}{|\nabla\Psi|}
          \,d\ell,
 \qquad
 C_e(s)=\int_{L_e(s)}\frac{\cos y}{|\nabla\Psi|}\,d\ell.
 \end{split}
\end{equation}
Here and below $\alpha=\alpha_0$ for a viscous limit; the same
definitions apply at any prescribed aspect.  The coefficient $\tau_e$
is the period of the Hamiltonian field
$(-\Psi_y,\Psi_x)$, $P_e$ is the diffusion conductance, and
$C_e$ is the integrated forcing on that orbit.  Thus $C_e/\tau_e$
is an orbit average, whereas $C_e$ itself is the source in the
one-dimensional graph equation.  These objects should not be
identified with the Dirichlet projection introduced below.
For a locally absolutely continuous edge function $g$, coarea gives
\begin{equation}\label{cg17:graph-norms}
 \begin{split}
 \int|g(\Psi)|^2\,dm
   &=(2\pi)^{-2}\sum_e\int_{I_e}\tau_e|g_e|^2\,ds,\\
 \int|\nabla_\alpha g(\Psi)|^2\,dm
   &=(2\pi)^{-2}\sum_e\int_{I_e}P_e|g'_e|^2\,ds.
 \end{split}
\end{equation}
The component label is understood in $g(\Psi)$.
In the second line the left side initially counts only the gradients
on the open edge regions. It is the energy of the global weak gradient
once the vertex traces match. A jump across a regular arc would be
invisible to the edge integrals.

We shall use the closed Hilbert subspace
\begin{equation}\label{cg17:invariants}
 \mathcal I_\Psi
 =\left\{v\in H^1(\mathbb T^2):\int v\,dm=0,
                 \ J(\Psi,v)=0\text{ in distributions}\right\},
 \quad
 a_\alpha(u,v)=\int\nabla_\alpha u\cdot\nabla_\alpha v\,dm.
\end{equation}
The mean-zero condition makes $a_\alpha$ an equivalent $H^1$
inner product.  Closedness follows from the boundedness of
$\nabla\Psi$.

\begin{lemma}[Density of graph tests]\label{cg17:density}
The functions in $\mathcal I_\Psi$ are precisely the mean-zero
edgewise functions with finite norm \eqref{cg17:graph-norms} and
matching traces at every saddle vertex.  No point trace is required
at an extremum.  In this space, graph functions smooth on open edges
and constant near each vertex are dense.  Their pullbacks are called
\emph{flattened graph tests}.
\end{lemma}

\begin{proof}
Regular annular coordinates turn $J(\Psi,v)=0$ into a vanishing
weak tangential derivative, so $v$ depends only on the edge and $s$.
Conversely such a representation implies transport invariance,
including across critical levels when the pullback is in $H^1$.
Coarea proves the norm formulas.

\emph{Endpoint weights and their limits.}
The local Morse bounds are
\begin{equation}\label{cg17:Morse-bounds}
 \begin{array}{ll}
 P_e(s)\asymp1,\quad \tau_e(s)\le C(1+|\log|s-s_v||),
     &\text{at a saddle},\\[2pt]
 P_e(s)\asymp|s-s_v|,\quad \tau_e(s)\asymp1,
     &\text{at an extremum}.
 \end{array}
\end{equation}
At an extremum these follow by scaling a definite quadratic form.
At a saddle, hyperbolic coordinates give the logarithmic period;
the conductance integral is bounded above because its numerator
vanishes quadratically, and it has a positive limit contributed by
a regular critical arc.  The coordinate Jacobians and elliptic
coefficients are bounded above and below.
More precisely, each incident $P_e$ extends continuously to its
endpoint.  At a saddle its limit is the sum of the conductance
integrals over the regular critical arcs approached by that edge,
counting the boundary sides when necessary, and is positive.  Indeed,
after deleting critical-point disks of radius $r$, the regular
integrals converge by level-coordinate flow.  Inside each disk
$|\nabla\Psi|=O(r)$ and the total level length is $O(r)$, so its
conductance contribution is $O(r^2)$, uniformly as the level approaches
the critical value.  Let the level tend to the endpoint and then
$r\downarrow0$.  At a center $P_e\to0$ with the stated linear
comparability in the level distance.  Also $|C_e|\le\tau_e$ is
integrable at every endpoint.  Hence each primitive
$Q_e(s)=\int_{\ell_e}^s C_e(t)\,dt$ extends continuously there.
The total sublevel conductance
$B_{\Psi,\alpha}(s)=\int_{\{\Psi<s\}}D_\alpha\Psi$
is continuous through every critical value, since each level has
area zero.  On regular levels it equals the sum of the incident
conductances.  These endpoint statements concern prescribed Morse
geometry; they do not use the Euler or viscous equation.  At an
extremum the endpoint constant can also be read from its definite
quadratic model:
\begin{equation}\label{cg19:center-conductance-limit}
 \lim_{s\to s_v}\frac{P_e(s)}{|s-s_v|}
   =\frac{2\pi|D_\alpha\Psi(v)|}
          {\sqrt{|\det\nabla^2\Psi(v)|}}.
\end{equation}
Indeed the area of the shrinking sublevel or superlevel is
$2\pi|s-s_v|/\sqrt{|\det\nabla^2\Psi(v)|}
+o(|s-s_v|)$, and the divergence integrand tends to its value
at $v$.

\emph{Dependence on the prescribed geometry.}
The same cutoff proof gives continuous saddle endpoint conductances
under $C^2$ perturbations for which the critical component and its
incident edges have fixed identifications.  Their omitted disk
contribution is uniformly $O(r^2)$; the remaining regular integrals
converge.  Endpoint primitives $Q_e$ are continuous under the same
identification by coarea and the uniformly integrable logarithmic
bound.  Through a collision of critical values no identification of
individual disappearing edges is claimed.  Instead the quantities
used below are the \emph{total} sublevel integrals $Q_\Psi$ and
$B_{\Psi,\alpha}$ from \eqref{ou17:gl-sublevel-quantities}, which
are jointly continuous in $(\Psi,\alpha,s)$, uniformly in $s$ on
a fixed bounded interval.  To see this, compare integrands in the
uniform norm and put the symmetric difference of the domains inside
$\{|\Psi-s|\le\|\Psi_n-\Psi\|_\infty\}$.
The areas of these strips tend to zero uniformly in $s$, because
the distribution function of a Morse function is continuous and
uniformly continuous on its compact range.  Thus neither the endpoint
limits nor the later total-conductance argument assume topological
stability through a saddle-height collision.

\emph{Saddle traces are attached to connected components.}
At a saddle, finite energy and the lower bound for $P_e$ give a
one-sided $H^1$ trace on each incident edge.  Across a regular
critical arc the two traces must agree: the ordinary Sobolev trace
on either side of that arc belongs to the same $H^1$ pullback, which
cannot have a jump.  In a saddle chart the four sectors are linked
by the four regular arms; repeating the same argument along the
finitely many arcs of a connected critical-level component identifies
all its incident traces.  No trace at the saddle point itself is
used.  Nor does equality of numerical critical values identify traces
on two different connected components.

\emph{Flattening at saddles.}
Replace the edge function by its common trace for $|s-s_v|<\varepsilon$
and interpolate back on the next collar.  The estimate
\[
 |g_e(s)-g(v)|^2
 \le C|s-s_v|\int_{|t-s_v|<2\varepsilon}
                    P_e(t)|g'_e(t)|^2\,dt
\]
shows that the added cutoff energy is bounded by
\[
 C\varepsilon^{-2}\int_0^{2\varepsilon}
       |g_e(s_v\mathbin\pm r)-g(v)|^2\,dr
 \le C\int_{|s-s_v|<2\varepsilon}P_e(s)|g'_e(s)|^2\,ds
 \longrightarrow0.
\]
The removed energy tends to zero by the same absolute continuity.
The logarithmic period in \eqref{cg17:Morse-bounds} is integrable,
so the $L^2$ error also vanishes.

\emph{Center endpoints have zero point capacity.}
At an extremum a general invariant may have no finite trace.
For example, $g(r)=\log\log(e/r)$ near $r=0$ satisfies
$\int_0^\varepsilon (|g|^2+r|g'|^2)\,dr<\infty$ but has no
finite endpoint value.  Accordingly, density here cannot be proved
by replacing $g$ with its endpoint trace.
For the density construction, first truncate the given function at
height $M$; these Lipschitz truncations converge
in $H^1$ as $M\to\infty$.  For a bounded function use a cutoff
which vanishes for $r=|s-s_v|\le\varepsilon^2$, equals one for
$r\ge\varepsilon$, and has derivative bounded by
$1/(r\log(1/\varepsilon))$.  Its additional energy is at most
\[
 C M^2\int_{\varepsilon^2}^{\varepsilon}
        \frac{dr}{r\log^2(1/\varepsilon)}
 \le \frac{CM^2}{\log(1/\varepsilon)}.
\]
The removed energy and the $L^2$ error vanish by absolute
continuity and coarea.  Take $\varepsilon\downarrow0$ for each
fixed truncation height $M$, and then let $M\to\infty$.
There are finitely many endpoints, so a diagonal choice handles
all of them.  Smooth the remaining functions on compact edge
intervals and subtract the mean; subtracting one common constant
preserves every matching condition.  The resulting pullbacks are
$H^1$ across each critical neighborhood because they are constant
there.  This proves density.  Starting instead from any edgewise
finite-energy data with the stated saddle traces gives the same
$H^1$ approximants and proves the converse characterization.
\end{proof}

\begin{lemma}[Disjoint Reeb stars for a finite Morse function]
\label{cg19:Reeb-stars}
Let $\Psi\in C^2(\mathbb T^2)$ be Morse.  For each connected
component $K$ of a critical level which contains a critical point,
there is a connected open neighborhood $U_K$ with compact closure.
These closures can be chosen pairwise disjoint, including for distinct
components at the same critical value.  Each boundary is a finite
union of regular level circles, one for each incident end of an edge
of $\mathcal G_\Psi$, and each such circle has a regular annular
collar crossing the boundary.  The complement of the open blocks is
a finite union of compact regular annuli.  The blocks may be chosen
arbitrarily small, so their boundary levels and collars may lie within
any prescribed vertex-flattening intervals on the incident edges.
\end{lemma}
The construction uses isolated components of a narrow closed level
band, not disjoint intervals of critical \emph{values}. We give the
topological details in Appendix~\ref{app:graph}.

\begin{lemma}[Realizing the full graph-test class]
\label{cg17:graph-tests}
Let $(\psi_j,\omega_j)$ converge as in
Theorem~\ref{cg17:compactness}, and suppose additionally that
$\Psi\in C^2$ is Morse.  Every flattened graph test $v$ has
smooth approximants $v_j$ satisfying
\[
 J(\psi_j,v_j)=0,
 \qquad v_j\to v\quad\text{strongly in }H^1.
\]
Consequently $\mathcal L_\Psi(v)=0$ for all
$v\in\mathcal I_\Psi$.
\end{lemma}

\begin{proof}
Fix a flattened test before choosing any neighborhood.  Apply
Lemma~\ref{cg19:Reeb-stars} to its vertex-flattening intervals.
It supplies disjoint blocks around the connected critical-level
components, including components of equal numerical height, and
finitely many intervening compact regular annuli.  Choose the
boundary collars with their closures strictly inside the intervals
where the corresponding edge function equals its vertex constant.
A positive margin in the \emph{level variable} then separates each
collar from the support of the edge derivative.  In particular the
constant assigned to one graph vertex is not imposed on a different
component at the same height.

On each regular annulus set $v_j=g_e(\psi_j)$, using a smooth
extension of the edge function that is constant across the adjacent
collars.  On the \emph{entire} block of a vertex $K$ set $v_j=g(K)$.
Uniform convergence of $\psi_j$ and the positive level margins
make these expressions identical on open collar overlaps for all
large $j$.  They therefore define a smooth global function.  If a
partition of unity is used to express this gluing, its derivative
terms cancel because the functions on each overlap are equal.
Every local expression is exactly invariant under $\psi_j$.

All variation of these tests lies on fixed regular annuli, where
$C^1$ convergence gives strong $H^1$ convergence.  Critical points
of $\psi_j$ may move, split, or be created inside a block without
affecting this construction: the test is constant throughout that
block, and no topological stability of the viscous critical set is
assumed.  Subtracting $\int v_j\,dm$ if desired preserves exact
invariance and strong convergence to the mean-zero test $v$.
The divided viscous identity passes to the limit as in
Lemma~\ref{cg17:tube-tests}.  Lemma~\ref{cg17:density} and
boundedness of \eqref{cg17:functional} extend it to
$\mathcal I_\Psi$.  Since $\mathcal L_\Psi(1)=0$, the same
identity holds for invariant $H^1$ tests without a mean constraint.
This observation will permit independent choices of vertex constants.
\end{proof}

\subsection{The selected elliptic--graph system}

\begin{theorem}[Graph selection and endpoint compactness]
\label{cg17:graph}
Under the hypotheses of Theorem~\ref{cg17:compactness}, assume
in addition that the limiting streamfunction is $C^2$ and Morse.
Then the complete selection identity holds:
\[
 \mathcal L_\Psi(v)=0\qquad(v\in\mathcal I_\Psi).
\]
On every edge there is a continuous law $F_e$ such that
\begin{equation}\label{cg17:edge-system}
 D_{\alpha_0}\Psi=-F_e(\Psi),
 \qquad (P_eF'_e)'=C_e,
 \qquad P'_e=-F_e\tau_e.
\end{equation}
The law is locally $H^1$ on the edge.  At every vertex all incident
laws have a common value $F_v$, and the fluxes
$W_e=P_eF'_e$ have finite one-sided limits satisfying
\begin{equation}\label{cg17:Kirchhoff}
 \sum_{e\sim v}\epsilon_{ve}W_e(v)=0,
 \qquad
 \epsilon_{ve}=
 \begin{cases}
 +1,&v\text{ is the upper endpoint of }e,\\
 -1,&v\text{ is the lower endpoint of }e.
 \end{cases}
\end{equation}
In particular the flux at a degree-one extremum is zero.
Moreover $\mathfrak d=0$, so the convergence is strong in
$H^1$ for vorticity and in $H^3$ for streamfunction.
\end{theorem}

\begin{proof}
\emph{Step 1: the edge law.}
The Euler equation in regular annular coordinates makes
$\Omega$ constant on almost every connected level circle.
Continuity upgrades this statement to every regular circle and
gives $\Omega=-F_e(\Psi)$, with $F_e\in H^1_{\rm loc}$.
Testing with a compactly supported edge function and applying
Lemma~\ref{cg17:tube-tests} gives
\[
 \int_{I_e}(P_eF'_e\phi'+C_e\phi)\,ds=0.
\]
This is the second equation in \eqref{cg17:edge-system}.
The third is an independent geometric identity: the divergence
theorem on an annulus between levels $a<b$ gives
\[
 P_e(b)-P_e(a)=\int_{\{a<\Psi<b\}_e}D_{\alpha_0}\Psi\,dx\,dy
             =-\int_a^b F_e(s)\tau_e(s)\,ds.
\]

\emph{Step 2: vertex values and flux matching.}
Continuity of $\Omega$ propagates its common value along the
regular arcs and critical points of each connected vertex.  At an
extremum it gives a finite value of this particular law, although
general invariant $H^1$ tests need not have a center trace.
Furthermore
\[
 \sum_e\int_{I_e}|C_e|\,ds
 \le\int_{\mathbb T^2}|\cos y|\,dx\,dy<\infty.
\]
Thus $W'_e=C_e$ gives finite endpoint limits.  Apply the full
graph-test identity from Lemma~\ref{cg17:graph-tests} and integrate
on each edge.  The interior terms cancel, leaving
\[
 \sum_v g(v)\sum_{e\sim v}\epsilon_{ve}W_e(v)=0.
\]
The finitely many vertex constants $g(v)$ can be prescribed
independently and smoothly joined on the edges.  Such a test need
not have zero mean, but the last observation in the proof of
Lemma~\ref{cg17:graph-tests} removes that restriction.  This proves
\eqref{cg17:Kirchhoff}.

\emph{Step 3: removal of the endpoint defect.}
Euler stationarity and zero mean give
$\Omega\in\mathcal I_\Psi$.  The full selection identity with $v=\Omega$ gives
$\|\nabla_{\alpha_0}\Omega\|_2^2
=\langle\cos y,\Omega\rangle=\|\Omega\|_2^2$.
Proposition~\ref{cg17:defect} supplies the strong convergence.
\end{proof}

This theorem does not infer Morse geometry from compactness.
Rather, it proves that \emph{if} the limiting geometry is finite
and nondegenerate, no further loss of the enstrophy identity occurs
at the critical levels.  The construction below produces selected
states with this geometry directly and subsequently realizes them
by exact viscous solutions.

\begin{definition}[Selected Euler state]\label{cg17:selected-class}
A mean-zero $\Psi\in C^2\cap H^3$ with Morse geometry is
\emph{selected} at aspect $\alpha>0$ if
$\Omega=D_\alpha\Psi\in H^1\cap C^0$, if
$J(\Psi,\Omega)=0$, and if
\begin{equation}\label{cg17:full-selection}
 a_\alpha(\Omega,v)=\langle\cos y,v\rangle
 \qquad(v\in\mathcal I_\Psi).
\end{equation}
Selection is a condition on the Euler state, not yet a claim of
viscous realizability.  In the near-cellular class we also impose
central evenness, $\Psi(-x,-y)=\Psi(x,y)$, and restrict $\Psi$ to a
small $C^2$ neighborhood of $H=-(\cos x+\cos y)/2$.
\end{definition}

\begin{proposition}[The Dirichlet projection formulation]
\label{cg17:projection}
Let $E^\alpha_\Psi$ be the orthogonal projection from mean-zero
$H^1$ onto $\mathcal I_\Psi$ for $a_\alpha$.
For mean-zero $\Psi\in C^2\cap H^3$ with Morse geometry and continuous
$\Omega=D_\alpha\Psi$, the selected condition is equivalent to
\begin{equation}\label{cg17:fixed-point}
 \Omega=E^\alpha_\Psi\cos y,
 \qquad
 \Psi=D_\alpha^{-1}E^\alpha_\Psi\cos y.
\end{equation}
It is also equivalent to the edge equations and matching conditions
in \eqref{cg17:edge-system}--\eqref{cg17:Kirchhoff}.
For prescribed geometry, $u=E^\alpha_\Psi\cos y$ is the
unique minimizer over $\mathcal I_\Psi$ of
\begin{equation}\label{cg17:Riesz}
 \frac12 a_\alpha(u,u)-\langle\cos y,u\rangle.
\end{equation}
Every selected state satisfies the exact identities
\eqref{cg17:balances}--\eqref{cg17:sphere} with $(\psi,\omega)$
replaced by $(\Psi,\Omega)$.
\end{proposition}

\begin{proof}
The Hilbert-space projection exists by closedness of
$\mathcal I_\Psi$.  Integration by parts gives
\[
 a_\alpha(\cos y,v)=\langle\cos y,v\rangle,
 \qquad -D_\alpha\cos y=\cos y.
\]
Thus \eqref{cg17:full-selection}, together with
$\Omega\in\mathcal I_\Psi$, characterizes that projection
and the unique minimizer of \eqref{cg17:Riesz}.
The graph equivalence follows by coarea, endpoint integration,
and Lemma~\ref{cg17:density}.  Testing with $v=\Omega$ gives
enstrophy equality.  Testing with $v=\Psi$ gives
$-\|\Omega\|_2^2=\langle\cos y,\Psi\rangle$.
Self-adjointness of $D_\alpha$ then gives all the identities.
\end{proof}

For prescribed streamlines, the Dirichlet projection determines the
selected vorticity.  Its gradient inner product distinguishes it from an
unweighted $L^2$ orbit average.  Equation~\eqref{cg17:fixed-point}
imposes the nonlinear consistency still missing from that projection:
the same streamfunction must generate the prescribed streamlines and
have the selected vorticity as its elliptic image.

For a direct solution on a prescribed graph, including a bound on
the current independent of the saddle gap, see Appendix~\ref{app:graph}.
We now let the geometry vary.

\section{The two selected Euler states}
\label{ou17:geometry-selection}
The argument proceeds in three steps. We first express the slope
$F'(s)$ of the graph law as a quotient of two sublevel integrals.
We then differentiate this formula with respect to the geometry,
allowing the critical values to vary. Finally we compute the one
obstruction at the square and use the exact stationary balance to
determine on which side of the square the solutions lie.

The unknown now plays two roles: it prescribes the streamlines
on which the graph equation is solved and has the resulting
vorticity as its elliptic image. We impose central evenness from
this point on. It will allow us to use a single scalar law even
when there are two middle edges.  For a fixed $0<\beta<1$, set
\[
 X_\beta=C^{2,\beta}_{\mathrm{ce},0}(\mathbb T^2),\qquad
 H=-\tfrac12(\cos x+\cos y),\qquad
 H_{\mathrm a}=\tfrac12(\cos x-\cos y).
\]
The four fixed points of the central involution are exactly the critical points
of every sufficiently small $C^2$ perturbation of $H$ in this class.  To
justify this uniform Morse neighborhood, choose disjoint small balls around
those points.  Outside them the gradient of $H$ is bounded away from zero.
Inside each ball the Hessian of a perturbation is uniformly close to a fixed
invertible matrix $B$.  The estimate
\[
 |\nabla\Psi(z)-\nabla\Psi(w)-B(z-w)|\le\varepsilon|z-w|,
 \qquad \varepsilon<\|B^{-1}\|^{-1},
\]
proves uniqueness of the critical point; central evenness supplies it at
the fixed point.  Thus the perturbation has one minimum, one maximum
and two saddles.

Recall that $E^\alpha_\Psi$ is the orthogonal projection onto the mean-zero
$H^1$ streamline invariants for the Dirichlet form
$a_\alpha(u,v)=\langle\nabla_\alpha u,\nabla_\alpha v\rangle$.
By graph density and the projection characterization
(Lemma~\ref{cg17:density} and Proposition~\ref{cg17:projection}),
the selected-state equation is
\begin{equation}\label{ou17:fixed-point}
 \Omega=E^\alpha_\Psi\cos y,\qquad
 \Psi=\mathcal T_\alpha(\Psi),\qquad
 \mathcal T_\alpha(\Psi)=D_\alpha^{-1}E^\alpha_\Psi\cos y.
\end{equation}
The inverse always has zero spatial mean.  Equivalently, for prescribed
$\Psi$, $\Omega$ minimizes
\[
 \tfrac12 a_\alpha(u,u)-\langle\cos y,u\rangle
 \quad\text{over }u\in\mathcal I_\Psi.
\]
This is a variational principle on fixed streamlines, not an unconstrained
minimization over the unknown geometry.
At a fixed point, where $\Omega=D_\alpha\Psi$, taking the graph tests
$v=\Omega$ and $v=\Psi$ in the projection equation gives
\begin{equation}\label{ou17:selected-balances}
 \|\Omega\|_2^2=\|\nabla_\alpha\Omega\|_2^2
 =\langle\cos y,\Omega\rangle=-\langle\cos y,\Psi\rangle.
\end{equation}
Here self-adjointness and $D_\alpha\cos y=-\cos y$ identify the last
two pairings.  These balances use both graph selection and the fixed-point
relation; projection on an arbitrary prescribed geometry alone does not
supply them.

\subsection{A single law on the two middle edges}

\begin{lemma}[Near-cellular topology and coincident saddle height]
\label{ou17:coincident-saddle-topology}
Let $\Psi$ be centrally even, $C^2$, Morse, and sufficiently close to
$H$, with one minimum, one maximum and two saddles at the four fixed
points of the central involution.  If the saddle values are distinct,
each intermediate regular level consists of two essential circles:
their classes in $H_1(\mathbb T^2;\mathbb Z)$ are nonzero.
The central involution exchanges the circles.

If the two saddle values coincide at $s_*$, their common level is
one connected critical-level component $\mathcal K_*$.  For every regular
$s<s_*$ sufficiently close to $s_*$, the level $L(s)=\{\Psi=s\}$
is one circle.  Moreover, with $d_{\rm H}$ the Hausdorff distance,
\begin{equation}\label{ou19:coincident-distance}
 d_{\rm H}(L(s),\mathcal K_*)\le C|s-s_*|^{1/2}.
\end{equation}
In particular its connected Hausdorff limit contains both saddles.
No Euler equation or viscous approximation is assumed.
\end{lemma}
\begin{proof}
For a regular level just above the unique minimum, the sublevel set
is a disk.  Crossing one saddle attaches an orientable one-handle;
until the next critical value the sublevel is an annulus.  The same
argument downward from the unique maximum shows that the superlevel
between the two saddle values is also an annulus.  Thus the common
boundary consists of two circles $L_1,L_2$, and both sides are
connected annuli.  Removing $L_1$ from the torus leaves these two
annuli joined across $L_2$, and therefore leaves a connected set.
So $L_1$ is nonseparating; the same holds for $L_2$.  On an orientable
torus a simple nonseparating circle has a nonzero primitive homology
class, proving the asserted essentiality.  This argument also rules
out two contractible middle circles.

The central involution $\iota(z)=-z$ acts as $-I$ on torus
homology.  If it preserved one middle circle, its degree on that
circle would therefore be $-1$, because the circle has nonzero
homology.  An orientation-reversing circle homeomorphism has a fixed
point.  But all four fixed points of $\iota$ are critical points
of $\Psi$, so none lies on a regular level.  The involution must
exchange the two circles.

Now suppose the saddle heights coincide.  There is no critical value
between the minimum and $s_*$, so all these sublevels remain disks
and $L(s)$ is one circle.  Take any sequence $s_n\uparrow s_*$.
A subsequence of these nonempty compact connected circles has a
compact connected Hausdorff limit $K\subset\{\Psi=s_*\}$.
Every regular point of $\{\Psi=s_*\}$ is approached by points
of $L(s_n)$ by the implicit function theorem.  Each saddle is also
approached: in a Morse chart $\Psi-s_*=uv$, choose
$|u|=|v|=\sqrt{|s_n-s_*|}$ with the appropriate sign.  These
are all the kinds of points on this level.  Thus
$K=\{\Psi=s_*\}$, which is connected and contains both saddles.
This is the component denoted by $\mathcal K_*$, and the argument is
independent of the chosen sequence.

For the quantitative assertion cover $\mathcal K_*$ by finitely many regular
level charts and the two Morse charts.  In a regular chart the
distance between levels is at most $C|s-s_*|$.  In a Morse chart,
the distance of $uv=s-s_*$ to the axes $uv=0$ is bounded by
$\min\{|u|,|v|\}\le\sqrt{|s-s_*|}$.  Conversely, a point $(u,v)$ on
either axis lies within $C\sqrt{|s-s_*|}$ of that hyperbola.
If $\max\{|u|,|v|\}\ge\sqrt{|s-s_*|}$, keep the nonzero coordinate
and determine the other by division.  Otherwise choose both coordinates
of magnitude $\sqrt{|s-s_*|}$ with the appropriate signs.
Work in smaller charts inside the original ones so these
comparison points remain in the chart.  The coordinate changes and
their inverses are Lipschitz on their compact closures.  Finally,
compactness excludes points of $L(s)$ outside this covering when
$s$ is sufficiently close to $s_*$.  The finitely many local bounds
therefore give \eqref{ou19:coincident-distance}.
\end{proof}

\begin{theorem}[Global law and uniform slope selection]
\label{ou17:gl-global-law}
Let $\Psi$ be a mean-zero, centrally even $C^2$ function sufficiently
close to $H$, and let $\alpha$ be sufficiently close to $1$.
Neither the Euler equation nor distinct saddle values are required in
this assertion.  The graph-selected vorticity $u=E^\alpha_\Psi\cos y$
associated with $\Psi$ satisfies
\begin{equation}\label{ou17:gl-global-representation}
 u=-F(\Psi),\qquad
 F\in C^1([m,M]),\qquad
 m=\min\Psi,\quad M=\max\Psi,
 \qquad\int_{\T^2}F(\Psi)=0.
\end{equation}
There is one law $F$ on the entire range, including the interval on
which a regular level has two connected components.  Put, with
unnormalized area measure,
\begin{equation}\label{ou17:gl-sublevel-quantities}
 Q_\Psi(s)=\int_{\{\Psi<s\}}\cos y\,dx\,dy,
 \qquad
 B_{\Psi,\alpha}(s)=
        \int_{\{\Psi<s\}}D_\alpha\Psi\,dx\,dy.
\end{equation}
Then, for $m<s<M$,
\begin{equation}\label{ou17:gl-ratio}
 F'(s)=\frac{Q_\Psi(s)}{B_{\Psi,\alpha}(s)},
 \qquad B_{\Psi,\alpha}(s)>0.
\end{equation}
The formula extends continuously across the saddle values, and the
endpoint derivatives are
\begin{equation}\label{ou17:gl-center-derivatives}
 F'(m)=\frac{1}{D_\alpha\Psi(0,0)},\qquad
 F'(M)=\frac{-1}{D_\alpha\Psi(\pi,\pi)}.
\end{equation}
Moreover,
\begin{equation}\label{ou17:gl-uniform-slope}
 \sup_{s\in[m,M]}|F'(s)-1|\longrightarrow0
 \quad\text{as}\quad
 \|\Psi-H\|_{C^2}+|\alpha^2-1|\longrightarrow0.
\end{equation}
In particular the neighborhood can be chosen so that
$\tfrac12<F'(s)<\tfrac32$ everywhere.
\end{theorem}

\begin{proof}
For distinct saddle values,
Lemma~\ref{ou17:coincident-saddle-topology} proves that the two
middle regular circles are essential and exchanged by the central
involution.  Uniqueness of the invariant
projection and invariance of the forcing under this involution show
that the two middle laws agree.  All other regular levels have one component.

If the saddle values coincide, Lemma~\ref{ou17:coincident-saddle-topology} shows that the
two saddles belong to the same connected critical-level component.
Here the geometry is prescribed and need not satisfy the Euler equation,
so we use the invariant projection directly.  Its $H^1$ graph traces
match at each connected saddle component by Lemma~\ref{cg17:density}.
The variational equation in Proposition~\ref{cg17:projection}, tested
on an open edge, gives $(P_eF'_e)'=C_e$; tests flattened to a common
saddle value give Kirchhoff matching.  Thus the saddle traces assemble
the edge laws into one function.  To check continuity also at the centers,
and to obtain bounded derivatives at every endpoint, use the following
elementary current estimate.  On every edge the current
$W=PF'$ has integrable derivative $C_e$, hence a finite endpoint
limit.  At a saddle $P$ has a positive limit.
At a center $v$, put $s_v=\Psi(v)$ and $r=|s-s_v|$.
Since $P\asymp r$, finiteness of $\int W^2/P\,ds$ forces $W(s_v)=0$.
The bound $|C_e|\le\tau_e=O(1)$ then gives $W=O(r)$.
Thus $F'$ is bounded at both kinds of endpoint.

For a regular value $s$, sum the fluxes over all components of that
level.  Integrating $W'_e=C_e$ upward from the minimum, using zero
extremal flux and Kirchhoff at every intervening vertex, gives
\[
 \sum_{e:\,s\in I_e}W_e(s)=Q_\Psi(s).
\]
Since the law is common to these components, the left-hand side is
$P_{\rm tot}(s)F'(s)$, where $P_{\rm tot}$ denotes the sum of
their conductances.  The divergence theorem on the sublevel region
gives independently
\[
 P_{\rm tot}(s)
 =\int_{\{\Psi=s\}}
       \frac{|\nabla_\alpha\Psi|^2}{|\nabla\Psi|}\,d\ell
 =B_{\Psi,\alpha}(s).
\]
This proves \eqref{ou17:gl-ratio} at regular values.  The total conductance
has a strictly positive trace at every interior critical value, by
the regular critical arcs or the uniform annulus bound.  Each critical
level has area zero, so both sublevel integrals in
\eqref{ou17:gl-sublevel-quantities} are continuous in $s$.  Thus their
quotient has the same limit from the two sides of a saddle value.
It is the derivative of the already continuous, piecewise $C^1$ law
there.  Near the unique minimum the shrinking sublevel region lies
near $(0,0)$, where $D_\alpha\Psi$ is positive.  The ratio of its
two integrals therefore tends to the first value in
\eqref{ou17:gl-center-derivatives}.  At the maximum use
$\int\cos y=\int D_\alpha\Psi=0$ and the complementary
shrinking superlevel region.  This gives the second endpoint value
and proves $F\in C^1([m,M])$.

It remains to verify the uniform conclusion, including the centers.
Write $\varepsilon=\|\Psi-H\|_{C^2}+|\alpha^2-1|$.
Uniformly on the torus,
\[
 D_\alpha\Psi=-H+O(\varepsilon).
\]
Let $Q_H$ and $B_H$ be the two sublevel quantities at $(H,1)$.
Exchange of $x$ and $y$ preserves every $H$ sublevel set, and gives
\begin{equation}\label{ou17:gl-H-identity}
 Q_H(s)=\tfrac12\int_{\{H<s\}}(\cos x+\cos y)
       =-\int_{\{H<s\}}H=B_H(s).
\end{equation}
The symmetric difference of $\{\Psi<s\}$ and $\{H<s\}$ is
contained in $\{|H-s|\le\varepsilon\}$.  The areas of these
strips tend to zero uniformly in $s$: the distribution function of
$H$ is continuous, since every level has area zero, and is uniformly
continuous on its compact range.  Consequently
\[
 \sup_s|Q_\Psi(s)-Q_H(s)|\to0,\qquad
 \sup_s|B_{\Psi,\alpha}(s)-B_H(s)|\to0.
\]
For each fixed $\eta>0$, the function $B_H$ is continuous and
strictly positive on $[-1+\eta,1-\eta]$.  Equation
\eqref{ou17:gl-H-identity} therefore proves $F'\to1$ uniformly on
that interval.

There is no division by a small sublevel area near the centers.
If $m<s\le-1+\eta$, then on $\{\Psi<s\}$ one has
$H<-1+\eta+\varepsilon$.  Hence both $\cos y$ and
$D_\alpha\Psi$ are $1+O(\eta+\varepsilon)$ there, with common
constants.  Their integrals have ratio $1+O(\eta+\varepsilon)$.
If $1-\eta\le s<M$, apply the same argument to the complementary
superlevel set, on which both integrands are
$-1+O(\eta+\varepsilon)$.  Taking first $\eta$ small and then
$\varepsilon$ small proves \eqref{ou17:gl-uniform-slope}, including
the endpoint limits.
\end{proof}

\begin{proposition}[Uniform regularity of the selected map]
\label{ou17:uniform-map}
In a sufficiently small $C^2$ neighborhood of $H$, for aspects close to one,
\[
 \|E^\alpha_\Psi\cos y\|_{W^{1,\infty}}\le C,
 \qquad \|\mathcal T_\alpha(\Psi)\|_{C^{2,\theta}}\le C_\theta
 \quad(0<\theta<1).
\]
In particular a selected state in this neighborhood belongs to every
$W^{3,p}$, $p<\infty$.
\end{proposition}
\begin{proof}
Since $F\in C^1$ with uniformly bounded slope, the classical gradient
$-F'(\Psi)\nabla\Psi$ of the projected vorticity is uniformly bounded.
Zero mean controls its supremum norm.  The elliptic estimate for
$D_\alpha^{-1}$ gives uniform $W^{3,p}$ bounds for all finite $p$;
Sobolev embedding proves the assertion.
\end{proof}

The ratio formula retains the unknown geometry in both numerator and
denominator.  Freezing either one would change the selection problem.
The formula also explains why the slope can remain differentiable
with respect to the geometry when the two saddle heights coincide.
The logarithmic singularities of the coarea densities lie in
$L^p(ds)$ for every finite $p$ on interior level intervals.

\subsection{Differentiating the selection map}
\label{ou17:c1-section}

The slope formula incorporates the motion and possible coincidence
of critical levels. Its derivative in the geometry need not be bounded
as a function of the level: a saddle produces a logarithm. We use
finite level $L^p$ norms on compact \emph{interior} intervals.
At the two ends we first combine the terms in the spatial derivative.
The resulting weighted pullback
gives both the compactness needed for the implicit-function theorem and
the energy derivative needed to count the selected states.

\begin{proposition}[Differentiability through merging heights]
\label{ou17:rev18:master-map}\label{ou17:map-h3}\label{ou17:map-c1}
Write $X_0=C^2_{\mathrm{ce},0}(\mathbb T^2)$. On an open neighborhood
of $(H,1)$ in $X_0\times\mathbb R$, the maps
\[
 (\Psi,\alpha)\longmapsto E^\alpha_\Psi\cos y\in W^{1,p},
 \qquad
 (\Psi,\alpha)\longmapsto\mathcal T_\alpha(\Psi)\in W^{3,p}
\]
are continuously Fr\'echet differentiable for every $1<p<\infty$.
All outputs are centrally even and mean zero. In particular,
the second map is $C^1$ into $H^3$ and into every $X_\beta$,
$0<\beta<1$, with compact state derivative on each $X_\beta$
and on $X_0$. The bounds require no positive saddle separation.
\end{proposition}

We prove this without differentiating individual edges. Throughout
the proof we work on the $C^2$ Morse neighborhood of
Section~\ref{ou17:geometry-selection}, and all level intervals are bounded.
The only analytic distinction is between interior levels (including
saddles) and extremal levels, where the denominator of the slope vanishes.
\subsubsection{A shape derivative in an integrable level norm}

For a continuous weight $w$, write
\[
 K_\Psi w(s)=\int_{\{\Psi=s\}}\frac{w}{|\nabla\Psi|}\,d\ell,
 \qquad
 \mathcal M_\Psi w(s)=\int_{\{\Psi<s\}}w\,dx\,dy.
\]
Integrals include every component of the level.  Fix a bounded level
interval containing the ranges of all nearby functions.

\begin{lemma}[Coarea continuity and differentiated sublevel integrals]
\label{ou17:c1-coarea-operator}
For $1\le p<\infty$, $K_\Psi$ is uniformly bounded from $C^0$ to
$L^p$ on this neighborhood, and depends continuously on $\Psi$ in
operator norm from $C^{0,\beta}$ to $L^p$.  The map $\mathcal M_\Psi w$
is continuous into $L^\infty$ and continuously Fr\'echet differentiable
into $L^p$, with
\begin{equation}\label{ou17:c1-sublevel-derivative}
 \delta(\mathcal M_\Psi w)=\mathcal M_\Psi\dot w-K_\Psi(wh).
\end{equation}
Here $h=\delta\Psi\in X_0$ and $\dot\alpha=\delta\alpha$.
If the weight $w$ is a $C^1$ function of $(\Psi,\alpha)$ with values
in $C^0$, we write $\dot w=\mathrm D w(\Psi,\alpha)[h,\dot\alpha]$.
For a fixed weight, $\dot w=0$.
\end{lemma}

\begin{proof}
Uniform Morse bounds give, with $s_v=\Psi(v)$,
\begin{equation}\label{ou17:c1-T-bound}
 0\le K_\Psi1(s)
 \le C\left(1+\sum_{v\text{ saddle}}
                        |\log|s-s_v||\right)
\end{equation}
on the range, with the logarithms cut off away from the critical values.
This bound requires only uniform $C^2$ proximity to $H$ near the quadratic
saddles.  In a fixed saddle disk, integrate in polar coordinates.
For radii larger than a fixed multiple of $|s-s_v|^{1/2}$, the
angular intersections near the four null rays have angular derivative
bounded below by a constant times $r^2$, and contribute at most
$C\,dr/r$.  Rescaling the remaining inner disk by
$|s-s_v|^{1/2}$ gives regular levels $\pm1$ of uniformly
nondegenerate quadratic perturbations and a bounded contribution.
Center contributions are bounded by the uniformly definite Hessians;
the rest of the torus is regular.  This proves \eqref{ou17:c1-T-bound}
with constants independent of saddle separation.

For $\Psi_n\to\Psi$ in $C^2$ and a fixed continuous $w$, the coarea
integrals converge at every regular value of $\Psi$, by finitely many
implicit-function charts.  The uniform $L^q$ bound following from
\eqref{ou17:c1-T-bound}, for any $q>p$, gives uniform integrability;
therefore $K_{\Psi_n}w\to K_\Psi w$ in $L^p$.  For $0<\beta<1$ the unit ball of
$C^{0,\beta}$ is precompact in $C^0$.  A finite-net approximation,
together with the uniform $C^0\to L^p$ bound, upgrades this to
operator-norm convergence from $C^{0,\beta}$ to $L^p$.

The symmetric difference of two sublevel sets is contained in a
shrinking level strip of the limiting Morse function.  Its distribution
function is uniformly continuous, so $\mathcal M_\Psi:C^0\to L^\infty$
is operator-norm continuous.  Finally the exact distributional identity
\[
 \mathcal M_{\Psi+h}w-\mathcal M_\Psi w
 =-\int_0^1K_{\Psi+th}(wh)\,dt
\]
gives \eqref{ou17:c1-sublevel-derivative}. In fact, for each
fixed continuous $w$ the products $wh$ with $\|h\|_{C^2}\le1$
are precompact in $C^0$, so strong coarea continuity is uniform
on this set. Changing $w$ adds at most $C_p\|\delta w\|_\infty$
to this operator bound. This proves continuity of the shape
derivative on the $C^2$ domain; for the volume term use the
$C^0\to L^\infty$ continuity of $\mathcal M_\Psi$.
\end{proof}

\subsubsection{The gradient formula and the extension to Sobolev variations}
\label{ou17:c1h-section}

The geometry must stay in the $C^2$ neighborhood so that its level sets
remain controlled. The \emph{difference} of two geometries, however,
can be measured using only square-integrable second derivatives.
This distinction will allow us to use the selected inverse in energy
norms.

\begin{lemma}[Sobolev extension of the derivative]\label{oudec:sobolev-DU}
Write $U_\alpha(\psi)=E^\alpha_\psi\cos y$. For $1<p<\infty$ the
state derivative extends uniquely to a compact operator
\[
 \mathrm D_\psi U_\alpha(\psi):
 H^2_{\mathrm{ce},0}\longrightarrow W^{1,p}_{\mathrm{ce},0},
\]
continuous in operator norm as $(\psi,\alpha)$ varies in the
$X_0\times\mathbb R$ neighborhood of Proposition~\ref{ou17:map-h3}.
In particular, for $\psi_1,\psi_2$ in a $C^2$ ball of radius $\delta$
around a fixed $\psi_*$ in that neighborhood, at fixed aspect,
\begin{equation}\label{oudec:two-norm}
 \|U_\alpha(\psi_1)-U_\alpha(\psi_2)
       -\mathrm D_\psi U_\alpha(\psi_*)[\psi_1-\psi_2]\|_{W^{1,p}}
 \le \varepsilon_p(\delta)\|\psi_1-\psi_2\|_{H^2},
 \qquad \varepsilon_p(\delta)\to0.
\end{equation}
\end{lemma}
\begin{proof}[Proof of Proposition~\ref{ou17:map-h3} and Lemma~\ref{oudec:sobolev-DU}]
It suffices to differentiate the spatial gradient, by zero mean.
Take $2\le p<\infty$; smaller exponents follow by inclusion. Put
$w=D_\alpha\psi$, $P=\mathcal M_\psi w$ and $g=F'$.
The slope law gives
\[
 -\nabla U_\alpha(\psi)(z)=g(\psi(z))\nabla\psi(z),
 \qquad g=\mathcal M_\psi(\cos y)/P .
\]
We work first off arbitrarily small fixed disks about the two centers.
There, locally in the parameters, the levels lie in the interior of
a common compact interval $I$ away from the extrema, with $P\ge c_I>0$.

\emph{Differentiation on interior levels.}
By Lemma~\ref{ou17:c1-coarea-operator}
the map $(\psi,\alpha)\mapsto g$ is continuous into $W^{1,p}(I)$
and $C^1$ into $L^p(I)$, with
\begin{equation}\label{ou17:c1-g-derivative}
 \begin{aligned}
 g' &= (K_\psi\cos y-g K_\psi w)/P,\\
 \dot g &=\{gK_\psi(wh)-K_\psi(h\cos y)-g\mathcal M_\psi\dot w\}/P,
 &\dot w&=D_\alpha h+2\alpha\dot\alpha\,\psi_{xx}.
 \end{aligned}
\end{equation}
Indeed, both integrals in the quotient are also continuous in the
uniform norm, so each product remainder is bounded by an $o(1)$
uniform factor times an $O(\|(h,\dot\alpha)\|)$ factor in $L^p$.

On the truncated spatial region use $R_\psi f=f(\psi)\nabla\psi$.
Coarea gives
\begin{equation}\label{ou17:c1h-pullback}
 \|R_\psi f\|_p^p\le
 \|\nabla\psi\|_\infty^{p-2}
 \sup_{s\in I}\left(\int_{\{\psi=s\}}|\nabla\psi|\,d\ell\right)
 \|f\|_{L^p(I)}^p\le C_p\|f\|_{L^p(I)}^p.
\end{equation}
The supremum can be taken over regular levels, where the full-level
integral equals $\int_{\{\psi<s\}}\Delta\psi$. These operators vary
strongly continuously by approximation with continuous functions.
Along a parameter segment, the derivative of $-\nabla U_\alpha(\psi)$
on this region is
\begin{equation}\label{ou17:c1h-gradient-interior}
 R_\psi\dot g+h R_\psi g'+g(\psi)\nabla h.
\end{equation}
For rigor, smooth $g$ on the level interval by convolution away from its
endpoints. On a smaller interval still containing all relevant levels,
the smoothings converge uniformly along the segment in $W^{1,p}$, and
their parameter derivatives converge uniformly along it in $L^p$, by
compactness of the two continuous paths. Thus the ordinary chain rule
passes to the limit in $L^p$ by \eqref{ou17:c1h-pullback} and
one-dimensional Sobolev embedding.

\emph{Compactness in the weaker norm.}
For directions with $\|h\|_{H^2}+|\dot\alpha|\le1$, $h$ ranges over
a precompact set in $C^{0,\theta}$ for $1-2/p<\theta<1$, and
$\nabla h$ over a precompact set in $L^p$. The last two terms of
\eqref{ou17:c1h-gradient-interior} therefore give compact operators
continuous in norm. So does the map to $\dot g$ in level $L^p(I)$:
the coarea terms involve precompact families of continuous weights,
and $\mathcal M_\psi:L^2\to C^0$ is compact and operator-norm
continuous in $\psi$. Indeed, on the $L^2$ unit ball its increments
are bounded by the square root of the area of the intervening level
strip or of the symmetric difference of two sublevels. Finally strong
continuity of $R_\psi$ is uniform on compact sets by a finite-net
argument, so composing with the map to $\dot g$ preserves both
compactness and norm continuity.

\emph{Removing the center disks.}
Substituting \eqref{ou17:c1-g-derivative} in
\eqref{ou17:c1h-gradient-interior} at $s=\psi(z)$ gives the candidate
derivative of $-\nabla U_\alpha(\psi)$ on the punctured torus:
\begin{equation}\label{oudec:cancel-gradient}
 g(s)\nabla h(z)+\frac{\nabla\psi(z)}{P(s)}
 \left\{K_\psi[(g(s)w-\cos y)(h-h(z))](s)
                 -g(s)\mathcal M_\psi\dot w(s)\right\}.
\end{equation}
The difference $h-h(z)$ is essential. At a center $v$ let
$d=|s-\psi(v)|\asymp|z-v|^2$. The whole level is in a disk of radius
$C\sqrt d$ about $v$, and its period is bounded. Thus the coarea term
in braces is $O(d^{\theta/2})$. The volume term is $O(\sqrt d)$ by
Cauchy--Schwarz, using complementary superlevels at the maximum
because $\int\dot w=0$. Since $P\asymp d$ and $|\nabla\psi|\le C\sqrt d$,
the second term in \eqref{oudec:cancel-gradient} is bounded by
$C|z-v|^{\theta-1}$. Its $L^p$ norm on the removed disks tends uniformly
to zero by our choice of $\theta$. The first term has the same
small-norm property by precompactness of $\nabla h$ in $L^p$ and
boundedness of $g$. Thus the full operator is a uniform operator-norm
limit of the truncated ones extended by zero.

For directions in $X_0\times\mathbb R$, integrate along parameter
segments, first on the truncated regions and then on the entire torus.
The resulting segment identity and norm continuity give Fr\'echet
differentiability of the gradient. Poincar\'e's inequality gives
differentiability of the mean-zero function in $W^{1,p}$ and, by
density, the asserted extension to $H^2$ directions. The same segment
identity proves \eqref{oudec:two-norm}. Elliptic inversion, smooth in
$\alpha$, gives the $W^{3,p}$ assertion; for each $\beta<1$ take
$p>2/(1-\beta)$ and use the compact embedding into $X_\beta$.
\end{proof}

\begin{remark}[Why one cannot simply differentiate the slope globally]
At the square put $\psi=\phi(H)-\langle\phi(H)\rangle$ with
$\phi(u)=u+c(1+u)^{1+\beta/2}$ near $-1$, $0<\beta<1$.
Cut off the perturbation away from $-1$. For small nonzero $c$ this is
an increasing change of height and $\psi$ is $C^2$ close to $H$:
the correction before centering has order $|z|^{2+\beta}$.
The sublevels are unchanged after relabeling, but conductance gains
a factor $\phi'(u)$. Thus $g(\phi(u)-\langle\phi(H)\rangle)=1/\phi'(u)$
and $|g'(s)|\asymp(s-\min\psi)^{\beta/2-1}$. Perturbing $\psi$ in
a smooth even mean-zero direction equal to one near the minimum
translates this slope near that endpoint. Any level $L^2$ derivative
would have to agree with $-g'$ on every compact subinterval there,
which is impossible. This singularity is canceled in \eqref{oudec:cancel-gradient}.
\end{remark}

\subsection{The square capacity and the local curve}
\label{ou17:outer-curve-section}
At the square cellular state the geometry equation has a one-dimensional
degeneracy.  It is useful to compute that degeneracy before trying to
invert the nonlinear map.  Differentiated Euler stationarity places $(I+\Delta)h$, for a kernel
direction $h$, in the space of streamline invariants.  Differentiated
viscous selection determines this invariant through a graph Riesz problem.
Its positive energy is the capacity $\Gamma$.  We use it first to identify
the kernel and cokernel, then to construct the selected curve and compute
its first nonzero aspect deficit.

Let $Q$ denote orthogonal projection away from the constant and the first
Fourier harmonics.  Recall from \eqref{in17:HC} that $H$ and $H_{\mathrm a}$ span the
first harmonics in the centrally even, mean-zero class.
Write
\[
 \Psi=\sigma H+\mu H_{\mathrm a}+\eta,\quad \eta=Q\Psi,\quad
 \sigma=4\langle\Psi,H\rangle,\quad
 \mu=\mathfrak m(\Psi)=4\langle\Psi,H_{\mathrm a}\rangle.
\]
Here $\mu$ parametrizes the Euler branch, $\nu$ denotes viscosity and $\eta$ is the high-frequency part of $\Psi$.
On the high space define
\begin{equation}\label{ou17:capacity-multipliers}
 \mathscr S=(I+\Delta)_Q^{-1},\qquad B=-\Delta^2\mathscr S,
 \qquad b_k=\frac{|k|^4}{|k|^2-1}.
\end{equation}
Thus $|k|^2\le b_k\le2|k|^2$.  The full multiplier, not just its
principal part, enters the coefficient below.

\subsubsection{The square graph functional}
Let
\[
 \mathcal Z_0=\{v\in Q(H^1(\T^2)):J(H,v)=0\}.
\]
This is a closed subspace with respect to the norm induced by $B$.
Its elements are
single functions of $H$. Indeed, each regular level with $0<|H|<1$
is connected: the two arcs obtained by solving
$\cos y=-2h-\cos x$ join at their endpoints on the torus. The weak
transport equation in regular coordinates makes $v$ constant on these
circles. The two one-sided graph traces at $h=0$ agree because $v\in H^1$
across any regular segment of that level. Hence every element of
$\mathcal Z_0$ is separately even and exchange symmetric, even though
only central evenness was imposed on the original space.

For smooth $\Phi$, define
\begin{equation}\label{ou17:cp-source}
 \mathfrak l(Q\Phi(H))
 =\langle (H_{\mathrm a})^2,\Phi'(H)\rangle-\langle H,\Phi(H)\rangle.
\end{equation}
Adding a constant or a multiple of $H$ leaves the right side unchanged:
$\langle H\rangle=0$ and
$\langle (H_{\mathrm a})^2\rangle=\langle H(x,y)^2\rangle=1/4$.

\begin{lemma}[The logarithmic distribution and its dual pairing]
\label{ou17:rev18:logarithmic-dual}
The periodic function
\[
 \ell=\log\left|\frac{\cos((x-y)/2)}{\cos((x+y)/2)}\right|
\]
belongs to $L^2(\mathbb T^2)$ and satisfies
\[
 J(H,\ell)=-H_{\mathrm a}\quad\text{in distributions},\qquad
 \|\ell\|_2^2=\frac{\pi^2}{6},\qquad
 \left\langle\frac{\sin x\sin y}{4},\ell\right\rangle=\frac18.
\]
The distribution $J(H_{\mathrm a},\ell)$ lies in $H^{-1}$, with the convention
\begin{equation}\label{ou17:rev18:log-duality}
 \langle J(H_{\mathrm a},\ell),v\rangle_{H^{-1},H^1}
       =-\langle\ell,J(H_{\mathrm a},v)\rangle,\qquad v\in H^1.
\end{equation}
For every smooth scalar function $\Phi$ on a neighborhood of $[-1,1]$,
\begin{equation}\label{ou17:rev18:log-graph-pairing}
 \langle J(H_{\mathrm a},\ell),Q\Phi(H)\rangle
   =\langle (H_{\mathrm a})^2,\Phi'(H)\rangle-\langle H,\Phi(H)\rangle.
\end{equation}
Thus this distribution represents the square graph functional on smooth
graph tests, and subsequently by continuity on their $H^1$ closure.
\end{lemma}
\begin{proof}
Set $u=(x-y)/2$, $v=(x+y)/2$.  Then
$H=-\cos u\cos v$, $H_{\mathrm a}=-\sin u\sin v$, and
$J_{x,y}=\tfrac12J_{u,v}$.  To justify differentiation across the zero
sets of the cosines, use the smooth periodic regularization
\[
 \ell_\varepsilon=\tfrac12\log(\cos^2u+\varepsilon^2)
                  -\tfrac12\log(\cos^2v+\varepsilon^2).
\]
Local one-dimensional integrability of squared logarithms gives
$\ell_\varepsilon\to\ell$ in $L^2$.  Direct differentiation gives
\[
 J(H,\ell_\varepsilon)
 =\tfrac12\sin u\sin v
    \left(\frac{\cos^2u}{\cos^2u+\varepsilon^2}
          +\frac{\cos^2v}{\cos^2v+\varepsilon^2}\right).
\]
The right side converges to $-H_{\mathrm a}$ in every finite $L^p$, by bounded
convergence; the left side converges distributionally by the $L^2$
convergence of $\ell_\varepsilon$.  This proves the transport identity
without omitting possible distributions on the zero sets.

The $L^2$ Fourier series
\[
 \ell=\sum_{n\ge1}\frac{2(-1)^{n-1}}n\sin(nx)\sin(ny)
\]
gives both stated scalar products by orthogonality in normalized Haar
measure.  Since $H_{\mathrm a}$ is smooth, the right side of
\eqref{ou17:rev18:log-duality} is bounded by
$\|\ell\nabla H_{\mathrm a}\|_2\|\nabla v\|_2$, and defines its $H^{-1}$
distributional derivative.  Put $g=\sin x\sin y/4$; then
$J(H,H_{\mathrm a})=2g$ and the product rule in distributions gives
$J(H,H_{\mathrm a}\ell)=-(H_{\mathrm a})^2+2g\ell$.
Pair this identity with the smooth invariant $\Phi'(H)$.  Its left
side vanishes, so
$2\langle g\ell,\Phi'(H)\rangle=\langle (H_{\mathrm a})^2,\Phi'(H)\rangle$.
Integration by parts in \eqref{ou17:rev18:log-duality} consequently gives
\[
 \langle J(H_{\mathrm a},\ell),\Phi(H)\rangle
 =2\langle g\ell,\Phi'(H)\rangle
 =\langle (H_{\mathrm a})^2,\Phi'(H)\rangle.
\]
Moreover its pairings with $1,H_{\mathrm a},H$ are $0,0,1/4$, respectively.
The $H$ coefficient removed by $Q$ is
$4\langle H,\Phi(H)\rangle$.  Subtracting it proves
\eqref{ou17:rev18:log-graph-pairing}.  Every integration by parts here
is first an $L^2$--smooth-test pairing; the $H^1$ extension follows
from the displayed dual norm bound, rather than from pointwise
multiplication of singular derivatives.
\end{proof}

\begin{lemma}[The full graph capacity]\label{ou17:cp-riesz}
The functional \eqref{ou17:cp-source} extends continuously to $\mathcal Z_0$.
There is a unique $\chi_\Gamma\in\mathcal Z_0$ satisfying
\begin{equation}\label{ou17:cp-riesz-equation}
 \langle B^{1/2}\chi_\Gamma,B^{1/2}v\rangle=\mathfrak l(v)
 \quad(v\in\mathcal Z_0).
\end{equation}
It is odd under the translation $(x,y)\mapsto(x+\pi,y+\pi)$.
The capacity
\begin{equation}\label{ou17:cp-Gamma}
 \Gamma=\|B^{1/2}\chi_\Gamma\|_2^2
 =\sup_{v\in\mathcal Z_0\setminus\{0\}}
      \frac{|\mathfrak l(v)|^2}{\|B^{1/2}v\|_2^2}
\end{equation}
satisfies the explicit bounds
\[
 \frac{2(75+8\pi^2)}{218\pi^2-567}
 \ \le\ \Gamma\ \le\ \frac{\pi^2}{8\cosh^2(\pi/2)}
 \qquad (0.1943<\Gamma<0.1960).
\]
\end{lemma}
\begin{proof}
By Lemma~\ref{cg17:density}, flattened tests are dense in the invariant
$H^1$ space. On the square graph they are smooth functions of $H$.
Projection by $Q$ removes only the constant and $H$ terms by exchange
symmetry, so these projected tests are dense in $\mathcal Z_0$.
Lemma~\ref{ou17:rev18:logarithmic-dual} now gives the continuous extension.
Riesz representation proves existence and uniqueness. The half-period
symmetry of the form and the oddness of the functional give the parity.

For the bounds write $m_n=n(n+1)$ and
\[
 E_n=(-1)^{n-1}
 \big[\cos(nx)\cos((n+1)y)+\cos((n+1)x)\cos(ny)\big],\qquad n\ge1.
\]
These orthogonal functions have squared norm $1/2$ and squared frequency
$2m_n+1$. The Fourier series of $\ell$ in the preceding proof gives
$QJ(H_{\mathrm a},\ell)=\sum_{n\ge1}E_n$ in $H^{-1}$ by the product-to-sum formula.
Dropping the invariance constraint in the dual norm gives
\[
 \Gamma\le\sum_{n\ge1}\frac{m_n}{(2m_n+1)^2}
 =\left.\frac{d}{dx}\sum_{j=1,3,5,\ldots}\frac{x}{j^2+x^2}\right|_{x=1}
 =\frac{\pi^2}{8\cosh^2(\pi/2)}.
\]
Indeed the sum before differentiation is $(\pi/4)\tanh(\pi x/2)$,
by logarithmic differentiation of the Euler product for $\cosh(\pi x/2)$.

For the lower bound keep just two invariant tests:
\[
 v=Q\bigl[H(x,y)^3\bigr]=-\tfrac3{16}E_1-\tfrac1{32}(\cos3x+\cos3y),
 \qquad w=Q(H\log|H|)=-\sum_{n\ge1}\frac{E_n}{2m_n}.
\]
The second series follows by writing $H=-\cos u\cos v'$ with
$u=(x-y)/2$, $v'=(x+y)/2$ and using the cosine series of
$\log(2|\cos u|)$, with coefficients $(-1)^{n-1}/n$ at $2n$.
The displayed series for $w$ converges in $H^1$, so $w$ is admissible. The functional vector
and form matrix in this basis are
\[
 d=\binom{-3/32}{-1/4},\qquad
 M=\begin{pmatrix}981/8192&75/512\\75/512&1/8+\pi^2/48\end{pmatrix}.
\]
For the last entry sum $(2m_n+1)^2/(16m_n^3)$ by partial fractions,
using $\sum m_n^{-1}=1$, $\sum m_n^{-2}=2\zeta(2)-3$ and
$\sum m_n^{-3}=10-6\zeta(2)$. Thus $\Gamma\ge d^TM^{-1}d$,
which gives the left bound.
\end{proof}

\paragraph{A convergent enclosure.} Let $f=QJ(H_{\mathrm a},\ell)$ and write $\|g\|_{B^{-1}}^2
=\sum_{|k|^2>1}|\widehat g(k)|^2/b_k$. Then
\[
 \Gamma=\sup_{P}\frac{|\mathfrak l(QP(H))|^2}
                         {\|B^{1/2}QP(H)\|_2^2}
        =\inf_{w}\|f-QJ(H,w)\|_{B^{-1}}^2 ,
\]
where $P$ ranges over polynomials with $QP(H)\ne0$ and $w$ over real
trigonometric polynomials. For the supremum use $C^1$ approximation
of the smooth graph tests above. For the infimum use the Hilbert space
of high modes with the $B$ norm: the common nullspace of the functionals
$QJ(H,w)$ is precisely $\mathcal Z_0$, by distributional testing.
Their closed linear span in the dual is therefore its annihilator,
and the distance formula gives the norm of the restriction of $f$.

Increasing degree cutoffs gives monotone bounds converging from
both sides. The finite Gram entries and linear terms are rational
in monomial and sine--cosine bases; the only infinite sum required
is the unrestricted upper bound above.

\subsubsection{The actual derivative at the square state}
Set $\gamma=1-\alpha^2$ and write
$\mathcal T(\Psi,\gamma)=\mathcal T_{\sqrt{1-\gamma}}(\Psi)$.
For a direction $(h,g)\in X_\beta\times\mathbb R$, let $R_{h,g}$ be
the primitive with $\langle R_{h,g}(H),1\rangle=0$ of
\begin{equation}\label{ou17:R-formula}
 R'_{h,g}(s)=\frac{
 \displaystyle\int_{\{H=s\}}\frac{H_{\mathrm a}h}{|\nabla H|}\,d\ell
 -\displaystyle\int_{\{H<s\}}\Delta h
 +g\displaystyle\int_{\{H<s\}}H_{xx}}
 {B_H(s)},\qquad
 B_H(s)=\int_{\{H<s\}}\Delta H.
\end{equation}
Use the quotient on $(-1,0)$ and $(0,1)$. Match the primitive
continuously across $0$ and extend it to both endpoints by continuity.

\begin{lemma}[Square derivative]\label{ou17:square-derivative}
The derivative of $\mathcal T$ at $(H,0)$ is the compact operator
\begin{equation}\label{ou17:linear-map}
 \mathcal L(h,g)=\Delta^{-1}[-h-R_{h,g}(H)+gH_{xx}].
\end{equation}
It takes bounded sets of directions into bounded sets of $H^3$ and of
$C^{2,\theta}$ for every $\theta<1$.
\end{lemma}
\begin{proof}
Differentiate the sublevel quotient of the global law at the square.
There $F(s)=s$, $D_1H=-H$, and $\cos y+H=-H_{\mathrm a}$.
The differentiated quotient is exactly \eqref{ou17:R-formula}.
Here $R_{h,g}'$ is locally integrable through the saddle level
by \eqref{ou17:c1-T-bound}. Since the base slope is constant one,
\eqref{ou17:c1h-gradient-interior} gives the gradient of the
vorticity variation as $-\nabla h-R_{h,g}'(H)\nabla H$ off the centers.
Thus the variation is $-h-R_{h,g}(H)$ by the mean normalization,
and differentiating its elliptic inverse adds
$g\Delta^{-1}H_{xx}$.  This gives \eqref{ou17:linear-map}.
The already established $C^1$ and $H^3$ conclusions justify these
operations in their stated Banach spaces.
One can also check the endpoint bound directly: near zero the first
numerator is logarithmic and $B_H$ is bounded below; at a center the
identity $K_HH_{\mathrm a}=0$ allows replacement of $h$ by $h-h(v)$, giving a
numerator $O(q)$ against $B_H\asymp q$, where
$q=|H-H(v)|$ is the level distance.  Hence the graph primitive
composed with $H$ belongs to every finite $W^{1,p}$, which gives the
stated stronger bounds after elliptic inversion.
\end{proof}

Put $L=I-\mathcal L(\cdot,0)$, $b=-\mathcal L(0,1)$.
Recall that $\mathfrak m(h)=4\langle h,H_{\mathrm a}\rangle$ is the coefficient of $H_{\mathrm a}$ in $h$.

\begin{proposition}[Kernel, cokernel, and aspect transversality]
\label{ou17:degeneracy}
On $X_\beta$, the operator $L$ is Fredholm of index zero and
\begin{equation}\label{ou17:kernel}
 \ker L=\operatorname{span}\{f_*\},\qquad
 f_*=H+H_{\mathrm a}-\mathscr S\chi_\Gamma,
 \qquad \operatorname{codim}\operatorname{ran}L=1.
\end{equation}
More explicitly,
\begin{equation}\label{ou17:rev18:cokernel}
 \operatorname{ran}L=\ker\mathfrak m,\qquad
 L^*\mathfrak m=0,\qquad \mathfrak m(b)=\tfrac12.
\end{equation}
Here $L^*$ is the Banach adjoint on $X_\beta^*$; thus
$2\mathfrak m$ is the cokernel functional normalized to take value $1$
on the aspect direction $b$.  In particular
$b\notin\operatorname{ran}L$.  Consequently
\begin{equation}\label{ou17:augmented}
 (h,g)\longmapsto(Lh+gb,\mathfrak m(h))
      :X_\beta\times\mathbb R\longrightarrow X_\beta\times\mathbb R
\end{equation}
is a bounded isomorphism.
\end{proposition}

\begin{proof}
\emph{Kernel reduction.}
Since $\mathcal L$ is compact, $L=I-\mathcal L(\cdot,0)$
is Fredholm of index zero on $X_\beta$. If $Lh=0$, then
$h=\mathcal L(h,0)\in H^3$ by the $H^3$ bound for $\mathcal L$.
To determine $\ker L$, we differentiate the invariance and
graph-selection identities
using Lemma~\ref{ou17:square-derivative} and Proposition~\ref{ou17:map-h3}.  The derivative of vorticity belongs to $H^1$,
so differentiated selection is legitimate against smooth moving graph
tests in $H^1$.  If $Lh=0$, the differentiated identities give
\[
 J(H,(I+\Delta)h)=0,
 \qquad
 \langle\Delta^2h,\Phi(H)\rangle
          -\langle H_{\mathrm a} h,\Phi'(H)\rangle=0
\]
for every smooth $\Phi$, with the first pairing in the second identity
understood in $H^{-1},H^1$ duality. Write
$h=aH+cH_{\mathrm a}+\mathscr S q$ with $q\in\mathcal Z_0$.  Testing with $\Phi(H)=H$
gives $a=c$.  The remaining graph tests and the Riesz equation give
$q=-c\chi_\Gamma$, as follows.  Exchange symmetry removes all terms containing
$H_{\mathrm a}\,(aH+\mathscr S q)$, and $a=c$ reduces the remaining relation to
$\langle Bq,Q\Phi(H)\rangle=-c\mathfrak l(Q\Phi(H))$.
Density in the graph form norm and its Riesz characterization give
$q=-c\chi_\Gamma$.  Thus the kernel
is contained in the displayed one-dimensional span.

\emph{Cokernel and transversality.}
A direct adjoint calculation identifies the missing range direction.
For every $h\in X_\beta$, the primitive $R_{h,0}(H)$ is exchange
symmetric because it is a single function of $H$.  It is therefore
orthogonal to $H_{\mathrm a}$.  Formula~\eqref{ou17:linear-map} yields, as an
identity of distributions,
\[
 \Delta Lh=(I+\Delta)h+R_{h,0}(H).
\]
Pairing with $H_{\mathrm a}$, using $\Delta H_{\mathrm a}=-H_{\mathrm a}$, proves
$\langle Lh,H_{\mathrm a}\rangle=0$.  Similarly
\[
 b=\Delta^{-1}\bigl[R_{0,1}(H)-H_{xx}\bigr],\qquad
 \langle b,H_{\mathrm a}\rangle=\langle H_{xx},H_{\mathrm a}\rangle=\tfrac18,
\]
because $H_{xx}=(H_{\mathrm a}-H)/2$ and $\|H_{\mathrm a}\|_2^2=1/4$.
Thus $\mathfrak m\circ L=0$ and $\mathfrak m(b)=1/2$.
This both identifies the adjoint obstruction and proves aspect
transversality; it does not presuppose a kernel formula.
Consequently $L$ is not surjective.  Its Fredholm index is zero, so
its kernel is nonzero and must equal the span already found; its
cokernel has dimension one.  Its range, already contained in the closed
codimension-one hyperplane $\ker\mathfrak m$, equals that hyperplane.
This proves \eqref{ou17:rev18:cokernel} and \eqref{ou17:kernel}, including
the membership of $f_*$ in the ambient space without an additional
regularity assumption on the graph representative.

\emph{The augmented inverse.}
Since the range has codimension one, addition of the aspect direction
makes the first component of \eqref{ou17:augmented} surjective.
Its residual kernel is $\operatorname{span}\{(f_*,0)\}$, and
$\mathfrak m(f_*)=1$.  The final scalar equation removes that kernel.
The bounded inverse theorem proves the assertion.
\end{proof}

\subsubsection{An augmented implicit-function theorem}
\begin{theorem}[The selected curve and its strong tangent]
\label{ou17:curve}
For every $0<\beta<1$ there is a neighborhood of $(H,0)$ in
$X_\beta\times\mathbb R$ whose complete selected set is a unique
$C^1$ curve
\[
 \mu\longmapsto(\Psi(\mu),\gamma(\mu)),\qquad
 \mathfrak m(\Psi(\mu))=\mu.
\]
The curve is also $C^1$ with values in $W^{3,p}\times\mathbb R$ for
every $1<p<\infty$. In particular
\begin{align}
 \Psi(\mu)&=H+\mu f_*+o_{H^3}(|\mu|),&
 f_*&=H+H_{\mathrm a}-\mathscr S\chi_\Gamma,\label{ou17:strong-tangent}\\
 \gamma(\mu)&=8\Gamma\mu^2+o(\mu^2).\label{ou17:capacity-law}
\end{align}
Consequently, $\alpha(\mu)=\sqrt{1-\gamma(\mu)}<1$ for every sufficiently
small nonzero $\mu$.  The two saddle values are
\begin{equation}\label{ou17:saddle-values}
 \Psi(\mu)(0,\pi)=\mu+o(|\mu|),\qquad
 \Psi(\mu)(\pi,0)=-\mu+o(|\mu|).
\end{equation}
\end{theorem}
\begin{proof}
Apply the Banach implicit-function theorem to
\[
 \mathcal G_{\rm aug}(h,g,\mu)=
 \bigl(H+h-\mathcal T(H+h,g),\mathfrak m(h)-\mu\bigr).
\]
It is $C^1$ from an open subset of
$X_\beta\times\mathbb R\times\mathbb R$ to
$X_\beta\times\mathbb R$.
At $(0,0,0)$ its derivative in $(h,g)$ is the augmented isomorphism
of the preceding proposition.  Thus the zero set is precisely the
asserted local curve.  Its derivative at zero is $(f_*,0)$ because
$\mathfrak m(f_*)=1$.
Since $\Psi=\mathcal T(\Psi,\gamma)$ and this map is $C^1$ into
$W^{3,p}$ by Proposition~\ref{ou17:map-h3}, composition gives the
asserted differentiability, in particular into $H^3$.
This proves \eqref{ou17:strong-tangent}.

The first aspect derivative vanishes.  To compute the leading deficit,
we use the exact energy--enstrophy balance.  For $k=(m,n)$ put
$\lambda_k=(1-\gamma)m^2+n^2$.  The exact selected balances give
\begin{equation}\label{ou17:spectral-balance}
 \frac{\gamma(1-\gamma)^2(\sigma-\mu)^2}{8}
 =\sum_{|k|^2>1}\lambda_k^2(\lambda_k-1)
                    |\widehat\eta(k)|^2.
\end{equation}
Here the horizontal first harmonic is
$-(\sigma-\mu)\cos x/2$, whose normalized squared norm is
$(\sigma-\mu)^2/8$; the vertical first harmonic has zero spectral
weight.  For small $|\gamma|$ the high-mode quadratic form is positive
and equivalent to the squared $H^3$ norm.  The strong tangent yields
$\eta=-\mu \mathscr S\chi_\Gamma+o_{H^3}(|\mu|)$, so the right side is
$\mu^2\Gamma+o(\mu^2)$.  The coefficient multiplying $\gamma$ tends
to $1/8$.  This proves \eqref{ou17:capacity-law}, including positivity
for nonzero detuning.

Finally, the square graph $\chi_\Gamma$ is exchange symmetric and odd under
$(x,y)\mapsto(x+\pi,y+\pi)$.  The same holds for $\mathscr S\chi_\Gamma$, so it
vanishes at both saddles.  Since $H+H_{\mathrm a}=-\cos y$, the strong $H^3$
tangent and its $C^1$ embedding give \eqref{ou17:saddle-values}.
\end{proof}

The square fixed point has local Leray--Schauder degree zero.
Indeed, on a small closed ball about $H$ and for $-\varepsilon\le
\gamma\le0$, the curve and its strict deficit law leave only the
solution $(H,0)$. The homotopy is compact by
Proposition~\ref{ou17:uniform-map} with $\theta>\beta$, and the degree
vanishes for $\gamma<0$. Augmentation removes precisely this degeneracy.

\subsection{Two signs of the detuning and the inverse away from the square}
\label{ou17:cl-section}
The capacity law suggests two states at a fixed aspect deficit.  To count
them rigorously, one must prove monotonicity of the aspect along each
side of the selected curve.  The $H^3$ derivative established above lets us differentiate the exact
energy identity, rather than an unspecified quadratic remainder.
This gives the local two-state count and a bounded selected inverse at
each fixed nonzero detuning.  That inverse supplies the reconstruction
step in the viscous construction; its constants deteriorate toward the square.

\begin{theorem}[The local fixed-aspect classification]
\label{ou17:classification}
Fix $0<\beta<1$ and use the mean-zero, centrally even space
$X_\beta=C^{2,\beta}_{\mathrm{ce},0}(\mathbb T^2)$. After shrinking the neighborhood of $H$, the
selected curve of Theorem~\ref{ou17:curve} is continuously
differentiable into $H^3$ as well as into $X_\beta$, and
\begin{equation}\label{ou17:cl-derivative-law}
 \gamma'(\mu)=16\Gamma\mu+o(|\mu|).
\end{equation}
Consequently there is $\gamma_*>0$ such that, for each
$0<\gamma<\gamma_*$, exactly two selected states in a fixed local
neighborhood occur, one with positive and one with negative detuning.
The count also holds in a fixed small $C^2$ neighborhood within the
same symmetry class. The detunings satisfy
\begin{equation}\label{ou17:cl-two-mu}
 \mu_\pm(\gamma)=\pm\sqrt{\frac{\gamma}{8\Gamma}}
                       +o(\sqrt\gamma).
\end{equation}
Each state has the prescribed split-saddle topology and a nonzero
first horizontal harmonic. As proved in Theorem~\ref{ou17:regularity}
below, each state belongs to every $W^{4,p}$, $p<\infty$, and is
$C^{3,\theta}$ for every $\theta<1$, but is not $C^4$.

All classification statements fix the stated symmetry and phase; no
unrestricted Euler classification is asserted.
\end{theorem}

\begin{proof}
\emph{Differentiate in the energy space.}
The fixed-point equation and Proposition~\ref{ou17:map-h3} show that
$\Psi(\mu)$ is $C^1$ into $H^3$. The base derivative is the capacity
tangent, so with $\eta(\mu)=Q\Psi(\mu)$,
\[
 \eta(\mu)=-\mu \mathscr S\chi_\Gamma+o_{H^3}(|\mu|),\qquad
 \eta'(\mu)=-\mathscr S\chi_\Gamma+o_{H^3}(1).
\]
Also $\sigma(\mu)=4\langle\Psi(\mu),H\rangle$ is $C^1$,
$\sigma(0)=1$, and $\sigma'(0)=1$.
For high Fourier modes set
\[
 \mathcal A_\gamma(\eta)
 =\sum_{|k|^2>1}\lambda_k^2(\lambda_k-1)|\widehat\eta(k)|^2,
 \qquad \lambda_k=(1-\gamma)m^2+n^2.
\]
This is a $C^1$ quadratic form on $H^3$, smoothly dependent on $\gamma$;
its value and its partial aspect derivative are uniformly bounded
by $C\|\eta\|_{H^3}^2$. The exact spectral identity is
\begin{equation}\label{ou17:cl-differentiated-balance-start}
 \gamma c(\mu,\gamma)=\mathcal A_\gamma(\eta),\qquad
 c(\mu,\gamma)=\frac{(1-\gamma)^2(\sigma(\mu)-\mu)^2}{8}.
\end{equation}
At $\gamma=0$ the quadratic form of $-\mathscr S\chi_\Gamma$ equals $\Gamma$.
Thus differentiation of the right side gives
\[
 \frac{d}{d\mu}\mathcal A_{\gamma(\mu)}(\eta(\mu))
 =2\Gamma\mu+o(|\mu|)+r(\mu)\gamma'(\mu),
 \qquad |r(\mu)|\le C\mu^2.
\]
The last term can therefore be moved to the left side. Differentiating
\eqref{ou17:cl-differentiated-balance-start} yields
\[
 \bigl(\tfrac18+o(1)\bigr)\gamma'(\mu)
    =2\Gamma\mu+o(|\mu|),
\]
because $\gamma=O(\mu^2)$ and $c$ has bounded partial derivatives.
This proves \eqref{ou17:cl-derivative-law}. In particular this step uses
$C^1$ dependence in $H^3$; it does not differentiate an uncontrolled
$o(\mu^2)$ remainder.

\emph{Count the local states.}
The aspect deficit is strictly increasing on a sufficiently small
positive detuning interval and strictly decreasing on a negative one.
It vanishes at zero and is positive elsewhere. The two intervals
therefore each attain every sufficiently small positive deficit exactly
once. Choose an implicit-function neighborhood whose selected set is
precisely the curve with $|\mu|<\mu_0$, and take $\gamma_*$ smaller
than both endpoint deficits. This proves the exact local count.
The asymptotic law of Theorem~\ref{ou17:curve} gives
\eqref{ou17:cl-two-mu}. The saddle values in that theorem give the stated topology.
Theorem~\ref{ou17:regularity} below supplies the regularity and nonzero
logarithms; the classification does not depend on that later argument.
The nonzero horizontal harmonic follows from the fixed neighborhood
of $H$.

The same local count holds after replacing this $X_\beta$ neighborhood
by a sufficiently small $C^2$ neighborhood of $H$ and restricting to
sufficiently small deficits. Indeed a contrary sequence of selected
states converging in $C^2$ to $H$ has uniformly bounded projected
vorticity in $W^{1,\infty}$, by Proposition~\ref{ou17:uniform-map}.
Elliptic regularity makes their streamfunctions bounded in
$C^{2,\theta}$ for any $\theta<1$. Interpolation with their $C^2$
convergence puts them in the prescribed $X_\beta$ neighborhood, using
$\theta>\beta$. No additional selected states can enter through a loss
of the chosen H\"older bound.
\end{proof}

\begin{corollary}[Symmetries of the selected targets]\label{oudec:reflection}
Each $\Psi_\mu$ is separately even in $x$ and in $y$, and
$\Psi_\mu(x+\pi,y+\pi)=-\Psi_\mu(x,y)$.  Its saddle values are
opposites and its normalized law $F$ is odd.  No translation carries
one selected sign branch to the other at a common fixed aspect.
\end{corollary}
\begin{proof}
Coordinate reflections and the operation
$\Psi\mapsto-\Psi(\cdot+(\pi,\pi))$ preserve $H$, central evenness,
the mean and the detuning.  They also preserve the fixed-point
equation: the Dirichlet form is invariant under the underlying
isometries, changing the sign of a geometry does not change its
invariant space, and $\cos y$ changes sign under the half-period shift.
Local uniqueness at fixed detuning gives all three symmetries.
Applying $D_\alpha$ yields the corresponding vorticity identities,
hence oddness of $F$ on the entire range.  Both first cosine
coefficients are negative and both sine coefficients vanish, so the
only translation taking one such phase to another is the identity.
The coordinate reflections concern the selected states; they are not
symmetries of the positive-viscosity equation with fixed forcing.
\end{proof}

\begin{theorem}[The fixed-aspect selected inverse]
\label{ou17:rev18:fixed-inverse}
Fix $0<\beta<1$ and the real, centrally even, mean-zero space
$X_\beta=C^{2,\beta}_{\mathrm{ce},0}(\mathbb T^2)$.  On the selected
curve of Theorem~\ref{ou17:curve}, define the fixed-aspect derivative of the Euler selection residual
\[
 G(\Psi,\gamma)=\Psi-\mathcal T(\Psi,\gamma),\qquad
 L_{\rm sel,\mu}=\mathrm D_\Psi G(\Psi(\mu),\gamma(\mu)):
                         X_\beta\longrightarrow X_\beta.
\]
At $\mu=0$ this is the operator $L$ in Proposition~\ref{ou17:degeneracy}.
There are $\mu_*>0$ and constants $0<c_\beta<C_\beta<\infty$ such
that, for every $0<|\mu|<\mu_*$, this map is a bounded isomorphism and
\begin{equation}\label{ou17:cl-inverse-bound}
 \frac{c_\beta}{|\mu|}
 \le\|L_{\rm sel,\mu}^{-1}\|_{X_\beta\to X_\beta}
 \le\frac{C_\beta}{|\mu|}.
\end{equation}
More precisely, in operator norm on $X_\beta$,
\begin{equation}\label{oudec:residue}
 \lim_{\mu\to0}\mu L_{\rm sel,\mu}^{-1}
     =-\frac{f_*\otimes\mathfrak m}{8\Gamma},
 \qquad (f_*\otimes\mathfrak m)w=f_*\mathfrak m(w).
\end{equation}
The aspect is fixed at $\gamma(\mu)$ when taking this derivative.
The constants are uniform in the indicated detuning interval; no
viscosity is present in this selected Euler inverse.  The square
endpoint $\mu=0$ is excluded.
\end{theorem}
\begin{proof}
Let $b_\mu=\mathrm D_\gamma G(\Psi(\mu),\gamma(\mu))$ and define
\[
 A_\mu(h,g)=(L_{\rm sel,\mu} h+b_\mu g,\mathfrak m(h)).
\]
The augmented derivatives remain isomorphisms, with uniformly bounded
inverses near zero. Differentiation of the selected curve gives
\[
 A_\mu(\Psi'(\mu),\gamma'(\mu))=(0,1).
\]
For $f\in X_\beta$, write $(h_0,g_0)=A_\mu^{-1}(f,0)$.
Since $\gamma'(\mu)\ne0$, the pair
\[
 (h,0)=(h_0,g_0)
             -\frac{g_0}{\gamma'(\mu)}
                         (\Psi'(\mu),\gamma'(\mu))
\]
satisfies $L_{\rm sel,\mu} h=f$. For a homogeneous solution, invertibility of
$A_\mu$ gives
$(h,0)=\mathfrak m(h)(\Psi'(\mu),\gamma'(\mu))$, hence $h=0$.
The solution formula now gives the leading term of the inverse. We have
$A_\mu^{-1}\to A_0^{-1}$ in operator norm, and at $\mu=0$ the
second component of $A_0^{-1}(f,0)$ is $2\mathfrak m(f)$ by
\eqref{ou17:rev18:cokernel}.  Since $\Psi'(\mu)\to f_*$ and
$\gamma'(\mu)/\mu\to16\Gamma$, multiplying the formula by $\mu$
gives \eqref{oudec:residue}. Its nonzero limit proves both bounds
in \eqref{ou17:cl-inverse-bound}.
\end{proof}

Thus the selected inverse has a rank-one leading term of
size $|\mu|^{-1}\asymp\gamma^{-1/2}$. The viscous
inverse in Section~\ref{mod:response} is a different operator, evaluated at a fixed
nonzero detuning.

\begin{lemma}[The selected inverse in vorticity variables]
\label{li17:selected-tangent}
Fix $\Psi_*=\Psi(\mu)$ at aspect $\alpha_0=\alpha(\mu)$ for sufficiently
small $\mu\ne0$. Write $D=D_{\alpha_0}$ and $U=U_{\alpha_0}$.
In the centrally even, mean-zero class the operator
\begin{equation}\label{li17:B1}
 B_1=I-\mathrm D_\psi U(\Psi_*)D^{-1}
\end{equation}
is a bounded isomorphism on $L^2$ and on every $W^{1,p}$,
$1<p<\infty$. In particular
$R=D^{-1}B_1^{-1}$ maps $L^2$ boundedly to $H^2$ and $W^{1,p}$
boundedly to $W^{3,p}$, including $H^1$ to $H^3$.
\end{lemma}
\begin{proof}
By Lemma~\ref{oudec:sobolev-DU} and elliptic inversion,
$\mathrm D_\psi U(\Psi_*)D^{-1}$ is compact from $L^2$ to every finite
$W^{1,p}$ with $p>1$. Each of these spaces embeds continuously into
$L^2$ in dimension two. Thus $B_1$ is Fredholm of index zero on all
the stated spaces. Any element $q$ of its $L^2$ kernel satisfies
$q=\mathrm D_\psi U(\Psi_*)[D^{-1}q]$ and hence belongs to every such
$W^{1,p}$. Consequently $r=D^{-1}q$ belongs to $X_\beta$ for each
$0<\beta<1$. There the extended derivative agrees with the original
one and
\[
 0=D^{-1}B_1q=r-D^{-1}\mathrm D_\psi U(\Psi_*)[r]=L_{\rm sel,\mu} r .
\]
Theorem~\ref{ou17:rev18:fixed-inverse} gives $r=0$, proving injectivity.
All the inverses agree on common data by uniqueness on $L^2$.
\end{proof}

\section{Saddle asymptotics and loss of the fourth derivative}
\label{ou17:saddle-section}
The outer curve solves the complete selection system, but its lack of
smoothness has not yet been established.  A nonzero logarithmic
coefficient must follow from the coupled equations themselves.  The key
point is that the forcing has values $-1$ and $+1$ at the two pinned
saddles, whereas the selected vorticity there is small.  The graph slope stays close to one and cannot cancel either forcing
value.  The resulting graph expansion gives global $W^{4,p}$ regularity
of the streamfunction for finite $p$, and a rank-one logarithmic term in its
full fourth derivative.  These are the regularity
properties of the fixed target used for viscous realization.

Fix a nonzero small detuning.  The saddle values are now distinct.  Write
$\Omega=-F_e(\Psi)$ on an edge
and put $W_e=P_eF'_e$. The equations are
$W'_e=C_e$ and $P'_e=-F_e\tau_e$.  The bounds above give
$\Omega\in W^{1,\infty}$ and $\Psi\in C^{2,\beta}$ for every
$\beta<1$, so the following elementary coarea expansion applies.

\subsection{A direct coarea calculation with bounded remainders}
\begin{lemma}[The single-saddle coarea coefficient]
\label{ou17:sad-coarea}
Let $z_v$ be the only critical point on its critical-level component, and
suppose it is a nondegenerate saddle of a $C^{2,\beta}$ function, $\beta>0$.
In this lemma and the next proposition use the shifted level
$s=\Psi-\Psi(z_v)$, translating all edge functions by the same amount.
For an incident edge, let $n_e\in\{1,2\}$ be
the number of local hyperbola passages belonging to that level component.
Then
\begin{equation}\label{ou17:sad-t-coefficient}
 \tau_e(s)=t_e\log|s|+O(1),\qquad
 t_e=-\frac{n_e}{\sqrt{|\det \nabla^2\Psi(z_v)|}},
\end{equation}
and
\begin{equation}\label{ou17:sad-c-coefficient}
 C_e(s)=\cos(y_v)t_e\log|s|+O(1).
\end{equation}
The remainders are bounded as $s$ tends to this endpoint.  Their constants
may depend on the separation from other critical values.
\end{lemma}
\begin{proof}
Translate the saddle to the origin and diagonalize its Hessian by an
orthogonal transformation.  Write its eigenvalues as $\lambda_+$ and $-\lambda_-$. In polar coordinates,
\[
 \Psi(r,\theta)-\Psi(0)
 =r^2q(\theta)+O(r^{2+\beta}),\qquad
 q(\theta)=\tfrac12(\lambda_+\cos^2\theta-\lambda_-\sin^2\theta),
 \quad\lambda_+,\lambda_->0.
\]
The corresponding angular derivative has error $O(r^{2+\beta})$.
The four zeros of $q$ are simple and satisfy
$|q'|=\sqrt{\lambda_+\lambda_-}$.  Choose a fixed large $K$.  For
$K\sqrt{|s|}\le r\le r_0$, each relevant angular intersection of the
level with the circle satisfies
\[
 \frac{r^2}{|\partial_\theta\Psi|}
 =\frac1{\sqrt{\lambda_+\lambda_-}}
   +O\left(r^\beta+\frac{|s|}{r^2}\right).
\]
The angular coarea formula multiplies this expression by $dr/r$.
Both error terms have uniformly bounded integrals, whereas the constant
term on one ray contributes
$-(2\sqrt{\lambda_+\lambda_-})^{-1}\log|s|+O(1)$.
Each local hyperbola passage has two such rays.

The remaining inner region $r\le K\sqrt{|s|}$ contributes $O(1)$.
Indeed, rescale by $\sqrt{|s|}$: the rescaled functions converge in $C^2$
to the nondegenerate quadratic form, and the relevant rescaled levels are
$+1$ or $-1$, uniformly separated from its critical value.  Their coarea
integrals on the fixed disk are uniformly bounded. The regular return
in the isolated block of Lemma~\ref{cg19:Reeb-stars} outside the
saddle disk also contributes $O(1)$. This proves
\eqref{ou17:sad-t-coefficient}. The weight
$\cos y-\cos y_v=O(r)$ changes the outer integral by an integrable
$O(1)\,dr$ term and the inner integral by a bounded term.  This proves
\eqref{ou17:sad-c-coefficient}.
\end{proof}

\begin{proposition}[A selected saddle law with two controlled derivatives]
\label{ou17:sad-expansion}
For a selected candidate at a single-saddle vertex, set
$P_e(v)>0$, $F_v=F_e(v)$, and $a_e=W_e(v)/P_e(v)$.  Then
\begin{equation}\label{ou17:sad-A}
 A_e=\frac{t_e}{P_e(v)}\bigl(\cos y_v+F_va_e\bigr)
\end{equation}
is the actual coefficient in the following asymptotic laws:
\begin{align}
 F_e''(s)&=A_e\log|s|+O(1),\label{ou17:sad-F2}\\
 F_e'(s)&=a_e+A_es\log|s|+O(s),\label{ou17:sad-F1}\\
 F_e(s)&=F_v+a_es+\tfrac12A_es^2\log|s|+O(s^2).
 \label{ou17:sad-F0}
\end{align}
Equivalently, the remainder in \eqref{ou17:sad-F0} has first derivative
$O(s)$ and second derivative $O(1)$.  The conclusions follow from the
selected $C^2$ finite-Morse hypotheses; no coarea expansion is assumed.
\end{proposition}
\begin{proof}
Even for a general selected Morse candidate, $F'_e=W_e/P_e$ is bounded:
$W_e$ has finite limits at saddles, where $P_e$ stays positive,
and at centers $W_e=O(d)$ and $P_e\asymp d$ in level distance $d$.
Thus the $H^1$ vorticity has a bounded gradient away from
the critical levels. Since these levels have measure zero, the
weak gradient is essentially bounded on the whole torus.
Elliptic inversion gives $\Psi\in C^{2,\beta}$
for every $\beta<1$, as needed for Lemma~\ref{ou17:sad-coarea}.
Since $F_e=F_v+O(s)$, integration of $P'_e=-F_e\tau_e$ gives
\[
 P_e=P_e(v)-F_vt_es\log|s|+O(s).
\]
Similarly, $W'_e=C_e$ gives
$W_e=W_e(v)+\cos(y_v)t_es\log|s|+O(s)$.
On an open regular edge, $P_e$ and $W_e$ are continuously differentiable,
so
\[
 F_e''=\frac{C_e}{P_e}
        +\frac{W_eF_e\tau_e}{P_e^2}.
\]
Substitution gives \eqref{ou17:sad-F2}.  Errors of size
$s\log^2|s|$ are bounded and tend to zero.  Integrating twice gives
\eqref{ou17:sad-F1}--\eqref{ou17:sad-F0}, with the stated remainder bounds.
\end{proof}

\subsection{Central evenness removes the slope-mismatch alternative}
\begin{proposition}[Matching of both slopes and logarithmic coefficients]
\label{ou17:sad-matching}
Suppose the selected candidate is centrally even,
$\Psi(-x,-y)=\Psi(x,y)$, and has exactly one minimum, one maximum,
and two saddles with distinct values in the near-$H$ topology.  At each
saddle all incident slopes $a_e$ agree.  All incident coefficients $A_e$
in \eqref{ou17:sad-A} agree as well.
\end{proposition}
\begin{proof}
The fixed points of the central involution are the four points with
$x,y\in\{0,\pi\}$, and central evenness makes each a critical point.
They are the four critical points in the specified topology.
Lemma~\ref{ou17:coincident-saddle-topology} shows that the two middle
circles are exchanged by the involution.  Invariance of the geometry
and forcing, and uniqueness of the selected graph solution, therefore
give identical coefficients and laws on the two middle edges $e_1,e_2$. Using $j$ as a subscript for $e_j$, we have
\[
 P_1=P_2,\qquad C_1=C_2,\qquad F_1=F_2,\qquad W_1=W_2.
\]

At either saddle, write $o$ for its outer edge, toward the extremum.
There is the geometric identity
\begin{equation}\label{ou17:sad-Padd}
 P_o(v)=P_1(v)+P_2(v).
\end{equation}
To see it, remove a small disk about the saddle.  The regular arcs of the
critical level are approached from the two sides and partition in exactly
the indicated manner.  Their coarea integrals converge by the implicit
function theorem.  The contribution inside a disk of radius $r$ is
$O(r^2)$: the level length is $O(r)$ and $|\nabla\Psi|=O(r)$.
Letting $r\downarrow0$ proves \eqref{ou17:sad-Padd}.

Kirchhoff matching gives $W_o(v)=W_1(v)+W_2(v)$.  Combining these
identities with symmetry yields
\[
 a_o=\frac{2W_1(v)}{2P_1(v)}=a_1=a_2.
\]
The outer edge contains two local hyperbola passages and each middle edge
contains one.  Thus $t_o=2t_1=2t_2$, while $P_o=2P_1=2P_2$ at the
vertex.  Formula~\eqref{ou17:sad-A}, the common $F_v$, and the matched slopes
give the same $A_e$ on all incident sides.
\end{proof}

\begin{theorem}[Nonzero logarithms and the precise regularity class]
\label{ou17:regularity}
For every sufficiently small nonzero detuning, the selected state has
\[
 \Omega\in W^{2,p}(\mathbb T^2),\qquad
 \Psi\in W^{4,p}(\mathbb T^2)\cap C^{3,\beta}(\mathbb T^2)
 \quad(1<p<\infty,\ 0<\beta<1),
\]
but $\Psi\notin C^{3,1}$, hence $\Psi\notin C^4$. At each saddle $v$ the incident laws share the
expansion, with $q=s-s_v$,
\begin{equation}\label{ou17:nonzero-expansion}
 F(s_v+q)=F_v+a_vq+\tfrac12 A_vq^2\log|q|+O(q^2),
 \qquad A_v=\frac{t_e}{P_e(v)}(\cos y_v+F_va_v)\ne0.
\end{equation}
The remainder has first derivative $O(q)$ and second derivative $O(1)$
on each side.  The sign is $A_v>0$ at $(0,\pi)$ and $A_v<0$ at
$(\pi,0)$.  Failure of $C^4$ occurs near every regular arc of either
saddle level.
\end{theorem}
\begin{proof}
By \eqref{ou17:gl-uniform-slope}, $|a_v|\le3/2$ in a sufficiently
small neighborhood.  Write $\delta=\|\Psi-H\|_{C^2}$.
At a pinned saddle,
\[
 |F_v|=|D_\alpha\Psi(v)|\le |1-\alpha^2|/2+2\delta.
\]
Shrink the neighborhood once more so that $|F_va_v|\le1/2$.
Since $\cos y_v=-1$ at $(0,\pi)$ and $+1$ at $(\pi,0)$,
\[
 |\cos y_v+F_va_v|\ge1/2.
\]
The coarea coefficient $t_e$ is negative and $P_e(v)>0$.
The preceding expansion and matching propositions prove
\eqref{ou17:nonzero-expansion} and its signs.

On regular regions the vorticity Hessian is
\begin{equation}\label{ou17:vorticity-hessian}
 \nabla^2\Omega=-F''(\Psi)\nabla\Psi\otimes\nabla\Psi
                   -F'(\Psi)\nabla^2\Psi.
\end{equation}
Near a saddle level its only unbounded coefficient is logarithmic.
That logarithm belongs to every finite spatial $L^p$: coarea reduces its
integral near a saddle to an integral bounded by
$C\int_0^\varepsilon(1+|\log q|)^{p+1}\,dq$.
At an extremum put $r=|s-s_v|$.  The graph bounds give
$P\asymp r$, $W=O(r)$ and $P',C_e=O(1)$, whence
$F''=O(r^{-1})$; since $|\nabla\Psi|^2=O(r)$ the first term in
\eqref{ou17:vorticity-hessian} stays bounded there.

The incident slopes match, so the traces of
$\nabla\Omega=-a_v\nabla\Psi$ agree across every regular critical
arc.  Hence its distributional derivative has no interface measure.
At a critical point, $|\nabla\Omega|\le C|z-v|$ because $F'$ is
bounded and $\nabla\Psi(v)=0$.  The boundary term on a circle of spatial
radius $\varepsilon$ is therefore $O(\varepsilon^2)$ against a fixed
smooth test.  Deleting the critical-point disks and letting
$\varepsilon\downarrow0$ produces no point distribution.
Thus \eqref{ou17:vorticity-hessian} is the global weak Hessian and
belongs to every finite $L^p$.  Elliptic regularity gives $W^{4,p}$,
and choosing arbitrarily large finite $p$ gives all $C^{3,\beta}$,
$\beta<1$.

If $\Psi$ were $C^{3,1}$ near a regular incident arc, then
$\Omega=D_\alpha\Psi$ would be $C^{1,1}$ there. Restricting to a
$C^2$ transversal parametrized by $s=\Psi$ would make $F''$
essentially bounded up to $s_v$.
This contradicts $F''=A_v\log|s-s_v|+O(1)$ with $A_v\ne0$.
\end{proof}

\subsection{How the two singularities cancel at the square}

\begin{proposition}[The merging levels]\label{outer:merger}
Let $h=|\mu|$, $a=\Psi_\mu(0,\pi)$, and denote the scalar law by $F_\mu$.
The logarithmic coefficients at $(0,\pi)$ and $(\pi,0)$ tend to
$1/2$ and $-1/2$, respectively, as $\mu\to0$. More precisely,
for every $1<p<\infty$,
\begin{align}
 F_\mu''(\mu t)&\longrightarrow
       \tfrac12\log\left|\frac{t-1}{t+1}\right|
       \quad\text{in }L^p_{\rm loc}(\R,dt),\label{outer:merged-law}\\
 \|\Psi_\mu-H\|_{W^{4,p}}&\asymp_p h^{1/p}.
 \label{outer:merged-size}
\end{align}
Moreover $F_\mu'(0)-1\sim\mu\log(1/h)$ and
$\|F_\mu'-1\|_\infty\sim h\log(1/h)$. At $p=2$ the exact limit is
\begin{equation}\label{outer:exact-H4}
 \|\Psi_\mu-H\|_{H^4}^2\sim h/3.
\end{equation}
\end{proposition}
\begin{proof}
Use summed level integrals $K_\mu=K_{\Psi_\mu}$,
$p_\mu=B_{\Psi_\mu,\alpha(\mu)}$ and $g_\mu=F_\mu'$.
At $\mu=0$ write $p_{\rm sq}=B_H$ for the conductance of the square state.
By symmetry the saddle heights are $\pm a$, with $a'(0)=1$,
and the absolute Hessian determinants coincide; write $d_\mu$
for their common square root. We have $d_\mu\to1/2$ and
$p_\mu(s)\to p_{\rm sq}(0)=8$ as $(\mu,s)\to(0,0)$. Indeed
$p_{\rm sq}(0)=\tfrac12\int_{\T^2}|H|\,dx\,dy=8$ by
$H=-\cos((x-y)/2)\cos((x+y)/2)$.
The two outer-edge passages give the limits by~\eqref{ou17:sad-A}.

For regular heights tending to zero together with $\mu$,
\begin{equation}\label{outer:both}
 K_\mu(\cos y)(s)=\frac{2}{d_\mu}\log\left|\frac{s-a}{s+a}\right|+o(1).
\end{equation}
Here a bounded remainder alone would not suffice. Remove equal disks
of radius $\rho$ about the saddles. Outside them the integral tends
to zero by regular convergence and the half-period translation.
Inside either disk replace the weight by its vertex value and the
function by its quadratic Taylor polynomial. The limsup of the error
is $O(\rho^\beta)$ by the uniform $C^{2,\beta}$ bound:
in the outer region of the proof of Lemma~\ref{ou17:sad-coarea}
compare the angular roots and Jacobians with those of the quadratic
at the \emph{same} height, with an error of $O(r^\beta)\,dr/r$.
In the rescaled inner region the difference tends to zero by
$C^2$ convergence to a regular quadratic level transverse to the
chosen large circle. For the quadratic integral use linear coordinates
$XY=s\mp a$ with area density $1/d_\mu$. The disk becomes an ellipse
$a_{11}X^2+2a_{12}XY+a_{22}Y^2<\rho^2$. At $XY=b$ the bounds on $X^2$
are the roots of $a_{11}z^2-(\rho^2-2a_{12}b)z+a_{22}b^2=0$. Thus the integral
of $dX/|X|$ over both signs is
$-2\log|b|+\log(\rho^4/(a_{11}a_{22}))+o(1)$.
The two quadratic forms differ just by sign, so the constant terms
cancel against the opposite weights. Let $\rho\downarrow0$.

On interior levels
\[
 p_\mu F_\mu''=K_\mu(\cos y)+F_\mu g_\mu K_\mu1.
\]
Since $F_\mu$ is odd with bounded slope, the last term at $s=\mu t$
tends to zero in every local finite $L^p(dt)$ by
\eqref{ou17:c1-T-bound}. Translation continuity of the logarithms
and $a/\mu\to1$ give \eqref{outer:merged-law}.

For the slope differentiate $g_\mu$ along the curve by
\eqref{ou17:c1-g-derivative}. Since $D_{\alpha(\mu)}\Psi_\mu=-F_\mu(\Psi_\mu)$,
the only unbounded term near zero is
\[
 p_\mu^{-1} K_\mu[(-g_\mu F_\mu-\cos y)\dot\Psi_\mu](s),
\]
where $g_\mu(s),F_\mu(s)$ are held fixed in the spatial integration.
At both vertices the weight tends to one as $(s,\mu)\to(0,0)$ by
\eqref{ou17:saddle-values} and the $C^1$ dependence on $\mu$.
After we subtract the vertex values, the remaining integral is
$O(1)$ by the uniform spatial Lipschitz bounds on the other factors.
Thus for every $\delta>0$, on a sufficiently small
fixed interval about zero,
\[
 |\dot g_\mu(s)|\le C_\delta+(\tfrac12+\delta)
 \big(|\log|s-a||+|\log|s+a||\big),
 \qquad \dot g_\mu(0)\sim\log(1/h).
\]
Here the last derivative is classical when $\mu\ne0$.
Integrate from zero to $\mu$, in level $L^p$ for the first estimate
(the resulting almost-everywhere bound
extends by continuity in $s$). At level zero integrate first from
a nonzero parameter of the same sign as $\mu$ and then let it tend
to zero, using continuity and the integrable logarithmic bound. Each translated logarithm
has integral at most $(1+o(1))h\log(1/h)$ uniformly in $s$, by changing
variables to $a$ and centering an interval of its length at the
singularity. This proves the slope claims after $\delta\downarrow0$:
away from this level interval $g_\mu-1=O_\delta(h)$, also at the
extrema. Indeed at a common level distance from the corresponding
extremum, the two shrinking domains for $\Psi_\mu,H$ are nested
between the $H$ domains with relative level changes $O(h)$, by
$C^2$ closeness of order $h$ and vanishing gradients at the pinned
centers. Their symmetric difference has area $O(h)$ times the
level distance, which suffices in the quotient.

Finally on a fixed interior interval excluding center neighborhoods,
for $2h<|s|$ and $w=1,\cos y$,
\[
 |K_\mu w(s)-K_H w(s)|\le C h/|s|.
\]
Indeed the derivative along the intervening curve at parameter $\lambda$
is $-\partial_s K_\lambda(w\dot\Psi_\lambda)$, by differentiating the
sublevel identity. The divergence theorem differentiates a regular level
integral of $b$ to the integral of
$\operatorname{div}(b\nabla\Psi_\lambda/|\nabla\Psi_\lambda|^2)$.
Near a vertex we bound this derivative in absolute value by
the orbit integral of $C/r^2$. This integral is at most $C/|s|$,
as we see by integrating $C\,dr/r^3$ outside the circle of radius
$K\sqrt{|s\mp a(\lambda)|}$ and rescaling inside it. Here both
level distances are comparable to $|s|$.
Since $K_H(\cos y)+s\,K_H(1)=0$, the slope
bound and oddness give
\[
 |F_\mu''(s)|\le C\{h/|s|+h\log(1/h)\}
\]
there. Near an extremum, at level distance $t$, one has
$|F_\mu''|\le Ch/t$: the differentiated ratio has numerator
$K_\mu(\cos y-g_\mu D_{\alpha(\mu)}\Psi_\mu)$, differing from its
zero square counterpart by $O(h)$ at equal $t$.
Indeed in polar coordinates centered there the radii are comparable
to $\sqrt t$ and differ by $O(h\sqrt t)$ by the radial derivative
bound. The coarea densities $r/|\partial_r\Psi_\mu|$ differ by
$O(h)$ by the same $C^2$ comparison.

Thus $\|F_\mu''(\Psi_\mu)|\nabla\Psi_\mu|^2\|_p=O_p(h^{1/p})$:
at the centers use $|\nabla\Psi_\mu|^2\lesssim t$; elsewhere use
$K_\mu(|\nabla\Psi_\mu|^{2p})\le C_p$, \eqref{outer:merged-law} for
$|s|\le2h$ and the preceding bounds outside. The reverse estimate
holds already on a fixed regular box crossing $H=0$ by
\eqref{outer:merged-law} and the uniform lower gradient bound there.
In \eqref{ou17:vorticity-hessian} the other term differs from its
square value by $O(h\log(1/h))=o(h^{1/p})$.
Elliptic norm equivalence applied to $D_{\alpha(\mu)}(\Psi_\mu-H)$
now gives \eqref{outer:merged-size}, since the metric error is $O(h^2)$.

For \eqref{outer:exact-H4}, Parseval, the $O(h)$ error in $H^3$
and the vorticity Hessian formula give
\[
 \|\Psi_\mu-H\|_{H^4}^2
 =\|F_\mu''(\Psi_\mu)|\nabla\Psi_\mu|^2\|_2^2+o(h).
\]
Indeed the order-four multiplier is $|k|^8$ in the squared norm;
replacing $\Delta$ by $D_{\alpha(\mu)}$ in $\nabla^2\Delta$
introduces a relative error of $O(h^2)$.
For $|s|>Rh$, $R>2$, the last squared integral restricted to these levels
is $O(h/R)+o(h)$ by the preceding bounds. For $|s|\le Rh$
the coarea weight $K_\mu(|\nabla\Psi_\mu|^4)(s)$ tends uniformly
to $K_H(|\nabla H|^4)(0)=8/3$. The saddle disks of radius $\rho$
contribute $O(\rho^4)$, and on $y=\pi\pm x$ each family of arcs contributes
$\frac12\int_0^{2\pi}|\sin x|^3dx=4/3$.
Use \eqref{outer:merged-law} and then let $R\to\infty$ to get
\[
 \lim_{\mu\to0}\frac{\|\Psi_\mu-H\|_{H^4}^2}{h}
 =\frac{8/3}{(2\pi)^2}\int_\R
       \frac14\log^2\left|\frac{t-1}{t+1}\right|\,dt
 =\frac13 .
\]
Indeed $u=(t-1)/(t+1)$ and inversion on $|u|>1$ reduce the
integral to $\int_0^1\log^2 u\,[(1-u)^{-2}+(1+u)^{-2}]\,du
=3\zeta(2)$ by geometric series.
\end{proof}

\subsection{The full fourth derivative and the endpoint modulus}

On a regular separatrix arc, \eqref{ou17:vorticity-hessian} already
gives the logarithm in the contraction of the fourth derivative
with $A_\alpha$. To recover all components we commute the elliptic
inverse past smooth factors \emph{before} dividing by the squared
gradient.

\begin{theorem}[Full tensor and sharp modulus]\label{dec:full-tensor}
Fix a state from Theorem~\ref{ou17:regularity}. Put $b=\nabla\Psi$ and
$G=b\cdot A_\alpha b$. On a level band about either saddle value $s_v$,
\begin{equation}\label{dec:tensor}
 \nabla^4\Psi=-A_v\frac{b^{\otimes4}}G\log|\Psi-s_v|+O(1)
 \qquad\text{a.e.}
\end{equation}
The remainder is essentially bounded on the whole band, even near
the saddle; the tensor coefficient extends by zero at $b=0$. Moreover
\begin{equation}\label{dec:modulus}
 \sup_{|z-z'|\le r}|\nabla^3\Psi(z)-\nabla^3\Psi(z')|
       \asymp r\log(1/r)\qquad(r\downarrow0).
\end{equation}
The lower bound holds already on any fixed neighborhood of a regular
separatrix point. Constants may depend on the state and, for that
lower bound, the neighborhood.
\end{theorem}
\begin{proof}
Let $R_{kl}=\partial_{kl}D_\alpha^{-1}$, zero on constants.
For Lipschitz $a$ and $p>2$, $[R_{kl},a]$ maps $L^p$ to $L^\infty$.
Indeed, the periodic Green function is the cutoff planar logarithmic
fundamental solution in rescaled coordinates plus a smooth remainder,
by applying $D_\alpha$ and elliptic regularity. Its second derivative
off zero is $O(|z|^{-2})$. In the commutator the local multiple of the
identity cancels and $a(z')-a(z)$ leaves a kernel bounded by
$C\|a\|_{\rm Lip}|z-z'|^{-1}$. H\"older's inequality proves the claim.
Likewise $R_{kl}$ sends a H\"older function to a bounded function by
subtracting the value at the evaluation point. Both observations
localize, as the kernel away from the diagonal is smooth.

With a scalar cutoff $\zeta$ supported near $s_v$ and equal to one
on a smaller interval, set $\Lambda_v=\zeta(\Psi)F''(\Psi)$, in every finite
$L^p$ by coarea. Then \eqref{ou17:vorticity-hessian} yields
\[
 \partial_{ij}\Omega=-b_i b_j \Lambda_v+H_{ij},\qquad
 D_\alpha\Omega=-G \Lambda_v+H_0,
\]
where $H_{ij},H_0$ are globally in $L^p$ and locally H\"older where
$\zeta=1$, since $F'$ is H\"older by \eqref{ou17:sad-F2}.
Apply $R_{kl}$ and the preceding estimates on a still smaller band:
\[
 \partial_{ijkl}\Psi=-b_i b_j R_{kl}\Lambda_v+O(1),\qquad
 \partial_{kl}\Omega=-G R_{kl}\Lambda_v+O(1).
\]
Multiply the second identity by $b_i b_j/G$, bounded wherever defined
by ellipticity, and compare with the first. Substituting
$\partial_{kl}\Omega=-b_k b_l \Lambda_v+O(1)$ proves \eqref{dec:tensor}.

We verify boundedness of $\nabla^4\Psi$ off saddle bands. The law
is locally $C^3$ on regular edges by ordinary coarea differentiation.
At a center $v_c$ set $d=|\Psi-\Psi(v_c)|\asymp|z-v_c|^2$.
Since $D_\alpha\Psi=-F(\Psi)$ has bounded level slope, both it
and $\cos y$ differ from their center values by $O(d)$ on the
shrinking disk. So does their ratio of integrals in
\eqref{ou17:gl-ratio}. In the differentiated ratio the numerator
is the orbit integral of $\cos y-F'D_\alpha\Psi$, hence $O(d)$,
and the denominator is comparable to $d$. Thus $F''=O(1)$.
In fact,
\begin{equation}\label{dec:center-derivatives}
 |F''|+d|F'''|\le C.
\end{equation}
To see the second estimate, differentiate the numerator just described.
The orbit integral of $u=\cos y-F'(\Psi)D_\alpha\Psi$ has a derivative
given by the orbit integral of $\operatorname{div}(u b/|b|^2)$, by the
divergence theorem. Here $u=O(d)$ and $\nabla u=O(\sqrt d)$, so the integrand
is bounded, as is the period. The denominator has bounded derivative,
which proves \eqref{dec:center-derivatives}. Consequently
$b_i b_j F''(\Psi)$ is $O(d)$ with gradient $O(\sqrt d)$, and extends
as a Lipschitz function across the center.
The local kernel estimate on $R_{kl}\partial_{ij}\Omega$ proves
the required boundedness.

Now \eqref{dec:tensor} and the logarithmic period bound imply
$|\{|\nabla^4\Psi|>t\}|\le Ce^{-ct}$. On any ball of radius $2r$,
integration of this tail, splitting at $C_0\log(1/r)$ for large
$C_0$, gives $\|\nabla^4\Psi\|_{L^4(B_{2r})}\le
Cr^{1/2}\log(1/r)$. The scaled Morrey inequality gives the upper
bound in \eqref{dec:modulus}. For the reverse inequality take the
normal direction $n$ at a regular separatrix point. In its $2r$-ball
the coefficient of $\log|\Psi-s_v|$ in $\partial_n^4\Psi$ has fixed
sign and magnitude bounded below, while $|\Psi-s_v|\le Cr$.
Integrate on almost every segment of length $r$ parallel to $n$ in
this ball, using absolute continuity on lines of $\partial_n^3\Psi$.
\end{proof}

\section{Transport at a fixed target: the residual and its primitive}
\label{li17:section}

We turn to realization. We now freeze a nonzero
selected detuning, and hence freeze its aspect ratio, throughout every
limit in viscosity. Write
\[
 D=\alpha_0^2\partial_x^2+\partial_y^2,
 \qquad \Omega_*=D\Psi_*=-F_*(\Psi_*),\qquad a=F_*'(\Psi_*),\qquad T=J(\Psi_*,\cdot).
\]
The residual of this Euler state in the viscous equation is $\nu g_*$,
where
\begin{equation}\label{li17:residual}
 g_*=D\Omega_*+\cos y=F_*F_*'+\cos y-F_*''G,
 \qquad G=|\nabla_{\alpha_0}\Psi_*|^2.
\end{equation}
Here $F_*$ and its derivatives in the source formula are evaluated at
$\Psi_*$. The formula holds almost everywhere and in distributions. Matching of
$F_*$ and $F_*'$ at each vertex prevents interface measures. The logarithmic
estimate for $F_*''$ from Section~\ref{ou17:saddle-section} gives $g_*\in L^p$ for every finite
$p$. Write $b_*=(-\partial_y\Psi_*,\partial_x\Psi_*)$, so $T=b_*\cdot\nabla$.

From here on, scalar unknowns on the torus and the corresponding
operator spaces are real and centrally even unless specified otherwise.
A subscript $0$ on the torus imposes zero mean. We suppress these
restrictions in operator norms. They do not apply to vector fields,
local cutoffs or one-sided tests; on bounded domains $H^1_0$ denotes
zero trace. Constants may depend on the fixed nonzero detuning.

Write $\Pi_0 u=u-\langle u\rangle$ for the projection onto mean-zero functions. Here $E_\psi$ means
$E_\psi^{\alpha_0}$, and $U(\psi)=E_\psi\cos y$.
For a physical perturbation $r$, let $q=Dr$ denote its vorticity perturbation and $\mathcal L_\nu^{\rm vor}$ the linearized operator acting on $q$.
Then $\psi=\Psi_*+r$ solves \eqref{in17:NS} if and only if
\begin{equation}\label{li17:correction}
 \nu g_*+\mathcal L_\nu^{\rm vor} q+\mathcal Q(q,q)=0,
 \quad \mathcal L_\nu^{\rm vor}=\nu D+T\mathcal A,
 \quad \mathcal A q=q+aD^{-1}q,
 \quad \mathcal Q(u,v)=J(D^{-1}u,v).
\end{equation}
Indeed $J(r,\Omega_*)=aJ(\Psi_*,r)$, because $\Omega_*=-F_*(\Psi_*)$.
The mean of $\mathcal A q$ need not vanish. Transport ignores this
constant; whenever it is used as a dual test, the intended test is
$\Pi_0\mathcal A q$. In particular, no inverse of the frozen scalar
operator $D+a$ is being assumed.

\subsection{Orbit averages and Dirichlet projections}
\label{li17:spaces}

There are two different notions of a slow component. Orbit averaging
belongs to transport on $L^2$, whereas Dirichlet projection belongs to
the viscous constraint on $H^1$. Confusing them would give the wrong
source domain and the wrong invariant component of the correction.
Let
\[
 \mathfrak a_0(u,v)=\int\nabla u\cdot A_*\nabla v\,dm,
 \qquad A_*:=A_{\alpha_0}=\operatorname{diag}(\alpha_0^2,1),
 \qquad \mathcal I_*=\{v\in H^1_0:Tv=0\}.
\]
Let $E_*=E^{\alpha_0}_{\Psi_*}$ be the $\mathfrak a_0$-orthogonal projection onto $\mathcal I_*$,
and set $\mathcal V_*=(I-E_*)H^1_0$. Constants are removed before applying
$E_*$. In contrast, $\mathcal P$ is the orthogonal projection onto the
full $L^2$ kernel of $T$, including constants.

On a regular level component, use the streamfunction value $s$ and
normalized Hamiltonian time $\theta\in\mathbb R/\mathbb Z$. With
period $\tau_e(s)$, coarea reads
\begin{equation}\label{li17:direct-integral}
 \|f\|_2^2=\frac1{(2\pi)^2}\sum_e\int\tau_e(s)
       \int_0^1|f_e(s,\theta)|^2\,d\theta\,ds,
 \qquad T=\tau_e(s)^{-1}\partial_\theta,
 \qquad \mathcal Pf=\int_0^1 f_e(s,\theta)\,d\theta.
\end{equation}
The $L^2$ invariant space has no vertex trace condition. Its $H^1$
form domain does have the matching conditions of Section~\ref{cg17:graph-section}.
The maximal transport realization is skew-adjoint: this follows either
from its measure-preserving flow or from the direct integral of the
periodic derivatives in \eqref{li17:direct-integral}. In particular,
$\mathcal P$ contracts every $L^p$ norm.

We call an $L^p$ source \emph{compatible} when $\mathcal Pf=0$.
For $1<p\le\infty$ and centrally even sources this is equivalent
to annihilating all centrally even $H^1$ invariants and constants.
For $p=1$ use only bounded $H^1$ invariants and constants. To see the nontrivial implication,
first test on a compact regular edge interval. On each contractible
edge, arbitrary compactly supported graph tests give zero orbit mean.
On the two middle edges, the central involution interchanges the components;
their orbit integrals are equal for a centrally even source. A common graph
test forces their sum, and therefore each integral, to vanish. These
local tests exhaust the regular set. Conversely, zero orbit mean
annihilates each indicated test by coarea and integrability. The exact selection
identity consequently says $\mathcal P g_*=0$.
For later use, a centrally even mean-zero $h\in L^2$ satisfies
\begin{equation}\label{proj:criterion}
 \mathcal Ph=0\quad\Longleftrightarrow\quad E_*D^{-1}h=0,
\end{equation}
since $\mathfrak a_0(D^{-1}h,v)=-\langle h,v\rangle$ for every $v\in\mathcal I_*$.

The endpoint qualification matters. Near the minimum take level
distance $d$, $L=\log(e/d)$ and cut off to small $d$. Then
$f=\cos(4\pi\theta)/(dL(\log L)^2)$ is centrally even and compatible
in $L^1$ (central inversion advances time by half a turn). The
invariant $v=\log L$ is in $H^1$ since the conductance is comparable
to $d$, yet $fv\notin L^1$ since the period is comparable to one.

In $L^2$ the compatible class strictly contains the transport range. If
$f_{e,n}$ denotes the angular Fourier coefficient, the orbit-mean-zero
primitive $Z_f$ has coefficients
\begin{equation}\label{li17:range}
 (Z_f)_{e,n}(s)=\frac{\tau_e(s)}{2\pi i n}f_{e,n}(s),\quad n\ne0.
\end{equation}
Thus $f$ belongs to the range of the maximal $L^2$ realization of $T$
exactly when
$\mathcal Pf=0$ and
$\sum_{e,n\ne0}\int \tau_e^3|f_{e,n}|^2/n^2<\infty$.
For example, on one middle edge take a cosine of angular frequency
one with amplitude $t^{-1/2}|\log t|^{-3/2}$ near a saddle, where $t$
is distance in level to that endpoint, and copy it by inversion to the
other edge. Near $t=0$ the squared $L^2$ norm of the source
is comparable to the convergent integral $\int dt/(t|\log t|^2)$.
For its primitive the corresponding integral is $\int dt/t$, which
diverges. Truncating the source away from $t=0$ therefore shows that
the range is not closed. In contrast, compatible $L^p$ data with $p>2$
always have an $L^2$ primitive, as we show next.
Define the explicit Banach source space
\begin{equation}\label{li17:Y0}
 \mathcal Y_0=\{f\in L^2:TV=f\text{ for some }V\in L^2\},
 \qquad \|f\|_{\mathcal Y_0}=\|f\|_2+\|Z_f\|_2,
 \qquad \mathcal PZ_f=0,
\end{equation}
where $Z_f$ is the unique solution of $TZ_f=f$ with zero
time average on almost every orbit.
Closedness of $T$ proves completeness: limits of a Cauchy sequence of
sources and their canonical primitives still solve the transport
equation. No viscous inverse occurs in this definition.

\begin{lemma}[Compatible sources with an integrable primitive]
\label{li17:primitive}
For $z$ on a regular component $L_e(s)$ with $s=\Psi_*(z)$,
let $\tau_{\rm orb}(z):=\tau_e(s)$ be the period of the orbit through $z$.
If $\mathcal Pf=0$ and $\tau_{\rm orb} f\in L^2$, then
\[
 \|f\|_{\mathcal Y_0}\le \|f\|_2+C\|\tau_{\rm orb} f\|_2.
\]
Consequently, for every $p>2$,
\begin{equation}\label{li17:Lp-Y0}
 \mathcal Pf=0,\quad f\in L^p
 \quad\Longrightarrow\quad
 \|f\|_{\mathcal Y_0}\le C_p\|f\|_p.
\end{equation}
The canonical primitive is centrally even when the source is.
\end{lemma}
\begin{proof}
The zero-time-mean solution of $\partial_tZ_f=f$ on an orbit obeys
$\int|Z_f|^2dt\le C\tau_e(s)^2\int|f|^2dt$ by periodic Poincar\'e.
Integrating this inequality over levels proves the first assertion.
The period is bounded at centers and grows at most logarithmically
at each saddle value. Coarea therefore gives $\tau_{\rm orb}\in L^r$ for
every finite $r$; its density contributes only one additional power
of a logarithm. H\"older with $1/2=1/p+1/r$ proves
\eqref{li17:Lp-Y0}. To verify the global distributional equation,
remove small level intervals around critical values using cutoffs
which depend only on $\Psi_*$. Transport annihilates these cutoffs, so
there is no boundary commutator. The $L^2$ bounds permit passage to
the limit. Finally the central involution commutes with transport and with
orbit averaging. Uniqueness of the canonical primitive proves its
symmetry.
\end{proof}
\subsection{Morse coordinates for the fixed target}
\begin{lemma}[Fixed Morse coordinates and volume densities]
\label{ge17:fixed-morse}
Near each critical point fixed by the central involution of $\Psi_*$, one may choose a
centrally equivariant $C^{2,\beta}$ Morse coordinate map $x=\chi_{\rm M}(z)$,
with bounded derivatives through order two and bounded inverse
Jacobian, such that $\Psi_*\circ\chi_{\rm M}=\Psi_*(v)+z_1z_2$ at a saddle and
$\Psi_*\circ\chi_{\rm M}=\Psi_*(v)\pm(z_1^2+z_2^2)$ at a center. Any fixed
$\beta<1$ is admissible after decreasing the neighborhood.
For a physical coefficient density $\mathbf C$, its coordinate density is
\[
 \mathbf C_M=J_M(\mathrm D\chi_{\rm M})^{-1}(\mathbf C\circ\chi_{\rm M})(\mathrm D\chi_{\rm M})^{-T},
 \qquad J_M=|\det \mathrm D\chi_{\rm M}|.
\]
Thus $\mathbf C_M\in C^{0,\beta}\cap W^{1,p}$ if $\mathbf C$ has these properties,
and $\mathbf C_M$ is $C^1$ if $\mathbf C$ is $C^1$. The local level integral in
$z_1z_2=s$ uses $dz_1/|z_1|$, with $J_M$ included in the scalar
source or, after a divergence transformation, in $\mathbf C_M$.
\end{lemma}
\begin{proof}
Central evenness gives $\nabla^3\Psi_*(v)=0$. After an orientation-preserving constant linear change
of coordinates, write $\Psi_*-\Psi_*(v)=Q+R$, where $Q$ is the stated
nondegenerate quadratic form and
$|\nabla^jR(z)|\le C|z|^{3+\beta-j}$ for $0\le j\le3$.
Solve
\[
 \Psi_*(z+u(z)\nabla Q(z))-\Psi_*(v)=Q(z).
\]
The derivative with respect to $u$ is comparable to $|z|^2$.
Differentiation gives
$u=O(|z|^{1+\beta})$, $\nabla u=O(|z|^\beta)$ and
$\nabla^2u=O(|z|^{\beta-1})$. Consequently the coordinate correction
has size $O(|z|^{2+\beta})$ and second derivative
$O(|z|^\beta)$. Indeed on $|z|\sim\rho$, divide the equation by $\rho^2$ and set
$z=\rho y$. The perturbation $R(\rho y)/\rho^2$ has $C^3$ norm
$O(\rho^{1+\beta})$ on a fixed enlarged annulus. Three implicit
differentiations bound $u(\rho\,\cdot)$ by the same quantity in $C^3$,
so the second derivative of the correction has a uniform
$C^{0,\beta}$ seminorm on each annulus. Comparing separated radii
through the vertex proves the extension. Taking this map for $\chi_{\rm M}$, together with the initial constant
linear change, gives the stated convention $\Psi_*\circ\chi_{\rm M}=\Psi_*(v)+Q$.
Its inverse has the same regularity by the inverse function theorem. The density formula follows by changing
variables in the Dirichlet form. Its claimed regularity follows from
the bounded second derivatives of $\chi_{\rm M}$, and the coarea convention
follows from $dz_1\,dz_2=ds\,dz_1/|z_1|$.
\end{proof}

In the positively oriented saddle chart,
$Tz_1=-z_1/J_M$ and $Tz_2=z_2/J_M$. For the dynamics we use
$(x,y)=(z_2,z_1)$, so $x$ is unstable and $y$ stable.
Area and Dirichlet densities always use the absolute Jacobian.

\subsection{Matching the logarithms of the source and the primitive}
\label{li17:source-section}

The pointwise logarithm of the source does not by itself determine
the response scale. The relevant question is how the source and its
primitive change across a separatrix. If the logarithmic coefficients
on the two sides had opposite signs, the translation modulus would
contain an extra logarithmic factor. Here the graph flux matches the coefficients of the source,
and reflection symmetry fixes the integration constant of its primitive
on both sides. This yields a sharp upper bound without any logarithmic
loss. A test on a single regular arc will give the matching lower bound.

\begin{theorem}[Endpoint regularity of the source and its orbit primitive]
\label{li17:source-modulus}
By Lemma~\ref{li17:primitive} and~\eqref{li17:Y0}, $Z=Z_{g_*}$ solves
$TZ=g_*$ with zero time average on almost every orbit. Put
$\omega_2(w,h)=\sup_{|y|\le h}{\|w(\cdot-y)-w\|_2}$. Almost everywhere,
\begin{equation}\label{li17:U-pointwise}
 |Z(z)|+|g_*(z)|+|Tg_*(z)|\le C\left(1+
     \sum_{v\text{ saddle}}|\log|\Psi_*(z)-\Psi_*(v)||\right).
\end{equation}
For $0<h<1/4$,
\begin{equation}\label{li17:source-translation}
 \omega_2(Z,h)+\omega_2(g_*,h)+\omega_2(Tg_*,h)\le C h^{1/2}.
\end{equation}
In fact $Z,g_*,Tg_*\in B^{1/p}_{p,\infty}$ for $1<p<\infty$.
In particular all three lie in $H^s$ for $0<s<1/2$, whereas
neither $g_*$ nor $Tg_*$ belongs to $H^{1/2}$. No $V\in H^{1/2}$
solves $\operatorname{div}(b_*V)=g_*$ in distributions.
\end{theorem}
\begin{proof}
\emph{Orbit estimates.}
Compatibility and the zero-average normalization give
\[
 |Z(s,t)|\le 2\int_0^{\tau_e(s)}|g_*(s,t')|\,dt'
          \le C\tau_e(s)+2|F_*''(s)|P_e(s)
\]
on a single regular component $L_e(s)$. Recall from \eqref{cg17:coarea} that
$\tau_e$ is its period and $P_e=\int G\,dt$ its conductance.
At a saddle, $\tau_e,F_*''$ are at most logarithmic and $P_e$ is bounded;
at a center all three are bounded by \eqref{dec:center-derivatives}
and the center geometry. This proves the first two bounds in \eqref{li17:U-pointwise}, including
membership in every finite $L^p$ by coarea.

Near a saddle $v$ write $s=\Psi_*-\Psi_*(v)$, $d=|s|$,
$L_d=1+|\log d|$ and $r=|z-v|$ in a small disk, taking $r$ comparable
to one on the regular return. Edge functions now have argument
$\Psi_*(v)+s$. Then $|\nabla\Psi_*|\asymp r$.
The key improvement over a worst-case bound times the orbit period is
\[
 \int r^{-2}\,dt\le C/d,\qquad \int r^2\,dt\le C.
\]
Indeed, in the fixed Morse chart $xy=s$ of
Lemma~\ref{ge17:fixed-morse} (whose proof uses only the fixed-state
regularity), on $|x|\ge |y|$ the time element is comparable to
$|dx|/|x|$, with $\sqrt d\le |x|\le c_0$. Interchange the axes for
the other half of the passage. The part outside the patch is regular
since the saddle heights are distinct.

For $Y=\nabla\Psi_*/|\nabla\Psi_*|^2$ one has $Y\Psi_*=1$,
$|Y|\le C/r$ and $|\operatorname{div}Y|\le C/r^2$. Differentiating
coarea on compact regular intervals gives, for smooth weights $H_1$,
\begin{equation}\label{li17:coarea-differentiation}
 \frac d{ds}\int H_1\,dt
       =\int (YH_1+H_1\operatorname{div}Y)\,dt.
\end{equation}
Hence $|\tau_e'|+|C_e'|\le C/d$. Differentiating
$F_*''=(C_e+F_*F_*'\tau_e)/P_e$ and using $P_e'=-F_*\tau_e$ gives
\begin{equation}\label{li17:Fthird}
 |F_*'''|\le C(d^{-1}+L_d^2)\le C/d.
\end{equation}
No derivative of an unspecified remainder is used. Formula
\eqref{li17:residual}, $G\asymp r^2$ and $|\nabla G|\le Cr$ now give
\[
 |g_*|\le C(1+r^2L_d),\qquad
 |\nabla g_*|\le C(1+rL_d+r^3/d),\qquad
 \int (|Yg_*|+|g_*\operatorname{div}Y|)\,dt\le C/d .
\]

The same bounds hold for $Tg_*$ in place of $g_*$:
\[
 Tg_*=T\cos y-F_*''TG,\qquad |TG|\le Cr^2,\qquad |\nabla(TG)|\le Cr .
\]
The expression is distributional as well: level cutoffs commute with
$T$ and both terms are integrable up to the critical levels.

\emph{The integration constant on a regular arc.}
The selected geometry is invariant under both coordinate reflections
(Corollary~\ref{oudec:reflection}). Each reflection preserves $g_*$
and reverses $T$, so uniqueness of the orbit-mean-zero primitive
makes $Z$ odd under either reflection. On regular annuli the orbit
formula gives a $C^1$ representative. At each split saddle the
critical level minus its vertex consists of two homoclinic arcs:
the four local rays pair off on the regular return, and there is no
additional component, since the outer regular level has only one circle.
Central inversion exchanges the two arcs, since it exchanges the two
outgoing rays. Of the two coordinate reflections precisely one therefore
preserves each arc. It reverses its time orientation and has a fixed point
there (in the time parameter it acts by $t\mapsto t_0-t$). Its fixed
line is transverse to the flow at that point, as the reflection negates
the nonzero velocity. It thus supplies a section on \emph{both} sides
of the critical level where $Z=0$. These sections meet every nearby
orbit: each middle circle passes through one regular return, and the
outer circle passes through both.

On the section $YZ=0$ since $Y$ is tangent to the fixed line.
The identity $[Y,T]=-(\operatorname{div}Y)T$ implies
\[
 T(YZ)=Yg_*+(\operatorname{div}Y)g_*.
\]
It holds distributionally on regular annuli, hence by integration
along the orbits for the continuous representative. The preceding
integral bound gives $|YZ|\le C/d$. Resolving the gradient in its
normal and tangential directions shows
\begin{equation}\label{lidec:arm-gradient}
 |\nabla Z|+|\nabla g_*|+|\nabla(Tg_*)|\le C r/d
       \le C/\operatorname{dist}(z,\{\Psi_*=\Psi_*(v)\}).
\end{equation}
Indeed $|\nabla Z|\le |YZ|\,|\nabla\Psi_*|+|g_*|/|\nabla\Psi_*|$,
$d\le Cr^2$, and $d/r$ is comparable to distance to the nearer axis
in the Morse chart.

\emph{Matching the logarithms up to the saddle.}
On the compact regular return, integrate from the reflection section,
using Hamiltonian time $t$ measured from it. By
Proposition~\ref{ou17:sad-matching}, on either side
\[
 g_*=-A_vG(0,t)\log d+O(1),\qquad
 Z=-A_v\left(\int_0^t G(0,t')\,dt'\right)\log d+O(1).
\]
The remainders are bounded since the return has bounded length in time
and $G(s,t)-G(0,t)=O(d)$. The expansion of $Tg_*$ is that of
$g_*$ with $G$ replaced by $TG$. Thus for each of these three
functions $w$ the coefficient
of $\log d$ agrees across the arc and varies Lipschitz continuously
along it.

To obtain a uniform version near a ray, use $xy=s$ with
$|x|\ge |y|$ and set $u=|x|$, $w_0=|y|$. Fix the sign of $x$.
For either transverse sign, the entry at $u=c_0$ lies on the same
compact return, reached from the same reflection section in signed time
varying by $O(d)$ from its limiting value. Thus the incoming logarithmic
coefficient is the same on both sides.
Along this half-passage integrate from $u=c_0$ to $u$, forwards or
backwards as appropriate, with signed time element
$\mathfrak j(x,s/x)\,du/u$, where $\mathfrak j$ is a signed $C^1$ density. The bounds
$G=O(u^2)$ and $|\nabla G|\le Cu$ in these coordinates give
\[
 |(\mathfrak jG)(x,s/x)-(\mathfrak jG)(x,0)|\le Cd .
\]
Inserting $F_*''=A_v\log d+O(1)$ in the integral for $Z$, the error
from freezing $\mathfrak jG$ in the logarithmic term is bounded by $Cd L_d|\log(u/c_0)|\le C$.
The bounded part of the source contributes at most $C(1+|\log u|)$.
The coefficient of $\log d$ is the coefficient at entry plus the
integral of $-A_v(\mathfrak jG)(x,0)\,du/u$; its derivative is $O(u)$.
For $g_*$ and $Tg_*$ the same conclusion follows directly from
the bounds on $G$ and $TG$. Since $\log d=\log w_0+\log u$,
all three functions have the form
\begin{equation}\label{lidec:arm-expansion}
 w=B(u)\log w_0+O(1+|\log u|),\qquad 0<w_0\le u\le c_0,
\end{equation}
where $B$ is bounded, Lipschitz and independent of the sign of $y$.
The other rays are identical with the axes interchanged as necessary.

\emph{Translations.}
Let $S$ be the union of the saddle levels and the two centers, and put
$\ell(z)=\operatorname{dist}(z,S)$. Near a center $w$ is bounded
and $|\nabla w|\le C/\ell$. Indeed, with $d$ the level distance to
the center, \eqref{dec:center-derivatives} and $G,TG=O(d)$ give
$|\nabla g_*|+|\nabla(Tg_*)|=O(1)$.
The equation for $YZ$ gives $O(d^{-1})$ oscillation on the orbit,
and differentiating $\int Z\,dt=0$ gives
$\mathcal P(YZ)=-\mathcal P(Z\operatorname{div}Y)=O(d^{-1})$.
This yields the asserted gradient bound since $\ell\asymp\sqrt d$.

For a translation of length at most $h$, the squared difference
integrated over $\ell>2h$ is bounded by
$Ch^2\int_{\ell>2h}\ell^{-2}\le Ch$, by \eqref{lidec:arm-gradient}
and $|\{\ell<t\}|\le Ct$. On the remaining tube both points have
$\ell\le3h$. Within distance $Mh$ of a saddle, for any fixed $M$,
\eqref{li17:U-pointwise} bounds the squared integral by
$C_Mh^2(1+|\log h|)^2$ in the Morse chart.
The corresponding integral near each center is $O(h^2)$.
Elsewhere choose $M$ sufficiently large so that the two points lie
along the same ray, allowing a change of sign of the transverse
coordinate. In fact the Morse chart is bi-Lipschitz, the smaller
coordinate is $O(h)$, and the larger one exceeds a fixed large
multiple of $h$. Regular return patches away from the saddle have
the same description with a smooth transverse coordinate and a
bounded remainder. Use a finite overlapping cover with smaller
patches for the initial points so that both points stay in the
corresponding chart.

In \eqref{lidec:arm-expansion} subtract $B(u)\log h$ at each point.
The subtracted terms differ by $O(h|\log h|)$; the squared integrals
of the remainders at either point are bounded by
\[
 C\int_0^{c_0}\int_0^{C h}
       \bigl(1+|\log u|^2+|\log(w_0/h)|^2\bigr)\,dw_0\,du\le Ch .
\]
Here one uses bounded Jacobians and changes variables by the translation
for the second point. The regular patches obey the same estimate.
This proves \eqref{li17:source-translation}. With $p$ in place of
$2$, the far contribution is $O(h^p\int_{2h}^1 t^{-p}\,dt)=O_p(h)$
for $p>1$, and the near contribution is still $O_p(h)$ by the same
logarithmic integrals. The difference-quotient characterizations give
the positive regularity assertions.

\emph{Failure at the Sobolev endpoint.}
In a regular Hamiltonian rectangle choose a smooth compactly supported
nonnegative $\zeta(t)\not\equiv0$. The transverse function
\[
 b(s)=\int g_*(s,t)\zeta(t)\,dt
      =-A_v\!\left(\int G(0,t)\zeta(t)\,dt\right)\log|s|+O(1)
\]
has nonzero logarithmic coefficient. It cannot lie in $H^{1/2}$ near
zero: compare $[\delta,2\delta]$ with $[K\delta,2K\delta]$ for a
large fixed $K$. The logarithmic difference dominates the two bounded
remainders, contributing a positive constant to the fractional seminorm
on each such pair of intervals. Sum over disjoint first intervals
tending geometrically to zero. Yet if either $g_*$ or any primitive
$V$ were locally $H^{1/2}$, so would be $b$: in the latter case
the weak equation gives $b=-\int V(s,t)\zeta'(t)\,dt$. Indeed smooth tangential averaging is
bounded on $H^{1/2}$ by localization and interpolation of the immediate
$L^2$ and $H^1$ bounds. For $Tg_*$ use a subarc where $TG$ has one strict sign:
$G$ is positive on an open return and tends to zero at both ends,
so such a subarc exists. The same logarithmic test applies with
$TG$ in place of $G$. This proves the obstruction.
\end{proof}

\begin{lemma}[Common finite parts]\label{lem:finite}
For the fixed targets, \eqref{ou17:sad-F2} admits the refinement
\begin{equation}\label{arc:finite}
 F_*''(\Psi_*(v)+s)=A_v\log|s|+B_v+O(\sqrt{|s|})
 \qquad(s\to0)
\end{equation}
with one constant $B_v$ on the two sides of a saddle level.
The bounded terms of $g_*$ and $Z$ likewise have common one-sided
limits on each compact regular arc.
\end{lemma}
\begin{proof}
Recall the edge integrals in \eqref{cg17:coarea}. For a regular height
$\sigma$, sum over the components of $\{\Psi_*=\sigma\}$ and write
\[
 p_*(\sigma)=\sum_e P_e(\sigma),\qquad
 \tau_{\rm tot}(\sigma)=\sum_e\tau_e(\sigma),\qquad
 C_{\rm tot}(\sigma)=\sum_e C_e(\sigma).
\]
By symmetry the quotient for $F_*''$ is unchanged when we sum over the level.
At $\sigma=\Psi_*(v)+s$ this gives
\[
 F_*''(\sigma)=\frac{C_{\rm tot}(\sigma)+F_*(\sigma) F_*'(\sigma)\tau_{\rm tot}(\sigma)}{p_*(\sigma)}.
\]
For each of the densities $1,\cos y$ the coarea integral outside
a saddle cutoff varies by $O(|s|)$. In the chart of
Lemma~\ref{ge17:fixed-morse} include the cutoff and Jacobian in a
$C^1$ weight $b$. On the arm $x\ge |y|$, $xy=s$, its contribution is
\[
 \int_{\sqrt{|s|}}^R b(x,s/x)\,\frac{dx}{x}
 = b(0,0)\log\frac R{\sqrt{|s|}}
   +\int_0^R\frac{b(x,0)-b(0,0)}x\,dx+O(\sqrt{|s|}),
\]
since replacing $b(x,s/x)$ by $b(x,0)$ introduces an error of at most
$C|s|\int_{\sqrt{|s|}}^R x^{-2}\,dx$. Each of the four rays occurs
once for either sign. The finite parts therefore agree. The variations
of $p_*,F_*,F_*'$ are $O(|s|(1+|\log |s||))$, proving
\eqref{arc:finite}. In particular, uniformly on compact regular arc
rectangles,
\begin{equation}\label{arc:g}
 g_*(s,t)=-A_vG(0,t)\log|s|+b_v(t)+O(\sqrt{|s|})
\end{equation}
for a continuous function $b_v$.
Integrating in Hamiltonian time from the common reflection section,
where $Z=0$, gives the corresponding assertion for $Z$.
\end{proof}

\subsection{Testing in a prescribed strip}

\begin{lemma}[A regular-arc source test]
\label{li17:arc-test}
For all sufficiently small $\delta>0$ there are centrally even,
mean-zero tests $\phi_\delta$ such that, for $1<p<\infty$,
$p'=p/(p-1)$, and $j=1,2$,
\begin{equation}\label{li17:arc-estimates}
\begin{aligned}
 |\langle g_*,\phi_\delta\rangle|&\ge c,&
 \|T\phi_\delta\|_{W^{-j,p'}}&\le C_p\delta^{j-1/p},\\
 \|\phi_\delta\|_{H^1}&\le C\delta^{-3/2},&
 \|\phi_\delta\|_{p'}&\le C_p\delta^{-1/p}.
\end{aligned}
\end{equation}
\end{lemma}
\begin{proof}
Choose a regular point of a saddle level, and Hamiltonian coordinates
$(s,t)$ on a rectangle crossing it, with $s=\Psi_*-\Psi_*(v)$,
$T=\partial_t$, and area $ds\,dt$. On either designated side take any $0<c_1<c_2$ and choose a
nonzero nonnegative $\rho\in C_c^\infty((c_1,c_2))$. Put
$\chi_{\rm test}=\rho''$, so
\[
 \int\chi_{\rm test}=\int u\chi_{\rm test}(u)\,du=0,\qquad
 \int\chi_{\rm test}(u)\log u\,du=-\int\rho(u)u^{-2}\,du<0 .
\]
For a nonzero nonnegative time cutoff $\zeta\in C_c^\infty$ set
$\phi_\delta=\delta^{-1}\chi_{\rm test}(s/\delta)\zeta(t)$ on the positive side,
and reflect the test in $s$ for the negative side. Up to the area normalization, \eqref{arc:g} gives the limiting pairing
\[
 A_v\left(\int G(0,t)\zeta(t)\,dt\right)
       \left(\int \rho(u)u^{-2}\,du\right)\ne0 .
\]
We give the estimates on the positive side.

For $j=1,2$ the $j$-fold primitive $X_j$ of $\chi_{\rm test}$ from $-\infty$
is compactly supported by the two moment conditions. Thus
\[
 T\phi_\delta=\delta^{j-1}\partial_s^j[X_j(s/\delta)\zeta'(t)].
\]
Integrating by parts against a $W^{j,p}$ test gives the stated dual
bounds since the Hamiltonian chart and its inverse are $C^2$ and
the area density is constant. Direct scaling gives the other norms.
The test already has zero mean; averaging with its central reflection
preserves that property and its pairing with $g_*$.
\end{proof}

\begin{proposition}[A necessary size for any physical correction]
\label{lidec:physical-lower}
For every sufficiently small $\nu>0$, every mean-zero vorticity correction $q\in H^1$ satisfying
\eqref{li17:correction} obeys $\|q\|_{H^1}\ge c\nu^{3/4}$.
The same holds with the quadratic term omitted.
\end{proposition}
\begin{proof}
Let $Q=\|q\|_{H^1}$ and test the linear or nonlinear equation
against the function $\phi_\delta$ constructed in Lemma~\ref{li17:arc-test}.
The estimates
\[
 \|\mathcal A q\|_{H^1}\le CQ,\qquad
 \|\mathcal Q(q,q)\|_2\le C Q^2
\]
follow from $a\in W^{1,p}$ and $D^{-1}:H^1\to H^3$.
Skew-adjointness and \eqref{li17:arc-estimates} give
\[
 c\nu\le C(\delta^{1/2}+\nu\delta^{-3/2})Q
                    +C\delta^{-1/2}Q^2,
\]
with the quadratic term omitted in the linear case. Choose
$\delta=\sqrt\nu$. If $Q<\eta_0\nu^{3/4}$, division by $\nu$
gives $c\le C\eta_0+C\eta_0^2\nu^{1/4}$, a contradiction
for sufficiently small fixed $\eta_0$ and then small $\nu$.
\end{proof}

\section{Fixing the streamlines}
\label{ge17:moving-projection}

The projected forcing $E_\psi\cos y$ depends differentiably
on $\psi$, yet the projection $E_\psi$ can fail to be continuous
in operator norm. To see why we need to move the coordinates with
the flow, consider a small deformation of a regular annulus. Even
an arbitrarily small deformation can rotate the invariant subspace
through an angle close to a right angle.
Write $\mathcal V_\psi=(I-E_\psi)H^1_{\rm ce,0}$. The next two statements use the Dirichlet norm
$\|u\|_{\mathfrak a}^2=\mathfrak a_0(u,u)$.

\begin{theorem}[Failure of the untransported $H^1$ chart]
\label{ge17mv:chart-failure}
Fix $0<\beta<1$. For every sufficiently small $\varepsilon\ne0$ there
is a centrally even $C^{2,\beta}$ geometry $\psi_\varepsilon$, with the same critical points and
critical values as $\Psi_*$, such that
\[
 \|\psi_\varepsilon-\Psi_*\|_{C^{2,\beta}}\le C_\beta|\varepsilon|,
 \qquad
 \|E_{\psi_\varepsilon}-E_*\|_{H^1_{\mathrm{ce},0}\to H^1_{\mathrm{ce},0}}=1.
\]
Moreover the bounded map
\begin{equation}\label{ge17mv:false-map}
 (I-E_{\psi_\varepsilon})|_{\mathcal V_*}:
 \mathcal V_*\longrightarrow\mathcal V_{\psi_\varepsilon}
\end{equation}
is not bounded below, even on any closed subspace of finite
codimension in its domain. The difference $E_{\psi_\varepsilon}-E_*$
also has essential norm one in the Dirichlet norm.
The perturbation and the gradients of the test sequences can be
supported away from every critical level. Mean normalization may
add constants to the test functions.
\end{theorem}

The proof in Appendix~\ref{app:coordinate} uses exact invariants
of the perturbed geometry that oscillate rapidly in its level
coordinate. A fixed angular deformation then produces rapid
oscillation along the reference circles.  A weight supported only near
the saddles cannot change this regular-annulus counterexample in the
Dirichlet topology.  The $C^1$ dependence of the single forced vector
$U(\psi)=E_\psi\cos y$ does not imply operator-norm continuity of
$E_\psi$ on arbitrary $H^1$ sources.

\subsection{Transport of the Dirichlet complement}

\begin{proposition}[A transported replacement]
\label{ge17mv:transported}
Suppose $\mathsf P_\psi:H^1_{\mathrm{ce},0}\to H^1_{\mathrm{ce},0}$ is a bounded linear
isomorphism satisfying $\mathsf P_\psi\mathcal I_*=\mathcal I_\psi$.
Then
\begin{equation}\label{ge17mv:correct-map}
 W_\psi=(I-E_\psi)\mathsf P_\psi|_{\mathcal V_*}:
       \mathcal V_*\longrightarrow\mathcal V_\psi
\end{equation}
is a bounded isomorphism, with exact inverse
\begin{equation}\label{ge17mv:inverse}
 W_\psi^{-1}=(I-E_*)\mathsf P_\psi^{-1}|_{\mathcal V_\psi}.
\end{equation}
In particular,
$\|W_\psi\|\le\|\mathsf P_\psi\|$ and
$\|W_\psi^{-1}\|\le\|\mathsf P_\psi^{-1}\|$ in Dirichlet norm.

\end{proposition}

\begin{proof}
For $v\in\mathcal V_*$,
$\mathsf P_\psi^{-1}E_\psi \mathsf P_\psi v\in\mathcal I_*$; hence the
right side of \eqref{ge17mv:inverse}, applied to $W_\psi v$, is $v$.
Conversely, for $w\in\mathcal V_\psi$,
$\mathsf P_\psi E_*\mathsf P_\psi^{-1}w\in\mathcal I_\psi$, so applying
$W_\psi$ to the right side of \eqref{ge17mv:inverse} gives $w$.
Orthogonal projections are contractions, proving the bounds.
\end{proof}
\subsection{Straightening the levels with a prescribed saddle derivative}
\label{ge17ge:section}\label{ge17tr:section}\label{ge17ba:section}

Let $f=\Psi_*$ and denote its four critical points by $z_v$, their
distinct heights by $s_v=f(z_v)$. We need to straighten the level sets
of $\psi=f+r$ without losing control at stagnation points. The first
derivative of this change of variables at a saddle is not unique. We
use its one free parameter to arrange a cancellation in diffusion.

\begin{theorem}[Balanced transport]\label{ge17ge:global}
\label{ge17tr:endpoint}\label{ge17:balance}
Fix $2<p<\infty$. On a sufficiently small $W^{3,p}_{\mathrm{ce},0}$
neighborhood of $f$ there is a centrally equivariant orientation-preserving
diffeomorphism $\Phi=\Phi_\psi$ fixing all four critical points, and
a smooth increasing function $\kappa=\kappa_\psi$, such that
\begin{equation}\label{ge17ge:conjugacy}
 \psi\circ\Phi=\kappa(f),\qquad
 \kappa(s)=s+\sum_v\chi_v(s)r(z_v).
\end{equation}
Here $\chi_v$ are fixed smooth cutoffs, equal to one near $s_v$
and supported in disjoint level intervals. With $j=\det \mathrm D\Phi$ put
\[
 \mathbf C=\mathbf C_\psi=j(\mathrm D\Phi)^{-1}A_*(\mathrm D\Phi)^{-T},
 \qquad \mathbf C_0=A_* .
\]
In any one fixed choice of Morse coordinates $f=s_v+xy$ at each
saddle, use the corresponding Dirichlet densities
$\mathbf C_v,\mathbf C_{0,v}$ evaluated at the origin. We may impose
\begin{equation}\label{ge17ba:condition}
   \frac{\mathbf C_v^{11}}{\mathbf C_{0,v}^{11}}
        =\frac{\mathbf C_v^{22}}{\mathbf C_{0,v}^{22}}.
\end{equation}
The maps $\psi\mapsto\Phi-I$ and $\psi\mapsto\mathbf C-A_*$ are $C^1$
into $W^{2,p}$ and $W^{1,p}$, respectively, and satisfy
\begin{equation}\label{ge17tr:bound}
 \|\Phi-I\|_{W^{2,p}}+\|\mathbf C-A_*\|_{W^{1,p}}
                  \le C_p\|r\|_{W^{3,p}} .
\end{equation}
Both $\Phi$ and its spatial inverse are uniformly bi-Lipschitz
and bounded in $W^{2,p}$ in local coordinates.
\end{theorem}

\subsubsection{The four derivatives to be prescribed}

By central symmetry $\nabla\psi(z_v)=0$, and we take the neighborhood
small enough for $\kappa'\ge1/2$.
Write $\mathbf H_v=\nabla^2 f(z_v)$ and $\mathbf H_{\psi,v}=\nabla^2\psi(z_v)$.
A derivative $L_v=\mathrm D\Phi(z_v)$ must satisfy
$L_v^T \mathbf H_{\psi,v}L_v=\mathbf H_v$. Put $S=\mathbf H_v^{-1}(\mathbf H_{\psi,v}-\mathbf H_v)$.
Take $L_v=(I+S)^{-1/2}$ by the convergent binomial series near $I$.
Since $S^T \mathbf H_v=\mathbf H_v S$, the same relation holds for $L_v$, and
$L_v^T\mathbf H_{\psi,v}L_v=\mathbf H_vL_v(I+S)L_v=\mathbf H_v$. This smooth choice works
also for indefinite Hessians.

At a center take this choice. At a saddle express this linear map
in the fixed Morse coordinates of Lemma~\ref{ge17:fixed-morse}
on both sides. Right multiplication by
$\operatorname{diag}(e^t,e^{-t})$ preserves the quadratic form $xy$.
Let $a,c$ be the diagonal entries of the tentative transformed
density in these coordinates, and $a_0,c_0$ the reference entries.
The extra factor has determinant one and changes $a,c$ to
$e^{-2t}a,e^{2t}c$. Hence choose
\[
                   t=\tfrac14\log\frac{a c_0}{c a_0}.
\]
Transform the resulting $L_v$ back to physical coordinates.
All choices depend smoothly on the four Hessians, which are
continuous functions of $\psi$ in the stated topology. At $\psi=f$
the prescribed derivatives are the identity.

Take even cutoffs $\eta_v$ supported in disjoint coordinate balls
and equal to one on smaller balls. The preliminary diffeomorphism
\begin{equation}\label{geo:predictor}
 \Phi_\psi^{\rm pre}(x)=x+\sum_v\eta_v(x)(L_v-I)(x-z_v)
\end{equation}
already fixes the critical points and has the right derivatives.
Only the scalar level identity remains.

\subsubsection{One normal correction}

\begin{proof}[Proof of Theorem~\ref{ge17ge:global}]
Put $V=\nabla f$ and seek an even scalar $u$ off the four vertices
such that
\begin{equation}\label{ge17ge:scalar}
 \mathcal B(\psi,u)=
       \frac{\psi(\Phi_\psi^{\rm pre}+uV)-\kappa_\psi(f)}{|V|^2}=0,
 \qquad \Phi=\Phi_\psi^{\rm pre}+uV.
\end{equation}
At $(f,0)$ the derivative in $u$ is the identity. The issue is
the apparent division by zero.

Write $x=z_v+\rho y$ with $\rho$ dyadic and $1/2<|y|<2$ in a
small ball where $\Phi_\psi^{\rm pre}$ is affine and $\kappa_\psi$ a translation.
Use slightly enlarged annuli for outer functions. For $g=f,\psi$
set
\[
 g_\rho(y)=\rho^{-2}
 [g(z_v+\rho y)-g(z_v)-\tfrac12\rho^2y^T\mathbf H_{g,v}y],
 \qquad \mathbf H_{g,v}=\nabla^2 g(z_v).
\]
Set $u_\rho(y)=u(z_v+\rho y)$, $V_\rho(y)=\rho^{-1}V(z_v+\rho y)$,
$Z=L_v y+u_\rho V_\rho$. The numerator divided by $\rho^2$ equals
\begin{equation}\label{geo:annulus}
 \tfrac12 u_\rho V_\rho^T\mathbf H_{\psi,v}(Z+L_v y)
                    +\psi_\rho(Z)-f_\rho(y).
\end{equation}
Here we used the Hessian congruence. The scaled denominator
$|V_\rho|^2$ is bounded below, with uniform $C^2$ bounds on it
and its reciprocal. Every term in \eqref{geo:annulus} contains a
factor with summable size on annuli.

To make this precise put $\theta=1-2/p$ and use the scalar norm
\[
 \left(\sum_{\rho,v}\rho^{-p\theta}
                  \|u_\rho\|_{W^{2,p}}^p\right)^{1/p}
\]
plus the usual $W^{2,p}$ norm on the remaining compact region.
The space of even functions that are locally $W^{2,p}$ away from the
vertices and have finite norm as defined above is complete by
consistency of limits on overlaps.
For a $W^{3,p}$ function $R$ with all jets through order two zero at
a vertex, $d$ the radial distance there, Taylor integration gives
\begin{equation}\label{ge17tr:hardy}
 \sum_{j=0}^2\|d^{j-3}\nabla^j R\|_p\le C_p\|\nabla^3 R\|_p.
\end{equation}
Indeed each quotient is bounded for smooth data by a constant times
$\int_0^1|\nabla^3 R(tx)|\,dt$ in centered coordinates. Apply
Minkowski with $\int_0^1 t^{-2/p}dt<\infty$ and approximate after
subtracting jets. Thus the $W^{3,p}$ norms of $g_\rho$ with weights
$\rho^{-\theta}$ belong to $\ell^p$: rescaling derivative $j$
gives the factor $\rho^{-\theta+j-2-2/p}=\rho^{j-3}$,
and enlarged annuli have bounded overlap.
Conversely, the map $u\mapsto uV$ is bounded into $W^{2,p}$.
On each annulus, rescaling the $L^p$ norm of $\nabla^2(uV)$ gives
precisely the weight $\rho^{-\theta}$. By the rescaled $C^1$
embedding, both $uV$ and its first derivative extend by zero at
the vertex. Integration on punctured disks therefore gives
the same weak derivatives.

In these spaces $\mathcal B$ is $C^1$. Indeed, on the unit annulus
$Z$ is uniformly close to the identity in $W^{2,p}$. Composition
with it is bounded on $W^{2,p}$, by change of variables, the chain
rule and the $C^1$ embedding. These estimates hold on segments
between two such maps (or extend their small displacements from the
fixed annulus to the plane). Hence
\[
 \|h(Z_1)-h(Z_2)\|_{W^{2,p}}
      \le C\|h\|_{W^{3,p}}\|Z_1-Z_2\|_{W^{2,p}}
\]
by integration and the algebra property. This gives operator-norm
continuity for the outer direction $h_\rho(Z)$ in the derivative
of $\psi_\rho(Z)$. For $(\nabla\psi_\rho)(Z)\dot Z$, the factor
$\dot Z$ is uniformly bounded on annuli for unit directions, and
strong continuity at fixed $\nabla\psi_\rho$ follows by smooth
approximation on finitely many annuli and the weighted $\ell^p$
tail estimate on the rest. The polynomial term in
\eqref{geo:annulus} and its derivative carry a weighted $u_\rho$
or $\dot u_\rho$. These bounds also justify integration of the
derivative along segments, proving Fr\'echet differentiability.
Away from the four balls the same composition estimates suffice
without weights.

The implicit-function theorem now solves \eqref{ge17ge:scalar},
preserving the four prescribed derivatives. The small periodic
$C^1$ displacement gives a global orientation-preserving
diffeomorphism. Differentiate its inverse identity and change
variables to obtain the inverse $W^{2,p}$ bound. The algebra
property of $W^{1,p}$ gives the metric assertion. This proves
\eqref{ge17tr:bound} and the theorem.
\end{proof}

\emph{Consistency across exponents.}
Fix the cutoffs, Morse charts and prescribed jets. For $2<q<p$
let $\vartheta_s=1-2/s$. On the rescaled annuli,
\[
 \rho^{-\vartheta_q}\|u_\rho\|_{W^{2,q}}
 \le C\rho^{\vartheta_p-\vartheta_q}
             \rho^{-\vartheta_p}\|u_\rho\|_{W^{2,p}} .
\]
The extra dyadic weight belongs to $\ell^{pq/(p-q)}$. By H\"older,
the small solution of \eqref{ge17ge:scalar} at $p$ is also small in
the scalar space at $q$, so uniqueness there gives the same map.

Henceforth $\Phi$ is this balanced map, also denoted $\Phi_\psi^{\rm bal}$.
The mean-corrected composition
\[
 \mathsf P_\psi h=\Pi_0(h\circ\Phi^{-1}),\qquad
 \mathsf P_\psi^{-1}w=\Pi_0(w\circ\Phi)
\]
is an isomorphism on mean-zero $H^1$, by the bi-Lipschitz bounds.
Since $\kappa$ is increasing, connected level components correspond
bijectively. Thus $\mathsf P_\psi\mathcal I_*=\mathcal I_\psi$,
as required in Proposition~\ref{ge17mv:transported}. No preservation
of area is needed.

\subsection{The Dirichlet projection in fixed coordinates}
\label{ge17ch:section}

Dirichlet energy changes by the coefficient $\mathbf C_\psi$ under
composition. Denote the projection onto $\mathcal I_*$ for a reference
coefficient $\mathbf C$ by $\mathcal E_{\mathbf C}$. Changing variables
in the defining orthogonality condition gives
\[
 E_\psi\mathsf P_\psi=\mathsf P_\psi\mathcal E_{\mathbf C_\psi}.
\]
We estimate this projection first at the level of one derivative.
Write $f=\Psi_*$ and let $\mathbf C$ be a symmetric, centrally equivariant
matrix field with
\[
 \lambda |z|^2\le z^T\mathbf C(x)z\le\Lambda |z|^2.
\]
The estimates here are uniform for these ellipticity bounds.
For almost every regular value put
\[
 Kb(s)=\int_{\{f=s\}}\frac{b}{|\nabla f|}\,d\ell,
 \qquad w_r(s)=K(|\nabla f|^r)(s),
 \qquad p_{\mathbf C}(s)=K(\nabla f^T\mathbf C\nabla f)(s).
\]
The integrals include all level components. We retain central evenness; the central involution identifies the two middle-edge laws and
excludes an independent cycle current.

\begin{theorem}[Projection including the two endpoints]
\label{ge17ch:projection}\label{ge17:projection}
For every $1\le p\le\infty$ the Dirichlet projection onto the fixed
invariant space extends boundedly to centrally even, mean-zero $W^{1,p}$:
\begin{equation}\label{ge17ch:projection-bound}
 \|\mathcal E_{\mathbf C} h\|_{W^{1,p}}
       \le C_{p,\lambda,\Lambda}\|h\|_{W^{1,p}}.
\end{equation}
The map
\[
 \mathbf C\longmapsto\mathcal E_{\mathbf C}
 \quad\text{is analytic into }\mathcal L(W^{1,p},W^{1,p})
\]
on the elliptic cone of symmetric, centrally equivariant
$L^\infty$ coefficients. Its local Lipschitz estimate uses
$\|\mathbf C_1-\mathbf C_2\|_\infty$; no spatial derivative of
the metric is needed.
\end{theorem}

\begin{proof}
For an $H^1$ input, write $\mathcal E_{\mathbf C} h=m(f)$. Test the
projection identity against smooth functions of $f$ with arbitrary
level derivative, subtracting their means. Coarea gives
\[
 m'(s)=\frac{n_{\mathbf C,h}(s)}{p_{\mathbf C}(s)},\qquad
 n_{\mathbf C,h}(s)=K(\nabla h\cdot \mathbf C\nabla f)(s).
\]
A symmetric positive majorant handles both endpoints. With
$a_f=|\nabla f|$ and $s=f(x)$, set
\begin{equation}\label{ge17ch:multiplier}
 \mathcal K z(x)=\frac{a_f(x)}{p_{\mathbf C}(s)}
                       K(a_f z)(s),\qquad
 |\nabla m(f)(x)|\le\Lambda\mathcal K(|\nabla h|)(x).
\end{equation}
By coarea $\int y\mathcal K z=\int z\mathcal K y$ for nonnegative
functions. Also $\mathcal K1=a_f w_1(f)/p_{\mathbf C}(f)$ is
bounded. Indeed near a center, at level distance $d$, both $a_f$
and $w_1$ are $O(\sqrt d)$ while $p_{\mathbf C}\asymp d$.
Near a saddle each spatial annulus of dyadic radius $R$ contributes
$O(R)$ to $w_1$, and the conductance stays positive by a fixed
regular arc. The remaining compact regular intervals are immediate.

These row and column bounds imply $\|\mathcal K\|_{L^p\to L^p}
\le\|\mathcal K1\|_\infty$ for $1\le p\le\infty$: for finite $p$,
integrate $|\mathcal K z|^p\le(\mathcal K1)^{p-1}\mathcal K(|z|^p)$.
Mean-zero Poincar\'e proves \eqref{ge17ch:projection-bound}.
For $p<2$ use density to extend from $H^1$, and for $p\ge2$
use the original projection directly.

For a perturbation $B$ of the metric,
\[
 \frac{n_{\mathbf C+B,h}}{p_{\mathbf C+B}}
 =\frac{n_{\mathbf C,h}+n_{B,h}}{p_{\mathbf C}}
       \sum_{k=0}^{\infty}\left(-\frac{p_B}{p_{\mathbf C}}\right)^k,
 \qquad
 \left|\frac{p_B}{p_{\mathbf C}}\right|
       \le\lambda^{-1}\|B\|_\infty.
\]
Each multiplication by $p_B/p_{\mathbf C}$ scales the $L^p$ norm
of the projected gradient by at most $\lambda^{-1}\|B\|_\infty$.
The preceding estimate also applies to $n_{B,h}/p_{\mathbf C}$,
with an additional factor $\|B\|_\infty$. Hence the series converges in the $W^{1,p}$
operator norm when $\|B\|_\infty<\lambda$. Mean normalization is
linear and bounded. Equivalently, the series first gives analytic
dependence of the gradient, and the space of mean-zero gradients
is closed with bounded inverse to differentiation by Poincar\'e.
This proves analyticity and the Lipschitz claim.
\end{proof}

For the balanced map, write $W_\psi^{\rm bal}=W_\psi$. Combining
the formula for the projection with the composition operator
$\mathsf P_\psi$ gives
\begin{equation}\label{ge17ch:fast-bound}
 W_\psi=\mathsf P_\psi(I-\mathcal E_{\mathbf C_\psi})|_{\mathcal V_*},
 \qquad
 \|W_\psi\xi\|_{W^{1,p}}\le C_p\|\xi\|_{W^{1,p}}.
\end{equation}
Only the uniform bi-Lipschitz bound for the transport is used here.
Consequently this statement has no endpoint dependence on a
$W^{2,p}$ estimate for the transport.

\subsection{The exact material equation}
\label{ge17ph:section}

We now use the change of variables from Section~\ref{ge17ge:section}
to pull the physical residual back to the reference streamlines.
The Jacobian $j$ accounts for the change of area. Multiplication by
$1/\kappa'$ then reduces the transport operator to $T$. Once the
selection equation holds, the Euler term is exactly $T\xi$, and
every remaining nonlinear term is proportional to $\nu$.
We write $\mathcal F_\nu$ for the left side of \eqref{in17:NS}.

Let $\Phi$ be an orientation-preserving, centrally equivariant
foliation conjugacy. Write $Y=\Phi(X)=(\Phi_1(X),\Phi_2(X))$
and suppose edgewise that
$\psi\circ\Phi=\kappa(\Psi_*)$. Put
\[
 j=\det \mathrm D\Phi,\qquad d=\kappa'(\Psi_*)^{-1},\qquad
 w=jd,\qquad \mathbf C_\Phi=j(\mathrm D\Phi)^{-1}A_*(\mathrm D\Phi)^{-T},
 \qquad A_*=A_{\alpha_0}.
\]
Take $\Phi$ bi-Lipschitz, $d,d^{-1}\in W^{1,\infty}$ and
$\mathbf C_\Phi\in L^\infty$, as for our balanced map.
For $\Phi=\Phi_\psi^{\rm bal}$, the coefficient $\mathbf C_\Phi$ is precisely $\mathbf C_\psi$ in the transported Dirichlet form. For any
$H^{-1}$ source define the weighted residual by duality:
\[
 \langle\mathcal F_\nu^\#,v\rangle
 :=\langle\mathcal F_\nu,(d v)\circ\Phi^{-1}\rangle,\qquad v\in H^1.
\]
The test map is an isomorphism on the full $H^1$ space. For a function
source this is just $jd(\mathcal F_\nu\circ\Phi)$. We subtract means
from potentials when needed, never from this source.

\begin{proposition}[The exact weighted residual]\label{ge17ph:weighted}
Let $\omega=D\psi\in H^1$ and $\omega^\flat=\omega\circ\Phi$.
Write $T_\psi=J(\psi,\cdot)$ for the transport operator associated with $\psi$.
Then in $H^{-1}$,
\begin{equation}\label{ge17ph:metric}
 \mathcal F_\nu^\#(\psi)
 =T\omega^\flat+
   \nu d\,\operatorname{div}\!\left(
      \mathbf C_\Phi\nabla[\omega^\flat-\cos(\Phi_2)]\right).
\end{equation}

The equation $\mathcal F_\nu^\#=0$ is equivalent to the original
steady Navier--Stokes equation. If $\psi$ satisfies the exact moving
selection identity, then $\mathcal F_\nu^\#$ annihilates every
$H^1$ reference invariant. If, in addition, there is $V_\psi^{\rm orb}\in L^2$
with $T_\psi V_\psi^{\rm orb}=D\omega+\cos y$ in distributions, then an
$L^2$ primitive of the weighted residual is
\begin{equation}\label{ge17ph:primitive}
 (I-\mathcal P)[(\omega+\nu V_\psi^{\rm orb})\circ\Phi].
\end{equation}
Its norm is controlled by the physical $L^2$ norms whenever $j$ and
$j^{-1}$ are bounded.
\end{proposition}
\begin{proof}
The determinant chain rule gives
\[
 J(\psi,h)\circ\Phi=j^{-1}J(\psi\circ\Phi,h\circ\Phi)
       =\frac{\kappa'}j T(h\circ\Phi).
\]
For $h\in H^1$, integration by parts and change of variables give
\[
 \langle Dh,(dv)\circ\Phi^{-1}\rangle
 =-\int\mathbf C_\Phi\nabla(h\circ\Phi)\cdot\nabla(dv)\,dm .
\]
In particular the derivative of $d$ is included. Since $D\cos y=-\cos y$,
the two formulas prove \eqref{ge17ph:metric}. Invertibility of the
test map gives equivalence of the equations.

For an invariant $v$ on the
reference graph the diffusion source pairs to zero because
$(dv)\circ\Phi^{-1}$ is a physical invariant. The transport term
also pairs to zero. Finally, by skew symmetry and the same determinant
rule applied to tests,
\[
 \langle T(V_\psi^{\rm orb}\circ\Phi),v\rangle
 =\langle T_\psi V_\psi^{\rm orb},(dv)\circ\Phi^{-1}\rangle
 =\langle D\omega+\cos y,(dv)\circ\Phi^{-1}\rangle ,
\]
which proves \eqref{ge17ph:primitive}. Compatibility alone does
not guarantee the existence of an $L^2$ primitive.
\end{proof}

\begin{proposition}[Exact linearity of the Euler term]\label{ge17ph:linear-Euler}
Suppose the transported selection equation is solved:
\[
 D\psi-U(\psi)-(I-E_\psi)\mathsf P_\psi\xi=0,
 \qquad \xi\in\mathcal V_*.
\]
Then
\begin{equation}\label{ge17ph:fast-exact}
 (I-E_*)\Pi_0\omega^\flat=\xi,
 \qquad T\omega^\flat=T\xi.
\end{equation}
Writing $r=\psi-\Psi_*$ and recalling \eqref{ge17ph:metric}, we obtain
\begin{equation}\label{ge17ph:reduced}
 \mathcal F_\nu^\#(\psi)=T\xi+\nu\mathcal H(r,\xi),\qquad
 \mathcal H(r,\xi)=d\,\operatorname{div}
     \left(\mathbf C_\Phi\nabla[\omega^\flat-\cos(\Phi_2)]\right).
\end{equation}
When $\psi$ is reconstructed from $\xi$, write
$\mathcal H_{\rm red}(\xi)=\mathcal H(r(\xi),\xi)$.
Every nonlinear Taylor remainder of the reduced equation is multiplied
by $\nu$.
\end{proposition}
\begin{proof}
Both $U(\psi)$ and $E_\psi \mathsf P_\psi\xi$ are current invariants.
Their compositions with $\Phi$ are reference invariants. On the other
hand, $(\mathsf P_\psi\xi)\circ\Phi$ differs from $\xi$ only by the
mean correction. Thus $\omega^\flat-\xi$ is invariant, proving
both assertions of \eqref{ge17ph:fast-exact}. Substitute them into
\eqref{ge17ph:metric}.
\end{proof}

\section{Balanced diffusion and elliptic reconstruction}
\label{nl17:coarea:section}

At a saddle, the balance condition \eqref{ge17ba:condition} cancels
the constant part of the diagonal terms but leaves a constant
off-diagonal term. To estimate it, we must integrate a mixed second
derivative along the level curves. For a general $L^q$ integrand,
the logarithmically long passage along a hyperbola can prevent the
coarea integral from belonging to $L^q(ds)$. We show that the mixed
derivative of a $W^{2,q}$ function has the cancellation needed to
avoid this loss. We then use the global condition $E_*\xi=0$.
Section~\ref{nl17:diffusion:section} completes the diffusion estimate
by treating the term in which the derivative falls on the coefficients.

Throughout this section the reference geometry $\Psi_*$ is fixed.
Write $K_e$ for coarea on one component and $K=\sum_e K_e$ on a whole
level. Let $I_v^{\rm sad}$ be fixed,
disjoint level intervals around its two saddle values. Each interval
contains just its designated critical value. Matrix coefficients in a Morse
chart always include its Dirichlet density.

\subsection{Cancellation for a mixed derivative}

\begin{lemma}[Mixed-Hessian coarea estimate]
\label{nl17:coarea:mixed}
Let $Q=(0,R)^2$ and define
\[
 K_Q h(s)=\int_{s/R}^{R}h(x,s/x)\,\frac{dx}{x},
 \qquad 0<s<R^2.
\]
For every $1<q<\infty$ and every $u\in W^{2,q}(Q)$,
\begin{equation}\label{nl17:coarea:mixed-estimate}
 \|K_Q(\partial_{xy}u)\|_{L^q(0,R^2)}
                  \le C_q\|\nabla^2u\|_{L^q(Q)}.
\end{equation}
The same estimate holds after reflection into the other quadrants
and, with a cutoff-dependent constant, with a fixed smooth cutoff
multiplying the mixed derivative near the saddle.
\end{lemma}

The cancellation can be seen by differentiating $u_y(x,s/x)$
along the longer arm. Integration by parts produces a difference
of diagonal traces, rather than an uncontrolled factor $1/\sqrt s$.
Appendix~\ref{app:mixed} gives the trace and Hardy estimates.

\begin{lemma}[A coefficient vanishing at the saddle]
\label{nl17:coarea:morrey}
If $|R(z)|\le M|z|^\vartheta$ on a fixed Morse patch $\mathcal U$, with
$\vartheta>0$, then for every $1<q<\infty$ and every $u\in W^{2,q}(\mathcal U)$,
\begin{equation}\label{nl17:coarea:morrey-estimate}
 \|K_M(R:\nabla^2u)\|_{L^q(ds)}
                     \le C_{q,\vartheta}M\|u\|_{W^{2,q}(\mathcal U)}.
\end{equation}
Here $K_M$ uses $dx/|x|$ on $xy=s$.
\end{lemma}
\begin{proof}
On the $x$ arm, $|z|\asymp|x|$, and
$\int|z|^{\vartheta q'}dx/|x|$ is uniformly bounded.
The same is true on the other arm. Weighted H\"older followed
by coarea proves the assertion.
\end{proof}

\subsection{The exact normal form and its coordinate terms}

Let $\mathbf C_0=A_*$ in physical reference coordinates and set $\delta\mathbf C=\mathbf C-\mathbf C_0$.
At a fixed saddle $v$, choose $X=\chi_{\rm M}(z)$ so that
$\Psi_*(\chi_{\rm M}(z))-\Psi_*(v)=xy$, and put $M=\mathrm D_z\chi_{\rm M}$ and
$J_M=|\det M|$. The local coarea variable is $s-\Psi_*(v)$;
we suppress this harmless translation in the local formulas. The two local Dirichlet densities are
\[
 \mathbf C_{0,M}=J_MM^{-1}\mathbf C_0M^{-T},\qquad
 \mathbf C_M=J_MM^{-1}(\mathbf C\circ\chi_{\rm M})M^{-T},\qquad (\delta\mathbf C)_M=\mathbf C_M-\mathbf C_{0,M}.
\]
They include the finite Morse-coordinate Jacobian. The balance
condition is exactly
\[
 \lambda:=\frac{(\delta\mathbf C)_M^{11}(0)}{\mathbf C_{0,M}^{11}(0)}
          =\frac{(\delta\mathbf C)_M^{22}(0)}{\mathbf C_{0,M}^{22}(0)}.
\]
Define
\begin{equation}\label{nl17:coarea:matrix-normal-form}
 b=(\delta\mathbf C)_M^{12}(0)-\lambda \mathbf C_{0,M}^{12}(0),\qquad
 E=\begin{pmatrix}0&1\\1&0\end{pmatrix},\qquad
 (\delta\mathbf C)_M(z)-\lambda \mathbf C_{0,M}(z)=bE+R(z).
\end{equation}
Then $R(0)=0$ and
\[
 |R(z)|\le C\|\delta\mathbf C\|_{C^{0,\vartheta}}|z|^\vartheta.
\]
In particular, balancing does not require full matrix
proportionality: the constant $b$ remains free.

There is a useful way to implement the fast cancellation without
introducing a false local compatibility condition. If
$\xi\in\mathcal V_*\cap W^{2,q}$, then
$K_e(D\xi)(s)=0$ for almost every $s\in I_e$. Therefore
\begin{equation}\label{nl17:coarea:global-cancellation}
 K_e[\delta\mathbf C:\nabla_X^2\xi]=K_e[(\delta\mathbf C-\lambda \mathbf C_0):\nabla_X^2\xi]
 \quad\text{for a.e. }s\in I_e\cap I_v^{\rm sad}.
\end{equation}
The scalar reference current is removed on the whole level before
any spatial cutoff is inserted. Indeed, the reference fast condition is
\[
 \int \nabla\xi\cdot A_*\nabla v=0\quad(v\in\mathcal I_*),
\]
so disintegration against invariant tests gives $K_e(D\xi)=0$ on
almost every complete regular component. Here $\int D\xi=0$ removes
the mean restriction on tests; central inversion gives equal integrals
on the two middle components, so vanishing of their sum suffices. In contrast,
$K_e(\rho D\xi)$ need not vanish: flux can enter and leave the cutoff
region. Formula~\eqref{nl17:coarea:global-cancellation} retains the
regular complementary current, which is the last term of
\eqref{nl17:coarea:normal-form}. This is why imposing a local
zero-current condition would change the operator being estimated.

Summing over components gives the identical formula with $K$;
we use this version below.
Choose $\rho$ equal to one near the saddle, supported in its Morse
patch, and write $u=\xi\circ\chi_{\rm M}$. The chain rule in
\eqref{nl17:coarea:global-cancellation} gives the exact identity
\begin{align}
 K[\delta\mathbf C:\nabla_X^2\xi]
 ={}&2bK_M(\rho u_{xy})+K_M(\rho R:\nabla_z^2u)
                 +K_M(\rho B_{\delta\mathbf C}\cdot\nabla_zu)\notag\\
 &+K\big[(1-\rho)(\delta\mathbf C-\lambda \mathbf C_0):\nabla_X^2\xi\big].
                                               \label{nl17:coarea:normal-form}
\end{align}
The cutoff in the last term is read in physical coordinates. The
fixed coordinate connection is
\begin{equation}\label{nl17:coarea:connection}
 (B_{\delta\mathbf C})_a
 =J_M\sum_{i,j}(\delta\mathbf C-\lambda \mathbf C_0)_{ij}(\chi_{\rm M}(z))
       \left[\partial_{X_j}\big((\mathrm D\chi_{\rm M}^{-1})_{ai}\big)
                                                    \right](\chi_{\rm M}(z)).
\end{equation}
Consequently $\|B_{\delta\mathbf C}\|_\infty\le C\|\delta\mathbf C\|_\infty$. Formula
\eqref{nl17:coarea:connection} contains only derivatives of the fixed
coordinate change. If divergence covariance is used instead, the
terms differentiating $\mathbf C$ cancel between the transformed principal
part and its divergence correction, leaving this same expression.
This accounts for the density and first-order terms in the normal form.

\begin{theorem}[Balanced current and two-metric estimates]
\label{nl17:coarea:current}
Fix $\vartheta>0$ compatible with the regularity of the reference
Morse charts. For every balanced $\mathbf C\in C^{0,\vartheta}$ and every
$\xi\in\mathcal V_*\cap W^{2,q}$, $1<q<\infty$,
\begin{equation}\label{nl17:coarea:current-estimate}
 \left(\sum_v\|K[(\mathbf C-\mathbf C_0):\nabla^2\xi]\|_{L^q(I_v^{\rm sad})}^q\right)^{1/q}
 \le C_{q,\vartheta}\|\mathbf C-\mathbf C_0\|_{C^{0,\vartheta}}
                                            \|\xi\|_{W^{2,q}}.
\end{equation}
If $\mathbf C_1,\mathbf C_2$ are both balanced and $\xi_1,\xi_2$ are both
exactly fast, then, with $\mathcal J_B\xi=K[B:\nabla^2\xi]$,
\begin{align}
 \|\mathcal J_{\mathbf C_1-\mathbf C_0}\xi_1-
                      \mathcal J_{\mathbf C_2-\mathbf C_0}\xi_2\|_{L^q(I_v^{\rm sad})}
 \le C_{q,\vartheta}\big(&
   \|\mathbf C_1-\mathbf C_0\|_{C^{0,\vartheta}}
                           \|\xi_1-\xi_2\|_{W^{2,q}}\notag\\
 &+\|\mathbf C_1-\mathbf C_2\|_{C^{0,\vartheta}}
                                      \|\xi_2\|_{W^{2,q}}\big).
                                               \label{nl17:coarea:two-metric}
\end{align}
In particular the $H^2\to L^2$ estimates hold with
coefficient norm $C^{0,\vartheta}$, or with the stronger norm
$W^{1,p}$ when $p>2$ and $\vartheta=1-2/p$.
\end{theorem}

\begin{proof}
Apply Lemma~\ref{nl17:coarea:mixed} to the first term of
\eqref{nl17:coarea:normal-form}, using $\rho u$ and estimating its cutoff
commutators on a regular part of the levels. Lemma~\ref{nl17:coarea:morrey}
controls the second term. For the third, choose $r>q$ for which
$W^{2,q}\hookrightarrow W^{1,r}$. Such an $r$ exists in two
dimensions for every $q>1$. The logarithmic period has all finite
moments, so coarea and H\"older give
\[
                \|Kh\|_{L^q(ds)}\le C_{q,r}\|h\|_{L^r},
                    \qquad r>q.
\]
This bounds the third term by
$C\|\delta\mathbf C\|_\infty\|\xi\|_{W^{2,q}}$. The final term lies on
a compact regular portion of the levels and is bounded by ordinary
coarea. Repeat at the other saddle. The fixed coefficient $\mathbf C_{0,M}$ and
all coordinate changes are absorbed into the constant.

The balance relation at each fixed vertex is affine linear in $\mathbf C$.
Thus $\mathbf C_1-\mathbf C_2$ satisfies the corresponding homogeneous relation.
Apply the same proof to
\[
 \mathcal J_{\mathbf C_1-\mathbf C_0}(\xi_1-\xi_2)
                         +\mathcal J_{\mathbf C_1-\mathbf C_2}\xi_2.
\]
This proves \eqref{nl17:coarea:two-metric}. Finally, Morrey's inequality
bounds $C^{0,1-2/p}$ by $W^{1,p}$ on the fixed smooth domains.
\end{proof}

To apply this estimate to diffusion, we must also bound the
second term in
\begin{equation}\label{rev19:divergence-decomposition}
 \operatorname{div}(\mathbf C\nabla\xi)
 =\mathbf C:\nabla^2\xi
               +(\operatorname{div}\mathbf C)\cdot\nabla\xi .
\end{equation}
When $\mathbf C\in W^{1,p}$ the case $q=p$ needs special care:
an $L^p$ product alone cannot absorb the logarithmic period.
The next subsection uses the vanishing of the gradient at the saddle
to obtain precisely this endpoint.

\subsection{A single flux estimate for projection and diffusion}
\label{nl17:diffusion:section}

We prove the projection estimates on the energy domain $H^2$ and
on the stronger domain $W^{2,p}$ in a single argument. There are two
useful simplifications. First, central evenness allows us to work on
the whole level interval, so that transmission at a saddle becomes
continuity of a one-dimensional flux. Second, dividing only by the
\emph{fixed} conductance $p_*=p_{\mathbf C_0}$ reduces all metric
derivatives to a Neumann series.
Recall that $p_*=\sum_e P_e$ includes all components of a level of $\Psi_*$.

Fix $p>2$, $2\le q\le p$, and set
\[
 \mathcal V^{2,q}=\mathcal V_*\cap W^{2,q},\qquad
 \mathcal I^{2,q}=\mathcal I_*\cap W^{2,q}
\]
with the usual $W^{2,q}$ norm and the same central symmetry and zero
mean as before. Coefficient perturbations $B\in W^{1,p}$ are symmetric,
centrally equivariant and satisfy the homogeneous vertex balance
of Section~\ref{nl17:coarea:section}. For any such matrix use the
following summed currents, with ordinary area and arc length:
\begin{align*}
 K w(s)&=\int_{\{\Psi_*=s\}}w\,\frac{d\ell}{|\nabla\Psi_*|},
 &Q_b(s)&=\int_{\{\Psi_*<s\}} b\,dX,\\
 n_{B,z}&=K(\nabla z\cdot B\nabla\Psi_*),
 &p_B&=n_{B,\Psi_*}.
\end{align*}
Write $\mathcal E_{\mathbf C}$ for the Dirichlet projection onto
$\mathcal I_*$ with metric $\mathbf C$, defined by
$\int\mathbf C\nabla(\xi-\mathcal E_{\mathbf C}\xi)\cdot\nabla v=0$
for $v\in\mathcal I_*$ and zero reference mean.

\subsubsection{Three primitives with a fixed denominator}

\begin{proposition}[Reference flux estimate]
\label{nl17:diffusion:projection}
Let $\xi\in\mathcal V^{2,q}$, $e=e(\Psi_*)\in\mathcal I^{2,q}$, and
let $b$ be a centrally even density of integral zero in $L^P$, $q<P\le\infty$.
The graph laws
\begin{equation}\label{nl17:chart:GM}
 p_*(G_B\xi)'=n_{B,\xi},\qquad
 p_*(M_B e)'=p_B e',\qquad
 p_* V_b'=-Q_b
\end{equation}
define unique continuous, mean-zero invariant functions in
$\mathcal I^{2,q}$. They satisfy
\begin{equation}\label{nl17:chart:GMbound}
 \begin{aligned}
 \|G_B\xi\|_{W^{2,q}}+\|M_B e\|_{W^{2,q}}
   &\le C\|B\|_{W^{1,p}}(\|\xi\|_{W^{2,q}}+\|e\|_{W^{2,q}}),\\
 \|V_b\|_{W^{2,q}}&\le C_{q,P}\|b\|_P .
 \end{aligned}
\end{equation}
\end{proposition}

\begin{proof}
We show that each numerator $N$ in \eqref{nl17:chart:GM} belongs
to $W^{1,q}(ds)$ on the \emph{entire} level interval, vanishes at
both endpoints and has norm bounded by the corresponding right side
of \eqref{nl17:chart:GMbound}.

\emph{The flux as a sublevel integral.}
For $z\in W^{2,q}$ the product estimate
\[
 \|\operatorname{div}(B\nabla z)\|_q
 \le C\|B\|_{W^{1,p}}\|z\|_{W^{2,q}}
\]
follows from Sobolev embedding (for $q=2$ take
$\nabla z\in L^{2p/(p-2)}$). By the divergence theorem and coarea,
\[
 n_{B,z}(s)=\int_{\{\Psi_*<s\}}\operatorname{div}(B\nabla z),
 \qquad n_{B,z}'=K\operatorname{div}(B\nabla z).
\]
These formulas hold first for almost every regular $s$, by smooth
approximation, and the integral gives an absolutely continuous
representative across all critical values. It vanishes at both
endpoints. This applies to $n_{B,\xi}$, to $n_{B,e}=p_B e'$ and to
$n_{B,\Psi_*}=p_B$. The same assertions hold for $Q_b$ with
$Q_b'=Kb$. By coarea and H\"older,
$\|Kb\|_{L^q(ds)}\le C_{q,P}\|b\|_P$ for $q<P\le\infty$,
because $K1$ has all finite moments. This gives the bound for $Q_b$. For the other currents only saddle
intervals remain: elsewhere the period is bounded.

\emph{Fast and invariant inputs near a saddle.}
For $z=\xi$, the principal term in
\eqref{rev19:divergence-decomposition} is covered by
Theorem~\ref{nl17:coarea:current}. For $q=2$ the other term
$(\operatorname{div}B)\cdot\nabla z$ lies in some $L^r$, $r>2$,
since $\nabla z$ lies in every finite $L^a$. Hence its coarea
integral lies in $L^2(ds)$. For $2<q\le p$, each saddle $v$ is
fixed by central inversion, so $\nabla z(v)=0$ and
\[
 |\nabla z(X)|\le C\|z\|_{W^{2,q}}|X-v|^{1-2/q}.
\]
On the two arms $K$ integrates any positive power of $|X-v|$
uniformly. H\"older on the level with exponents $q,q'$ and then
coarea therefore give, even for $q=p$,
\[
 \|K[(\operatorname{div}B)\cdot\nabla z]\|_{L^q(ds)}
 \le C\|B\|_{W^{1,p}}\|z\|_{W^{2,q}}.
\]
This argument for $z=\Psi_*$ and the bounded reference Hessian
give $\|p_B\|_{W^{1,p}(ds)}\le C\|B\|_{W^{1,p}}$.

For $z=e(\Psi_*)$, take a regular flow box straddling the saddle
level, away from the saddle point. In coordinates $(s,t)$ with
$s=\Psi_*$ the function is independent of $t$: the middle components
have equal values by central evenness. Restricting to a rectangle
and integrating in $t$ bounds the one-dimensional $W^{2,q}$ norm
of $e(s)$ on a smaller interval by $C\|e(\Psi_*)\|_{W^{2,q}}$.
Thus $e'$ is bounded there and $(p_B e')'=p_B'e'+p_B e''$ has
the required $L^q(ds)$ bound.

\smallskip\noindent\textit{Transmission through critical levels.}
Let $h'=N/p_*$. On interior compact intervals $p_*>0$ and
$h'\in W^{1,q}$, including across each saddle value. Both numerator
and denominator on either middle edge are half their summed values
(by symmetry, with the equal split of the cumulative forcing current).
Consequently this single primitive has the correct edge slopes, with
no period around the cycle. On such intervals
\[
 \nabla^2[h(\Psi_*)]
 =h''(\Psi_*)\nabla\Psi_*\otimes\nabla\Psi_*+h'(\Psi_*)\nabla^2\Psi_* .
\]
Indeed, approximate $h$ in one-dimensional $W^{2,q}$: the first
term converges in $L^q$ since $K(|\nabla\Psi_*|^{2q})$ is bounded,
and the slopes converge uniformly. This proves the distributional
identity through the separatrices.

Near a center write $t$ for distance in level to the endpoint.
Here $p_*\asymp t$, $|p_*'|\le C$, $|\nabla\Psi_*|^2\le Ct$
and $K1$ is bounded. Hardy's inequality gives
\[
 \|h'\|_q+\|t h''\|_q
 \le C(\|N/t\|_q+\|N'\|_q)\le C_q\|N'\|_q
\]
in the level variable. Hence $h$ has a continuous endpoint value,
and the same Hessian formula is integrable to power $q$.
For $w=h(\Psi_*)$ or its gradient, we use a spatial cutoff of
radius $\epsilon$ around the center. The resulting error in the weak
derivative identity is bounded by
$C\epsilon^{1-2/q}\|w\|_{L^q(B_{2\epsilon})}=o(1)$. This proves
the global estimates after fixing the mean.
\end{proof}

\begin{corollary}[Analytic projection and selected law]
\label{nl17:chart:projection}
Write $\mathbf C=\mathbf C_0+B$ with $\|B\|_{W^{1,p}}$ small.
On $\mathcal V^{2,q}$ the Dirichlet projection is
\begin{equation}\label{nl17:chart:Neumann}
 \mathcal E_{\mathbf C}\xi=(I+M_B)^{-1}G_B\xi.
\end{equation}
It is analytic in $B$ in operator norm, with
\begin{align}
 \|\mathcal E_{\mathbf C}\xi\|_{W^{2,q}}
 &\le C\|B\|_{W^{1,p}}\|\xi\|_{W^{2,q}},\label{nl17:diffusion:Evalue}\\
 \|(\mathcal E_{\mathbf C_1}-\mathcal E_{\mathbf C_2})\xi\|_{W^{2,q}}
 &\le C\|\mathbf C_1-\mathbf C_2\|_{W^{1,p}}\|\xi\|_{W^{2,q}}.
 \label{nl17:diffusion:Edifference}
\end{align}
For a forcing density $b$ as above the selected material law is
\begin{equation}\label{nl17:chart:selected-material}
 U^\flat=(I+M_B)^{-1}V_b+c,\qquad \int jU^\flat=0.
\end{equation}
It is analytic into $W^{2,q}$ in $(B,b,j)$ for continuous positive $j$.
In the geometric application $b=j\cos\Phi_2$.
\end{corollary}
\begin{proof}
Exact fastness gives $n_{\mathbf C_0,\xi}=0$: test against
arbitrary functions of $\Psi_*$, subtracting their means. Thus the
two flux equations are $(p_*+p_B)e'=n_{B,\xi}$ and
$(p_*+p_B){U^\flat}'=-Q_b$. The Neumann series on
$\mathcal I^{2,q}$ converges by \eqref{nl17:chart:GMbound}, and
\eqref{nl17:chart:GM} identifies its sums by these equations and the
mean constraints. Indeed, integrating the two flux identities against the
level derivative of an invariant test $v$ gives respectively the
Dirichlet projection and
\[
 \int\mathbf C\nabla U^\flat\cdot\nabla v=\int b v .
\]
In the latter formula one integrates $-Q_b v'$ by parts, first for
tests constant near critical levels, then by density. For
$b=j\cos\Phi_2$, changing variables gives precisely the selected
invariant law in the physical geometry. The scalar normalization is
analytic because $\int j>0$.
\end{proof}

\begin{corollary}[Recovering the reference fast coordinate]
\label{bal:reverse}
For the same coefficients the map $I-\mathcal E_{\mathbf C}$ is
an isomorphism from $\mathcal V^{2,q}$ onto the centrally even,
mean-zero $W^{2,q}$ functions $w$ with $\mathcal E_{\mathbf C}w=0$.
Its inverse is $I-\mathcal E_{\mathbf C_0}$, and
\begin{equation}\label{bal:reverse-est}
 \|\mathcal E_{\mathbf C_0} w\|_{W^{2,q}}
 \le C\|B\|_{W^{1,p}}\|w\|_{W^{2,q}}.
\end{equation}
\end{corollary}
\begin{proof}
The two projections have the same invariant range in $H^1$, so the
inverse identity is algebraic. To prove the regularity, write
$n_0=n_{\mathbf C_0,w}$. Since $n_{\mathbf C,w}=0$, we have
$n_0=-n_{B,w}$. The estimate for its derivative on each saddle
interval requires care because $w$ need not be reference fast.
With $\lambda$ as defined immediately before~\eqref{nl17:coarea:matrix-normal-form},
\[
 (1+\lambda)n_0'
 =-K\big[(B-\lambda\mathbf C_0):\nabla^2w+
                (\operatorname{div}B)\cdot\nabla w\big].
\]
Here $1+\lambda$ stays away from zero. The principal coefficient
already has zero diagonal at the vertex in Morse coordinates, so the
proof following \eqref{nl17:coarea:global-cancellation} applies
directly. The first-order term and the remaining level intervals
are covered by the argument of Proposition~\ref{nl17:diffusion:projection}.
Thus $\|n_0'\|_{L^q(ds)}\le C\|B\|_{W^{1,p}}\|w\|_{W^{2,q}}$.
Integrating the slope $n_0/p_*$ as in that proposition proves
\eqref{bal:reverse-est}. This argument gives no bound for either
projection on arbitrary $W^{2,q}$ data.
\end{proof}

\subsubsection{Separating the geometry source from the fast diffusion}

For $\psi=\Psi_*+r$ use the balanced conjugacy
$\psi\circ\Phi=\kappa(\Psi_*)$, with
\[
 j=\det \mathrm D\Phi,\qquad
 \mathbf C=j(\mathrm D\Phi)^{-1}A_*(\mathrm D\Phi)^{-T},\qquad
 d=1/\kappa'(\Psi_*),\qquad b=j\cos\Phi_2 .
\]
Use this density in \eqref{nl17:chart:selected-material}. Recall that $U(\psi)=E_\psi\cos y$, so $U^\flat=U(\psi)\circ\Phi$ for this choice of $b$. Assign the
material vorticity $\omega^\flat=U^\flat+
(I-\mathcal E_{\mathbf C})\xi+c_\xi$, where $\int j\omega^\flat=0$.
On the selection constraint $\omega^\flat=(D\psi)\circ\Phi$.
By change of variables the density $jd$ times the pullback of
$D(D\psi)+\cos y$ equals
$d[\operatorname{div}(\mathbf C\nabla\omega^\flat)+b]$.
We extend the diffusion term in \eqref{ge17ph:reduced} to
independent $r$ and $\xi$ by setting
\begin{equation}\label{nl17:diffusion:affine}
 \mathcal H(r,\xi)=H_0(r)+A(r)\xi,
 \qquad
 A(r)\xi=d\operatorname{div}
                 \bigl(\mathbf C\nabla(I-\mathcal E_{\mathbf C})\xi\bigr),
\end{equation}
where
\begin{equation}\label{nl17:diffusion:H0}
 H_0(r)=d\big[\operatorname{div}(\mathbf C\nabla U^\flat)+b\big].
\end{equation}
Both $H_0(r)$ and $A(r)\xi$ annihilate the reference invariants:
integrate against any such test, absorbing the invariant multiplier
$d$ into the test, and use the two variational identities above.
The same argument with constant test gives zero mean. In particular
compatibility does not require solving the selection constraint.
\begin{theorem}[Bounded and locally Lipschitz balanced diffusion]
\label{nl17:diffusion:diffusion}\label{nl17:chart:source}
For $r$ in a sufficiently small $W^{3,p}$ ball and $2\le q\le p$,
\begin{equation}\label{final20:chart:A-C1}
 r\longmapsto\big(H_0(r),A(r)\big)
 \in L^p\times\mathcal L(\mathcal V^{2,q},L^q)
 \quad\text{is }C^1.
\end{equation}
At the base $H_0(0)=g_*$ and $A(0)\xi=D\xi$ on fast data.
For any two perturbations $r^{(1)},r^{(2)}$ in this ball,
\begin{align}
 \|H_0(r^{(1)})-H_0(r^{(2)})\|_p
       &\le C\|r^{(1)}-r^{(2)}\|_{W^{3,p}},\label{nl17:diffusion:H0diff}\\
 \|(A(r^{(1)})-A(r^{(2)}))\xi\|_q
       &\le C\|r^{(1)}-r^{(2)}\|_{W^{3,p}}\|\xi\|_{W^{2,q}}.
       \label{final20:chart:A-difference}
\end{align}
For $\xi\in\mathcal V_*$ the same divergence formula also gives
\begin{equation}\label{nl17:diffusion:weak}
 \|(A(r^{(1)})-A(r^{(2)}))\xi\|_{H^{-1}}
       \le C\|r^{(1)}-r^{(2)}\|_{W^{3,p}}\|\xi\|_{H^1}.
\end{equation}
The full map $\mathcal H$ is continuously differentiable from
$W^{3,p}\times\mathcal V^{2,q}$ to $L^q$ in this neighborhood.
\end{theorem}

\begin{proof}
Theorem~\ref{ge17ge:global} gives a continuously differentiable
map from $r\in W^{3,p}$ into $\mathbf C\in W^{1,p}$ and $d\in L^\infty$.
Combine this with Corollary~\ref{nl17:chart:projection}, the divergence
product bound above, and the exact formula
\eqref{nl17:diffusion:affine}. This proves the assertions about $A(r)$
in \eqref{final20:chart:A-C1} and \eqref{final20:chart:A-difference}.

For the weaker source norm, the Dirichlet projection identity gives
\[
 \|(\mathcal E_{\mathbf C_1}-\mathcal E_{\mathbf C_2})\xi\|_{H^1}
               \le C\|\mathbf C_1-\mathbf C_2\|_\infty\|\xi\|_{H^1}.
\]
The scalar $d=1/\kappa'(\Psi_*)$ depends on the finite critical-value
parameters through the fixed smooth level interpolation. Consequently
$r\mapsto d$ is locally Lipschitz into $W^{1,\infty}$.
Multiplication by $d$ is bounded on $H^{-1}$, and divergence maps
$L^2$ vector fields to $H^{-1}$. Subtracting the two expressions for
$A(r)\xi$ in \eqref{nl17:diffusion:affine} therefore proves
\eqref{nl17:diffusion:weak}.

Finally, $b=j\cos\Phi_2$ and $j$ are $C^1$ functions of $r$
with values in $C^0$. A change of variables gives $\int b=0$. Thus
\eqref{nl17:chart:selected-material} and \eqref{nl17:diffusion:H0}
even give continuous differentiability of $H_0$ into $L^p$. At the
base the projection vanishes on fast data and $U^\flat=\Omega_*$.
The assertions follow by subtraction in \eqref{nl17:diffusion:affine}.
\end{proof}

\subsection{Reconstructing the physical streamfunction}
\label{nl17:chart:section}

The graph calculation gives the vorticity in material coordinates.
To recover the streamfunction, we return to physical coordinates.
Differentiating this change of variables with respect to the geometry
requires one spatial derivative of the vorticity. We therefore take
$\xi\in\mathcal V^{2,p}$, $p>2$, and measure differences between
fast variables in $W^{1,p}$.

The balanced transport is continuously differentiable
$W^{3,p}\to W^{2,p}$, as is its induced metric map into
$W^{1,p}$. Composition by its inverse is continuous on
$W^{2,p}$ and continuously differentiable into $W^{1,p}$
when the input and the diffeomorphism both have $W^{2,p}$
regularity. To see the derivative loss explicitly, if
$\mathsf R_\Phi v=v\circ\Phi^{-1}$, then
\[
 \mathrm D(\mathsf R_\Phi v)[\dot\Phi,\dot v]
   =\dot v\circ\Phi^{-1}
      -(\dot\Phi\circ\Phi^{-1})\cdot
                                \nabla(v\circ\Phi^{-1}).
\]
Recall that the map on mean-zero functions is $\mathsf P_\psi=\Pi_0\mathsf R_\Phi$ for $\Phi=\Phi_\psi^{\rm bal}$.
Both terms lie in $W^{1,p}$; the second uses the available
second derivatives of $v$ and the embedding
$W^{2,p}\hookrightarrow W^{1,\infty}$. Approximation by smooth
functions gives continuity of composition at fixed input in $W^{2,p}$.
For the varying input in the first term one needs operator-norm
continuity into $W^{1,p}$. Integrating the second term along a
segment between nearby diffeomorphisms $\Phi^{(1)}$ and $\Phi^{(2)}$ gives
\[
 \|(\mathsf R_{\Phi^{(1)}}-\mathsf R_{\Phi^{(2)}})v\|_{W^{1,p}}
 \le C\|\Phi^{(1)}-\Phi^{(2)}\|_{W^{2,p}}\|v\|_{W^{2,p}},
\]
first for smooth data and then by density. This proves continuity
of the displayed derivative in operator norm; the same segment
identity gives Fr\'echet differentiability. The scalar mean
correction respects these estimates.

It follows from Corollary~\ref{nl17:chart:projection} and
\eqref{nl17:chart:selected-material} that the exact selection map
\begin{equation}\label{nl17:chart:G}
 \mathcal G(r,\xi)=D(\Psi_*+r)-U(\Psi_*+r)
                         -W_{\Psi_*+r}^{\rm bal}\xi
\end{equation}
is $C^1$ from a neighborhood in
$W^{3,p}\times\mathcal V^{2,p}$ into mean-zero centrally even
$W^{1,p}$. In particular,
\begin{equation}\label{nl17:chart:mixed-derivative}
 \|\mathrm D_r(W_{\Psi_*+r}^{\rm bal}\xi)[h]\|_{W^{1,p}}
                  \le C\|h\|_{W^{3,p}}\|\xi\|_{W^{2,p}}.
\end{equation}

\begin{theorem}[Selected reconstruction on a $W^{2,p}$ fast ball]
\label{nl17:chart:chart}
There are radii $\epsilon_p>0$ and $r_*>0$ and a unique local $C^1$ map
\[
 \xi\longmapsto r(\xi)\in W^{3,p},\qquad
 \xi\in\mathcal V^{2,p},\quad\|\xi\|_{W^{2,p}}<\epsilon_p,
\]
with $r(0)=0$ and $\|r(\xi)\|_{W^{3,p}}<r_*$. For every
mean-zero centrally even $r\in W^{3,p}$ with
$\|r\|_{W^{3,p}}<r_*$ and every $\xi$ in the displayed fast ball,
\[
           \mathcal G(r,\xi)=0\quad\Longleftrightarrow\quad r=r(\xi).
\]
Thus for each such $\xi$, the reconstructed perturbation $r(\xi)$
is unique in the fixed $W^{3,p}_{\rm ce,0}$ ball of radius $r_*$.
Moreover, for directions $\eta\in\mathcal V^{2,p}$,
\begin{align}
 \|\mathrm D r(\xi)[\eta]\|_{W^{3,p}}
      &\le C\|\eta\|_{W^{1,p}},\label{nl17:chart:chart-derivative}\\
 \|r(\xi)\|_{W^{3,p}}
      &\le C\|\xi\|_{W^{1,p}},\label{nl17:chart:chart-value}\\
 \|r(\xi_1)-r(\xi_2)\|_{W^{3,p}}
      &\le C\|\xi_1-\xi_2\|_{W^{1,p}}.
                                                  \label{nl17:chart:chart-difference}
\end{align}
In the last estimate both data belong to this same small
$W^{2,p}$ ball. At zero $\mathrm D r(0)=D^{-1}B_1^{-1}$ on $\mathcal V^{2,p}$.
\end{theorem}

\begin{proof}
At the reference geometry $W_{\Psi_*}^{\rm bal}\eta=\eta$.
By Lemma~\ref{li17:selected-tangent} the geometry derivative is
the isomorphism
\[
 \mathrm D_r\mathcal G(0,0)=B_1D:
                  W^{3,p}_{\rm ce,0}\longrightarrow W^{1,p}_{\rm ce,0}.
\]
Apply the implicit-function theorem to the $C^1$ map
\eqref{nl17:chart:G}. Choose its product neighborhoods to contain
the balls with radii $\epsilon_p$ and $r_*$, and shrink the fast
ball so that the resulting $r(\xi)$ stays in the geometry ball.
The implicit-function theorem gives the stated equivalence on
this product. Decrease both neighborhoods so that
$\mathrm D_r\mathcal G$ stays invertible with uniformly bounded inverse.
The mixed bound \eqref{nl17:chart:mixed-derivative} shows explicitly why
smallness in $W^{2,p}$ suffices for this step.

Differentiating the selection equation gives
\[
 \mathrm D r(\xi)[\eta]
 =\big[\mathrm D_r\mathcal G(r(\xi),\xi)\big]^{-1}
                         W_{\Psi_*+r(\xi)}^{\rm bal}\eta.
\]
The projection and pullback estimate \eqref{ge17ch:fast-bound}
bounds the final factor by $C\|\eta\|_{W^{1,p}}$. This proves
\eqref{nl17:chart:chart-derivative}. Integrate it along the segment from
zero to $\xi$, or between $\xi_1$ and $\xi_2$, inside a
smaller convex $W^{2,p}$ ball, to obtain the other two bounds.
The formula at zero follows from the two base identities.
\end{proof}

\section{Viscous realization and the local count}
\label{nl17:entry:section}
We first solve the scalar equation on the fixed space $\mathcal V_*$.
The estimate for the selected source determines the radius of the
ball on which we iterate. The estimate for general compatible sources
controls differences between iterates. We then show that every nearby
viscous solution enters this ball, which proves uniqueness in a
neighborhood independent of viscosity.
\subsection{The compatible scalar inverse}

The selection chart has reduced the transport term to $T\xi$.
The principal diffusion at the origin is $D\xi$. We invert just
these two terms, retaining all dependence on the geometry in the
source. In particular we do not need to differentiate a viscous
residual with respect to a moving foliation.

For a compatible, centrally even $h\in L^2$ write
\begin{equation}\label{nl17:entry:material}
 u=\mathcal S_\nu h,\qquad (T+\nu D)u=\nu h,\qquad \int u=0,
 \qquad w_\nu^0=-\mathcal S_\nu g_* .
\end{equation}
Here the sign in
$w_\nu^0$ compensates the residual of the Euler state.

\begin{theorem}[Two energy estimates and a sharp response]
\label{nl17:inverse:inverse}
For $0<\nu\le1$, \eqref{nl17:entry:material} has a unique solution
$u\in\mathcal V_*\cap H^2$. If also $h\in L^p$ with $2<p<\infty$,
\begin{equation}\label{nl17:inverse:main}
 \|u\|_{H^1}+\sqrt\nu\,\|u\|_{H^2}
       \le C_p\sqrt\nu\,\|h\|_p .
\end{equation}
For each \emph{fixed} $h\in L^p$ the left side is $o(\sqrt\nu)$.
For the selected source, as $\nu\downarrow0$,
\begin{equation}\label{nl17:entry:original-H2}
 \|w_\nu^0\|_{H^1}\asymp\nu^{3/4},\qquad
 \|w_\nu^0\|_{H^2}\asymp\nu^{1/4}.
\end{equation}
\end{theorem}

\begin{proof}
On mean-zero $H^1$, the form of $-T-\nu D$ is coercive with constant
$c\nu$ by skew symmetry and Poincar\'e's inequality. Lax--Milgram
gives a unique $u$ there; symmetry follows by uniqueness. Testing
against $v\in\mathcal I_*$ gives $\mathfrak a_0(u,v)=0$ by
compatibility, so $u\in\mathcal V_*$. Since $Tu\in L^2$, the
equation gives $u\in H^2$. If $h\in L^p$ then $Tu\in L^p$ as well,
and elliptic regularity gives $u\in W^{2,p}$ at each fixed $\nu$.

\smallskip\noindent
\emph{One derivative by smoothing a primitive.}
Now take $h\in L^p$, $p>2$. By Lemma~\ref{li17:primitive},
the canonical primitive $Z_h$ is centrally even, satisfies $TZ_h=h$ and obeys
\begin{equation}\label{nl17:inverse:Y0}
 \|Z_h\|_2+\|h\|_2\le C_p\|h\|_p\qquad(p>2).
\end{equation}
Fix an even, nonnegative $\rho\in C_c^\infty(B_1(0))$ of integral one.
Set $\rho_\epsilon(y)=\epsilon^{-2}\rho(y/\epsilon)$ and
$\mathsf J_\epsilon u(x)=\int_{\R^2}\rho_\epsilon(y)u(x-y)\,dy$
using periodic extension. Write $\omega_2(f,\epsilon)=
\sup_{|y|\le\epsilon}\|f(\cdot-y)-f\|_2$. The estimates we need are
\begin{align}
 \|\nabla\mathsf J_\epsilon Z_h\|_2
 &\le C\epsilon^{-1}\omega_2(Z_h,\epsilon),
                                      \label{li17:smooth-primitive}\\
 \|h-T\mathsf J_\epsilon Z_h\|_{H^{-1}}
 &\le C\epsilon\big[\omega_2(h,\epsilon)+\omega_2(Z_h,\epsilon)
                       +\epsilon\|Z_h\|_2\big].\label{li17:smooth-error}
\end{align}
The derivative of the kernel $\rho_\epsilon$ has zero integral,
giving the first bound. By evenness, with $\tau_y$ denoting translation,
\[
 \langle h-\mathsf J_\epsilon h,v\rangle
 =\tfrac12\int\rho_\epsilon(y)
       \langle h-\tau_yh,v-\tau_yv\rangle\,dy.
\]
This is bounded by $C\epsilon\omega_2(h,\epsilon)\|\nabla v\|_2$.
Writing $T=b_*\cdot\nabla$ with $\operatorname{div}b_*=0$ gives
\[
 [T,\mathsf J_\epsilon]Z_h
 =\operatorname{div}\int\rho_\epsilon(y)
           [b_*(x)-b_*(x-y)]Z_h(x-y)\,dy .
\]
The term $\nabla b_*(x)yZ_h(x)$ integrates to zero. Since $b_*\in C^2$,
the remaining vector field has $L^2$ norm at most
$C\epsilon\omega_2(Z_h,\epsilon)+C\epsilon^2\|Z_h\|_2$.
This proves \eqref{li17:smooth-error}.

Put $v_\epsilon=\Pi_0\mathsf J_\epsilon Z_h$, where $\Pi_0$
removes constants. Its $H^1$ norm is controlled by
\eqref{li17:smooth-primitive} and $Tv_\epsilon=T\mathsf J_\epsilon Z_h$.
The equation for $u-\nu v_\epsilon$ and coercivity yield
\[
 \|u-\nu v_\epsilon\|_{H^1}
 \le C\big(\|h-T\mathsf J_\epsilon Z_h\|_{H^{-1}}
                       +\nu\|v_\epsilon\|_{H^1}\big).
\]
Choosing $\epsilon=\sqrt\nu$ gives
\begin{equation}\label{li17:modulus-inverse}
 \|u\|_{H^1}\le C\epsilon\big[\omega_2(Z_h,\epsilon)
                   +\omega_2(h,\epsilon)+\epsilon\|Z_h\|_2\big].
\end{equation}
Now use \eqref{nl17:inverse:Y0}, continuity of translations for fixed
data, and Theorem~\ref{li17:source-modulus} for $h=-g_*$.

\smallskip\noindent
\emph{A second derivative by energy.}
Pair \eqref{nl17:entry:material} with $Du$. Integrating by parts,
the term with $T\nabla u$ vanishes and the remaining term involves
only $\nabla b_*$ and two first derivatives of $u$. Hence
\begin{equation}\label{nl17:entry:energy}
 \|Du\|_2^2\le |\langle h,Du\rangle|+C\nu^{-1}\|u\|_{H^1}^2 .
\end{equation}
Applying Cauchy--Schwarz proves \eqref{nl17:inverse:main}.
For fixed data split $h=(h-\mathsf J_\epsilon h)+\mathsf J_\epsilon h$
and integrate the second term by parts once. This gives
\[
 |\langle h,Du\rangle|\le C\omega_2(h,\epsilon)
                  \big(\|Du\|_2+\epsilon^{-1}\|u\|_{H^1}\big).
\]
Thus $\|Du\|_2=o(1)$ for fixed data and
$\|Dw_\nu^0\|_2=O(\epsilon^{1/2})$ for the selected source.
Elliptic norm equivalence gives the asserted upper bounds.

\smallskip\noindent
\emph{Both lower bounds from one arc.}
Test the equation for $w_\nu^0$ against the function
$\phi_\epsilon$ of Lemma~\ref{li17:arc-test}. Moving transport to
the test function gives, for $k=1,2$,
\[
 c\nu\le \|w_\nu^0\|_{H^k}
      \big(\|T\phi_\epsilon\|_{H^{-k}}
                +C\nu\|\phi_\epsilon\|_{H^{2-k}}\big)
      \le C\epsilon^{k-1/2}\|w_\nu^0\|_{H^k}.
\]
Here the two vanishing moments of the transverse profile are used
when $k=2$. This proves \eqref{nl17:entry:original-H2}.
\end{proof}

\subsection{A gain for the selected source}
\label{nl17:inverse:section}

Reconstruction requires $\xi\in W^{2,p}$ for some $p>2$.
To obtain this regularity, we estimate the transport term before
applying elliptic regularity. We already have an $L^2$ bound for
$\nu^{-1}Tu=h-Du$. For the selected source, we obtain a sharper
estimate by removing the smooth part of $h$ and differentiating
once along the flow.

\begin{corollary}[Uniform estimate for compatible data]
\label{nl17:inverse:strong-inverse}
For $2<p<\infty$, put $\vartheta=1-2/p$. If $h\in L^p$ is compatible
and centrally even, then
\begin{equation}\label{nl17:inverse:two-scale}
 \|\mathcal S_\nu h\|_{H^1}
 +\sqrt\nu\,\|\mathcal S_\nu h\|_{H^2}
 +\nu^{1/2+\vartheta}\|\mathcal S_\nu h\|_{W^{2,p}}
 \le C_p\sqrt\nu\,\|h\|_p .
\end{equation}
\end{corollary}
\begin{proof}
Set $u=\mathcal S_\nu h$ and $z=\nu^{-1}Tu$. By
\eqref{nl17:inverse:main},
\[
 \|z\|_2\le\|h\|_2+\|Du\|_2\le C_p\|h\|_p,\qquad
 \|z\|_{H^1}\le C\nu^{-1}\|u\|_{H^2}\le C_p\nu^{-1}\|h\|_p .
\]
Gagliardo--Nirenberg gives $\|z\|_p\le C_p\|z\|_2^{1-\vartheta}
\|z\|_{H^1}^{\vartheta}\le C_p\nu^{-\vartheta}\|h\|_p$.
Now use $Du=h-z$ and elliptic regularity.
\end{proof}

\begin{theorem}[Strong regularity of the leading response]
\label{nl17:entry:leading}
For $2<p<4$ and $\vartheta=1-2/p$,
\begin{equation}\label{nl17:entry:rate}
 c_p\nu^{1/(2p)}\le\|w_\nu^0\|_{W^{2,p}}\le C_p\nu^{1/4-\vartheta/2}.
\end{equation}
In particular $w_\nu^0$ enters the ball of
Theorem~\ref{nl17:chart:chart} as $\nu\downarrow0$.
\end{theorem}
\begin{proof}
Take $h=-g_*$, $u=w_\nu^0$, $\epsilon=\sqrt\nu$, and
$h_\epsilon=\mathsf J_\epsilon h$. By
Theorem~\ref{li17:source-modulus},
$\omega_2(h,\epsilon)+\omega_2(Th,\epsilon)\le C\epsilon^{1/2}$.
Consequently
\begin{equation}\label{nl17:entry:smooth-T}
 \|h-h_\epsilon\|_2+\|T(h-h_\epsilon)\|_2
       +\nu\|Dh_\epsilon\|_2\le C\epsilon^{1/2}.
\end{equation}
Indeed the second derivatives of the kernel have zero integral
and $L^1$ norm $O(\epsilon^{-2})$. For the transport term, use
the translation estimate on $Th$ and the commutator identity
\[
 [T,\mathsf J_\epsilon]h(x)=\int
 \nabla\rho_\epsilon(y)\cdot[b_*(x)-b_*(x-y)]
                         [h(x-y)-h(x)]\,dy .
\]
Subtraction of $h(x)$ is exact by $\operatorname{div}b_*=0$.
The $L^2$ norm is at most $C\omega_2(h,\epsilon)$ since $b_*$
is Lipschitz.

Now $z=\nu^{-1}Tu-h_\epsilon=h-h_\epsilon-Du$ belongs to $H^1$
by the first expression and satisfies $\|z\|_2\le C\epsilon^{1/2}$
by the second and \eqref{nl17:entry:original-H2}. In distributions,
\[
 (T+\nu D)z=T(h-h_\epsilon)+[D,T]u-\nu Dh_\epsilon .
\]
The commutator is of order two with bounded coefficients. Thus
the entire right side has $L^2$ norm at most $C\epsilon^{1/2}$.
Testing by $z$ gives
$\nu\|\nabla z\|_2^2\le C\epsilon^{1/2}\|z\|_2\le C\epsilon$.
Another application of Gagliardo--Nirenberg yields
\[
 \|z\|_p\le C_p
   (\epsilon^{1/2})^{1-\vartheta}
   (\epsilon^{-1/2})^\vartheta=C_p\epsilon^{1/2-\vartheta}.
\]
Finally $\|h-h_\epsilon\|_p\le C_p\epsilon^{1/p}$ by
Theorem~\ref{li17:source-modulus}. Since $1/p>1/2-\vartheta$,
the identity $Du=h-h_\epsilon-z$ proves the upper bound.
For the lower bound, use the $W^{-2,p'}$ test in
Lemma~\ref{li17:arc-test}, now with $p'=p/(p-1)$:
\[
 c\nu\le C_p\|u\|_{W^{2,p}}
       \big(\epsilon^{2-1/p}+\nu\epsilon^{-1/p}\big).
\]
This proves \eqref{nl17:entry:rate}. The two powers agree at
$p=2$. This upper bound suffices for the construction;
Corollary~\ref{sharp:passive} below gives the sharp order.
\end{proof}

\subsection{From the scalar equation to a viscous solution}\label{nl17:closure:section}
We use the $L^p$ bound on the change in diffusion to prove
that the iteration is a contraction when $\xi$ is small in $W^{2,p}$.
To prove uniqueness, we first estimate a scalar equation with the
competing solution's own drift. Only then do we change coordinates.

\paragraph{One weighted norm.}
Fix $2<p<4$, $\vartheta=1-2/p\in(0,1/2)$, and write
$\epsilon=\sqrt\nu$. In the notation of
\eqref{nl17:diffusion:affine} put
\begin{equation}\label{dec:N}
 N(r,\xi)=H_0(r)-g_*+(A(r)-D)\xi,\qquad
 \mathcal N(\xi)=N(r(\xi),\xi).
\end{equation}
Recall that \eqref{nl17:diffusion:affine} allows $r$ and $\xi$ to vary independently.
After reconstruction, \eqref{ge17ph:reduced} gives
$\mathcal N(\xi)=\mathcal H_{\rm red}(\xi)-g_*-D\xi$.
For every small $r\in W^{3,p}_{\mathrm{ce},0}$ and \emph{every}
$\xi\in\mathcal V^{2,p}$, without a size restriction on $\xi$,
\eqref{nl17:diffusion:affine}--\eqref{nl17:diffusion:H0} define a
compatible affine source $N(r,\xi)$. In particular $D\xi$ annihilates
invariants by fastness. If $\mathcal G(r,\xi)=0$, the physical equation
is equivalent, by \eqref{ge17ph:reduced}, to
$\xi=w_\nu^0-\mathcal S_\nu N(r,\xi)$. Only for small $\xi$ do we
invoke reconstruction, set $r=r(\xi)$ and obtain

\begin{equation}\label{nl17:closure:exact}
 (T+\nu D)\xi=-\nu(g_*+\mathcal N(\xi)),
 \qquad \xi=w_\nu^0-\mathcal S_\nu\mathcal N(\xi).
\end{equation}
We leave the term linear in the change of geometry on the right.
Its smallness will come from the compatible inverse.

Use the norm
\begin{equation}\label{dec:norm}
 Y_\epsilon(\xi)=\|\xi\|_{H^1}+\epsilon\|\xi\|_{H^2}
                +\epsilon^{1+\vartheta}\|\xi\|_{W^{2,p}} .
\end{equation}
It makes $\mathcal V^{2,p}$ complete for each $\epsilon>0$, by
equivalence to $W^{2,p}$ and closedness of the fast condition in $H^1$.
Interpolation gives
\[
 \|\xi\|_{W^{1,p}}\le C\|\xi\|_{H^1}^{1-\vartheta}
                    \|\xi\|_{H^2}^{\vartheta}
           \le C\epsilon^{-\vartheta}Y_\epsilon(\xi).
\]
By \eqref{nl17:entry:original-H2}, \eqref{nl17:entry:rate} and
\eqref{nl17:inverse:two-scale},
\begin{equation}\label{dec:entry}
 Y_\epsilon(w_\nu^0)\le C_0\epsilon^{3/2},\qquad
 Y_\epsilon(\mathcal S_\nu h)\le C\epsilon^{1-\vartheta}\|h\|_p
                \quad(\mathcal Ph=0).
\end{equation}
The different powers reflect the extra regularity of the selected source.

\begin{proposition}[Contraction on the reconstructed geometries]
\label{dec:banach}
For every sufficiently large fixed $M$, and then all sufficiently
small $\epsilon$, equation \eqref{nl17:closure:exact} has exactly one
solution on
\begin{equation}\label{in17:tube}
 \mathscr D_\nu=\{\xi\in\mathcal V^{2,p}:
                   Y_\epsilon(\xi)\le M\epsilon^{3/2}\}.
\end{equation}
Denote this solution by $\xi_\nu$. It satisfies
\begin{equation}\label{nl17:closure:leading-error}
 \begin{aligned}
 \|\xi_\nu-w_\nu^0\|_{H^1}
     +\epsilon\|\xi_\nu-w_\nu^0\|_{H^2}
       &\le C\epsilon^{5/2-\vartheta},\\
 \|\xi_\nu-w_\nu^0\|_{W^{2,p}}
       &\le C\epsilon^{3/2-3\vartheta}.
 \end{aligned}
\end{equation}
\end{proposition}
\begin{proof}
The $W^{2,p}$ radius is at most $M\epsilon^{1/2-\vartheta}=o(1)$,
so Theorem~\ref{nl17:chart:chart} applies.
Let $\xi_1,\xi_2$ belong to this ball and set
$r^{(i)}=r(\xi_i)$ for $i=1,2$ and $\delta\xi=\xi_1-\xi_2$.
Subtracting the expressions for $\mathcal N(\xi_1)$ and
$\mathcal N(\xi_2)$ in \eqref{dec:N} and applying
Theorem~\ref{nl17:chart:source} and
\eqref{nl17:chart:chart-value}--\eqref{nl17:chart:chart-difference},
we obtain
\begin{align*}
 \|\mathcal N(\xi_1)-\mathcal N(\xi_2)\|_p
 &\le C(1+\|\xi_2\|_{W^{2,p}})\|r^{(1)}-r^{(2)}\|_{W^{3,p}}
       +C\|r^{(1)}\|_{W^{3,p}}\|\delta\xi\|_{W^{2,p}}\\
 &\le C_M(\epsilon^{-\vartheta}
            +\epsilon^{1/2-2\vartheta})Y_\epsilon(\delta\xi)
 \le C_M\epsilon^{-\vartheta}Y_\epsilon(\delta\xi).
\end{align*}
The Lipschitz constant in \eqref{nl17:closure:exact} is therefore
$O_M(\epsilon^{1-2\vartheta})=o(1)$. Since $\mathcal N(0)=0$, the ball
is invariant for $M>2C_0$ and small $\epsilon$. Banach's theorem gives
the fixed point. The source there is $O(\epsilon^{3/2-\vartheta})$
in $L^p$; apply \eqref{nl17:inverse:two-scale} to this source to get
both errors.
\end{proof}

Set $\psi^\nu=\Psi_*+r(\xi_\nu)$. The selection identity and
\eqref{ge17ph:metric}--\eqref{ge17ph:reduced} prove the physical
equation, since the scalar weights never vanish. At fixed positive
viscosity $\omega^\nu=D\psi^\nu\in W^{1,p}$ satisfies
$D\omega^\nu=-\cos y-\nu^{-1}J(\psi^\nu,\omega^\nu)\in L^p$.
Successive elliptic estimates give smoothness.

\subsection{The converse: start with the competitor's drift}

\begin{theorem}[Physical local uniqueness]\label{nl17:closure:realization}
There is $\rho>0$, independent of $\nu$, such that for all sufficiently
small $\nu>0$ the solution just constructed is the only centrally even
mean-zero solution of \eqref{in17:NS} with
\begin{equation}\label{final20:closure:uniqueness-domain}
                \|\psi-\Psi_*\|_{C^2}<\rho .
\end{equation}
In particular the constructions with different $2<p<4$ agree for
sufficiently small viscosities (for each pair of exponents).
\end{theorem}

The first step uses a passive equation with the \emph{competitor's}
drift. It does not differentiate its change of variables. This is
useful because the physical hypothesis gives no initial control on
the third derivatives of the competitor.

\begin{lemma}[Uniform estimate before transport]\label{dec:before}
For centrally even mean-zero smooth geometries $\psi$ in a small
$C^2$ ball about $\Psi_*$, write $T_\psi=J(\psi,\cdot)$,
$U(\psi)=E_\psi\cos y$. Recall that $D=D_{\alpha_0}$. In $D[U(\psi)]$ it acts on the spatial variables of the selected vorticity. For every fixed $2<p<\infty$,
\[
 \|D[U(\psi)]+\cos y\|_p\le C_p .
\]
This source is compatible with $T_\psi$. If $\psi$ is an exact
viscous solution in that ball, then $w=D\psi-U(\psi)$ satisfies
\begin{equation}\label{dec:coarse}
 \|w\|_{H^1}+\epsilon\|w\|_{H^2}\le C\epsilon .
\end{equation}
\end{lemma}
\begin{proof}
Keep the two saddle heights separated by shrinking the ball.
Write $U(\psi)=-F(\psi)$ and $g=F'$ as in
\eqref{ou17:gl-global-representation}--\eqref{ou17:gl-ratio}.
The slope formula holds for arbitrary nearby geometries. On interior level
intervals the denominator stays positive, $g$ is bounded,
and $|g'|$ is bounded by a constant times the total period.
Indeed on such an interval $I$,
\[
 \int_{\{\psi\in I\}} |g'(\psi)|^p\,dX
       \le C\int_I (K_\psi 1)^{p+1}\,ds\le C_p .
\]
The period is bounded by a sum of translated logarithmic singularities
and a constant, so this calculation is uniform even at merging heights. Near
a center, at level distance $t$, the denominator is comparable
to $t$, the numerator is $O(t)$ and both derivatives are bounded.
Hence $|g|+t|g'|\le C$. Since $|\nabla\psi|^2\le Ct$ there,
\[
 D[U(\psi)]=-g(\psi)D\psi-g'(\psi)|\nabla_{\alpha_0}\psi|^2
\]
has the asserted bound. The absolutely continuous interior ratio
has no jump across a saddle; at centers the bounded gradient permits
removal of a disk. The identity therefore holds weakly. Compatibility
follows by testing the defining projection and using the orbit
criterion of Section~\ref{li17:spaces} with $\psi$ in place of
$\Psi_*$. In particular the two middle components are still
exchanged by central inversion.

For an exact solution the equation for $w$ is
\[
 (T_\psi+\nu D)w=\nu h,\qquad h:=-\bigl(D[U(\psi)]+\cos y\bigr).
\]
The proof of \eqref{nl17:inverse:main} is uniform here with one
minor change. The period has uniformly bounded finite moments,
so the primitive is uniformly bounded in $L^2$. In the smoothing
commutator use just
$|b_\psi(x)-b_\psi(x-y)|\le C|y|$, with
$b_\psi=(-\psi_y,\psi_x)$; the divergence error is
$O(\epsilon\|Z_{\psi,h}\|_2)$ in $H^{-1}$, where $T_\psi Z_{\psi,h}=h$
and $Z_{\psi,h}$ has zero time average on almost every orbit. This suffices for the $O(\epsilon)$ bound on $H^1$.
The second energy estimate \eqref{nl17:entry:energy} also uses
only the uniform Lipschitz bound on the drift. This proves
\eqref{dec:coarse}.
\end{proof}

\begin{proof}[Proof of Theorem~\ref{nl17:closure:realization}]
A $C^2$ distributional solution at positive viscosity is smooth:
the divergence form of $J(\psi,D\psi)$ first gives $D\psi\in W^{1,p}$
for finite $p$, and the preceding elliptic bootstrap applies.
Fix $p$ sufficiently close to $2$ that $0<\vartheta<1/3$.
Set $r=\psi-\Psi_*$ and $a_0=\|r\|_{W^{3,p}}$. By
Lemma~\ref{oudec:sobolev-DU},
\[
 w=B_1Dr+o_{\rho\to0}(1)\|r\|_{H^2}
                  \quad\text{in }W^{1,p}.
\]
The inverse of Lemma~\ref{li17:selected-tangent} absorbs the last
term for small fixed $\rho$. Interpolation in \eqref{dec:coarse}
then gives
\begin{equation}\label{dec:coarse2}
 a_0\le C\|w\|_{W^{1,p}}\le C\epsilon^{1-\vartheta}.
\end{equation}

We can now use the balanced conjugacy $\Phi$. Testing the exact
equation with invariants gives $E_\psi D\psi=U(\psi)$, so
$\mathcal E_{\mathbf C}\Pi_0(w\circ\Phi)=0$. Here $\Pi_0$ subtracts
the reference mean. The function $\Pi_0(w\circ\Phi)$ belongs to
$W^{2,p}$ by smoothness of $D\psi$, the transport theorem and
\eqref{nl17:chart:selected-material}. Corollary~\ref{bal:reverse}
and \eqref{ge17mv:inverse} give
\[
 \xi=(I-E_*)\Pi_0[(D\psi)\circ\Phi]\in\mathcal V^{2,p},\qquad
 D\psi-U(\psi)=W_\psi^{\rm bal}\xi .
\]
Only finiteness of the fast norm has been used. By
\eqref{ge17ph:reduced} we have
$\xi=w_\nu^0-\mathcal S_\nu N(r,\xi)$, still without invoking the
implicit chart. Thus $X=\|\xi\|_{W^{2,p}}$ satisfies
\[
 X\le C\epsilon^{1/2-\vartheta}
        +C\epsilon^{-2\vartheta}a_0(1+X)
 \le C\epsilon^{1/2-\vartheta}+C\epsilon^{1-3\vartheta}(1+X).
\]
Here we used \eqref{nl17:entry:rate},
\eqref{nl17:inverse:two-scale} and Theorem~\ref{nl17:chart:source}.
The last coefficient tends to zero. Hence $X=o(1)$ uniformly,
and Theorem~\ref{nl17:chart:chart} gives $r=r(\xi)$.

Finally $\|\mathcal N(\xi)\|_p\le C\|\xi\|_{W^{1,p}}$ since
$X\le1$. By \eqref{dec:entry},
\[
 Y_\epsilon(\xi)\le C_0\epsilon^{3/2}
                   +C\epsilon^{1-2\vartheta}Y_\epsilon(\xi).
\]
Absorption places the competitor in \eqref{in17:tube}.
Proposition~\ref{dec:banach} proves uniqueness. Every constructed
solution tends to the target in $C^2$ by
\eqref{nl17:chart:chart-value} and Sobolev embedding. This also
identifies the solutions obtained with all other fixed $2<p<4$.
\end{proof}

\begin{corollary}[An exact count near the cellular state]\label{dec:count}
There exist $\eta_{\rm asp}>0$ and a fixed $C^2$ ball $\mathcal O$ centered
at $H$ such that, for every fixed $1-\eta_{\rm asp}<\alpha<1$ and all sufficiently
small $\nu>0$ depending on $\alpha$, there are exactly two centrally
even, mean-zero viscous solutions in $\mathcal O$.
\end{corollary}
\begin{proof}
The estimates of Lemma~\ref{dec:before} hold uniformly on a small
closed $C^2$ ball about $H$, also when the saddle heights merge.
Indeed Theorem~\ref{ou17:gl-global-law} still gives one slope and
Lemma~\ref{ou17:c1-coarea-operator} bounds the total period in every
finite level $L^p$ uniformly (the majorant is a sum of logarithms).
In the compatibility argument there is just one component on each
regular level when the heights coincide. The constants in the
energy argument are uniform for $\alpha$ near one by ellipticity.

Consequently any sequence of viscous solutions in this ball at fixed
aspect with $\nu\to0$ satisfies
\[
 \psi=\mathcal T_\alpha(\psi)+D_\alpha^{-1}w,\qquad
 \|D_\alpha^{-1}w\|_{W^{3,p}}\le C_p\epsilon^{2/p}
                 \quad (2<p<\infty),
\]
by interpolation. The first term is bounded in $W^{3,p}$ by the
uniform slope bound. Compact embedding gives a $C^2$ convergent
subsequence, and continuity makes its limit selected. Choose the
closed ball sufficiently small and then the aspect interval so that
all such limits lie in the classification neighborhood of
Theorem~\ref{ou17:classification}: this follows from continuity of
$\mathcal T_\alpha:C^2\to X_\beta$ at $(H,1)$ and the fixed-point
equation at the limit. Both targets lie in the interior after one
more reduction of the aspect interval.

For this fixed aspect take disjoint uniqueness balls about the two
targets inside $\mathcal O$, the interior of our closed ball.
Each contains a viscous solution for all sufficiently small $\nu$.
A sequence of additional solutions outside their union would have
a subsequence converging to one of their centers, a contradiction.
\end{proof}

\section{The first correction and the Sobolev thresholds}
\label{fin:passive}
The count is complete. To identify the first correction we must
now recover the constants of integration along orbits. The passive
response has zero Dirichlet projection; the canonical primitive
has zero orbit average. A weighted current connects the two.
The Fourier calculation below explains how the same logarithmic
singularity will enter two different Sobolev norms.
\subsection{What the logarithms contribute in Fourier space}

The common finite part in Lemma~\ref{lem:finite} is essential: a jump in the
bounded term would contribute at the same order as the logarithm.
One translation calculation gives both critical norm constants and a
band law for every fixed ratio, however close to one.

\begin{proposition}[The spectral measure of the two logarithms]
\label{fin:spectral}
Let $\Sigma$ be the union of the open saddle arcs, $n$ either unit
normal and $d\ell$ ordinary length.
Near a saddle arc at $v$, put $s=\Psi_*-\Psi_*(v)$.
For $w\in\{g_*,Z\}$, where $Z=Z_{g_*}$, let $B_w$ denote the
coefficient of $\log|s|$ in the expansion of $w$ along that arc. Thus
\[
 B_{g_*}=-A_vG,\qquad B_Z(t)=-A_v\int_0^tG(0,t')\,dt',
\]
where $t$ is measured from the reflection section. Both coefficients
are bounded on $\Sigma$ and neither vanishes identically. For every
continuous $\varphi$ compactly supported in $\R^2\setminus\{0\}$,
\begin{equation}\label{fin:normal}
 \lim_{N\to\infty}N\sum_k|\widehat w(k)|^2\varphi(k/N)
 =\frac1{4\pi}\int_\Sigma B_w^2
       \int_0^\infty\frac{\varphi(rn)+\varphi(-rn)}2\,
                        \frac{dr}{r^2}\,d\ell .
\end{equation}
The formula also holds for a continuous weight restricted to a
fixed closed or half-open annulus of positive inner radius.
\end{proposition}

\begin{proof}
We first compute a translation limit. For every $y\in\R^2$,
\begin{equation}\label{fin:translate-limit}
 \lim_{h\downarrow0}\frac{\|w(\cdot+hy)-w\|_2^2}{h}
          =\tfrac14\int_\Sigma B_w^2|n\cdot y|\,d\ell .
\end{equation}
On a compact subarc take signed normal distance $d$ and arc length
$l$. By \eqref{arc:g}, and for $Z$ by integration from the common
zero section, we have
$w=B_w(l)\log|d|+b(l)+o(1)$ uniformly, with $B_w$ locally
Lipschitz and $b$ continuous and common to both sides. Indeed
$s/d$ extends as a nonvanishing $C^1$ function.
With $d=hu$ and $|u|\le M$, the translated distance divided by $h$
is $u+n(l)\cdot y+O_M(h)$, with $u$ derivative $1+O_M(h)$.
The difference therefore converges in local $L^2(dl\,du)$ to
\[
 B_w(l)\big(\log|u+n(l)\cdot y|-\log|u|\big).
\]
For the logarithms use almost everywhere convergence and uniform
fourth moments from the derivative bound. Since $B_w$ is locally
Lipschitz, the change in $B_w$ multiplied by $\log h$ is
$O(h|\log h|)$. The tubular Jacobian tends to
one. This computation localizes by a partition of unity multiplying
the squared difference.

For $M>2|y|$, the gradient estimate in the proof of
Theorem~\ref{li17:source-modulus} bounds the contribution from points
at distance greater than $Mh$ from the critical levels by $O_y(1/M)$
after division by $h$. In the remaining tube, the contribution from
disks of radius $\rho$ about the vertices has limit superior at most
$C_{M,y}\int_0^{C\rho}(1+|\log u|^2)\,du$. To see this, restrict the
larger coordinate to $C\rho$ in the calculation along each ray
following \eqref{lidec:arm-expansion}. Disks of radius $O_{M,y}(h)$
contribute only $O_{M,y}(h(1+|\log h|)^2)$ after division by $h$.
Thus we may send $\rho$ to zero and then $M$ to infinity.
Finally
\[
 \int_\R(\log|u+a|-\log|u|)^2\,du=\pi^2|a|.
\]
For $a=1$ each of the three intervals cut out by $-1,0$ contributes
$\pi^2/3$, by expanding the logarithm on the middle interval and
using $t=u/(1+u)$ on the positive half-line. Division by $(2\pi)^2$ gives~\eqref{fin:translate-limit}.

By Parseval the left side before passage to the limit is the integral
of $2(1-\cos(y\cdot\xi))$ against
$N\sum|\widehat w(k)|^2\delta_{k/N}$, $N=1/h$. Its limit is the
same integral against the right side of \eqref{fin:normal}, since
$\int_0^\infty 2(1-\cos(ar))\,dr/r^2=\pi|a|$.
For a smooth compactly supported test away from zero take its even
part by reality of $w$. Fourier inversion expresses it as a Schwartz
weighted integral of these cosine differences since its value at zero
is zero. Dominated convergence applies: the integrals of the cosine
differences are bounded by $C|y|$ by \eqref{li17:source-translation}
and the trivial bound for large translations. Positive smooth majorants
now give the continuous test case by approximation; the limiting
measure charges no circle about zero.
\end{proof}

\subsection{Comparison between nearby levels}

We will also need the size of the fast response below the energy
norm. First compare its values on nearby levels, taking special care
of the time spent at a saddle. Then identify its limit after division
by viscosity.

\begin{lemma}[A uniform bound by comparison between levels]\label{fin:supbarrier}
With $\epsilon=\sqrt\nu$ and $L=1+|\log\epsilon|$, the selected
response $w=w_\nu^0$ satisfies
\[
                         \|w\|_\infty\le C\nu L,\qquad \sup_{\mathcal C}|w|\le C\nu,
\]
where $\mathcal C$ is a fixed neighborhood of the two centers.
\end{lemma}
\begin{proof}
Put $f=\Psi_*$, $G=\nabla f\cdot A_*\nabla f$, $p_*=KG$, where $K$
sums over the complete level.
Recall that $\tau_{\rm tot}(s)=(K1)(s)=\sum_{e:\,s\in I_e}\tau_e(s)$ is the sum
of the periods of all components at height $s$. We use
$(T+\nu D)w=-\nu g_*$, exact fastness, and
$\|Dw\|_2\le C\sqrt\epsilon$ from \eqref{nl17:entry:original-H2}.
At fixed viscosity $w\in W^{2,p}$ for every finite $p>2$.
Two distinct estimates are needed: to control the drift of the
orbit means and to pass from well-chosen levels to the points between them.

\emph{Boundary data on a mesh of levels.}
Write $m=K(Gw)/p_*$ and $a_2(s)=(K|Dw|^2)^{1/2}$, so
$\|a_2\|_{L^2(ds)}\le C\sqrt\epsilon$. On the interior of the
level range,
\[
 p_*m'=K((w-m)Df),\qquad
 \operatorname{osc}_{\{f=s\}}w
 \le \nu\big(K|g_*|+\sqrt{\tau_{\rm tot}}\,a_2\big)
 \quad\text{a.e.}
\]
Indeed $K(Gw)$ is the sublevel integral of
$\operatorname{div}(w A_*\nabla f)$, and the mixed current vanishes
by fastness. Thus $m$ is locally absolutely continuous even across
saddle values. The second estimate integrates the equation along
an orbit; the two middle circles have identical ranges by symmetry.

Near an extremum write $d$ for distance in level to that extremum.
There $p_*\asymp d$, $\tau_{\rm tot}\le C$ and $|g_*|\le Cd$: in
\eqref{li17:residual} the first term is constant on each orbit,
$\cos y$ varies by $O(d)$, $F_*''G=O(d)$ by
\eqref{dec:center-derivatives}, and the source has zero orbit mean.
Elsewhere $p_*\ge c$ and $K|g_*|\le C(1+\tau_{\rm tot})$ by the saddle estimates.
Consequently outside the two caps $d<\epsilon$,
\[
 \int |m'|\,ds\le C\nu\left(1+\|a_2\|_{L^2(ds)}
              \left[1+\left(\int_\epsilon^1 d^{-2}\,dd\right)^{1/2}\right]\right)
 \le C\nu ,
\]
using the finite moments of $\tau_{\rm tot}$. Denote one fixed interior value
of $m$ by $m_0$.

Remove caps $d<M\epsilon$ with $M$ a large fixed number. Partition
the remaining interval into pieces of lengths between $\epsilon$
and $2\epsilon$. In each piece choose one regular level at distance
at least $\epsilon/10$ from the saddle values, with $a_2\le C$ and
the oscillation estimate valid. This is possible by the global
$L^2(ds)$ bound. On every chosen level $|w-m_0|\le C\nu L$.
Successive levels are at distance at most $4\epsilon$.

\emph{Comparison across a gap.}
Write $\mathscr L_\nu=T+\nu D$. On each intervening band we construct
$0\le B\le C\nu L$ with $-\mathscr L_\nu B\ge\nu |g_*|$.
On the level interval of this band choose $b$ zero at both ends with
\[
 -b''(s)=W(s)=L+\sum_{v\ {\rm saddle}}|\log|s-f(v)|| .
\]
Then $0\le b\le C\epsilon^2 L$, $|b'|\le C\epsilon L$, and
\[
 -\nu^{-1}\mathscr L_\nu b(f)=G W(f)-b'(f)Df .
\]
The formula holds weakly by approximation and coarea. Away from
fixed small saddle disks the right side is at least $GW(f)/2$ if
$M$ is large and $\epsilon$ small: $G\gtrsim d$ at centers and is
bounded below elsewhere. Near a saddle $|g_*|\le C(1+G W(f))$.
Only the constant here requires another barrier.

In the Morse chart of Lemma~\ref{ge17:fixed-morse} take the unstable
coordinate $x$, so $Tx=\lambda x$ with $\lambda\ge c>0$ by the
Jacobian formula. Set $R=x^2+K_0\nu$. For a large fixed $K_0$,
\[
 \mathscr L_\nu\log R=\frac{2\lambda x^2}{R}
 +\frac{2\nu(K_0\nu-x^2)}{R^2}\nabla x\cdot A_*\nabla x
 +\frac{2\nu x}{R}Dx\ge c_0>0 .
\]
Indeed the last term is $O(\sqrt\nu)$; for $x^2\le K_0\nu/2$
the second term is bounded below by a positive multiple of $1/K_0$,
and otherwise the first is bounded below and the second at worst
$-C/K_0$. Choose a smooth cutoff $\chi_v$ equal to one on the small
disk and supported in a larger chart disjoint from all other vertices.
For $\mathcal B_v^\nu=\nu\chi_v\log(C_0/R)$ with $C_0$ large, $0\le \mathcal B_v^\nu\le C\nu L$,
$-\mathscr L_\nu \mathcal B_v^\nu\ge c_0\nu$ on the small disk and
$|\mathscr L_\nu \mathcal B_v^\nu|\le C\nu L$ on the transition annulus.
Take
$B=C_1\sum_v \mathcal B_v^\nu+C_2 b(f)$: choose $C_1$ first to dominate the
constant near the saddles, then $C_2$ to dominate the remaining
source and the cutoff errors where $G\ge c$. The error
$C_2|b'Df|=O(C_2\epsilon L)$ in the disks is absorbed for small
$\epsilon$. All constants are independent of the band.

Finally, on each remaining cap $0\le d\le d_0\le(M+2)\epsilon$
bounded by the first or last chosen level, $Dd\ge c>0$.
Use $B=C d_0(d_0-d)$ since $|g_*|\le Cd$. In each domain comparison
with $C\nu L+B$ bounds both signs of $w-m_0$; the weak maximum
principle follows by testing the positive part with zero boundary
trace, using skew symmetry of $T$. Away from $d<\epsilon$ the orbit estimate also gives
$|w-m_0|/\nu\le C(1+\tau_{\rm tot})+\sqrt{\tau_{\rm tot}}\,a_2$.
The right side has bounded integral in area by coarea and the period
moments. The omitted caps have area $O(\epsilon)$. By the comparison
estimate, their contribution to the integral of $|w-m_0|/\nu$
is $O(\epsilon L)$. Zero mean therefore gives $|m_0|\le C\nu$.
Near the centers each chosen level has $|w-m_0|\le C\nu$;
on bands there repeat the comparison with $-b''=1$, since
$|g_*|\le Cd$ and $G\gtrsim d$.
On the two end caps use the same cap barrier with boundary bound
$C\nu$. This proves both estimates.
\end{proof}

\subsection{A first correction and the half derivative}
\begin{proposition}[The first viscous correction in the fast variable]
\label{fin:fastprofile}
Put $u=w_\nu^0/\nu$, $Z=Z_{g_*}$ and $L=1+|\log\epsilon|$.
Then
\begin{align}
 \|u+Z\|_2&\le C\epsilon^{1/2}L,\qquad
          u\longrightarrow -Z\quad\text{in every finite }L^p,
             \label{fin:profilesmall}\\
 \|u+\mathsf J_\epsilon Z\|_{H^\sigma}
          &\le C_\sigma\epsilon^{1/2-\sigma}\qquad(0<\sigma\le1).
             \label{fin:profilehalf}
\end{align}
Consequently $u\to-Z$ in $H^\sigma$ for $\sigma<1/2$, and
\begin{equation}\label{fin:middle}
 \|u\|_{H^{1/2}}\asymp\sqrt L,\qquad
 \|u\|_{H^\sigma}\asymp_\sigma \epsilon^{1/2-\sigma}
                                     \quad(1/2<\sigma\le1).
\end{equation}
For any fixed union $\mathcal U$ of sufficiently small disks around the two saddles,
$z=u+Z$ satisfies the stronger local and weighted bounds
\begin{equation}\label{fin:weighted}
 \|z\|_{L^2(\mathcal U^c)}+\|\sqrt G\,z\|_2\le C_{\mathcal U}\sqrt\epsilon .
\end{equation}
\end{proposition}
\begin{proof}
Use $f,G,p_*,K,\tau_{\rm tot},w,a_2$ as in Lemma~\ref{fin:supbarrier}.
For $z=u+Z$ we have $Tz=-Dw$. This estimates oscillation, not the
orbit constants. To recover them set $m=K(Gz)/p_*$.
Both $KZ$ and $K(GZ)$ vanish by reflection: $G$ is even and $Z$
odd under each coordinate reflection. Thus the current identity
in the preceding proof gives
\[
 p_*m'=Df\,K(z-m),\qquad
 |z-m|\le\operatorname{osc}_{\{f=s\}}z\le\sqrt{\tau_{\rm tot}}\,a_2(s).
\]
Here $Df=-F_*(f)$, and central inversion identifies the ranges on the
middle components. In particular $m$ is locally absolutely continuous
through the two saddle values.

On compact interior level intervals the total variation of $m$
is $O(\sqrt\epsilon)$ by $\int\tau_{\rm tot}^{3/2}a_2\,ds\le C\sqrt\epsilon$.
At distance $d$ from a center value, $|m'|\le C a_2/d$.
Since $\tau_{\rm tot}$ is bounded there, the dual Hardy inequality
$\|\int_d^{d_0} a_2(t)\,dt/t\|_{L^2(dd)}\le2\|a_2\|_{L^2(dt)}$
shows that $m(f)$ differs from a single constant by $O(\sqrt\epsilon)$
in $L^2$. That constant is $O(\sqrt\epsilon)$ as well:
$\int z=0$ and $\int|z-m(f)|\le\int\tau_{\rm tot}^{3/2}a_2\,ds$.
Moreover
\[
 \|z-m(f)\|_2\le C\|\tau_{\rm tot}(f)Dw\|_2\le C\sqrt\epsilon\,L.
\]
Indeed $\tau_{\rm tot}(f)$ has an exponential tail by coarea and the logarithmic
period bound. Split at $C_0L$, using $\|Dw\|_2\le C\sqrt\epsilon$
below and the bounded $L^p$ norm of $Dw$ for a fixed $2<p<4$
from Theorem~\ref{nl17:entry:leading} above, with $C_0$ large.
Interpolate with $\|u\|_\infty\le CL$ and the finite moments
of~$Z$ to obtain~\eqref{fin:profilesmall}.

\emph{Removing the period loss away from the saddles.}
Off any fixed disks about the saddles, the restricted $L^2$ norm of $z$ is $O(\sqrt\epsilon)$.
To see this, it suffices to consider levels close to a saddle. Use
the two regular returns in the proof of Theorem~\ref{li17:source-modulus},
choosing a point on each by central inversion so that both values of $z$
are the same, say $c(s)$. From the return to a point at distance $r$
from the saddle one can travel in either time direction as appropriate
in time at most $C(1+|\log r|)$: on the half-arm $|x|\ge|y|$
integrate $|dx|/|x|$ from the outer section, and interchange $x,y$
on the other half. Thus
\[
 |z-c(s)|\le C(1+|\log r|)^{1/2}a_2(s)
\]
with $r$ taken comparable to one on the returns. Since $G=O(r^2)$,
$K(G(1+|\log r|)^{1/2})$ stays bounded; hence
$|m-c(s)|\le Ca_2(s)$. Off the disks the time length is bounded, so
coarea proves the first bound in \eqref{fin:weighted}. For the second,
the estimate for $m$ and $|m-c|\le Ca_2$ give
$\|c\|_{L^2(ds)}\le C\sqrt\epsilon$ on these bands. Apply coarea
to $G|z-c|^2$ using $K(G(1+|\log r|))\le C$; the extra logarithm
is integrable along either half-arm.

\emph{A dilation estimate inside the disks.}
Write $v=u+\mathsf J_\epsilon Z$. Then
\[
 \|Tv\|_2\le C\sqrt\epsilon,\qquad
 \|v\|_{H^1}\le C\epsilon^{-1/2},\qquad
 \|v\|_{L^2(\text{off the disks})}\le C\sqrt\epsilon .
\]
Indeed $Tv=-Dw+(\mathsf J_\epsilon-I)g_*+
[T,\mathsf J_\epsilon]Z$; use the commutator proof of
\eqref{nl17:entry:smooth-T} and Theorem~\ref{li17:source-modulus}.
The last two bounds give \eqref{fin:profilehalf} off the disks
by interpolation with fixed cutoffs.

Near each saddle let $V$ be $v$ times a cutoff equal to one on
the disk, in the fixed Morse coordinates, extended by zero to the
plane. For $X=x\partial_x-y\partial_y$ we have
$\|XV\|_2\le C\sqrt\epsilon$, since $X$ is a bounded multiple of
$T$ there and the cutoff derivative lies off the disk. For
$0<\sigma\le1/2$ the identity
\[
 \sigma\big(\||\partial_x|^\sigma V\|_2^2+
             \||\partial_y|^\sigma V\|_2^2\big)
 =\langle XV,(|\partial_x|^{2\sigma}-|\partial_y|^{2\sigma})V\rangle
\]
follows by differentiating the difference of the two squared norms
under $(x,y)\mapsto(e^t x,e^{-t}y)$, first for smooth functions,
then by approximation in $H^1$ on a fixed compact set.
For $E_\sigma=\|V\|_{\dot H^\sigma}$ this gives
\[
 E_\sigma^2\le C_\sigma\sqrt\epsilon\, E_{2\sigma}
 \le C_\sigma\sqrt\epsilon\,
 E_\sigma^{(1-2\sigma)/(1-\sigma)}
 E_1^{\sigma/(1-\sigma)} .
\]
Using $E_1\le C\epsilon^{-1/2}$ gives
$E_\sigma\le C_\sigma\epsilon^{1/2-\sigma}$.
The $L^2$ part follows from \eqref{fin:profilesmall} and the
translation bound for $Z$. The chart is bi-Lipschitz, so these
estimates transfer to the torus. Interpolation with $H^1$ proves
\eqref{fin:profilehalf} for the remaining exponents.

Finally, Proposition~\ref{fin:spectral} gives
$\sum_{N\le|k|<2N}|\widehat Z(k)|^2\asymp N^{-1}$ at all high
frequencies. Dyadic summation to $\epsilon^{-1}$ and the $H^1$
bound $C\epsilon^{-1/2}$ for the mollification above it give the
upper bounds in \eqref{fin:middle}. At $1/2$ the squared norm
of the mollification is also bounded below by $cL$, since its
multiplier stays away from zero below $c_0/\epsilon$ for small fixed
$c_0$. Apply \eqref{fin:profilehalf} there. For $1/2<\sigma<1$
interpolate the $H^1$ lower and $H^2$ upper bounds for $u$ in
\eqref{nl17:entry:original-H2} to get the matching lower estimate.
Convergence below $1/2$ follows from \eqref{fin:profilehalf}
and the dyadic estimate.
\end{proof}

\subsection{Returning to physical coordinates}
\label{pe17:section}

A transport estimate measures vorticity in moving coordinates.
To pass to fixed coordinates we must estimate the displacement of
the singular limiting vorticity itself. We then use the physical
equation once more to reach the critical Sobolev index.

\begin{proposition}[Physical errors and the displacement of the limit]\label{dec:physical}
Write $r_\nu=\psi^\nu-\Psi_*$, $q_\nu=Dr_\nu$ and $\epsilon=\sqrt\nu$.
Then
\begin{align}
 \|r_\nu\|_{H^3}&\asymp\epsilon^{3/2},&
 \|r_\nu\|_{H^4}&\asymp\epsilon^{1/2},\label{dec:sharp}\\
 \|r_\nu-R w_\nu^0\|_{H^3}&=o(\epsilon^{3/2}),&
 \|q_\nu\|_\infty&\le C\nu(1+|\log\epsilon|).
 \label{dec:approx}
\end{align}
Here $R$ is the selected inverse of Lemma~\ref{li17:selected-tangent}.
Also $\|r_\nu\|_{W^{4,p}}\le C_p\epsilon^{1/2-\vartheta}$ for
$2<p<4$, $\vartheta=1-2/p$. Near the two centers $|q_\nu|\le C\nu$
and globally $\|r_\nu\|_{W^{2,l}}\le C_l\nu$ for every $1<l<\infty$.
\end{proposition}
\begin{proof}
Suppress the subscript $\nu$ on $r,\xi,q$. For fixed $2<p<4$
the chart gives $\delta=\|r\|_{W^{3,p}}=O(\epsilon^{3/2-\vartheta})$,
and $\|\Phi-I\|_{W^{2,p}}+\|\mathbf C-A_*\|_{W^{1,p}}\le C\delta$,
where $I$ here denotes the identity map. In particular $\delta=o(\epsilon)$.
From selection and \eqref{oudec:two-norm},
\[
 B_1 q=W_{\psi^\nu}^{\rm bal}\xi+o(1)\|r\|_{H^2}
                          \quad\text{in }H^1 .
\]
Uniform $H^1$ boundedness of $W$ and the inverse give
$\|r\|_{H^3}\le C\|\xi\|_{H^1}=O(\epsilon^{3/2})$ by absorption.
In~fact
\[
 \|W_{\psi^\nu}^{\rm bal}\xi-\xi\|_{H^1}
 \le C\delta\|\xi\|_{H^2}=o(\epsilon^{3/2}).
\]
Indeed $\mathcal E_{\mathbf C}\xi$ is bounded in $H^1$ by
$C\delta\|\xi\|_{H^1}$ since $E_*\xi=0$. For composition subtract
the identity along a straight segment of maps; the chain rule and
change of variables bound the difference by
$C\|\Phi^{-1}-I\|_{C^1}\|\xi\|_{H^2}$. Subtraction of the mean is
bounded as well. Now use \eqref{nl17:closure:leading-error} and
invert $B_1D$. This proves the approximation in \eqref{dec:approx}
and both $H^3$ bounds, since $R$ is an isomorphism. See also
Proposition~\ref{lidec:physical-lower}.

The following displacement estimate holds for every $1<l\le p$:
\begin{equation}\label{dec:shift}
 \|\Omega_*\circ\Phi-\Omega_*\|_{W^{2,l}}
                         \le C_l\delta^{1/l}.
\end{equation}
By $D\Omega_*=g_*-\cos y$, elliptic estimates applied to translations
and Theorem~\ref{li17:source-modulus} give
$\|\tau_z\nabla^2\Omega_*-\nabla^2\Omega_*\|_l\le C_l |z|^{1/l}$.
Mollify this Hessian at scale $\delta$. The error in $L^l$ is
$O(\delta^{1/l})$ before and after composition; the mollified tensor
has gradient of norm $O(\delta^{1/l-1})$. Integrate along the
bi-Lipschitz segment from $I$ to $\Phi$ for the smooth part.
The remaining terms in the chain rule have $L^l$ norm at most
$C\delta$ by the bound on $\nabla\Omega_*$ and the $W^{2,p}$ and
$C^1$ bounds on $\Phi-I$.
This proves \eqref{dec:shift} (the case $\delta=0$ is immediate).

For the remaining estimates take $l=2$ or $l=p$.
In material coordinates,
\[
 q\circ\Phi=\xi-\mathcal E_{\mathbf C}\xi
        +(U^\flat-\Omega_*)+c_\xi+(\Omega_*-\Omega_*\circ\Phi).
\]
The projection term is bounded in $W^{2,l}$ by
$C\delta\|\xi\|_{W^{2,l}}$; the selected difference is $O(\delta)$
there by \eqref{nl17:chart:selected-material}. The mean adjustment is
$O(\delta\|\xi\|_{H^1})$ since $j-1=O(\delta)$.
Thus $\|q\circ\Phi-\xi\|_{H^2}=o(\epsilon^{1/2})$.
Composition by $\Phi$ and its inverse is uniformly bounded on $H^2$
and $W^{2,p}$; for $H^2$ use
$\|\nabla u\|_{2p/(p-2)}\le C_p\|u\|_{H^2}$ in the second derivative.
The sharp $H^2$ size of $\xi$ follows from
\eqref{nl17:entry:original-H2} and \eqref{nl17:closure:leading-error}.
For $l=p$ use $(3/2-\vartheta)/p>1/2-\vartheta$.
Elliptic inversion proves the upper bounds and the $H^4$ lower
bound.

\emph{Uniform and lower-order estimates.}
Put $w=w_\nu^0$ and $L=1+|\log\epsilon|$. Fourier summation split
at $\epsilon^{-1}$ gives
\[
 \|\xi-w\|_\infty\le C\sqrt L\,\|\xi-w\|_{H^1}
                +C\epsilon\|\xi-w\|_{H^2}=o(\nu)
\]
by \eqref{nl17:closure:leading-error}. By the metric estimate of
Theorem~\ref{ge17ch:projection},
$\|\mathcal E_{\mathbf C}\xi\|_{W^{1,p}}\le
 C\delta\|\xi\|_{W^{1,p}}=O(\epsilon^{3-2\vartheta})=o(\nu)$.
Consequently
\begin{equation}\label{fin:transport-error}
 W_{\psi^\nu}^{\rm bal}\xi=w\circ\Phi^{-1}+o_{L^\infty}(\nu).
\end{equation}
The right side is $O(\nu)$ in $L^2$ by
Proposition~\ref{fin:fastprofile}. Invert $B_1$ on $L^2$ in the first
identity of this proof and absorb the remainder to get
$\|r\|_{H^2}\le C\nu$. Hence $\|U(\Psi_*+r)-U(\Psi_*)\|_{W^{1,p}}\le C\nu$
by Lemma~\ref{oudec:sobolev-DU}.
Since $q=U(\Psi_*+r)-U(\Psi_*)+W_{\psi^\nu}^{\rm bal}\xi$, the
pointwise conclusions follow from Lemma~\ref{fin:supbarrier}
on slightly smaller center neighborhoods and globally.
The finite $L^l$ estimates for $w$ and elliptic inversion give the
remaining bounds.
\end{proof}

\subsection{The first physical correction}

\begin{theorem}[The lower Sobolev threshold]\label{fin:physicalprofile}
Let $Z=Z_{g_*}$ denote the orbit primitive with zero orbit mean.
There is a nonzero correction $r_1=-RZ$, odd in each coordinate,
satisfying $(D+a)r_1=-Z$ and $r_1\notin H^{5/2}$. On either branch
\[
 \frac{r_\nu}{\nu}\longrightarrow r_1
 \quad\text{in every }W^{2,p},\ 1<p<\infty,\quad
 \text{and every }H^s,\ s<5/2.
\]
Moreover
\[
 \|r_\nu\|_{H^{5/2}}\asymp\nu\sqrt{1+|\log\nu|},\qquad
 \|r_\nu\|_{H^s}\asymp_s\epsilon^{9/2-s}
                    \quad(5/2<s\le3).
\]
In particular the saddle heights and the first cosine coefficients
change by $o(\nu)$.
\end{theorem}
\begin{proof}
By \eqref{fin:transport-error} and Proposition~\ref{fin:fastprofile},
$W_{\psi^\nu}^{\rm bal}\xi/\nu\to-Z$ in all finite $L^p$: composition
by $\Phi^{-1}$ is uniformly bounded there and converges strongly to
the identity. By \eqref{oudec:two-norm} and the $H^2$ estimate just
proved, $B_1 q_\nu/\nu\to-Z$ in these same spaces. Invert first on
$L^2$, then use Lemma~\ref{oudec:sobolev-DU} on the smoothing term
$I-B_1$ to get $q_\nu/\nu\to -B_1^{-1}Z$ in each finite $L^p$.
The symmetries of $U$ imply that $B_1$ commutes with both reflections.
Since $Z$ is odd under each, so is $r_1$. For such a direction $h$
the level integrals in $\dot g$ in \eqref{ou17:c1-g-derivative}
vanish by reflection, hence $\mathrm D_\psi U(\Psi_*)[h]=-a h$
by the spatial formula and density. This gives the equation. Since $ar_1\in H^1$ and $Z\notin H^{1/2}$
by Theorem~\ref{li17:source-modulus}, $r_1\notin H^{5/2}$. Central symmetry pins the saddles, so the
last assertion follows from uniform convergence of $r_\nu/\nu$.

For $0\le\sigma<1$ choose $p>2$ so that $\vartheta=1-2/p<\min\{1/2,1-\sigma\}$.
With $\delta=\|r_\nu\|_{W^{3,p}}$ as in Proposition~\ref{dec:physical},
composition and projection give
\[
 \|(W_{\psi^\nu}^{\rm bal}\xi-\xi)/\nu\|_2
    \le C\delta\|\xi\|_{H^1}/\nu=O(\epsilon^{1-\vartheta}),\qquad
 \|(W_{\psi^\nu}^{\rm bal}\xi-\xi)/\nu\|_{H^1}
    \le C\delta\|\xi\|_{H^2}/\nu=O(\epsilon^{-\vartheta}).
\]
Thus the difference tends to zero in $H^\sigma$. Also
$(\xi-w_\nu^0)/\nu=o_{H^1}(1)$ and
$(U(\Psi_*+r_\nu)-U(\Psi_*))/\nu\to\mathrm D_\psi U(\Psi_*)[r_1]$
in $H^1$ by \eqref{oudec:two-norm}. The claims now follow from
\eqref{fin:middle}, the subcritical convergence in
Proposition~\ref{fin:fastprofile}, and \eqref{dec:sharp} for $s=3$.
\end{proof}

\begin{corollary}[Error after subtracting the first correction]
\label{fin:second}
Write $Z=Z_{g_*}$, $r_1=-RZ$, $L=1+|\log\epsilon|$. For $0<\sigma<1/2$,
\[
 \|\psi^\nu-\Psi_*-\nu r_1\|_{H^{2+\sigma}}
       \asymp_\sigma\nu\epsilon^{1/2-\sigma}.
\]
At $\sigma=0$ the proof below gives the preliminary bounds
$c\nu\sqrt\epsilon$ and $C\nu\sqrt\epsilon\,L$. The sharp order
$\nu\sqrt{\epsilon L}$ will follow from the local saddle analysis
(Corollary~\ref{fin:endpoint}).
\end{corollary}
\begin{proof}
First we give a quantitative Taylor estimate for the selected map.
Put $f=\Psi_*$, $r=\psi^\nu-f$, $\delta=\|r\|_{W^{3,p}}$,
$b=\Phi-I$, $\eta_{\rm lev}=\kappa(f)-f$; both $b,\eta_{\rm lev}$ have
$W^{2,p}$ norm at most $C\delta$. Then
\[
 \|U(f+r)-U(f)-\mathrm D_\psi U(f)[r]\|_2\le C\delta^2 .
\]
Indeed by Theorem~\ref{ge17ch:projection} the material law
$\mathcal E_{\mathbf C}\Pi_0(\cos\Phi_2)$ depends analytically on $b$
in a full $W^{2,p}$ neighborhood of zero in the equivariant space,
with values in $H^1$. Write it as $\Omega_*+M[b]+O_{H^1}(\delta^2)$.
Composing with $\Phi^{-1}$ and subtracting the physical mean yields
\[
 U(f+r)=\Omega_*+\Pi_0(M[b]-\nabla\Omega_*\cdot b)+O_{L^2}(\delta^2).
\]
Here $\|\Phi^{-1}-I+b\|_\infty\le C\delta^2$; Taylor integration
on bi-Lipschitz segments uses $\Omega_*\in H^2$ and
$\|M[b]\|_{H^1}\le C\delta$. The displayed linear part equals
$\mathrm D_\psi U(f)[-\Pi_0(\nabla f\cdot b)]$: differentiate the same
conjugation identity for $\Pi_0(f\circ(I+tb)^{-1})$ first for smooth
$b$ and then use density and Lemma~\ref{oudec:sobolev-DU}.
Also $\mathrm D_\psi U(f)[\Pi_0\eta_{\rm lev}]=0$ by reparametrization. Finally
$\|r+\nabla f\cdot b-\eta_{\rm lev}\|_{H^2}\le C\delta^2$
by Taylor expansion of $(f+r)\circ(I+b)=f+\eta_{\rm lev}$:
$f\in W^{4,p}$, $r\in W^{3,p}$ and composition with $I+tb$
is uniformly bounded on $W^{2,p}$. This proves the Taylor estimate.

For any centrally even compatible $h\in L^p$, $2<p<\infty$, one has
$\|\mathcal S_\nu h/\nu\|_2\le C_p L\|h\|_p$.
Indeed repeat the current and oscillation proof of
\eqref{fin:profilesmall} with $z=\mathcal S_\nu h/\nu$ and
$Tz=h-D\mathcal S_\nu h$: this right side is bounded by
$C_p\|h\|_p$ in $L^2$ and by $C_p\epsilon^{-2\vartheta}\|h\|_p$
in $L^p$ by \eqref{nl17:inverse:two-scale}, enough for the same
exponential-tail split.
Consequently $\|(\xi-w_\nu^0)/\nu\|_2\le C_p L\delta$ by
\eqref{dec:N} and Theorem~\ref{nl17:chart:source}.
Moreover $\|W_{\psi^\nu}^{\rm bal}\xi-\xi\|_2
\le C\delta\|\xi\|_{H^1}$ by composition as in
Proposition~\ref{dec:physical}. Take $\vartheta<1/4$. Substituting in
the selection equation gives
\begin{equation}\label{fin:reconstruction-error}
 \left\|B_1 q_\nu/\nu-w_\nu^0/\nu\right\|_2
 \le C(\delta^2/\nu+L\delta+\delta\epsilon^{3/2}/\nu)
 \le C\sqrt\epsilon .
\end{equation}
Equations \eqref{fin:profilesmall} and \eqref{li17:B1} now prove
the $L^2$ upper bound on $e=q_\nu/\nu-Dr_1$. For $\sigma>0$ apply
the preceding display and \eqref{fin:profilesmall} to see that
$e-(w_\nu^0/\nu+Z)=O_{L^2}(\sqrt\epsilon L)$; to avoid the logarithm
note that $e-B_1e$ is $O_{H^1}(\sqrt\epsilon L)$ by
Lemma~\ref{oudec:sobolev-DU}. The function
$B_1e-(w_\nu^0/\nu+Z)=B_1q_\nu/\nu-w_\nu^0/\nu$
has $H^1$ norm $O(\epsilon^{-1/2})$, so interpolation gives the
required $\epsilon^{1/2-\sigma}$ bound. The same bound for
$w_\nu^0/\nu+Z$ follows from \eqref{fin:profilehalf} and the
translation estimate for $Z$ by dyadic summation.

For the lower bound use a band $[N,2N)$ from
Proposition~\ref{fin:spectral}, with $N=B/\epsilon$. The band
norm of $Dr_1=-Z+\mathrm D_\psi U(f)[r_1]$ is at least $c N^{-1/2}$
for large $N$, since the second term is $H^1$. That of $q_\nu/\nu$
is at most $CN^{-1}\epsilon^{-1/2}$. Take $B$ large and apply
elliptic inversion.
\end{proof}

\subsection{One more energy estimate for the viscous solutions}
\label{fin:uppers}

\begin{lemma}[The fifth derivative]\label{dec:h5}
The exact viscous solution satisfies $\|\psi^\nu\|_{H^5}
\le C\epsilon^{-1/2}$.
\end{lemma}
\begin{proof}
Let $T_\nu=J(\psi^\nu,\cdot)$ and $h_\nu=D\omega^\nu+\cos y$.
Since $T_\nu\omega^\nu=-\nu h_\nu$, applying $D$ gives
\[
 (T_\nu+\nu D)h_\nu=[T_\nu,D]\omega^\nu+T_\nu\cos y.
\]
At the target $[T,D]\Omega_*+T\cos y=Tg_*$ distributionally.
Write $v=(-\psi^\nu_y,\psi^\nu_x)$ and
recall that $A_*=\operatorname{diag}(\alpha_0^2,1)$. Since $Dv\cdot\nabla\omega^\nu=0$,
the commutator reduces to
\[
 [T_\nu,D]\omega^\nu=-2\sum_i (A_*)_{ii}\,
                \partial_i v\cdot\nabla\partial_i\omega^\nu .
\]
The same identity holds for the limit. The right sides of the
transport equations thus differ in $L^2$ by $O(\epsilon^{1/2})$:
use the $L^\infty$ bound on the first velocity derivative and the
$L^2$ bound on the second vorticity derivative, applying
\eqref{dec:sharp} to the respective differences.

Set $z=h_\nu-\mathsf J_\epsilon g_*$. Then
$\|z\|_2\le C\epsilon^{1/2}$ by \eqref{dec:sharp} and
\eqref{li17:source-translation}. Moreover
$\|(T_\nu+\nu D)z\|_2\le C\epsilon^{1/2}$ by
\eqref{nl17:entry:smooth-T} and the preceding comparison. Indeed
the additional transport error is bounded by
$C\|r_\nu\|_{H^3}\|\nabla\mathsf J_\epsilon g_*\|_2
\le C\epsilon^{3/2}\epsilon^{-1/2}$.
Testing against $z$ gives $\nu\|\nabla z\|_2^2\le C\epsilon$.
Adding back the smoothed source yields
$\|\nabla h_\nu\|_2\le C\epsilon^{-1/2}$, which suffices by ellipticity.
\end{proof}

\begin{corollary}[Higher viscous derivatives]\label{dec:high}
For every integer $m\ge1$,
$\|\psi^\nu\|_{H^{m+4}}\le C_m\epsilon^{1/2-m}$.
\end{corollary}
\begin{proof}
Denote the right side of the equation for $h_\nu$ by $F$.
The preceding lemma starts the
induction. Suppose the assertion holds through $m$ and set
$A_0'=1$, $A_j'=\epsilon^{1/2-j}$ for $1\le j\le m$.
The induction hypothesis, the uniform $H^4$ bound and Sobolev
embedding give
\[
 \|\nabla^{j+1}v\|_\infty+
 \|\nabla^{j+2}\omega^\nu\|_2+\|\nabla^j h_\nu\|_2\le C_m A_j'.
\]
Since $A_j'A_{m-j}'\le A_m'$, Leibniz' rule gives
$\|\nabla^m F\|_2+\|[\nabla^m,T_\nu]h_\nu\|_2\le C_m A_m'$.
Indeed each transport commutator term has $j+1$ derivatives of $v$
and $m-j$ of $h_\nu$, $0\le j<m$. Test the differentiated equation
by $\nabla^m h_\nu$ to get
$\nu\|\nabla^{m+1}h_\nu\|_2^2\le C_m(A_m')^2$.
Elliptic inversion proves the next step.
\end{proof}

\subsection{The critical exponent and multiplicative Fourier bands}

Let $P_{[a,b)}$ denote Fourier restriction to $a\le |k|<b$.
For a fixed band ratio $\Lambda>1$, write
\[
 \mathscr E_N(u)=\tfrac12\sum_{N\le |k|<\Lambda N}
        (\alpha_0^2 k_1^2+k_2^2)|\widehat u(k)|^2.
\]
For $w=g_*,Z$ and $j\ge0$ define the positive constants
\[
 \mathcal C_j(w)=\frac1{4\pi}\int_\Sigma
             \frac{B_w^2}{(n\cdot A_* n)^j}\,d\ell
\]
using Proposition~\ref{fin:spectral}.

\begin{theorem}[Spectrum and sharp Sobolev rates]\label{dec:spectrum}
For every fixed $\Lambda>1$,
\begin{equation}\label{dec:shell}
 \lim_{N\to\infty}N^7\mathscr E_N(\Psi_*)
  =\frac{1-\Lambda^{-7}}{14}\,\mathcal C_3(g_*).
\end{equation}
The same limit holds for $\psi^\nu$ when $N\to\infty$ and
$N\epsilon\to0$. For some $N_0,c_0>0$ depending on the target and
band ratio,
\begin{equation}\label{dec:shellNS}
 \mathscr E_N(\psi^\nu)\asymp N^{-7}\qquad
                         (N_0\le N\le c_0/\epsilon).
\end{equation}

In particular $\Psi_*\in B^{9/2}_{2,\infty}\setminus H^{9/2}$.
For every fixed $3\le s<9/2$,
\begin{equation}\label{dec:scale}
 \|\psi^\nu-\Psi_*\|_{H^s}\asymp_s\epsilon^{9/2-s}.
\end{equation}
The exact endpoint laws and the supercritical rates are
\begin{align}
 \lim_{\nu\to0}\frac{\|r_\nu\|_{H^{5/2}}^2}{\nu^2|\log\epsilon|}
      &=\mathcal C_2(Z),&
 \lim_{\nu\to0}\frac{\|\psi^\nu\|_{H^{9/2}}^2}{|\log\epsilon|}
      &=\mathcal C_4(g_*),\label{dec:above}\\
 \|\psi^\nu\|_{H^s}&\asymp_s\epsilon^{9/2-s}
                         &&(9/2<s<\infty).\notag
\end{align}
Here $|\log\epsilon|=\tfrac12|\log\nu|$; normalizing by
$|\log\nu|$ instead halves both constants in \eqref{dec:above}.
\end{theorem}

\begin{proof}
Since $D^2\Psi_*=g_*-\cos y$, apply \eqref{fin:normal} to the
weight $\tfrac12(\xi\cdot A_*\xi)^{-3}$ on $1\le|\xi|<\Lambda$.
Integration of $r^{-8}/2$ proves \eqref{dec:shell}. Thus
$\|P_{[N,\Lambda N)}\Psi_*\|_2\asymp N^{-9/2}$.
Dyadic bands give the Besov statement and divergence. The perturbation
has band norm at most $CN^{-3}\epsilon^{3/2}$ by \eqref{dec:sharp},
a relative $O((N\epsilon)^{3/2})$. This gives the viscous limit
and \eqref{dec:shellNS}.

For either $w$ apply \eqref{fin:normal} on $[1,2)$ with weight
$|\xi|(n_\xi\cdot A_*n_\xi)^{-j}$, where $n_\zeta=\zeta/|\zeta|$ for $\zeta\ne0$.
The sum of $|k|(n_k\cdot A_*n_k)^{-j}|\widehat w(k)|^2$
over $N\le|k|<2N$ tends to $(\log 2)\mathcal C_j(w)$.
Summing up to $\epsilon^{-1}$ and dividing by $|\log\epsilon|$
therefore gives $\mathcal C_j(w)$ by Ces\`aro summation.
The final partial band contributes $O(1)$. Write $P=P_{[0,1/\epsilon)}$.
For $j=4,w=g_*$ the sum differs from $\|P\Psi_*\|_{H^{9/2}}^2$
by $O(1)$, since the lower orders are bounded in $H^4$. Moreover
$\|\psi^\nu-P\Psi_*\|_{H^{9/2}}\le C$ by the $H^3$ error below
the cutoff and Lemma~\ref{dec:h5} above.

For $j=2,w=Z$ the comparison is with $\|D^{-1}PZ\|_{H^{5/2}}^2$.
Here $\|q_\nu/\nu+\mathsf J_\epsilon Z\|_{H^{1/2}}\le C$ by
\eqref{fin:profilehalf} and the proof of Theorem~\ref{fin:physicalprofile}.
Replacing $\mathsf J_\epsilon$ by $P$ changes this norm by
$O(1)$. Indeed, the difference of the multipliers is $O(\epsilon|k|)$
below the cutoff and $O((\epsilon|k|)^{-1})$ above it, so the
bounds are summable over dyadic bands.
Inverting $D$ proves the other limit in \eqref{dec:above}.

For $3\le s<9/2$, the contribution of frequencies below $\epsilon^{-1}$
to $\|r_\nu\|_{H^s}$ is at most $C_s\epsilon^{3-s}\|r_\nu\|_{H^3}$.
Above this scale the target contributes at most
$C_s\epsilon^{9/2-s}$ by the geometric sum. The viscous flow
contributes at most $C_s\epsilon^{5-s}\|\psi^\nu\|_{H^5}$,
of the same order by Lemma~\ref{dec:h5}. For the reverse inequality
take one band starting at $N=B/\epsilon$. The ratio of its viscous
$L^2$ upper bound to its inviscid lower bound is at most
\[
 C N^{-5}\epsilon^{-1/2} N^{9/2}=C B^{-1/2}.
\]
Fix $B$ large. The reverse triangle inequality gives the required
lower bound throughout the stated range of $s$.

For $s>9/2$ split the viscous norm at $c_0/\epsilon$.
Below this cutoff, apply \eqref{dec:shellNS} on successive disjoint
bands. Each band contributes an amount comparable to $N^{2s-9}$ to
the squared norm, so the last full band dominates. Above the cutoff,
Corollary~\ref{dec:high} with $m+4\ge s$ bounds the $H^s$ norm of
the tail by $C_s\epsilon^{m+4-s}\epsilon^{1/2-m}$.
\end{proof}

\begin{remark}[What the exponent describes]\label{pe17:rev18:shell}
The exponent $-7$ in \eqref{dec:shell} refers to energy summed over
a band of width proportional to $N$.
For unit-width shells, set
\[
 E_n^{\rm unit}:=\frac12\sum_{n\le |k|<n+1}
       (\alpha_0^2 k_1^2+k_2^2)|\widehat{\Psi_*}(k)|^2,
 \qquad n\ge1.
\]
Since $\Psi_*\in H^4$, we have $\sum_{n\ge1}n^6 E_n^{\rm unit}<\infty$.
In particular
a lower bound $E_n^{\rm unit}\ge c n^{-7}$ for every large $n$ is impossible.
The angular information in \eqref{fin:normal} is a weak limit;
there is no assertion about individual modes or shrinking sectors.
\end{remark}

\section{Uniform errors and the two sides of a separatrix}\label{fin:local}

Dividing $q$ by $\nu$ reveals two scales. Its variation along a
regular return is of order $|\log\nu|$, but its oscillation in a ball
of radius $\sqrt\nu$ is bounded. We first control this local oscillation.
It lets us truncate the logarithm in the source and integrate along
each return. The $L^2$ estimate off the saddle disks then fixes the
additive constant. Finally we match the two ends through a saddle
square and test the error separately on either side of the arc.

\subsection{Local oscillation at the diffusive scale}
\label{sharp:local}
Throughout this section $q=q_\nu$, $r=r_\nu$, $L=1+|\log\epsilon|$,
$f=\Psi_*$, $s=f-f(v)$ in the band at $v$, and
$G=\nabla f\cdot A_*\nabla f$. Write $|\zeta|_{A_*}^2=\zeta\cdot A_*\zeta$.
In rescaled coordinates $z=(z_1,z_2)$, write
$D_z=\alpha_0^2\partial_{z_1}^2+\partial_{z_2}^2$.

\begin{lemma}[Oscillation on moving cylinders]\label{sharp:gradlemma}
The logarithmic growth of $q/\nu$ does not imply a logarithmic loss
in its derivatives at scale $\epsilon$. We prove
\begin{equation}\label{sharp:grad}
 \|\nabla q\|_\infty\le C\epsilon,\qquad
 [\nabla q]_{C^\beta}\le C_\beta\epsilon^{1-\beta}
                   \quad(0<\beta<1).
\end{equation}
More precisely, put $Q_a=(-a,a)\times B_a(0)$, $T=b_*\cdot\nabla$,
$X'=-b_*(X)$ and $u_{\rm loc}(t,z)=q(X(t)+\epsilon z)/\nu$ on $Q_2$.
Uniformly in $X(0)$, for $0<\beta<1$ and $1<p<\infty$,
\begin{equation}\label{sharp:cylinder}
 \sup_{|t|<1}\|\nabla_z u_{\rm loc}(t,\cdot)\|_{C^\beta(B_1)}
                 +\|\nabla_z^2u_{\rm loc}\|_{L^p(Q_1)}\le C_{\beta,p}.
\end{equation}
In particular $\nabla_z^2u_{\rm loc}=(\nabla^2 q)(X(t)+\epsilon z)$ since
$\epsilon^2=\nu$.
\end{lemma}
\begin{proof}
Write $u=q/\nu$, $\mathscr L_\nu=T+\nu D$. By
\eqref{li17:correction},
\[
 \mathscr L_\nu u=-g_*-e,\qquad e=aTr/\nu+J(r,q)/\nu.
\]
Here $\|\nabla r\|_\infty\le C\nu$ and $\|\nabla q\|_\infty\le
C\epsilon^\sigma$ for some $\sigma>0$, the latter from the preliminary
$W^{4,p}$ estimate with $2<p<4$. Thus $|e|\le C(|\nabla f|+\epsilon^\sigma)$.

\paragraph{Moving cylinders.}
We first prove a local criterion, then verify it away from the
saddles. This gives the gradient bound on the exit sections, which
is all we use to prove the criterion inside each saddle square.
The choice $X'=-b_*(X)$ gives the forward parabolic equation
\[
 \partial_t u_{\rm loc}-D_z u_{\rm loc}-\epsilon^{-1}[b_*(X+\epsilon z)-b_*(X)]\cdot\nabla_z u_{\rm loc}
 =(g_*+e)(X+\epsilon z).
\]
All such cylinders have bounded drift. Near a saddle level, set
$s=f-f(v)$ and $d=\max(\epsilon,|s(X(0))|)$. Recall that
$G=|\nabla f|^2_{A_*}$.
At each time the source differs from $-A_vG(X(t))\log d$
by a uniformly bounded amount in each finite $L^p_z$.
Indeed when $|s(X)|\gg\epsilon$ the logarithms differ by $O(1)$.
Otherwise $\log(|s|/\epsilon)$ is bounded in these norms on regular
arcs by flow coordinates. In a Morse chart $s=xy$, put
$R=\max(|x(X)|,|y(X)|,\epsilon)$. For $R\gg\epsilon$ the larger
coordinate is comparable to $R$ throughout the ball. The smaller,
divided by $\epsilon$, has negative logarithmic part bounded in
$L^p_z$ by change of variables; the positive part of $\log(|s|/\epsilon)$
is bounded. The extra $|\log R|$ is absorbed by $G=O(R^2)$.
For $R=O(\epsilon)$ rescale both coordinates and use the same argument.
The identical estimate holds for $Tg_*$ with $TG$ replacing $G$.

If the spatial oscillation of $u_{\rm loc}$ is bounded in $L^2_{t,z}$ after
subtraction of its smooth weighted spatial mean at each time, then
the interior parabolic $W^{2,1}_p$ estimates give a uniform bound
for both terms of \eqref{sharp:cylinder}.
Indeed first subtract a time primitive of the displayed constant
source (zero outside fixed saddle bands). The derivative of the weighted
mean of the result is bounded in $L^2_t$ by testing against a fixed
smooth compactly supported density of mass one and integrating by
parts, since the drift is divergence free. Subtracting one further
constant now gives a full $L^2$ bound. Apply the interior estimates
on nested cylinders: from $W^{2,1}_2$ parabolic Sobolev embedding in
two spatial dimensions gives every finite $L^p$, then take
$p>4/(1-\beta)$. The estimates for bounded drift follow from the
constant-coefficient heat estimate by interior interpolation.
In detail, localize between nested cylinders with gap $a$.
On the smaller cylinder the $L^p$ norms of $\nabla_z^2 u_{\rm loc}$
and $\partial_t u_{\rm loc}$ are bounded by
$C(\|\mathrm{source}\|_p+a^{-2}\|u_{\rm loc}\|_p+a^{-1}\|\nabla_z u_{\rm loc}\|_p)$,
where the norms on the right are taken on the larger cylinder and
$u_{\rm loc}$ denotes the normalized function.
Interpolate the last term on that cylinder at length $\theta a$,
obtaining $C\theta$ times the second derivative norm and
$C_\theta a^{-2}\|u_{\rm loc}\|_p$. Take $C\theta<1/8$ and iterate with halving
gaps. The embeddings used here also follow by convolution after cutoff:
on bounded time intervals the heat kernel belongs to $L^b$ for
$b<2$, and its spatial gradient has translation modulus
$O(|h|^{1-4/p})$ in $L^{p'}$ for $p>4$, by splitting the time
integral at $|h|^2$ and scaling.

This oscillation criterion holds near the centers by the $O(1)$
bound on $u$ there. For initial points in a compact set of regular
points the trajectories for $|t|\le2$ stay in another compact set
of regular points. Thus the spatial
Poincar\'e inequality suffices:
\[
 \int_{-2}^2\!\!\int_{|z|<2}|\nabla_z u_{\rm loc}|^2\,dz\,dt
 \le C\epsilon\nu^{-2}\|\nabla q\|_2^2\le C .
\]
Indeed the path spends $O(\epsilon)$ time in any ball of radius
$2\epsilon$, by partition into finitely many time intervals on each
of which a coordinate is uniformly monotone. This proves
\eqref{sharp:cylinder} and the local gradient bound on compact regular sets.

\paragraph{A saddle square.}
Use the ordered saddle coordinates introduced after
Lemma~\ref{ge17:fixed-morse}:
$s=xy$, $Tx=\lambda x$, $Ty=-\lambda y$, with $\lambda>0$ of class $C^1$. Let $\lambda_0=\lambda(0,0)$.
In these coordinates, define
\[
 H_v(x,y)=\int_0^x\frac{G(t,0)}{t\lambda(t,0)}\,dt
          -\int_0^y\frac{G(0,t)}{t\lambda(0,t)}\,dt .
\]
For $|x|,|y|\le h/4$ in a fixed small square of half-width $h$, put
$s_0=xy$, $d=\max(|s_0|,\epsilon)$. We show, uniformly in the initial
point, that
\begin{equation}\label{sharp:saddle-form}
 u(x,y)=u(h,s_0/h)+
 \frac{c_v}{\lambda_0}\log\frac h{\sqrt{x^2+K_0\nu}}
 -A_v[H_v(h,0)-H_v(x,y)]\log d+O(1),
\end{equation}
where $c_v=(F_*F_*')(f(v))+\cos y_v$ in the original coordinates.
In particular the oscillation on
balls of radius $2\epsilon$ is bounded: the exit term uses the regular
gradient estimate for $q$, both logarithms have bounded oscillation,
and $\epsilon L$ is bounded. For a sufficiently small inner square the
moving cylinder stays inside this region by the Lipschitz bound for
$b_*$. The criterion then gives \eqref{sharp:cylinder} also at
these initial points once \eqref{sharp:saddle-form}
is proved.

We use only the maximum principle. Round the corners of the square
smoothly, retaining $x=\pm h$ for $|y|\le h/2$ and the inner half-square.
For a fixed interior point $z_0=(x_0,y_0)$ write $E b$ for the value
there of the $\mathscr L_\nu$-harmonic extension of boundary data $b$,
and $I k$ for the value of the zero-boundary solution of
$-\mathscr L_\nu v=k$. Both are positive linear functionals, $E1=1$ and
\[
                  V(z_0)=E V-I(\mathscr L_\nu V).
\]
These formulas hold for $W^{2,p}$ functions, $p>2$, by ordinary
Dirichlet theory at each fixed $\nu$. In particular $I$ is represented
by a positive $L^{p'}$ density; no uniform elliptic constant is used.
Likewise $E$ is integration against a boundary probability measure,
by positivity and $E1=1$.
In the next estimates $s_0=x_0y_0$, $d=\max(|s_0|,\epsilon)$,
$\rho=|x|+|y|$ and $R_x=x^2+K_0\nu$.

\emph{Time and boundary estimates.}
The logarithm barrier of Lemma~\ref{fin:supbarrier} gives $I1\le CL$.
Applying the formula to $\sqrt{x^2+\nu}-\sqrt{y^2+\nu}$, whose
$\mathscr L_\nu$ is bounded below by $c\rho-C\epsilon$, gives $I\rho\le C$.
In particular $IG\le C$. The boundary mass of $|y|\ge h/2$ is
$O(\nu L)$ for $|y_0|\le h/4$: test with $(|y|-h/4)_+^4$,
whose drift is nonpositive and diffusion bounded above by $C\nu$.
Further,
\[
 \mathscr L_\nu(-K_0\nu/R_x)\ge c\nu/R_x,\qquad
 \mathscr L_\nu(\tfrac12\log R_x)=\lambda_0+
                   O(\rho+\epsilon+\nu/R_x).
\]
In the first inequality the drift is $2\lambda K_0\nu x^2/R_x^2$;
the principal diffusion is
$2K_0\nu^2(K_0\nu-3x^2)|\nabla x|_{A_*}^2/R_x^3$.
Split at $x^2=K_0\nu/4$ and take $K_0$ large, absorbing the
$Dx$ term of size $O(\epsilon K_0\nu/R_x)$.
Thus $I(\nu/R_x)\le C$. On the boundary portion $|y|<h/2$,
we have $\log\sqrt{R_x}=\log h+O(\nu)$. The remainder of the boundary
has mass $O(\nu L)$ and contributes $O(\nu L^2)$ to the boundary
average. We obtain
\[
 I1=\lambda_0^{-1}\log(h/\sqrt{x_0^2+K_0\nu})+O(1).
\]
In particular $|s_0|I1\le Cd(1+|\log d|)$ since
$|x_0|\ge |s_0|/h$.

\emph{Displacement in level.}
Set $l=s-s_0$. Since $Ts=0$ and $|s|\le CG$,
$I|l|\le C IG+|s_0|I1\le C$.
Applying the formula to $l^2$ yields $E l^2\le C\nu$ because
$\mathscr L_\nu l^2=2\nu(G+l Df)$. To see the corresponding
interior estimate, take $V=C_0-x^2+y^2>0$, so
$-\mathscr L_\nu V\ge cG-C\nu$. The product rule gives
$-\mathscr L_\nu(Vl^2)\ge cG l^2-C\nu(G+|l|)$, using bounded
coefficients. Since $Vl^2$ vanishes at $z_0$ and is nonnegative on
the boundary, $I(G l^2)\le C\nu$. Consequently
\[
 I(G|l|)\le C\epsilon,\qquad
 I|s|\le 2|s_0|I1+C\sqrt{\epsilon L}
\]
by Cauchy--Schwarz and $|s|\le2|s_0|+C\sqrt{G|l|}$.

For $0<b\le\epsilon$, apply the formula to a smooth convex
function of $s$ with second derivative at least one on $[-b,b]$
and derivative bounded by $Cb$. Since $E|l|\le C\epsilon$,
$\nu I(G\,{\bf1}_{|s|<b})\le C b(\epsilon+\nu I1)$.
It follows that
\[
                  I(G|\log(|s|/d)|)\le C.
\]
Indeed, the positive part of the logarithm contributes at most
$I(G|l|)/d$.
For the negative part integrate the sublevel estimates with $db/b$:
below $\epsilon$ use $Cb/\epsilon$; between $\epsilon$ and $d/2$
use $C\epsilon/d$ by displacement; above $d/2$ use $IG\le C$.

\emph{Recovering the logarithmic term.}
Since $G$ is $C^2$ and vanishes to second order, $H_v$ is $C^2$.
Moreover $TH_v=G+O(|xy|)$ by the bounded mixed derivative of $G$
and Lipschitz continuity of $\lambda$. Central symmetry makes $H_v$
even under simultaneous inversion. On the good boundary $x=\pm h$,
symmetry and the regular gradient bound give
$|u-u(h,s_0/h)|\le C|l|/\epsilon$ and
$|H_v-H_v(h,0)|\le C|s|$. On the exceptional boundary use
$|u|\le CL$ and boundedness of $H_v$. Hence
\[
 E u=u(h,s_0/h)+O(1),\qquad
 IG=H_v(h,0)-H_v(z_0)+O(d+\nu L+I|s|).
\]
Use the displacement estimate $I|s|\le 2|s_0|I1+C\sqrt{\epsilon L}$
and the time bound $|s_0|I1\le Cd(1+|\log d|)$.
After multiplication by $|\log d|$, the error in $IG$ is
therefore bounded by
$C[d(1+|\log d|)^2+\nu L^2+\sqrt\epsilon L^{3/2}]=O(1)$,
uniformly in the initial point.
Finally $g_*=c_v-A_vG\log|s|+O(\rho)$ in the square and $I|e|\le C$.
Inserting these estimates in $u(z_0)=E u+I(g_*+e)$ proves
\eqref{sharp:saddle-form}. The rescaled gradient estimate gives
\eqref{sharp:grad} for pairs at distance at most $c\epsilon$; for
more distant pairs use the supremum bound on the gradient.
\end{proof}

\subsection{Freezing the logarithm}

\begin{lemma}[The truncated source]\label{sharp:freeze}
Write $h_\nu=D\omega^\nu+\cos y$. In a fixed small band of either
saddle value,
\[
 h_\nu=-A_vG\log\max(|s|,\epsilon)+O(1).
\]
Off these bands $h_\nu=O(1)$. For $2\le p<\infty$ one has
$\|Dq\|_p\le C_p\epsilon^{1/p}$.
In the notation of Lemma~\ref{sharp:gradlemma} let
$d=\max(\epsilon,|s(X(0))|)$ and $B(t)=-A_vG(X(t))\log d$
in a saddle band, and $B=0$ off the bands. For every $0<\beta<1$,
\begin{equation}\label{sharp:cylinder-source}
 \sup_{|t|<1/2}\|h_\nu(X(t)+\epsilon\,\cdot)-B(t)\|_{C^\beta(B_{1/2})}
       \le C_\beta.
\end{equation}
\end{lemma}
\begin{proof}
Use the commutator equation
of Lemma~\ref{dec:h5}. In a moving cylinder as above subtract
$B(t)=-A_vG(X(t))\log d$ from $h_\nu(X+\epsilon z)$
(take zero outside saddle bands). The difference is bounded in
every finite cylinder $L^p$ norm. Indeed $h_\nu=g_*+Dq$ and
the second term in \eqref{sharp:cylinder} controls the full physical
Hessian of $q$ in these norms, hence also $Dq$, since $\epsilon^2=\nu$.

For the equation of the difference move with $X'=-b_*(X)$, retaining
the viscous drift. This adds a drift of size $O(\nu/\epsilon)$ in
scaled variables. Split the Hessian in the commutator as
$\nabla^2\omega^\nu=\nabla^2\Omega_*+\nabla^2q$.
The second summand is controlled as above.
By \eqref{ou17:vorticity-hessian} and the estimates for the
rescaled logarithm, the first has $L^p$ norm $O_p(L)$ on the cylinder.
The difference of the first drift derivatives is $O(\epsilon^{1/2})$
by the physical $H^4$ bound. Thus the right side before subtracting
$B'$ is $-Tg_*+O_{L^p}(1)$, and
$B'=A_v TG(X)\log d$ cancels its leading term. Interior parabolic
estimates on $Q_1$, followed by parabolic Sobolev embedding with
$p>4/(1-\beta)$, give \eqref{sharp:cylinder-source} on $Q_{1/2}$. At $t=0$, $z=0$ this yields
\[
 |h_\nu(X)+A_vG(X)\log\max(|s(X)|,\epsilon)|\le C.
\]
For $|s|\ge\epsilon$, it follows that $|Dq|\le C$.
For $|s|<\epsilon$, we obtain
\[
 |Dq|\le C(1+G|\log(|s|/\epsilon)|).
\]
For $p\ge2$ use $|Dq|^p\le C_p |Dq|^2$ where $|Dq|$ is bounded,
and on the remaining set use the last display with the constant
absorbed. Since $K(G^p)$ is uniformly bounded, coarea gives
\[
 \|Dq\|_p^p\le C_p\left(\|Dq\|_2^2+
           \int_0^\epsilon|\log(s/\epsilon)|^p\,ds\right)\le C_p\epsilon .
\]
\end{proof}

\subsection{The exact uniform error}

\begin{theorem}[Size and sign of the logarithmic correction]\label{sharp:exact}
For each saddle $v$ write $\lambda_v=\sqrt{|\det\nabla^2 f(v)|}$
and $c_v=\cos y_v+F_v a_v$. Then
\begin{equation}\label{sharp:constant}
\begin{aligned}
 q(v)&=\frac{c_v}{4\lambda_v}\nu|\log\nu|+O(\nu),\\
 \|q\|_\infty&=K_*\nu|\log\nu|+O(\nu),\qquad
 K_*:=\max_{v\ {\rm saddle}}\frac{|c_v|}{4\lambda_v}.
\end{aligned}
\end{equation}
On compact regular portions of a saddle return, let $t$ be Hamiltonian
time from the reflection section, $s=f-f(v)$, $d=\max(|s|,\epsilon)$.
There, uniformly in a fixed thin band,
\begin{equation}\label{sharp:regular}
 \frac{q(s,t)}{\nu}=A_v I_v(t)\log d+O(1),\qquad
 I_v(t)=\int_0^t G(0,t')\,dt'.
\end{equation}
\end{theorem}

\begin{proof}
\emph{Fixing the additive constant on an arc.}
With $e=(aTr+J(r,q))/\nu$ as in the proof of Lemma~\ref{sharp:gradlemma},
the equation gives $T(q/\nu)=-h_\nu-e$. The pointwise estimate
for $h_\nu$ just proved shows that the difference between the two
sides of \eqref{sharp:regular} has bounded $t$ derivative, since
$|s\log d|$ is bounded. Its oscillation across any interval of length
$\epsilon$ in $s$ is bounded by \eqref{sharp:grad} and the cutoff
in $d$. It suffices to bound its mean absolute value on every such
rectangle with time length fixed and positive.

Off fixed saddle disks the $L^2$ norm of $w_\nu^0/\nu+Z$ is
$O(\sqrt\epsilon)$ by \eqref{fin:weighted}.
Replacing $w_\nu^0$ by $w_\nu^0\circ\Phi^{-1}$ adds at most
$C\delta\|w_\nu^0\|_{H^1}/\nu=O(\epsilon^{1-\vartheta})$ to that bound,
where $\delta=\|r\|_{W^{3,p}}$ and $\vartheta<1/2$.
By \eqref{fin:transport-error} and the $O(\nu)$ bound for the
selected vorticity difference in the proof of
Proposition~\ref{dec:physical}, the mean of $|q/\nu+Z|$ on the
rectangle is bounded. Now $Z=-A_v I_v(t)\log|s|+O(1)$ by the
return calculation in Theorem~\ref{li17:source-modulus}, and
$\int_{-\epsilon}^\epsilon|\log(|s|/\epsilon)|\,ds=2\epsilon$.
This proves \eqref{sharp:regular}. The same argument with bounded
$Z,h_\nu$ gives $q=O(\nu)$ on regular compact sets disjoint from
the saddle levels. Near centers this follows from Proposition~\ref{dec:physical}.

\emph{Matching at the ends.}
Recall that $p_*$ is the sum over the level. The two middle edges are exchanged by central symmetry, so the limiting conductance of either one at $v$ is $P_v=\tfrac12\lim_{\sigma\to s_v}p_*(\sigma)$.
It is the integral of $G\,dt$ on one complete regular return
from the saddle to itself, by the disk estimate in the proof of
\eqref{ou17:sad-Padd}. Reflection about the section reverses time
and preserves $G$, so the endpoint values of $I_v$ are
$-P_v/2$ and $P_v/2$. The time element on one local passage is
$|dx|/(\lambda |x|)$; the positive eigenvalue $\lambda_0$ of the
linearized Hamiltonian field is $\lambda_v$. Thus
$t_e=-1/\lambda_v$ on a middle edge and
$A_v=-c_v/(\lambda_v P_v)$ by \eqref{ou17:sad-A}.
In particular the arc contribution in absolute value is at most
$|c_v||\log\epsilon|/(2\lambda_v)+O(1)$ after division by $\nu$.

Take $h$ fixed and small in \eqref{sharp:saddle-form}. At the outgoing
section $x=h$ the value of $I_v$ on the limiting arc is
$-P_v/2+H_v(h,0)$. Moving along the section to $s=s_0$ changes the
time coordinate by $O(|s_0|)$. Write $H_v(x,y)=H_x(x)-H_y(y)$,
where both terms are nonnegative, $O(x^2)$ and $O(y^2)$ respectively.
Substitution gives, with $l=\log(1/d)$ and $j=\log(h/\sqrt{x^2+K_0\nu})$,
\begin{equation}\label{sharp:core}
 \frac{\lambda_v q}{c_v\nu}
  =j-\tfrac12 l+\frac{H_x(x)-H_y(y)}{P_v}\,l+O(1).
\end{equation}
Here $0\le j\le l+O(1)$ in the inner square. Decrease $h$ so both
ratios $H_x/P_v,H_y/P_v$ are below $1/4$.
If $j\ge l/2$, then $x^2\le h^2 d$ and $H_x l$ is bounded, while
$H_y l/P_v\le j$. If $j<l/2$, then $H_x l/P_v\le l-j$ and
$H_y l$ is bounded: for small $d$ one has
$x^2\ge h^2d-K_0\epsilon^2\gtrsim_h d$ and $|xy|\le d$.
Thus the absolute value in \eqref{sharp:core} is at most $l/2+O(1)$.
At the saddle $j=|\log\epsilon|+O(1)$, $l=|\log\epsilon|$.
Together with the regular estimates this proves \eqref{sharp:constant}.
\end{proof}

By Corollary~\ref{oudec:reflection} the two saddles have equal
$\lambda_v$ and opposite $c_v$. Both therefore give the same
leading absolute value. As $\mu\to0$, $\lambda_v\to1/2$ and
$|c_v|\to1$, so $K_*\to1/2$. This is an iterated limit; the
estimate does not locate a maximizer at positive viscosity.

\subsection{The sharp remainder in \texorpdfstring{$H^2$}{H²}}
Along a regular arc the strip $|s|<\epsilon$ has area $O(\epsilon)$.
Near a saddle, $s=xy$ and the area element is comparable to
$dx\,ds/|x|$. We show that the error persists over a logarithmic
range of $x$ and that this accounts for the entire loss.

\begin{corollary}[The endpoint after subtraction]\label{fin:endpoint}
On either branch at fixed aspect,
\[
  \|r_\nu-\nu r_1\|_{H^2}\asymp \nu\sqrt{\epsilon L},
  \qquad L=1+|\log\epsilon|,\quad \epsilon=\sqrt\nu.
\]
\end{corollary}
\begin{proof}
\emph{Upper bound.}
Set $v=w_\nu^0/\nu+\mathsf J_\epsilon Z$. Let $\mathcal U$ be the union of two
small fixed saddle disks. By \eqref{fin:weighted},
\eqref{fin:profilehalf} and the translation bound for $Z$,
\[
 \|\nabla v\|_2\lesssim\epsilon^{-1/2},\qquad
 \|v\|_{L^2(\mathcal U^c)}\lesssim\sqrt\epsilon .
\]
For $F=(T+\nu D)v=T\mathsf J_\epsilon Z-g_*+\nu D\mathsf J_\epsilon Z$,
\eqref{li17:smooth-primitive}--\eqref{li17:smooth-error} and
\eqref{li17:source-translation} give
$\|F\|_{H^{-1}}\lesssim\epsilon^{3/2}$.

In each saddle square use the \emph{stable} coordinate $y$, so
$Ty=-\lambda y$, $\lambda\ge c>0$. Take a nonnegative cutoff $\chi$
equal to one on the corresponding disk and supported in the larger
chart, with the two supports disjoint. Sum the local
weights $\chi\log(C/\sqrt{y^2+K\nu})$ to form $b$, with $C$ fixed
large so $b\ge0$. Then $\|b\|_\infty\lesssim L$ and
$\|\nabla b\|_\infty\lesssim\epsilon^{-1}$. Where $\chi=1$ write
$R_y=y^2+K\nu$. There
\[
 (T-\nu D)b=\frac{\lambda y^2}{R_y}
 +\frac{\nu(K\nu-y^2)}{R_y^2}|\nabla y|_{A_*}^2
 +\frac{\nu y}{R_y}Dy\ge c_K>0.
\]
Indeed split at $y^2=K\nu/2$, take $K$ large and then $\nu$ small,
as in Lemma~\ref{fin:supbarrier}. On the cutoff annuli the absolute
value is $O(L)$. The sign of the diffusion here is the adjoint one.
Testing by $-2bv$ gives
\[
 \int (T-\nu D)b\,v^2\,dm+
       2\nu\int b|\nabla v|_{A_*}^2\,dm=-2\langle F,bv\rangle .
\]
Thus, with $X=\|v\|_2$,
\[
 X^2\lesssim\epsilon L+\epsilon^{3/2}
      \big(L\epsilon^{-1/2}+\epsilon^{-1}X\big)
 \quad\Longrightarrow\quad X\lesssim\sqrt{\epsilon L}.
\]
As $\|Z-\mathsf J_\epsilon Z\|_2\lesssim\sqrt\epsilon$,
the same bound holds for $w_\nu^0/\nu+Z$. Now $B_1Dr_1=-Z$ and
\eqref{fin:reconstruction-error} gives
$\|B_1 q_\nu/\nu-w_\nu^0/\nu\|_2\lesssim\sqrt\epsilon$.
Use Lemma~\ref{li17:selected-tangent} and invert $D$.

\emph{Lower bound.}
In a positive quadrant of one saddle square let $0<x,y<h/4$,
$s=xy$, $H_v=H_x-H_y$ as in \eqref{sharp:core}. The corresponding
inviscid formula is
\[
 \frac{\lambda_v}{c_v}(-Z(x,y))
 =\log(h/x)+
       \left(-\frac12+\frac{H_v(x,y)}{P_v}\right)
                              \log(1/s)+O(1).
\]
Indeed flow to $(h,s/h)$ in time $t_{\rm exit}$. Then
$-Z(x,y)=-Z(h,s/h)+\int_0^{t_{\rm exit}} g_*\,dt$. Since
$\int_0^{t_{\rm exit}} (x(t)+y(t))\,dt=O(1)$ by hyperbolicity,
$t_{\rm exit}=\lambda_v^{-1}\log(h/x)+O(1)$. Also
$\int_0^{t_{\rm exit}} G\,dt=H_v(h,0)-H_v(x,y)+O(s+st_{\rm exit})$
by $TH_v=G+O(s)$. The error times $\log s$ stays bounded since
$x\ge s/h$. Insert $g_*=c_v-A_vG\log s+O(x+y)$ and the return
formula $-Z(h,s/h)=A_v(-P_v/2+H_v(h,0))\log s+O(1)$
from Theorem~\ref{li17:source-modulus} and the matching argument of
Theorem~\ref{sharp:exact}. This proves the formula with a uniform
bounded remainder.

Take a large fixed $M>0$ and the region
\[
 e^{-M-1}\epsilon<s<e^{-M}\epsilon,\qquad
              \epsilon^{2/3}<x<\epsilon^{1/3},\qquad y=s/x .
\]
Both coordinates tend uniformly to zero and $x/\epsilon\to\infty$.
Subtract the inviscid formula from \eqref{sharp:core}.
Since $Dr_1=-Z-a r_1$ and $ar_1$ is bounded, we get
\[
 \frac{\lambda_v}{c_v}(q_\nu/\nu-Dr_1)
 =-\tfrac12\log(1+K_0\nu/x^2)
   +\left(\tfrac12-\frac{H_v}{P_v}\right)\log(\epsilon/s)+O(1).
\]
The remainder bound is independent of $M$, and the coefficient of
the last logarithm is at least $1/4$ in a small square. Choose $M$
first and then $\epsilon$ sufficiently small. The absolute value is
bounded below by a positive constant throughout this region, whose
area is comparable to $\epsilon|\log\epsilon|$ with constants depending
on $M$, by $dx\,dy=dx\,ds/x$ and the bounded chart Jacobian and
its inverse. This gives the matching lower bound.
\end{proof}

\subsection{The correction on each regular arc}

One can read the signed coefficient at two transverse scales without
differentiating any remainder. Take $0<\lambda<1$, $0\le\rho\in
C_c^\infty((1,2))$ of mass one, $\rho_b(s)=b^{-1}\rho(s/b)$,
and a smooth time cutoff $\zeta$ supported on a regular return.
By \eqref{sharp:regular}, on either side,
\[
 \int\!\!\int q(s,t)\zeta'(t)
  [\rho_\epsilon(\pm s)-\rho_{\epsilon^\lambda}(\pm s)]\,ds\,dt
 = \nu A_v(1-\lambda)|\log\epsilon|
             \int G(0,t)\zeta(t)\,dt+O(\nu).
\]
Indeed the two averages of $\log d$ differ by
$(1-\lambda)\log\epsilon$, and $I_v'=G(0,\cdot)$.
To detect derivatives \emph{inside} a single strip we instead
use the two vanishing moments of Lemma~\ref{li17:arc-test}.

\begin{theorem}[Strip estimates and a signed increment]\label{arc:sharp}
Take any regular Hamiltonian rectangle on a saddle level through $v$,
with $s=\Psi_*-\Psi_*(v)$, $T=\partial_t$, and any time interval $I$
of positive length compactly inside the rectangle. Fix $0<c_1<c_2$.
On either strip
$S_\epsilon^\pm=\{c_1\epsilon<\pm s<c_2\epsilon,\ t\in I\}$,
\begin{equation}\label{arc:strip}
 \|\nabla^j q\|_{L^p(S_\epsilon^\pm)}
 \asymp \epsilon^{2-j+1/p}
 \qquad (j=1,2,\quad 1\le p\le\infty).
\end{equation}
Here $q=D(\psi^\nu-\Psi_*)$, derivatives are in the original torus
coordinates, and $1/\infty=0$. Uniformly for $|s|\le c_2\epsilon$ and
$t_0,t\in I$,
\begin{equation}\label{arc:increment}
 q(s,t)-q(s,t_0)
 =-\nu A_v|\log\epsilon|\int_{t_0}^t G(0,t')\,dt'+O(\nu).
\end{equation}
In particular $\operatorname{osc}_{S_\epsilon^\pm}q\asymp\nu|\log\nu|$.
The constants may depend on the target, rectangle, interval and strip.
\end{theorem}

\begin{proof}
The increment follows from \eqref{sharp:regular} (or by integrating
$Tq=-\nu h_\nu-aTr-J(r,q)$ and using Lemma~\ref{sharp:freeze}).
The transverse gradient bound \eqref{sharp:grad} then gives the
oscillation assertion. For the Hessian upper bound take balls of
radius $c\epsilon$ about points of the strip, so $|s|\asymp\epsilon$
in each enlarged ball. In rescaled coordinates $h_\nu$ minus the
frozen constant $B(0)$ has bounded $C^\beta$ norm by
\eqref{sharp:cylinder-source}. The same holds for $g_*-B(0)$:
\eqref{arc:g} bounds the difference at the center, and
\eqref{lidec:arm-gradient} gives $|\nabla g_*|\le C/\epsilon$
on the enlarged ball. Thus $Dq=h_\nu-g_*$ is bounded
in rescaled $C^\beta$. Apply the interior elliptic Schauder estimate
to $(q(z_0+\epsilon z)-q(z_0))/\nu$, bounded by \eqref{sharp:grad}.
This proves the upper estimates. Put $L=1+|\log\epsilon|$.

For the lower bounds, take the test of Lemma~\ref{li17:arc-test}
before central averaging, supported in the chosen strip; the
physical equation holds against all tests. Use ordinary area.
The forcing pairing in \eqref{li17:correction} has magnitude
at least $c\nu$. The pairing with $J(r,q)$ is $O(\nu\epsilon)$.
In the pairing with $T(ar)$, move $T$ onto the test function.
Since $T\phi_\epsilon$ has zero transverse mass, we may subtract
$(ar)(0,t)$ from $ar$. Since $a-a_v=O(\epsilon(1+L))$, the resulting pairing is
$O(\nu\epsilon(1+L))$. For $Tq$ integrate by parts transversely
using the first or second compactly supported primitive of
$T\phi_\epsilon$, of respective supremum norms $O(1),O(\epsilon)$.
For $\nu Dq$ move one or zero derivatives onto the test. Hence
\[
 c\epsilon^2\le C\|\nabla q\|_{L^1(S_\epsilon^\pm)},\qquad
 c\epsilon^2\le C\epsilon
 \big(\|\nabla^2 q\|_{L^1(S_\epsilon^\pm)}
               +\|\nabla q\|_{L^1(S_\epsilon^\pm)}\big).
\]
The last gradient term arises when we differentiate the chart.
It contributes $O(\epsilon^2)$ inside the parentheses. This proves both $L^1$
bounds, and H\"older on the strip proves the rest.
\end{proof}

Each such strip therefore carries a positive fraction of the global
squared $L^2$ norm of each derivative in \eqref{arc:strip}. The
$L^\infty$ estimate for the Hessian requires the inner cutoff $c_1>0$:
on a strip reaching $s=0$ the limiting Hessian of vorticity is
unbounded whereas the viscous one is smooth.

\begin{corollary}[Transverse variation]\label{arc:holder}
For every $0<\beta<1$ and either strip of Theorem~\ref{arc:sharp},
\[
 [\nabla q]_{C^{0,\beta}(S_\epsilon^\pm)}
   \asymp_\beta\epsilon^{1-\beta}.
\]
In particular $\|r\|_{C^{3,\beta}}\gtrsim_\beta\epsilon^{1-\beta}$.
\end{corollary}
\begin{proof}
The upper bound follows by interpolation of the two supremum bounds
in \eqref{arc:strip}, using the uniformly bi-Lipschitz flow chart
on a rectangular strip. For the lower bound revisit the $j=1$ test
in that proof. First absorb the $O(\epsilon^3(1+L))$ errors from
$J(r,q)$ and $T(ar)$ into the forcing lower bound, where
$L=1+|\log\epsilon|$. The principal pairings after integration by parts are
integrals against $\nabla q$ of a bounded $C^1$ vector coefficient
times either the first transverse primitive of $T\phi_\epsilon$
or $\nu\partial_s\phi_\epsilon$. Both scalar factors are bounded
and have zero transverse integral at each time, the former by the
vanishing first moment of $\chi_{\rm test}$. The remaining diffusion term
with $\nu\partial_t\phi_\epsilon$ is $O(\epsilon^3)$ by
\eqref{arc:strip}. Subtract the value of each coefficient times
$\nabla q$ at the transverse midpoint for the same time. Its variation
is at most $C(\epsilon^\beta[\nabla q]_{C^{0,\beta}(S_\epsilon^\pm)}
+\epsilon^2)$ by the gradient bound. Hence
$c\epsilon^2\le C\epsilon^{1+\beta}
[\nabla q]_{C^{0,\beta}(S_\epsilon^\pm)}+O(\epsilon^3)$, as required.
\end{proof}

\begin{corollary}[Global derivative rates]\label{dec:holder}
For $0<\beta<1$ and $2\le p<\infty$,
\[
 \|r\|_{C^{3,\beta}}\asymp_\beta\epsilon^{1-\beta},\qquad
 \|r\|_{W^{3,p}}\asymp_p\epsilon^{1+1/p},\qquad
 \|r\|_{W^{4,p}}\asymp_p\epsilon^{1/p}.
\]
For $1<p<2$ and $j=3,4$,
\[
 c_p\epsilon^{1/p}\le \epsilon^{j-4}\|r\|_{W^{j,p}}
 \le C_p\epsilon^{1/p}(1+|\log\epsilon|)^{1/p-1/2}.
\]
There is no convergence in $C^{3,1}$ or $W^{4,\infty}$.
\end{corollary}
\begin{proof}
Use Schauder inversion of $Dr=q$ with \eqref{sharp:grad}, and
$L^p$ inversion with Lemma~\ref{sharp:freeze} and
$\|\nabla q\|_p^p\le\|\nabla q\|_\infty^{p-2}\|\nabla q\|_2^2$
for $p\ge2$. For smaller $p$ use Appendix~\ref{app:low}.
The reverse inequalities follow by restriction to just one strip,
Theorem~\ref{arc:sharp} and Corollary~\ref{arc:holder}. The endpoint
fails by the unbounded Hessian of $\Omega_*$.
\end{proof}

The restriction $p<4$ in the contraction concerns the construction,
not the final regularity of the fast variable. To see this, return
to the physical solution and use a moving cylinder once more.

\begin{corollary}[Sharp size of the fast response]\label{sharp:passive}
On either branch, for each fixed $2<p<\infty$,
\[
 \|\xi_\nu\|_{W^{2,p}}\asymp_p\|w_\nu^0\|_{W^{2,p}}
 \asymp_p\epsilon^{1/p},\qquad
 \|\xi_\nu-w_\nu^0\|_{W^{2,p}}\le C_p\epsilon^{3/p}.
\]
Here $\xi_\nu=(I-E_*)\Pi_0[(D\psi^\nu)\circ\Phi_{\psi^\nu}]$.
\end{corollary}
\begin{proof}
By Corollary~\ref{dec:holder}, $\delta=\|r_\nu\|_{W^{3,p}}\lesssim_p
\epsilon^{1+1/p}$. Apply Theorem~\ref{ge17ge:global} at this $p$; the consistency
argument in Section~\ref{ge17ge:section} gives the same map $\Phi$.
As in the proof of Theorem~\ref{nl17:closure:realization},
$w=\Pi_0[(D\psi^\nu)\circ\Phi-U^\flat]$ satisfies
$\mathcal E_{\mathbf C}w=0$ and $\xi_\nu=(I-E_*)w$. The proof of
\eqref{dec:shift} uses only the $W^{2,p}$ displacement estimate for
$\Phi$ and the translation bound from Theorem~\ref{li17:source-modulus},
so it applies at this exponent. Thus by Corollary~\ref{bal:reverse}
and \eqref{nl17:chart:selected-material},
\[
 \|\xi_\nu\|_{W^{2,p}}\lesssim\|w\|_{W^{2,p}}
 \lesssim\|q_\nu\|_{W^{2,p}}+\delta^{1/p}+\delta
 \lesssim\epsilon^{1/p}.
\]

For centrally even compatible $h\in L^p$ set $u=\mathcal S_\nu h$. We claim
\[
 \|u\|_{W^{2,p}}\lesssim_p\|h\|_p+\epsilon^{-1}\|\nabla u\|_p
 \lesssim_p\epsilon^{-(1-2/p)}\|h\|_p .
\]
Indeed, with $\vartheta=1-2/p$, interpolation and
\eqref{nl17:inverse:main} give
$\|\nabla u\|_p\lesssim_p\|u\|_{H^1}^{1-\vartheta}
\|u\|_{H^2}^{\vartheta}\lesssim_p\epsilon^{1-\vartheta}\|h\|_p$,
proving the second inequality.
For the first, take $X'=-b_*(X)$, $X(0)=a$, and
$u_{\rm loc}=u(X+\epsilon z)/\nu$ as in Lemma~\ref{sharp:gradlemma}. Then
$\partial_t u_{\rm loc}-D_zu_{\rm loc}=c\cdot\nabla_z u_{\rm loc}-h(X+\epsilon z)$ with
$c=\epsilon^{-1}[b_*(X+\epsilon z)-b_*(X)]$ uniformly bounded on $Q_2$.
Subtract $m(t)=\int\chi u_{\rm loc}\,dz$ for a smooth density $\chi$ of mass one
supported inside $B_2$. Integration by parts bounds $|m'|$ by the
spatial $L^p$ norms of $\nabla_z u_{\rm loc}$ and $h(X+\epsilon z)$ there.
Poincar\'e and the interior heat estimate for $u_{\rm loc}-m$ give
\[
 \|\nabla_z^2 u_{\rm loc}\|_{L^p(Q_1)}
 \lesssim_p\|\nabla_z u_{\rm loc}\|_{L^p(Q_2)}
             +\|h(X+\epsilon z)\|_{L^p(Q_2)} .
\]
Integrate the $p$th powers over $a$. For fixed $t,z$ the map
$a\mapsto X(t;a)+\epsilon z$ preserves area. Since $\nabla_z^2u_{\rm loc}=\nabla^2 u$
and $\nabla_z u_{\rm loc}=\epsilon^{-1}\nabla u$ at the translated point, the claim
follows by zero mean.

The affine formula \eqref{dec:N} applies at this $p$ by
Theorem~\ref{nl17:chart:source}, independently of the contraction.
Thus \eqref{ge17ph:reduced} gives
$\xi_\nu-w_\nu^0=-\mathcal S_\nu N(r_\nu,\xi_\nu)$ with compatible
source of size $O(\delta)$ in $L^p$.
The claim gives the stated error. The lower test in the proof of
Theorem~\ref{nl17:entry:leading} uses Lemma~\ref{li17:arc-test}
and works for every such $p$. Since $3/p>1/p$, both lower bounds follow.
\end{proof}

\section{Linear response and dependence on viscosity}\label{mod:response}
The contraction was designed to solve the stationary equation.
For a forced linearization one must also account for the invariant
part of the forcing. This part determines the singular limit of the
inverse. The complementary estimate then controls the speed at
which a solution moves as viscosity varies.

\subsection{Nondegeneracy at positive viscosity}
\label{dec:analyticsec}

Counting solutions does not imply nondegeneracy. We perturb a
physical solution and separate its residual into invariant and fast
parts. Only the former contributes to the limit of the inverse
multiplied by viscosity.
Recall that $\mathscr L_\nu=T+\nu D$ acts on a scalar with the drift fixed.
Here $L_\nu$ denotes the derivative of the full residual with respect to the streamfunction.

\begin{theorem}[Analytic branches and the singular physical inverse]\label{dec:analytic}
At either solution of Corollary~\ref{dec:count}, for all sufficiently
small $\nu>0$, the physical derivative
$L_\nu=\mathrm D_\psi\mathcal F_\nu(\psi^\nu)$ is an isomorphism
\[
 H^{k+4}_{\mathrm{ce},0}\longrightarrow H^k_{\mathrm{ce},0}
                    \qquad (k=0,1,\ldots).
\]
The branches are locally real analytic in $(\alpha,\nu)$ in these
streamfunction spaces at positive viscosity. For each $2<p<\infty$ and
$2\le P\le\infty$, at fixed aspect we have the operator-norm limit
\begin{equation}\label{fin:physical-inverse}
 \nu L_\nu^{-1}\ \longrightarrow\ R E_* D^{-1}
 \quad\text{in }\mathcal L(L^P_{\mathrm{ce},0},W^{3,p}_{\mathrm{ce},0}),
 \qquad R=(B_1D)^{-1}.
\end{equation}
The limit is compact of infinite rank. In particular the inverse
norm between these spaces is comparable to $\nu^{-1}$.
\end{theorem}
\begin{proof}
The derivative is $\nu D^2$ plus terms of order at most three,
so it is Fredholm of index zero and its kernel is smooth.
We first prove a quantitative estimate with $2<p<4$ and
$p<P<\infty$; the gap is used in the graph estimate below. For a smooth mean-zero centrally even $h$, set
$\psi^\nu(t)=\psi^\nu+th$, $r^\nu(t)=\psi^\nu(t)-\Psi_*$ and
\[
 f_t=\mathcal F_\nu(\psi^\nu(t))=t L_\nu h+t^2J(h,Dh),\qquad
 \eta_t=\nu^{-1}\|f_t\|_P .
\]
Here $t$ parametrizes a perturbation at fixed viscosity. Recall that $r^\nu(0)=r_\nu=\psi^\nu-\Psi_*$.
Write $\omega_t=D\psi^\nu(t)$ and use the subscript $t$ for the balanced
coefficients and pullbacks. All estimates below have constants
independent of small $\nu$ and of $h$; the admissible size of $t$
may depend on both.

\emph{The invariant part of the defect.}
For invariant $v$ the physical Dirichlet pairing of
$e_t=E_{\psi^\nu(t)}\omega_t-U(\psi^\nu(t))$ with $v$ is
$-\nu^{-1}\langle f_t,v\rangle$, since transport pairs to zero.
Thus
\begin{equation}\label{fin:eulerian-defect}
 e_t=\nu^{-1} E_{\psi^\nu(t)}D^{-1}f_t,\qquad
 \|e_t^\flat\|_{W^{2,p}}\le C\eta_t,\qquad
 e_t^\flat=e_t\circ\Phi_t .
\end{equation}
Indeed the material invariant Dirichlet problem has density
$b_t=-\nu^{-1}j_t(f_t\circ\Phi_t)$ of integral zero, with
$\|b_t\|_P\le C\eta_t$. Use \eqref{nl17:chart:selected-material}
with the weighted mean constraint. The bound for $V_{b_t}$ in
Proposition~\ref{nl17:diffusion:projection} needs only
$\|K b_t\|_{L^p(ds)}\le C\|b_t\|_P$, which holds by H\"older and
the finite moments of the period since $P>p$.

Put $w_t=\Pi_0[\omega_t\circ\Phi_t-U_t^\flat-e_t^\flat]$.
Then $\mathcal E_{\mathbf C_t}w_t=0$ and $w_t$ is continuous at zero
in $W^{2,p}$ by smoothness of the physical path and the material
estimates. By Corollary~\ref{bal:reverse},
$\xi^\nu(t)=(I-E_*)w_t$ is bounded in $W^{2,p}$ and
$(I-\mathcal E_{\mathbf C_t})\xi^\nu(t)=w_t$. At $t=0$ this gives $\xi^\nu(0)=\xi_\nu$. In fact $\xi^\nu(t)\to\xi_\nu$
in this norm: write $\mathbf C^{\,\nu}=\mathbf C_{\psi^\nu}$ and use
\[
 (I-\mathcal E_{\mathbf C^{\,\nu}})(\xi^\nu(t)-\xi_\nu)
 =w_t-w_0+(\mathcal E_{\mathbf C_t}-\mathcal E_{\mathbf C^{\,\nu}})\xi^\nu(t).
\]
The right side tends to zero by \eqref{nl17:diffusion:Edifference},
and the fixed left map has bounded inverse on its range. In particular
$\xi^\nu(t)$ stays inside the contraction ball for small $t$, since the
fixed point lies in its interior by \eqref{dec:entry} and the strict
choice of radius.

\emph{The fast part is smaller.}
By construction $\mathcal G(r^\nu(t),\xi^\nu(t))=e_t$, with
$\|e_t\|_{W^{1,p}}\le C\eta_t$ by composition.
The proof of Theorem~\ref{nl17:chart:chart} gives a locally Lipschitz
inverse of $(r,\xi)\mapsto(\mathcal G(r,\xi),\xi)$ near zero.
Both pairs are in this neighborhood for small $\nu$ and then small
$t$, so $\|r^\nu(t)-r(\xi^\nu(t))\|_{W^{3,p}}\le C\eta_t$.
The difference between the actual material vorticity and the one
assigned to $(r^\nu(t),\xi^\nu(t))$ is exactly $e_t^\flat$. It has zero
transport and $\|d_t\operatorname{div}(\mathbf C_t\nabla e_t^\flat)\|_p
\le C\eta_t$. Thus \eqref{ge17ph:metric} gives
\[
 \|T\xi^\nu(t)+\nu\mathcal H(r^\nu(t),\xi^\nu(t))\|_p\le C\nu\eta_t .
\]
The same estimate holds with $r(\xi^\nu(t))$ in place of $r^\nu(t)$ by
Theorem~\ref{nl17:chart:source}. The resulting residual is compatible.
Applying $\nu^{-1}\mathcal S_\nu$ and using \eqref{dec:entry}
bounds the fixed point defect by $C\epsilon^{1-\vartheta}\eta_t$
in $Y_\epsilon$. Contraction and interpolation therefore give
\[
 Y_\epsilon(\xi^\nu(t)-\xi_\nu)\le C\epsilon^{1-\vartheta}\eta_t,\qquad
 \|\xi^\nu(t)-\xi_\nu\|_{W^{1,p}}\le C\epsilon^{1-2\vartheta}\eta_t.
\]

\emph{Linearization.}
Set $Q_\nu=\mathrm D_r\mathcal G(r_\nu,\xi_\nu)$.
By Theorem~\ref{nl17:chart:chart} and the convergence of the chart
data, $Q_\nu\to B_1D$ in operator norm from $W^{3,p}$ to $W^{1,p}$.
By affinity in the fast variable,
\[
 \mathcal G(r^\nu(t),\xi_\nu)=e_t+W_{\psi^\nu(t)}^{\rm bal}(\xi^\nu(t)-\xi_\nu).
\]
Divide by $t$ and let $t\to0$ at fixed $\nu$, using
\eqref{fin:eulerian-defect} and \eqref{ge17ch:fast-bound}. This yields
\begin{equation}\label{fin:linear-response}
 \|\nu Q_\nu h-E_{\psi^\nu}D^{-1}L_\nu h\|_{W^{1,p}}
 \le C\epsilon^{1-2\vartheta}\|L_\nu h\|_P .
\end{equation}
No derivative of $\xi^\nu(t)$ is needed. Here $E_{\psi^\nu(t)}$ is strongly
continuous on $W^{1,p}$ by its conjugation formula in
Section~\ref{ge17ch:section}: the transported projections vary in
operator norm, and both composition maps vary strongly by smooth
approximation and their uniform bounds.

As $Q_\nu$ is invertible for small $\nu$, \eqref{fin:linear-response}
excludes a kernel. Fredholm theory proves the stated isomorphisms.
The physical map is polynomial in the parameters and streamfunction,
so the analytic implicit-function theorem gives local analytic germs;
at fixed aspect these agree by the count and the sign of the detuning.
Central symmetry matters: in the unrestricted space the nonzero
centrally odd function $\partial_x\psi^\nu$ lies in the kernel.

\emph{Changing the target exponent.}
Now fix any $2<p<\infty$. Corollaries~\ref{dec:holder} and
\ref{sharp:passive} give $(r_\nu,\xi_\nu)\to(0,0)$ in
$W^{3,p}\times\mathcal V^{2,p}$. Thus $Q_\nu\to B_1D$ also at
this exponent by \eqref{nl17:chart:G}--\eqref{nl17:chart:mixed-derivative}.
No contraction at this exponent is needed.
Put $M_\nu=Q_\nu^{-1}E_{\psi^\nu}D^{-1}$. The operators $M_\nu$
converge to $RE_*D^{-1}$ in norm from $L^2$ to $W^{3,p}$. Indeed
$D^{-1}$ takes the $L^2$ unit ball into a relatively compact subset
of $W^{1,p}$. On a finite $\delta$-net for this image the projections
converge uniformly by strong continuity. Their uniform bounds control
the error off the net by $C\delta$. Now use $Q_\nu^{-1}\to R$.

Write $\vartheta_s=1-2/s$ and choose $2<q<P_c<\min\{p,4\}$ with
$\vartheta_{P_c}<\min\{1/12,(1-\vartheta_p)/5\}$. Run the defect
estimate at $(q,P_c)$ through the $Y_\epsilon$ bound. The base
solution is the same by Theorem~\ref{nl17:closure:realization}.
For fixed $\nu$ take $t$ small enough for both coordinate neighborhoods.
The consistency argument in Section~\ref{ge17ge:section} gives the same
$\Phi_t$ at both exponents. Since $U_t^\flat$ and $e_t^\flat$
are invariant, the fast path is $\xi^\nu(t)=(I-E_*)\Pi_0(\omega_t\circ\Phi_t)$.
Interpolating the $H^1$ and $H^2$ terms into $W^{1,p}$ gives
\[
 \|\xi^\nu(t)-\xi_\nu\|_{W^{1,p}}
 \le C\epsilon^{1-\vartheta_q-\vartheta_p}\nu^{-1}\|f_t\|_{P_c}.
\]
In $W^{1,p}$ use the exact identity
\[
 \mathcal G(r^\nu(t),\xi_\nu)=\nu^{-1} E_{\psi^\nu(t)}D^{-1}f_t
                     +W_{\psi^\nu(t)}^{\rm bal}(\xi^\nu(t)-\xi_\nu).
\]
Differentiate only the left side, with $\xi_\nu$ fixed. On the right
use strong continuity and $D^{-1}:L^{P_c}\to W^{1,p}$ for the first
term and \eqref{ge17ch:fast-bound} for the second. In particular
no $W^{2,p}$ estimate on $e_t^\flat$ is used.
For $h=L_\nu^{-1}g$ with smooth $g$ this gives
\begin{equation}\label{response:gap}
 \|(\nu L_\nu^{-1}-M_\nu)g\|_{W^{3,p}}
 \le C\epsilon^{1-\vartheta_q-\vartheta_p}\|g\|_{P_c}.
\end{equation}
The estimate extends by density, using the fixed-$\nu$ inverse
$L^2\to H^4$. In particular
$\|L_\nu^{-1}\|_{L^{P_c}\to W^{3,p}}\le C/\nu$.

\emph{Reaching $L^2$ forcing.}
Split an $L^2$ unit vector at frequency $N=\lceil\epsilon^{-3}\rceil$.
For the low modes Bernstein's inequality bounds the right side of
\eqref{response:gap} by $C\epsilon^{1-\vartheta_q-\vartheta_p}N^{\vartheta_{P_c}}=o(1)$:
the exponent $1-\vartheta_q-\vartheta_p-3\vartheta_{P_c}$ exceeds
$1-\vartheta_p-4\vartheta_{P_c}>0$. For the high part $g$, put $k=D^{-2}g$.
Fourier localization and interpolation give
$\|k\|_{W^{3,s}}\le C_s N^{-2/s}$ for $s=p,P_c$ (interpolate the
$H^3$ and $H^4$ estimates). Thus $M_\nu g=O_{W^{3,p}}(N^{-2/p})$.
Moreover
\[
 \nu L_\nu^{-1}g=k-L_\nu^{-1}(L_\nu-\nu D^2)k .
\]
The operator in parentheses maps $W^{3,P_c}$ uniformly into $L^{P_c}$
by the two Jacobian terms and the uniform $W^{3,P_c}$ bound on
the branch. The last term is therefore
$O(\nu^{-1}N^{-2/P_c})=O(\epsilon^{1-3\vartheta_{P_c}})=o(1)$ in $W^{3,p}$. This proves \eqref{fin:physical-inverse} on $L^2$,
hence on all the stated source spaces by restriction.

For any smooth scalar function $m$, let $v=\Pi_0m(\Psi_*)$.
On input $Dv\in L^\infty$ the limit gives $Rv$. Such $v$ span an infinite-dimensional
space and $R$ is injective, proving the last claims.
\end{proof}

\subsection{Compatible forcing}\label{fin:sensitivity}

By \eqref{proj:criterion} and injectivity of $R$, the kernel of
the limit in \eqref{fin:physical-inverse} consists exactly of compatible
sources. We estimate the norm of $L_\nu^{-1}$ on this kernel,
allowing the source to vary with $\nu$. The little-$o$ estimate in
Theorem~\ref{nl17:inverse:inverse} concerns $\mathcal S_\nu$ for a fixed source.

\begin{corollary}[Sharp inverse on compatible sources]\label{fin:fastinverse}
For each $2<P\le\infty$, in the same symmetry class,
\[
 \sup_{0\ne f\in L^P,\ \mathcal Pf=0}
 \frac{\|L_\nu^{-1}f\|_{H^3}}{\|f\|_P}\asymp_P\nu^{-1/2}.
\]
\end{corollary}
\begin{proof}
Take $2<p<P$ with $\vartheta=1-2/p<1/6$. We refine the proof of
Theorem~\ref{dec:analytic}, with its notation.
For $h=L_\nu^{-1}f$ the affine path argument applies without change:
$h\in W^{4,P}$ for finite $P$ by elliptic regularity (restrict
to a smaller finite exponent for $P=\infty$), enough for
$\omega_t\circ\Phi_t$ to vary continuously in $W^{2,p}$.
The $L^p$ norm of the difference of the two nonlinear sources
$\mathcal N(\xi^\nu(t))-\mathcal N(\xi_\nu)$ is
$O(\epsilon^{-\vartheta}Y_\epsilon(\xi^\nu(t)-\xi_\nu))
=O(\epsilon^{1-2\vartheta}\eta_t)$.
The residual in the equation for $\xi^\nu(t)$, divided by $\nu$,
has $L^p$ norm $O(\eta_t)$ before we apply $\mathcal S_\nu$.
Combining these two bounds with \eqref{nl17:inverse:main} gives
$\|\xi^\nu(t)-\xi_\nu\|_{H^1}\le C\epsilon\eta_t$.
Thus \eqref{fin:linear-response}
also holds in $H^1$ with $C\epsilon\|f\|_P$ on the right.

Write $\delta=\|\psi^\nu-\Psi_*\|_{W^{3,p}}=O(\epsilon^{3/2-\vartheta})$.
Since $E_*D^{-1}f=0$ by compatibility,
$\|E_{\psi^\nu}D^{-1}f\|_{W^{1,p}}\le C\delta\|f\|_P$.
Indeed, in the conjugation formula the change of metric perturbs
the projection by $O(\delta)$ in operator norm on $W^{1,p}$
by Theorem~\ref{ge17ch:projection}. Integrating along the segment
from the identity to $\Phi$ gives
$\|(D^{-1}f)\circ\Phi-D^{-1}f\|_{W^{1,p}}\le C\delta\|f\|_P$.
Set $k=\nu h$. Applying \eqref{fin:linear-response} in both norms gives
\[
 \|k\|_{W^{3,p}}\le C\epsilon^{1-2\vartheta}\|f\|_P,\qquad
 \|Q_\nu k\|_{H^1}\le C\epsilon\|f\|_P.
\]
By Lemma~\ref{oudec:sobolev-DU} and
\eqref{nl17:chart:mixed-derivative},
\[
 \|(Q_\nu-B_1D)k\|_{H^1}
 \le o(1)\|k\|_{H^3}
       +C\epsilon^{1/2-\vartheta}\|k\|_{W^{3,p}} .
\]
Since $3/2-3\vartheta>1$, inversion and absorption give the upper bound.

To prove the reverse inequality, choose a regular Hamiltonian rectangle disjoint from
its central reflection. Put
$f=\chi(s)\zeta'(t)\sin(s/\epsilon)$ there for nonzero smooth
compactly supported cutoffs and extend by central symmetry and zero.
This is a transport derivative and hence compatible.
Its $L^\infty$ norm is bounded and its $L^2$ norm bounded below by
oscillatory averaging. Integration by parts in $s$ yields
$\|Tf\|_{H^{-1}}\le C\epsilon$, while
$\|\nabla f\|_2\le C/\epsilon$. Pair $L_\nu h=f$ with $f$.
Since $a\in W^{1,p}$, the contribution of $T(Dh+ah)+\nu D^2h$
to this pairing is bounded by $C\epsilon\|h\|_{H^3}$. Sobolev
embedding bounds the contribution of the two remaining Jacobians
by $C\|\psi^\nu-\Psi_*\|_{H^3}\|h\|_{H^3}$.
Proposition~\ref{dec:physical} now proves the lower bound. This is an
operator-norm test: the source oscillates on the scale $\epsilon$
and depends on $\nu$.
\end{proof}

\subsection{Viscosity as a parameter}
\begin{corollary}[Sharp dependence on viscosity]\label{fin:speed}
On each branch set $\psi^0=\Psi_*$. Uniformly for
$0\le\nu^\prime<\nu$ sufficiently small at fixed aspect,
\[
 \|\psi^\nu-\psi^{\nu^\prime}\|_{H^3}\asymp \nu^{3/4}-(\nu')^{3/4},
 \qquad \|\partial_\nu\psi^\nu\|_{H^3}\asymp\nu^{-1/4}.
\]
Thus the branch is bi-Lipschitz in $H^3$ as a function of $\nu^{3/4}$.
\end{corollary}
\begin{proof}
Write $\dot u=\nu\partial_\nu u$, $\mathscr L_\nu=T+\nu D$ and $w_\nu=w_\nu^0$.
The inverse $\mathscr L_\nu^{-1}:H^{-1}\to H^1$ on mean-zero data satisfies
$\|\nu \mathscr L_\nu^{-1} D\|_{H^1\to H^1}\le1$ in Dirichlet norm by energy.
For $\nu>0$ the inverse depends differentiably on $\nu$, also from
mean-zero $L^p$ to mean-zero $W^{2,p}$ for $1<p<\infty$, by elliptic
regularity and the inverse identity.
For $0<\lambda<1$ the equations give
\[
 \dot w_\nu=(I-\nu \mathscr L_\nu^{-1}D)w_\nu,\qquad
 w_\nu-w_{\lambda\nu}
    =(1-\lambda)\mathscr L_{\lambda\nu}^{-1}\mathscr L_\nu\dot w_\nu .
\]
Since $\mathscr L_{\lambda\nu}^{-1}\mathscr L_\nu=I+(1-\lambda)\nu \mathscr L_{\lambda\nu}^{-1}D$,
this product and its inverse have Dirichlet operator norms at most
$1/\lambda$ and $2$, respectively. The first identity gives
$\|\dot w_\nu\|_{H^1}\lesssim\nu^{3/4}$.
Fixing $\lambda$ sufficiently small, the two-sided bounds
\eqref{nl17:entry:original-H2} make the difference on the left at
least $c\nu^{3/4}$ in $H^1$, proving the reverse derivative estimate.
Now the inverse bound gives
$\|w_\nu-w_{\lambda\nu}\|_{H^1}\gtrsim(1-\lambda)\nu^{3/4}$
for every $\lambda$. Integrating the derivative gives the matching
upper bound since $1-\lambda^{3/4}\asymp1-\lambda$.

We show that $\dot r_\nu=R\dot w_\nu+o_{H^3}(\epsilon^{3/2})$.
Take $p>2$ with $\vartheta=1-2/p<1/8$ and write $\xi=\xi_\nu$, $r=r_\nu$.
The fixed point is $C^1$ in $W^{2,p}$ at each $\nu>0$ by the implicit
function theorem, since the fixed point is interior and the map
contracts in the equivalent $Y_\epsilon$ norm. Differentiating gives
\[
 \dot\xi=(I-\mathcal S_\nu D)\xi-
                     \mathcal S_\nu\mathrm D\mathcal N(\xi)[\dot\xi].
\]
The last operator has norm $O(\epsilon^{1-2\vartheta})$ on
$Y_\epsilon$. As $D\xi$ is compatible, \eqref{dec:entry} and the
radius of the ball yield
\[
 Y_\epsilon(\dot\xi)\lesssim \epsilon^{3/2}
          +\epsilon^{1-\vartheta}\|\xi\|_{W^{2,p}}
          \lesssim\epsilon^{3/2-2\vartheta},\qquad
 \|\dot r\|_{W^{3,p}}\lesssim\epsilon^{3/2-3\vartheta}.
\]
Subtract the passive derivative identity. The energy bound on
$\mathcal S_\nu D$, \eqref{nl17:closure:leading-error} and the
contraction estimate give
$\|\dot\xi-\dot w_\nu\|_{H^1}
 \lesssim\epsilon^{5/2-\vartheta}+\epsilon^{5/2-4\vartheta}$.

Differentiate the selection identity. The term obtained by
differentiating $W_{\psi^\nu}^{\rm bal}$ has $H^1$ norm at most
$C\|\dot r\|_{W^{3,p}}\|\xi\|_{W^{2,p}}
 =O(\epsilon^{2-4\vartheta})$ by \eqref{nl17:chart:mixed-derivative}.
Replacing $W_{\psi^\nu}^{\rm bal}\dot\xi$ by $\dot\xi$ introduces
an error in $H^1$ bounded by
$C\|r\|_{W^{3,p}}\|\dot\xi\|_{H^2}=O(\epsilon^{2-3\vartheta})$
as in Proposition~\ref{dec:physical}. Lemma~\ref{oudec:sobolev-DU}
therefore gives
\[
 \|B_1D\dot r-\dot w_\nu\|_{H^1}
   \le o(1)\|\dot r\|_{H^3}+o(\epsilon^{3/2}).
\]
Invert and absorb to obtain the desired approximation.
Integrating the error against $d\nu/\nu$ from $\nu^\prime$ to
$\nu$ gives $o(1)(\nu^{3/4}-(\nu')^{3/4})$ uniformly in the two
viscosities. Apply the two-sided passive estimate and the
isomorphism $R:H^1\to H^3$, then use continuity
at zero.
\end{proof}

\paragraph{Completion of the main theorem.}
\emph{Part (i).} Fix $\alpha_0$ and take $\nu>0$ sufficiently
small. Section~\ref{nl17:closure:section} constructs a smooth solution
near each of the two Euler states in Theorem~\ref{ou17:classification}.
Corollary~\ref{dec:count} excludes any other solution in the fixed
$C^2$ ball. By the proof of Theorem~\ref{nl17:closure:realization},
each branch converges in $C^2$ to its corresponding Euler state.
Continuity of $\mathfrak m$ therefore transfers the opposite signs in
\eqref{ou17:cl-two-mu} to the viscous branches.
Theorem~\ref{ou17:regularity} establishes the stated regularity
of both limits, and Corollary~\ref{dec:holder} strengthens the
convergence to $W^{4,p}$ for every $1<p<\infty$.
Theorem~\ref{dec:analytic} proves that the linearization is invertible
and that the branches are locally real analytic at positive viscosity.

\emph{Part (ii).} Theorem~\ref{fin:physicalprofile} identifies
the limit $r_1$ of $r_\nu/\nu$ and establishes its sharp Sobolev
threshold $s=5/2$. The Fourier band estimates in
Theorem~\ref{dec:spectrum} yield the second threshold $s=9/2$
for $\Psi_*$ and the remaining Sobolev rates. After subtracting
$\nu r_1$, we obtain the sharp $H^2$ estimate for the remainder
from Corollary~\ref{fin:endpoint}.

\emph{Part (iii).} The uniform vorticity asymptotic follows
from Theorem~\ref{sharp:exact}, with $K_*$ given by
\eqref{sharp:constant}. Corollary~\ref{dec:holder} supplies the
$C^{3,\beta}$ and $W^{4,p}$ estimates, including the logarithmic
factor in the upper bound for $1<p<2$.

\appendix
\section{A drift-independent modulus on a flat torus}
\label{cg17:rev18:drift-appendix}

The key point is to truncate twice: locally to obtain a comparison
estimate and globally to pay only for the range of values under
consideration.

\begin{proof}[Proof of Lemma~\ref{cg17:drift}]

We first establish a local comparison estimate.  In a Euclidean disk
$B_R$, let $w\in H^1_0(B_R)$ solve
$-\Delta w+b\cdot\nabla w=f$.  Existence follows from the coercive
bilinear form on $H^1_0$: its drift term is skew because the boundary
trace vanishes.  For $k\ge0$ put $w_k=(w-k)_+$ and
$A_k=\{w>k\}$.  The same cancellation gives
\[
 \|\nabla w_k\|_2^2\le\|f\|_\infty\int w_k.
\]
The scaled disk inequality
$\|w_k\|_4\le CR^{1/2}\|\nabla w_k\|_2$ implies
\[
 \|w_k\|_4\le CR\|f\|_\infty|A_k|^{3/4},
 \quad
 |A_h|\le
 \left(\frac{CR\|f\|_\infty}{h-k}\right)^4|A_k|^3
 \quad(h>k).
\]
For completeness, take $k_j=K(1-2^{-j})$ and divide the last
inequality by $|B_R|$.  If $K=cR^2\|f\|_\infty$ with $c$
sufficiently large, induction gives
$|A_{k_j}|/|B_R|\le2^{-2j}$.  Hence $w\le K$ almost everywhere.
Applying the same argument to $-w$ proves
\begin{equation}\label{cg17:comparison}
 \|w\|_\infty\le CR^2\|f\|_\infty.
\end{equation}

Put $F=\|f\|_\infty$; the case $F=0$ follows by the energy test.
Take $r$ sufficiently small that $\sqrt r$ is below the injectivity
radius. Let $a=\min_{\overline B_r}v$, $\delta=\max_{\overline B_r}v-a$
and $u=\min\{(v-a)_+,\delta\}$. Testing the global equation with $u$
gives
\[
 \int_{\mathcal M}|\nabla u|^2=\int_{\mathcal M}fu
 \le |\mathcal M|F\delta ,
\]
because the drift acts on a primitive of the truncation. For
$r<\rho<\sqrt r$ subtract the zero-boundary comparison solution on
$B_\rho$. The homogeneous maximum principle and
\eqref{cg17:comparison} show that the boundary maximum of $v$ is
at least $a+\delta-CrF$ and the boundary minimum at most $a+CrF$.
The maximum principle follows by testing a positive part with zero
trace. Ordinary local elliptic regularity for each fixed smooth drift
justifies using continuous representatives.

Thus for almost every such $\rho$,
\[
 (\delta-2CrF)_+^2\le
 (\operatorname{osc}_{\partial B_\rho}u)^2
 \le 2\pi\rho\int_{\partial B_\rho}|\partial_\tau u|^2 .
\]
Integrate with $d\rho/\rho$ to get
$(\delta-2CrF)_+^2\log(1/r)\le C_{\mathcal M}F\delta$.
Either $\delta\le4CrF$ or we divide by $\delta$ to conclude.
A finite chain of disks and zero mean give the supremum bound.
All geometric constants are uniform for the indicated rectangles.
\end{proof}

\section{Critical blocks and the graph on a prescribed geometry}\label{app:graph}
\subsection{Isolation of critical components}
\begin{proof}[Proof of Lemma~\ref{cg19:Reeb-stars}]
There are finitely many critical points.  The local definite and
hyperbolic Morse models show that each critical level is locally a
point, a regular arc, or a crossing of four arcs.  Away from small
critical-point disks, its regular part is a compact one-dimensional
manifold with boundary, with finitely many components.  In particular
each critical level has finitely many connected components.  Those
containing critical points are compact, and finitely many disjoint
open sets $N_K$, with disjoint closures, can be placed around them.
Choose each $N_K$ to exclude all other critical points.

Write $c_K=\Psi(K)$.  For $\varepsilon>0$ let $A_K(\varepsilon)$
be the connected component of the compact band
$\{|\Psi-c_K|\le\varepsilon\}$ containing $K$.  These compact
connected sets are nested as $\varepsilon\downarrow0$.  Their
intersection is a connected subset of $\{\Psi=c_K\}$ containing
$K$, and hence is exactly $K$.  Compactness therefore implies
$A_K(\varepsilon)\subset N_K$ for all sufficiently small
$\varepsilon$.  This argument distinguishes components by location,
even when their numerical critical values agree.  Choose such an
$\varepsilon$ so that $c_K\pm\varepsilon$ are regular values and
no critical value other than $c_K$ lies between them.  Set
$U_K=\operatorname{int}A_K(\varepsilon)$, omitting the nonexistent
side at an extremum.  The local Morse models show that this interior
is connected and contains $K$, and that its closure is
$A_K(\varepsilon)$.

Every boundary component is now a compact regular level circle.
The field $\nabla\Psi/|\nabla\Psi|^2$ supplies its two-sided
regular collar, with $\Psi$ as the collar coordinate.  Each regular
annular end approaching $K$ intersects one such boundary circle;
flow in the level coordinate shows both that no incident end is
missed and that none is counted twice.  Equivalently these are
precisely the edge ends of the Reeb star at $K$; parallel edges
contribute distinct boundary circles.  There are finitely many,
by the finite local Morse models and the compact regular remainder.

After all blocks have been removed there are no critical points.
Each connected component of the remaining compact surface is
therefore a regular level fibration over a compact interval.  Flow
in the same field trivializes it.  Its fibers are circles and, after
separating connected components, it is an annulus.  Finiteness
follows from the finite number of boundary circles.  Shrinking the
bands first, and then choosing smaller collars, puts them inside
any prescribed open flattening intervals.  This proves the last
assertion as well.
\end{proof}

\subsection{Solving the graph on a prescribed near-cellular geometry}

The frozen graph can be solved explicitly.  This calculation shows why the
cycle does not introduce a free current once the edge values match.  Suppose the two saddle values are
distinct, with
\[
 m<a<b<M.
\]
Label the lower edge $e_0$, the two middle edges $e_1,e_2$,
and the upper edge $e_3$. Their height intervals are
\[
 I_{e_0}=(m,a),\qquad I_{e_1}=I_{e_2}=(a,b),\qquad I_{e_3}=(b,M).
\]
For brevity we write $P_j=P_{e_j}$ and use the same convention for
$C_j,Q_j,q_j$ and $W_j$.
For the lower endpoint $\ell_e$ of each edge put
\begin{equation}\label{cg17:quadratures}
 \begin{split}
 Q_e(s)&=\int_{\ell_e}^s C_e(t)\,dt,
 \qquad q_e=\int_{I_e}C_e(t)\,dt,\\
 R_j&=\int_a^bP_j(s)^{-1}\,ds,
 \qquad M_j=\int_a^bQ_j(s)P_j(s)^{-1}\,ds
 \quad(j=1,2).
 \end{split}
\end{equation}
In particular $R_1,R_2>0$, and $\sum_e q_e=0$.

\begin{proposition}[Frozen split-graph solver]\label{cg17:frozen}
There is a unique continuous finite-energy solution of
$(P_eF'_e)'=C_e$ with common vertex values, Kirchhoff matching,
and $\sum_e\int \tau_eF_e=0$.  Its fluxes are
\begin{equation}\label{cg17:frozen-flux}
 W_0=Q_0,\qquad W_3=Q_3-q_3,
 \qquad W_j=w_j+Q_j\quad(j=1,2),
\end{equation}
where
\begin{equation}\label{cg17:matrix}
 \begin{pmatrix}1&1\\R_1&-R_2\end{pmatrix}
 \binom{w_1}{w_2}=\binom{q_0}{M_2-M_1}.
\end{equation}
Before fixing the mean, the kernel consists of common constants.
The determinant is ${-(R_1+R_2)}$.
\end{proposition}
\begin{proof}
The zero extremal fluxes give the first two formulas in
\eqref{cg17:frozen-flux}.  The lower saddle condition is
$w_1+w_2=q_0$; the upper condition follows from it and
$\sum_e q_e=0$.  Equality of the potential drops along the two
middle edges is
$R_1w_1+M_1=R_2w_2+M_2$, which gives the second row of
\eqref{cg17:matrix}.  Its determinant is strictly negative.

Integrate $F'_e=W_e/P_e$, starting with one arbitrary saddle
value.  These integrals converge at every endpoint.  At saddles
$P_e$ has a positive limit.  At centers $C_e$ is bounded,
the endpoint flux is zero, and $P_e\asymp|s-s_v|$, so
$W_e/P_e$ is bounded.  The resulting continuous function has
finite graph energy.  Its common additive constant is fixed
uniquely by the mean, because $\sum_e\int \tau_e=4\pi^2$.
Subtracting two solutions and integrating the homogeneous equation
against their difference shows that its graph energy is zero;
connectedness makes the difference a common constant.
\end{proof}

Although the determinant tends to zero as $b-a\to0$, this does
not mean that the invariant variational problem loses coercivity.
For a mean-zero finite-energy graph function with matching saddle
traces, the ordinary torus Poincar\'e
inequality gives directly
\begin{equation}\label{cg17:graph-Poincare}
 \sum_e\int \tau_e|g_e|^2\,ds
 \le\lambda_\alpha^{-1}\sum_e\int P_e|g'_e|^2\,ds.
\end{equation}
The constant does not depend on saddle separation.  It is the
particular coordinates $(w_1,w_2)$ in a collapsing interval that
degenerate.  The outer construction will use the variational
formulation to pass through that change of graph topology.

\begin{proposition}[A uniform current bound]\label{cg17:current}
Let $F$ be a continuous finite-energy graph solution on a connected
finite Morse graph, with common vertex values and Kirchhoff
matching.  Let $C_{\rm gr}$ be the function on the graph whose restriction to each open edge is $C_e$ from \eqref{cg17:coarea}. Then
\begin{equation}\label{cg17:current-estimate}
 |P_e(s)F'_e(s)|
 \le\int_{\mathcal G_\Psi}(C_{\rm gr})_-\,ds
 =\tfrac12\int_{\mathcal G_\Psi}|C_{\rm gr}|\,ds
 \le4\pi.
\end{equation}
The bound includes endpoint limits and is independent of the
separation of the saddle values.  For coarea coefficients normalized
with Haar measure, the final constant is $1/\pi$.
\end{proposition}

\begin{proof}
Write $W_e=P_eF'_e$, so $W'_e=C_e$.  Each $F_e$ is $C^1$ on its open edge because $W_e$ is continuous
and $P_e>0$ there.  Choose a value $c$ different from all vertex values
and regular for every such $F_e$.  Such values have full measure by the
one-dimensional Sard theorem.  Each set $F_e^{-1}(c)$ is
finite: it is compactly contained in the open edge and all its
points are isolated.  Integrate $W'=C_{\rm gr}$ over the graph superlevel
set $\{F>c\}$.  Internal vertex contributions cancel by
Kirchhoff, while each boundary contribution equals $-|W|$.
Consequently
\[
 \int_{\{F>c\}}C_{\rm gr}\,ds
       =-\sum_{\{F=c\}}|W|.
\]
Every summand is bounded by $\int (C_{\rm gr})_-$.  Where $W\ne0$,
$F$ has a local inverse; approximate its value by the regular
values just used and pass to the limit.  Points with $W=0$ and
endpoint limits follow immediately.  Finally
$\int_{\mathcal G_\Psi}C_{\rm gr}=0$ and coarea gives
$\int_{\mathcal G_\Psi}|C_{\rm gr}|\le
\int_{\mathbb T^2}|\cos y|\,dx\,dy=8\pi$.
\end{proof}

This bound applies to a matched graph solution.  It would
be false for arbitrary independently assigned integration constants
on the edges.  In particular, when the saddle conductance has a
uniform positive lower bound, it controls the selected slopes at
the vertex independently of the saddle-value gap.

\section{Two estimates for the change of coordinates}\label{app:coordinate}
\subsection{The obstruction on a regular annulus}
\begin{proof}[Proof of Theorem~\ref{ge17mv:chart-failure}]
Choose a closed regular annulus $\mathcal A$ surrounding the minimum
of $\Psi_*$.  The central involution acts freely on each of its level
circles.  There are level and angular coordinates
\[
 s=\Psi_*,\qquad \varphi\in\mathbb R/(2\pi\mathbb Z),
 \qquad (x,y)\mapsto(-x,-y):\varphi\mapsto\varphi+\pi.
\]
Recall that the normalized Hamiltonian time $\theta$ in
\eqref{li17:direct-integral} has period one. Here we take $\varphi=2\pi\theta$.
The central involution commutes with the flow and shifts each circle by half a period.  Since the state belongs to
$C^{3,\vartheta}$ for every $\vartheta<1$, regular flow coordinates
are $C^{2,\vartheta}$ on a slightly larger annulus. Choose
$\beta<\vartheta<1$. Pick nested intervals strictly inside its
level interval, a cutoff $\chi(s)$ which is one on the middle interval,
and a nonzero $\chi_0$ compactly supported in the inner interval.
Choose $|\varepsilon|$ smaller than the gaps between these intervals.
Set
\begin{equation}\label{ge17mv:perturb}
 \psi_\varepsilon=\Psi_*+\varepsilon\chi(s)\cos(2\varphi)
 \quad\text{on }\mathcal A,
 \qquad \psi_\varepsilon=\Psi_*\quad\text{off }\mathcal A.
\end{equation}
A smooth cutoff at the two boundary circles makes this a global centrally even
perturbation.  It is a submersion on $\mathcal A$ for small
$\varepsilon$, so it creates no critical point.  Near the existing
critical points it is unchanged.  The perturbation has mean zero: in travel-time
coordinates the area density depends only on $s$, and the angular
average of $\cos(2\varphi)$ vanishes.

Define, before subtracting its mean,
\begin{equation}\label{ge17mv:oscillations}
 h_n=\frac1n\chi_0(\psi_\varepsilon)
                         \sin(n\psi_\varepsilon)
 \quad\text{on }\mathcal A,
 \qquad h_n=0\quad\text{outside }\mathcal A.
\end{equation}
Its support stays a positive distance from both boundary circles.
Thus $h_n$ is a global centrally even invariant of $\psi_\varepsilon$.
The term arising from differentiation of the cutoff $\chi_0$
is $O(n^{-1})$ in $L^2$. Thus
\begin{equation}\label{ge17mv:h-norm}
 \nabla h_n=\chi_0(\psi_\varepsilon)
       \cos(n\psi_\varepsilon)\nabla\psi_\varepsilon+O_{L^2}(n^{-1}).
\end{equation}
Coarea for the submersion $\psi_\varepsilon$ and the
Riemann--Lebesgue lemma give
\[
 \|h_n\|_{\mathfrak a}^2\longrightarrow
 \frac12\int_{\mathcal A}\chi_0(\psi_\varepsilon)^2
                  |\nabla_{\alpha_0}\psi_\varepsilon|^2\,dm>0.
\]

It remains to prove $E_*h_n\to0$ in Dirichlet norm.  For a reference
invariant $v$, write $v=f_e(s)$ on each graph edge and recall $P_e$ from \eqref{cg17:coarea}. Define $K_n$ on the same levels by
\[
 P_e(s)=\int_{\{\Psi_*=s\}_e}
          \frac{|\nabla_{\alpha_0}\Psi_*|^2}{|\nabla\Psi_*|}\,d\ell,
 \qquad
 K_n(s)=\int_{\{\Psi_*=s\}\cap\mathcal A}
   \frac{\nabla h_n\cdot A_{\alpha_0}\nabla\Psi_*}
             {|\nabla\Psi_*|}\,d\ell,
\]
where $A_{\alpha_0}=\operatorname{diag}(\alpha_0^2,1)$.
Coarea and Cauchy--Schwarz give
\begin{equation}\label{ge17mv:flux-bound}
 |\mathfrak a_0(h_n,v)|
 \le\frac1{2\pi}\left(\int_{\Psi_*(\mathcal A)}\frac{|K_n(s)|^2}{P_e(s)}\,ds\right)^{1/2}
           \|v\|_{\mathfrak a}.
\end{equation}
There is no claim here that graph derivatives can be prescribed
independently of their vertex conditions; the inequality holds for
every admissible invariant and is all that is required.

On every level meeting the support of $\nabla h_n$, the cutoff in
\eqref{ge17mv:perturb} equals one.  In the fixed coordinates,
$\psi_\varepsilon=s+\varepsilon\cos(2\varphi)$.
The leading contribution to $K_n(s)$ is therefore the real part of
\begin{equation}\label{ge17mv:oscillatory-flux}
 e^{ins}\int_0^{2\pi}B(s,\varphi)
     \chi_0(s+\varepsilon\cos(2\varphi))
                  e^{in\varepsilon\cos(2\varphi)}\,d\varphi,
\end{equation}
with a bounded continuous amplitude $B$ independent of $n$; the
remaining contribution is uniformly $O(n^{-1})$.  Split the circle
into the finitely many intervals of monotonicity of $\cos(2\varphi)$.
Changing variable to $u=\cos(2\varphi)$ produces an integrable
density, whose only possible endpoint singularities have order
$(1-|u|)^{-1/2}$.  The Riemann--Lebesgue lemma now proves
$K_n(s)\to0$ for every such $s$.  Both $K_n$ and $P_e^{-1}$
are uniformly bounded on this compact regular level interval.
Dominated convergence in \eqref{ge17mv:flux-bound} proves
\begin{equation}\label{ge17mv:E-small}
 \|E_*h_n\|_{\mathfrak a}\longrightarrow0.
\end{equation}

Normalize $h_n$ to unit Dirichlet norm and retain its notation.
Since $E_{\psi_\varepsilon}h_n=h_n$, equation
\eqref{ge17mv:E-small} gives
$\|(E_{\psi_\varepsilon}-E_*)h_n\|_{\mathfrak a}\to1$.
The difference of two orthogonal projections has norm at most one:
write $(\Pi_1-\Pi_2)x=\Pi_1(I-\Pi_2)x-(I-\Pi_1)\Pi_2x$ and use the orthogonality of
the two terms.  Thus its norm is exactly one.

Finally let $v_n=(I-E_*)h_n$.  Then $v_n\in\mathcal V_*$,
$\|v_n\|_{\mathfrak a}\to1$, but
\[
 (I-E_{\psi_\varepsilon})v_n
       =-(I-E_{\psi_\varepsilon})E_*h_n\longrightarrow0.
\]
The normalized $h_n$ still tend to zero in $L^2$ and hence
weakly in $H^1$ by boundedness. Subtracting any compact operator
from the projection difference therefore leaves the lower bound
one. The formula for $m'$ in the proof of Theorem~\ref{ge17ch:projection}
shows that $\nabla E_*h_n$ vanishes outside the same fixed regular
level band as $\nabla h_n$. Let $V$ be the closed linear span of the $v_n$
in $\mathcal V_*$. Given a closed finite-codimensional subspace $F$
of $\mathcal V_*$, project $v_n$ within $V$ onto $V\cap F$.
Since $V\cap F$ has finite codimension in $V$ and
$v_n\rightharpoonup0$ in $H^1$, the change is $o(1)$ in $H^1$.
The projected gradients remain supported in the band, since this
property is closed under $H^1$ convergence.
\end{proof}

\subsection{The mixed derivative on a hyperbola}\label{app:mixed}
\begin{proof}[Proof of Lemma~\ref{nl17:coarea:mixed}]
Work first with smooth $u$. We prove the estimate with the full
$W^{2,q}$ norm on a fixed square; subtracting an affine function
and applying Poincar\'e twice gives the Hessian seminorm on the unit
square. Rescaling then gives the same constant for all $R$.
Split each hyperbola at $x=y=\sqrt{s}$ and consider
its $x\ge y$ arm. Put $r=\sqrt{s}$ and $g(x)=u_y(x,x)$.
Denote the contribution of this arm to $K_Q$ by
\[
 (K_x h)(s):=\int_{\sqrt{s}}^R h(x,s/x)\,\frac{dx}{x},
 \qquad 0<s<R^2.
\]
Along the hyperbola,
\[
 \frac{d}{dx}u_y(x,s/x)=u_{xy}(x,s/x)
                         -\frac{s}{x^2}u_{yy}(x,s/x).
\]
Integration by parts, followed by
$u_y(x,s/x)=g(x)-\int_{s/x}^xu_{yy}(x,t)\,dt$, gives
\begin{align}
 (K_xu_{xy})(s)&=R^{-1}u_y(R,s/R)+(\mathcal J_{\rm tr}g)(r)+A(s)+B(s),\\
 (\mathcal J_{\rm tr}g)(r)&=\int_r^R\frac{g(x)-g(r)}{x^2}\,dx-\frac{g(r)}R,
                                                        \label{nl17:coarea:J}\\
 A(s)&=-\int_r^Rx^{-2}\int_{s/x}^xu_{yy}(x,t)\,dt\,dx,\\
 B(s)&=s\int_r^Ru_{yy}(x,s/x)\,\frac{dx}{x^3}.
                                                        \label{nl17:coarea:AB}
\end{align}
The outer-edge term is bounded in $L^q(ds)$ by the ordinary trace
theorem with $ds=R\,dy$. The term $-g(r)/R$ remains after cancellation
at the splitting point $x=y=r$. We estimate $\mathcal J_{\rm tr}g$ by a fractional
trace, $A$ by a weighted Hardy inequality, and $B$ by coarea.

For the trace term let $q'=q/(q-1)$. H\"older's inequality gives
\begin{align*}
 \left|\int_r^R\frac{g(x)-g(r)}{x^2}\,dx\right|^q
 &\le \left(\int_r^R
       \frac{|g(x)-g(r)|^q}{|x-r|^q}\,dx\right)
       \left(\int_r^R\frac{(x-r)^{q'}}{x^{2q'}}\,dx
                                                    \right)^{q-1}\\
 &\le \frac{C_q}{r}\int_r^R
       \frac{|g(x)-g(r)|^q}{|x-r|^q}\,dx.
\end{align*}
Multiplying by $ds=2r\,dr$ and integrating gives precisely the
fractional trace seminorm. The remaining term $g(r)/R$ is bounded
by its ordinary $L^q$ norm. Hence
\begin{equation}\label{nl17:coarea:trace}
 \|(\mathcal J_{\rm tr}g)(\sqrt{\cdot})\|_{L^q(ds)}
 \le C_{q,R}\|g\|_{W^{1-1/q,q}(0,R)}
 \le C_{q,R}\|u\|_{W^{2,q}(Q)}.
\end{equation}
The denominator $|x-r|^q$ is exactly the one-dimensional
Slobodeckij denominator $|x-r|^{1+(1-1/q)q}$. Thus the preceding
integral is part of the full fractional seminorm of $g$, with no
endpoint correction suppressed. The last inequality is the trace
theorem for $u_y\in W^{1,q}$ on either side of the diagonal.
Neither a gradient value at the saddle nor a pointwise Hardy inequality
for an $H^1$ function is used.

For the vertical error put
\[
 F(x)=\left(\int_0^x|u_{yy}(x,t)|^q\,dt\right)^{1/q},
 \qquad H(r)=\int_r^Rx^{-1-1/q}F(x)\,dx.
\]
Then $|A(s)|\le H(\sqrt{s})$. Integration by parts and
H\"older's inequality yield the weighted Hardy estimate
\begin{equation}\label{nl17:coarea:hardy}
 \int_0^RrH(r)^q\,dr
 \le \left(\frac q2\right)^q\int_0^RF(x)^q\,dx.
\end{equation}
For completeness, the integration by parts gives
$\int rH^q=(q/2)\int r^{1-1/q}H^{q-1}F$; the first
H\"older factor is $(\int rH^q)^{(q-1)/q}$ and the second
is $\|F\|_q$. Truncation at a positive lower endpoint proves
the inequality without assuming finiteness in advance. Thus
$\|A\|_{L^q(ds)}\le C_q\|u_{yy}\|_q$.

Finally,
\[
 \int_r^R\left(\frac{s}{x^2}\right)^{q'}\frac{dx}{x}
                      \le\frac1{2q'}.
\]
H\"older's inequality along the arm and then coarea bound
$\|B\|_{L^q(ds)}$ by $C_q\|u_{yy}\|_q$. Interchanging
$x$ and $y$ treats the other arm. Reflections treat the other
quadrants. For a smooth cutoff first take its value at the vertex.
The difference is $O(|z|)$ and is controlled by Lemma~\ref{nl17:coarea:morrey}. Approximation proves
\eqref{nl17:coarea:mixed-estimate} for all $W^{2,q}$ functions.
\end{proof}

\section{Derivative estimates below \texorpdfstring{$p=2$}{p = 2}}\label{app:low}
We prove the remaining upper bound in Corollary~\ref{dec:holder}.
The global $L^2$ estimate alone loses a power of $\epsilon$.
Localizing to level bands lets us exploit their small area.
The logarithmic factor comes from the growth of the orbit period
near a saddle.

\begin{proposition}
For $1<p<2$ set $\theta_p=1/p-1/2$. At fixed aspect,
\[
 \|r_\nu\|_{W^{4,p}}+\epsilon^{-1}\|r_\nu\|_{W^{3,p}}
        \le C_p\epsilon^{1/p}(1+|\log\epsilon|)^{\theta_p}.
\]
\end{proposition}
\begin{proof}
Write $u=w_\nu^0/\nu$, $z=u+Z$, $g=g_*$, so that
$Tz=-\nu Du$. By \eqref{fin:weighted},
$\|\sqrt G\,z\|_2\lesssim\sqrt\epsilon$. The weight is exactly the
one incurred in differentiating a level cutoff.
In a fixed small band of a saddle value put $s=f-f(v)$.
For $\epsilon\le d\ll1$ take a smooth cutoff $\chi=\chi(s)$
equal to one on $d\le |s|\le 2d$, supported on
$d/2<|s|<4d$, with $|\chi'|\le C/d$. By \eqref{lidec:arm-gradient}
and the uniform bound on $K(r^2)$, with $r$ here denoting distance
to the saddle in the disk and comparable to one outside,
\[
 \|\chi\nabla Z\|_2+\|\chi\nabla g\|_2\lesssim d^{-1/2}.
\]
Test $Tz=-\nu Du$ with $\chi^2z$. Since $T\chi=0$,
\[
 \|\chi\nabla u\|_2\lesssim
 \|\chi\nabla Z\|_2+\|z\nabla\chi\|_2
 \lesssim d^{-1/2}+\sqrt\epsilon/d\lesssim d^{-1/2}.
\]
The same bound holds with a larger cutoff, so
$\||\nabla\chi|\nabla u\|_2\lesssim d^{-3/2}$.

Now test $Tu+\nu Du=-g$ with
$\operatorname{div}(\chi^2 A_*\nabla u)$.
In the transport pairing, the term containing $T\nabla u$
integrates to zero because $T\chi=0$. The commutator term is
bounded by $C\|\chi\nabla u\|_2^2$. Integrate the source by parts and absorb
the cross term in diffusion to obtain
\[
 \nu\|\chi Du\|_2^2\lesssim
 \|\chi\nabla u\|_2^2+\|\chi\nabla g\|_2\|\chi\nabla u\|_2
        +\nu\||\nabla\chi|\nabla u\|_2^2
 \lesssim d^{-1}+\nu d^{-3}\lesssim d^{-1}.
\]
In particular $\|D w_\nu^0\|_2+\epsilon^{-1}\|\nabla w_\nu^0\|_2$
on the band is $O(\epsilon/\sqrt d)$.
Off fixed saddle bands the same tests with a fixed cutoff give
$O(\epsilon)$. At centers $\nabla g$ is bounded and $\nabla Z$ is
locally in $L^2$: in the center argument of Theorem~\ref{li17:source-modulus}
use $g=O(t)$ at level distance $t$ as in Lemma~\ref{fin:supbarrier},
so $Z=O(t)$ and
$|Yg|+|g\operatorname{div}Y|=O(t^{-1/2})$. The orbit mean formula
for $YZ$ then gives $YZ=O(t^{-1/2})$, hence $\nabla Z=O(1)$.
Remove the isolated point by a cutoff.

The band area is at most $Cd(1+|\log d|)$.
For $d=2^j\epsilon$, H\"older's inequality therefore bounds
each of the two $L^p$ norms on the band by
\[
 C_p\,\epsilon^{1/p}(1+|\log\epsilon|)^{\theta_p}
                            2^{j(1/p-1)}.
\]
This is summable for $p>1$. On $|s|\le\epsilon$ use the global
$L^2$ estimates \eqref{nl17:entry:original-H2} with the area bound
$C\epsilon(1+|\log\epsilon|)$. The local second-order bounds are
for the scalar $Dw_\nu^0$, not for each entry of the Hessian.
Only after summing over the bands do we apply the global estimate
$\|w_\nu^0\|_{W^{2,p}}\le C_p\|Dw_\nu^0\|_p$ on the torus.
The summed gradient bound and zero mean give the corresponding
estimate for $\epsilon^{-1}\|w_\nu^0\|_{W^{1,p}}$ by Poincar\'e.

To transfer these estimates, choose the reconstruction exponent
$p_0>2$ close to $2$ and put $\vartheta_0=1-2/p_0<1/4$,
$\delta=\|r_\nu\|_{W^{3,p_0}}=O(\epsilon^{3/2-\vartheta_0})$.
By \eqref{nl17:closure:leading-error}, the difference $\xi-w_\nu^0$ is
$O(\epsilon^{3/2-\vartheta_0})$ in $H^2$ and
$O(\epsilon^{5/2-\vartheta_0})$ in $H^1$.
For two derivatives use the material decomposition of
Proposition~\ref{dec:physical}: projection and selected-law errors
are $O(\delta)$ in $H^2$, and the shift is
$O(\delta^{1/p})$ in $W^{2,p}$ by \eqref{dec:shift}. Composition back is bounded in $W^{2,p}$
since $pp_0/(p_0-p)\le 2p/(2-p)$ gives
$W^{1,p}\hookrightarrow L^{pp_0/(p_0-p)}$ and
$\Phi^{-1}$ is bounded in $W^{2,p_0}$.
For one derivative use instead the physical identity
$q=U(f+r_\nu)-U(f)+W_{\psi^\nu}^{\rm bal}\xi$.
Its first difference is $O(\nu)$ in $W^{1,p}$ by
Lemma~\ref{oudec:sobolev-DU} and Proposition~\ref{dec:physical};
apply \eqref{ge17ch:fast-bound} to the other term.
These errors fit the stated bounds. Invert $D$ once more.
\end{proof}

\section*{Funding}
Gao's research is supported in part by the National Natural Science Foundation of China under Grant~12494541. Lin's research is supported in part by the National Natural Science Foundation of China under Grant~12494544.

\section*{Acknowledgment of assistance}
AI tools assisted in mathematical drafting, proof review and editorial preparation.

\phantomsection\addcontentsline{toc}{section}{References}
\setlength{\bibsep}{4pt plus 1pt minus 0.5pt}
\bibliographystyle{plainnat}
\bibliography{okamoto_fixed_aspect_submission_final}

\newcommand{\authorinfo}[3]{%
  \begin{minipage}[t]{0.48\linewidth}
    \raggedright\small
    \textsc{#1}\\[3pt]
    #2\\[2pt]
    \href{mailto:#3}{\nolinkurl{#3}}
  \end{minipage}}
\par\bigskip\noindent
\authorinfo{Chen Gao}
  {School of Mathematical Sciences,\\
   University of Science and Technology of China,\\
   Hefei 230026, China}
  {gaochen@amss.ac.cn}%
\hfill
\authorinfo{Zhiwu Lin}
  {School of Mathematical Sciences,\\
   Fudan University,\\
   Shanghai 200433, China}
  {zwlin@fudan.edu.cn}
\end{document}